\pdfoutput=1
\documentclass[10pt,reqno]{amsart}
\usepackage[margin=1in]{geometry}
\usepackage{amsmath,amssymb,amsthm,mathtools,mathrsfs,microtype,booktabs}
\usepackage[colorlinks=true]{hyperref}
\usepackage[capitalise,nameinlink]{cleveref}
\usepackage{cite}
\allowdisplaybreaks
\numberwithin{equation}{section}
\newtheorem{theorem}{Theorem}[section]
\newtheorem{proposition}[theorem]{Proposition}
\newtheorem{lemma}[theorem]{Lemma}
\newtheorem{claim}[theorem]{Claim}
\newtheorem{corollary}[theorem]{Corollary}
\theoremstyle{definition}
\newtheorem{definition}[theorem]{Definition}
\theoremstyle{remark}
\newtheorem{remark}[theorem]{Remark}
\newcommand{\C}{\mathbb C}
\newcommand{\R}{\mathbb R}
\newcommand{\N}{\mathbb N}
\newcommand{\Z}{\mathbb Z}
\newcommand{\be}{\begin{equation}}
\newcommand{\E}{\mathbb E}
\newcommand{\cA}{\mathcal A}

\newcommand{\cL}{\mathcal L}

\newcommand{\al}{\alpha}
\newcommand{\e}{\varepsilon}
\newcommand{\Pp}{\mathbb P}
\newcommand{\one}{\mathbf1}
\newcommand{\Id}{\mathrm I}
\newcommand{\Tr}{\operatorname{Tr}}
\newcommand{\tr}{\operatorname{Tr}}
\newcommand{\diag}{\operatorname{diag}}

\newcommand{\supp}{\operatorname{supp}}
\newcommand{\av}{\operatorname{av}}
\newcommand{\bT}{\mathbb T}
\newcommand{\ZL}{\mathbb T_L^d}
\newcommand{\dd}{\,\mathrm d}
\newcommand{\ii}{\mathrm i}
\newcommand{\oo}{\mathrm o}
\newcommand{\OO}{\mathrm O}

\newcommand{\fd}{\mathfrak d}
\newcommand{\fc}{\mathfrak c}
\newcommand{\fC}{\mathfrak C}
\newcommand{\1}{\mathbf{1}}
\newcommand{\bepsilon}{\boldsymbol{\varepsilon}}
\newcommand{\boldeta}{\boldsymbol{\eta}}

\newcommand{\En}{\mathscr{E}}
\newcommand{\tg}{t_{\rm{GOE}}}
\newcommand{\wt}{\widetilde}
\newcommand{\wh}{\widehat}

\DeclareMathOperator{\re}{Re}
\DeclareMathOperator{\im}{Im}
\newcommand{\cD}{\mathscr L}

\newcommand{\p}[1]{({#1})}
\newcommand{\pb}[1]{\bigl({#1}\bigr)}
\newcommand{\pB}[1]{\Bigl({#1}\Bigr)}

\newcommand{\pa}[1]{\left({#1}\right)}

\newcommand{\q}[1]{[{#1}]}
\newcommand{\qb}[1]{\bigl[{#1}\bigr]}

\newcommand{\qa}[1]{\left[{#1}\right]}

\newcommand{\hbb}[1]{\biggl\{{#1}\biggr\}}

\newcommand{\ha}[1]{\left\{{#1}\right\}}

\newcommand{\absb}[1]{\bigl\lvert #1 \bigr\rvert}
\newcommand{\absB}[1]{\Bigl\lvert #1 \Bigr\rvert}
\newcommand{\absbb}[1]{\biggl\lvert #1 \biggr\rvert}

\newcommand{\absa}[1]{\left\lvert #1 \right\rvert}

\newcommand{\normB}[1]{\Bigl\lVert #1 \Bigr\rVert}

\newcommand{\norma}[1]{\left\lVert #1 \right\rVert}

\newcommand{\avg}[1]{\langle #1 \rangle}

\newcommand{\cal}{\mathcal}
\renewcommand{\bar}{\overline }

\title[Local laws and GOE statistics for Anderson models]
{Delocalization and Bulk Universality for Finite-Volume Anderson Models at Weak Disorder} 

\author{Fan Yang$^\star$}
\author{Jun Yin$^\dagger$}

\thanks{$^\star$Yau Mathematical Sciences Center, Tsinghua University, and Beijing Institute of Mathematical Sciences and Applications, Beijing, China, \href{mailto:fyangmath@mail.tsinghua.edu.cn}{fyangmath@mail.tsinghua.edu.cn}}

\thanks{$^\dagger$Department of Mathematics, University of California, Los Angeles, \href{mailto:jyin@math.ucla.edu}{jyin@math.ucla.edu}}

\begin{document}
\begin{abstract}
We consider the Anderson model on the discrete torus \((\mathbb Z/L\mathbb Z)^d\) with \(N=L^d\) sites in dimensions \(d\ge3\). The site potentials are i.i.d.~random variables with mean zero, unit variance, and finite moments of all orders. For any fixed \(\varepsilon>0\) and disorder strength \(L^{-1/2+\varepsilon}\le\lambda\le L^{-\varepsilon}\), we prove complete delocalization and quantum unique ergodicity of the bulk eigenvectors and establish fixed-energy GOE statistics for the bulk eigenvalues. These results hold throughout the interior of the free Laplacian's spectral band in dimensions \(d\ge3\). Our proof relies on a local law for the Green's function. We establish this law for Gaussian disorder using a Brownian flow of the diagonal potential and then extend it to general disorder by Green's function comparison.
This work grew out of our study of OpenAI's preprint on the absolutely continuous spectrum of the infinite-volume Anderson model at weak disorder and draws on earlier research on Anderson models and random band matrices.
\end{abstract}

\maketitle
\tableofcontents

\section{Introduction}\label{sec:introduction}

In his seminal paper, Anderson~\cite{Anderson} introduced a tight-binding model for electron transport in disordered media and showed that a random potential can suppress transport even when electrons can hop between neighboring lattice sites. One of the simplest versions of his model is the random Schr\"odinger operator (RSO) \(H=-\Delta+\lambda V\) on \(\mathbb Z^d\), where \(\Delta\) is the graph Laplacian, \(V\) is a diagonal potential with i.i.d.\ entries, and \(\lambda>0\) is the disorder strength. Early work on disordered chains related transport to the spatial decay of individual eigenstates~\cite{mott1961theory,Borland1963TheNature,ishii1973localization}. The scaling theory of Abrahams, Anderson, Licciardello, and Ramakrishnan~\cite{PRL_Anderson} predicts that in dimensions one and two, eigenstates remain localized even at arbitrarily weak disorder. At a bulk energy, the characteristic length \(\ell\) of this spatial decay, called the \emph{localization length}, is predicted to satisfy \(\ell\asymp\lambda^{-2}\) in one dimension (1D) and \(\log\ell\asymp\lambda^{-2}\) in two dimensions (2D) as \(\lambda\to0\). In dimensions \(d\ge3\), an Anderson transition is expected: at weak disorder, bulk states are expected to be delocalized and states near the spectral edges are localized; at sufficiently strong disorder, localization is expected throughout the spectrum. For accounts of the physical and mathematical theory of Anderson localization, see~\cite{evers2008anderson,Kirsch2007,Aizenman_book,LifshitsGredeskulPastur1988,LeeRamakrishnan1985}.

In 1D, Anderson localization has long been established both in the continuum and on the lattice~\cite{GMP,KunzSou,Carmona1982_Duke}, and also extends to singular distributions of the random potential~\cite{Carmona1987,Damanik2002}. More recently, large deviation estimates for transfer matrices have yielded simpler proofs of localization for the 1D lattice model~\cite{BucajEtAl2019,JitomirskayaZhu2019}. In higher dimensions, the multiscale analysis introduced by Fr\"ohlich and Spencer~\cite{FroSpen_1983} led to the first proofs of localization at large disorder and near spectral edges~\cite{FroSpen_1985,DelyonLevySouillard1985}. Von Dreifus and Klein~\cite{vonDreifusKlein1989} later streamlined the multiscale argument for the lattice model. For continuum operators with Anderson-type disorder, Barbaroux, Combes, and Hislop~\cite{BarbarouxCombesHislop1997} used multiscale analysis to prove localization near the edges of spectral gaps. 
Aizenman and Molchanov~\cite{Aizenman1993} introduced the fractional moment method and proved that fractional moments of the Green function decay exponentially. Subsequent work used this method to obtain bounds at weak disorder~\cite{Aizenman1994}, derive finite-volume criteria for localization~\cite{ASFH2001}, and establish localization for continuum models~\cite{AENSS2006}. 
Using multiscale analysis, Germinet and De Bi\`evre~\cite{GerminetDeBievre1998} established dynamical localization for both lattice and continuum models. Germinet and Klein~\cite{GerminetKlein2001} subsequently developed a bootstrap multiscale analysis that yields strong dynamical localization. Other crucial tools developed in the theory include the Combes--Thomas estimate~\cite{CombesThomas1973}, rank-one perturbation theory and spectral averaging~\cite{SimonWolff,JaksicLast2000,Marx2011}, and a multiscale analysis based on finite-volume eigenfunctions~\cite{ElgartKlein2019}. 
For continuum models with Bernoulli disorder, Bourgain and Kenig combined quantitative unique continuation with multiscale analysis to prove localization near the spectral edge~\cite{Bourgain2005}. Related work treated large Bernoulli disorder~\cite{Bourgain2005Bernoulli} and more general singular site distributions~\cite{AizenmanEtAl2009Bernoulli,Germinet2013}. On the lattice, early work of Bourgain treated operators with Bernoulli randomness~\cite{Bourgain2004Bernoulli}. Discrete unique continuation estimates later led to proofs of edge localization in two, three, and higher dimensions~\cite{DingSmart2020,LiZhang2019,LiLiuZhang2026,Li2022LargeDisorder}. With the results in dimensions two and three, Rangamani and Zhu~\cite{RangamaniZhu2025} deduced strong dynamical localization near the lower spectral edge. Related localization results cover Anderson--Bernoulli models with long-range hopping~\cite{LiuShiZhang2025Alloy,LiuShiZhang2026LongRange} or hierarchical disorder~\cite{LiuShiZhang2026Hierarchical}, as well as Anderson models with nonstationary potentials~\cite{Hurtado2026,Hurtado2026ThreeDimensions}. 
In sufficiently high dimensions, Liu, Shi, and Zhang~\cite{LiuShiZhang2026Percolation} report a nonzero absolutely continuous component for the Anderson--Bernoulli model even at arbitrarily large disorder.
For the Anderson model on an infinite strip, Bourgain~\cite{Bourgain2013Strip} bounded the Lyapunov exponents from below in terms of the strip width, and Binder, Goldstein, and Voda~\cite{BinderGoldsteinVoda2015} obtained a width-dependent upper bound on the localization length. For accounts of the mathematical theory of localization and further references, see~\cite{Kirsch2007,CarLa1990,PasturFigotin1992,Aizenman_book,Stollmann2001,Stolz2011}. 

Compared with localization, delocalization in Anderson models is less well understood. Much of the theory concerns the Bethe lattice, an infinite regular tree. Since removing a site separates the tree into independent branches, the Green functions on the rooted branches satisfy a recursion that allows an exact self-consistent calculation~\cite{AbouChacra1973,AbouChacraThouless1974}. Subsequent work in physics analyzed the localization transition~\cite{MirlinFyodorov1991Bethe} and developed a weak-disorder expansion~\cite{MillerDerrida1994}. Klein proved that, on each compact interval in the interior of the free band, the spectrum is purely absolutely continuous at sufficiently weak disorder~\cite{Klein1994,Klein1998}, and established ballistic spreading of wave packets in this regime~\cite{Klein1996Spreading}. Further proofs and extensions of absolute continuity on trees appear in~\cite{ASW2006,FroeseHaslerSpitzer2007,FroeseHaslerSpitzer2009,ArrasBordenave2023,JLW2026,JaksicLast2026Bethe}. Aizenman and Warzel showed that resonances between distant sites can produce extended states beyond the free band~\cite{Bethe_PRL,aizenman2013resonant,AizenmanWarzel2011Bounded}, and proved ballistic lower bounds on wave-packet spreading in the absolutely continuous regime~\cite{AizenmanWarzel2012Ballistic}. Drogin and Smart~\cite{DS2025} extended the weak-disorder delocalization estimates across the edges of the free band. Bapst~\cite{Bapst2014} studied the transition as the degree tends to infinity. For sufficiently large degree and a class of unbounded site potentials, Aggarwal and Lopatto~\cite{Bethe-Anderson} proved that finitely many mobility edges separate intervals of absolutely continuous spectrum from intervals of pure point spectrum. For reviews of the Bethe lattice model, see~\cite{Warzel2013Bethe,PascazioScardicchioTarzia2023}.
For sequences of finite graphs with a tree as their local limit, Anantharaman and Sabri~\cite{AnantharamanSabri2017,AnantharamanSabri2019} showed how bounds on the Green function of the limiting tree yield quantum ergodicity on the finite graphs under certain expansion assumptions. For random regular graphs of sufficiently large degree with Gaussian disorder, Liu and Lopatto~\cite{LiuLopatto2026Mobility} identified two mobility edges separating a delocalized central interval from the localized spectral tails.

On Euclidean lattices, an early rigorous result on delocalization was obtained by Bourgain~\cite{Bourgain2002Random}, who established the existence of absolutely continuous spectrum for Anderson-type models on $\mathbb Z^2$ with decaying random potentials. For the standard Anderson model with spatially homogeneous disorder, establishing delocalization is considerably more challenging. In the weak-disorder regime, polynomial lower bounds in $\lambda^{-1}$ on the localization length were obtained in~\cite{SchlagShubinWolff2002,Chen2005}. Black, Drogin, and Hern\'andez~\cite{Black:2025CMP} used tail bounds for the Dyson series to establish delocalization estimates for approximate eigenfunctions. Substantial progress has also been made in understanding quantum transport at weak disorder. On the kinetic time scale $t\asymp\lambda^{-2}$, Spohn~\cite{Spohn1977Transport} derived a transport equation for electrons scattered by random impurities, and Erd{\H o}s and Yau~\cite{ErdosYau2000Boltzmann} derived the linear Boltzmann equation for the averaged Wigner distribution of the continuum random Schr\"odinger evolution. Going beyond the kinetic time scale, Erd{\H o}s, Salmhofer, and Yau~\cite{ESY2007} established quantum diffusion on $\mathbb Z^d$ for $d\ge3$ by proving that the appropriately rescaled averaged Wigner distribution converges to a solution of the heat equation as $\lambda\to0$. Analogous results were established in the continuum for $d\ge3$~\cite{ESY2008,ESY2007Recollisions} and, more recently, in 2D by Hern\'andez~\cite{Hernandez2024Semigroup}. For the Anderson model with Gaussian disorder on $\mathbb Z^d$, $d\ge2$, Black, Drogin, and Hern\'andez~\cite{BDH2025} recently developed a self-consistent approach based on resolvent equations, establishing quantum diffusion on longer time scales and obtaining improved lower bounds on the localization length.

Alongside the infinite-volume Anderson model, considerable attention has been devoted to its finite-volume counterpart, obtained by restricting the operator to a finite box with Dirichlet or periodic boundary conditions. In the localized regime, eigenvectors are concentrated in small regions of the box, whereas in the delocalized regime, they spread throughout the system. In particular, even in dimensions one and two, delocalization is expected to occur at weak disorder when the side length of the box is much smaller than the predicted localization length. In the delocalized regime, the mass of each bulk eigenvector is expected to be approximately uniformly distributed across the box, a property known as \emph{quantum unique ergodicity} (QUE), while neighboring eigenvalues are expected to exhibit level repulsion on the scale of the mean level spacing. More precisely, the local eigenvalue statistics in the bulk are conjectured to coincide with those of the Gaussian orthogonal ensemble (GOE)~\cite{Efetov1982Metallic,ShklovskiiEtAl1993}. Conversely, in the localized regime, eigenvectors with well-separated localization centers are influenced by essentially independent regions of the random potential, leading to the prediction of Poisson eigenvalue statistics. Molchanov~\cite{Molchanov1981} first established Poisson statistics for a 1D continuum RSO. For the lattice Anderson model, Wegner~\cite{Wegner1981DOS} obtained an upper bound on the expected number of eigenvalues in a short interval. Minami~\cite{Minami1996} subsequently established a bound on the probability of finding two or more eigenvalues in such an interval and proved the Poisson limit in the localized regime in arbitrary dimensions. Higher-order estimates for eigenvalue counts were later obtained in~\cite{AizenmanWarzel2009Levels}.

GOE statistics in the delocalized regime have been established for certain quasi-1D models. Valk\'o and Vir\'ag~\cite{ValkoVirag2014} proved convergence to the $\mathrm{Sine}_1$ process~\cite{ValkoVirag2009Carousel}, the bulk scaling limit of the GOE, for weakly disordered RSOs along sequences of long, thin boxes in $\mathbb Z^2$. By treating both elliptic and hyperbolic channels in the transfer matrix, Sadel and Vir\'ag~\cite[Theorem~1.2]{SadelVirag2016} extended this result to almost every fixed energy in $(-4,4)$ for the standard Anderson model. At fixed disorder strength, Sadel~\cite{Sadel2018Antitrees} established the $\mathrm{Sine}_1$ limit along sequences of antitrees, or equivalently, on thin boxes in $\mathbb Z^3$ with a projected Laplacian. A related family of limiting statistics arises in 1D for random potentials decaying at the critical rate $|x|^{-1/2}$. In this setting, $\mathrm{Sine}_\beta$ statistics were established by Kritchevski, Valk\'o, and Vir\'ag~\cite{KritchevskiValkoVirag2012} in the discrete case and by Kotani and Nakano~\cite{KotaniNakano2014,Nakano2014GaussianBeta} in the continuum, with $\beta$ depending on the energy and the disorder strength. Despite these advances, establishing GOE statistics for the standard Anderson model on finite boxes of equal side lengths in dimensions $d\ge3$ has remained an open problem, even at weak disorder. 

In October 2026, OpenAI released several preprints reporting major breakthroughs in the study of localization and delocalization for Anderson models on $\mathbb Z^d$ and random regular graphs with uniformly distributed disorder. First, \cite{OpenAI2026PurePoint} resolves the pure-point spectrum conjecture for the Anderson model on $\Z^2$ at every positive disorder strength. The exponential decay of fractional moments of the finite-volume resolvent established in Theorem~10.1 therein also implies exponential localization of all eigenvectors. It is worth noting, however, that obtaining a quantitative upper bound on the localization length in terms of $\lambda^{-1}$ in the weak-disorder regime remains open. 
Second, \cite{OpenAI2026AbsolutelyContinuous} establishes the existence of an interval of purely absolutely continuous spectrum for the Anderson model in every dimension $d\ge3$ at sufficiently weak disorder. The interval established therein covers only part of the spectrum, and the existence of mobility edges remains open. Moreover, a quantitative characterization of the corresponding extended states in finite volume, including QUE for eigenvectors and GOE statistics for eigenvalues, remains to be established. Third, for the Anderson model on random regular graphs of fixed degree, OpenAI~\cite{OpenAI2026RegularGraphDisorder} establishes fixed-energy GOE statistics in the bulk under sufficiently weak, fixed i.i.d.\ uniform diagonal disorder.

In this paper, we study the delocalized phase of the finite-volume Anderson model on the discrete torus $(\Z/L\Z)^d$ in dimensions $d\ge3$, with side length $L$ and $N=L^d$ sites. After a scalar shift, the Hamiltonian takes the form $H=\Delta_0+\lambda V$, where $-\Delta_0$ is the adjacency matrix of the torus and $V$ is diagonal with i.i.d.\ real entries of mean zero, unit variance, and finite moments of all orders. We consider the weak-disorder regime $L^{-1/2+\varepsilon}\le\lambda\le L^{-\varepsilon}$ for fixed $\varepsilon>0$. Our results hold uniformly on compact subsets of the bulk of the free spectrum, namely $(-2d,2d)$. Throughout the bulk, we prove an entrywise local law for the resolvent of $H$ down to the nearly optimal spectral scale $\eta=N^{-1+c}$ for every fixed $c>0$. The local law implies complete delocalization of the bulk eigenvectors. At each fixed bulk energy, we also prove QUE of the eigenvectors and GOE statistics for the eigenvalues. We first prove the local law for Gaussian disorder by evolving the diagonal potential along a Brownian flow and then extend it to general disorder by Green's function comparison. 

This paper is the first in a series on the delocalized phase of the Anderson model at weak disorder in dimensions $d\ge3$, both in finite volume and on $\Z^d$. We have divided the work into several parts to keep each paper manageable and to help us develop our own understanding of the theory one step at a time. A main goal of this first paper is to establish complete delocalization, QUE, and GOE statistics for general disorder with finite moments of all orders. Under these moment assumptions, the widest range accessible to our method is $L^{-1/2+\varepsilon}\le\lambda\le L^{-\varepsilon}$. The Gaussian local law under \eqref{eq:coupling} therefore suffices for this purpose. For Gaussian disorder and, more generally, for sub-Gaussian disorder, similar results should hold for larger values of $\lambda$. In particular, in \href{https://yangf75.github.io/3D-Anderson-delocalization.html}{the second part of this series}, we establish complete delocalization, QUE, and GOE statistics for Gaussian disorder with $\lambda>0$ sufficiently small but fixed independently of $L$. We are still working through the proof and will post the paper once we fully understand the argument.
Two concurrent works address complementary aspects of the delocalized phase for Gaussian disorder. On $\Z^3$, Barez and Long~\cite{BarezLong2026Gaussian} report purely absolutely continuous spectrum on any fixed compact interval $J\subset(-6,6)$ for sufficiently weak disorder, with the threshold depending on $J$. In dimensions $d\ge3$, Fu and Wang~\cite{FuWang2026Diffusion} study the finite-volume model under assumptions similar to ours. They show that, for $\lambda^{-2}\ll T\ll\lambda^2L^2$, the mean-square displacement from a point source at time $T$ is asymptotic to $c_d T/\lambda^2$. 

\subsection{Notation}
Before proceeding, we introduce the notation used throughout the paper. We write $\N=\{1,2,3,\ldots\}$ for the natural numbers and $\C_+=\{z\in\C:\im z>0\}$ for the upper half-plane. For $\alpha,\beta\in\R$, we set $\alpha\vee\beta=\max\{\alpha,\beta\}$ and $\alpha\wedge\beta=\min\{\alpha,\beta\}$. All asymptotic statements refer to the limit $N\to\infty$. When we refer to a constant, it will not depend on $N$ or $\lambda$.
For possibly complex sequences $\xi_N$ and $\zeta_N$, the notations $\xi_N=\OO(\zeta_N)$, $\zeta_N=\Omega(\xi_N)$, and $\xi_N\lesssim\zeta_N$ all mean that $|\xi_N|\le C|\zeta_N|$ for some constant $C>0$ and all sufficiently large $N$. We write $\xi_N\asymp\zeta_N$ if both $\xi_N\lesssim\zeta_N$ and $\zeta_N\lesssim\xi_N$. We write $\xi_N=\oo(\zeta_N)$ or $|\xi_N|\ll|\zeta_N|$ if $|\xi_N|/|\zeta_N|\to0$. 
For a vector $\mathbf v$, we write $\|\mathbf v\|_p$ for its $\ell^p$ norm and $\|\mathbf v\|$ for its $\ell^2$ norm. We denote the identity matrix or operator by $\Id$. For a matrix $A$, we use $A_{ij}$ and $A(i,j)$ interchangeably and write
\[
 \|A\|_{p\to q}=\|A\|_{\ell^p\to\ell^q},\qquad
 \|A\|=\|A\|_{\rm op}=\|A\|_{2\to2},\qquad
 \|A\|_{\max}=\max_{i,j}|A_{ij}|.
\]
For a square matrix $A$, its real and imaginary parts are defined as $\re A=(A+A^*)/2$ and $\im A=(A-A^*)/(2\ii)$. For matrices $A$ and $B$ of the same size, their Hadamard product has entries $(A\odot B)_{ij}=A_{ij}B_{ij}$, and their Hilbert--Schmidt inner product is $\langle A,B\rangle=\Tr(A^*B)$.
For a vector $\mathbf v=(v_i)_i$, we write $\diag(\mathbf v)$ for the diagonal matrix whose $i$-th diagonal entry is $v_i$. Conversely, for a matrix $A$, we write $\diag(A)=(A_{ii})_i$ for the vector of its diagonal entries.
By convention, the maximum and supremum over an empty set are zero, and the minimum and infimum are $+\infty$. We say an event holds with high probability if, for every fixed $D>0$, its probability is at least $1-N^{-D}$ for all sufficiently large $N$.

\subsection{Key ideas and related work}\label{sec:idea}

Our proofs draw primarily on the two OpenAI preprints~\cite{OpenAI2026AbsolutelyContinuous,OpenAI2026RegularGraphDisorder} and also incorporate several ideas from our earlier work on random band matrices and the block Anderson model. We claim no credit for the ideas originating in those preprints. To the best of our knowledge, no complete human-written exposition of either proof is yet available. We therefore explain in our own words how we understand the main ideas of the two preprints and how we use them to prove our results. 
Along the way, we discuss earlier work that we believe introduced ideas central to both the OpenAI preprints and the present paper, even though some of these works do not directly address Anderson models or other random Schr\"odinger operators. In our view, the two preprints give insufficient credit to most of these contributions. Given the breadth of the literature, we focus on the works most closely related to our proofs. Our account is far from comprehensive, and we welcome suggestions for references we may have overlooked.
We emphasize that the discussion below is heuristic in places. Our aim is to explain what, in our view, motivates the main ideas in \cite{OpenAI2026AbsolutelyContinuous} and how these ideas relate to earlier work. 

\subsubsection{The flow approach} 

Our proof crucially combines the resolvent flow approach developed for random band matrices \cite{DYYY25_d3,YY_25,DYYY25,DY,erdHos2025zigzag,2D_Band} with the self-consistent diagonal correction idea and new observables from \cite{OpenAI2026AbsolutelyContinuous}. In both models, we introduce the randomness gradually as a matrix-valued random process while lowering the imaginary part of the spectral parameter. 

Random band matrices (RBMs) are among the most important models in the study of non-mean-field random matrices. 
Consider a \(d\)-dimensional discrete torus of side length \(WL\), with \(N=(WL)^d\) sites. A random band matrix \(H=(H_{xy})\) of bandwidth \(W\) on this torus is a Hermitian random matrix whose entries are centered and independent up to Hermitian symmetry. Its variance profile \(S_{xy}=\mathbb{E}|H_{xy}|^2\) is concentrated on pairs $(x,y)$ at distance of order \(\OO(W)\) and decays rapidly to zero at larger distances. 
Early studies in the physics literature introduced RBMs to investigate transport in disordered systems and quantum chaos \cite{PhysRevLett.64.1851,PhysRevLett.64.5,PhysRevLett.66.986}. Since then, RBMs have been studied extensively in random matrix theory and have become a paradigm for understanding the localization--delocalization transition. 

In their study of 1D random band matrices with $\sum_y S_{xy}=1$, Dubova and Yang~\cite{DY} adapted the approach of von Soosten and Warzel~\cite{10.1214/19-ECP278,Sooster2019} by coupling a Brownian flow of the matrix entries with a characteristic flow of the spectral parameter. More precisely, the entries of $H_t$ evolve as independent Brownian motions subject to Hermitian symmetry, with $\E|(H_t)_{xy}|^2=tS_{xy}$. The spectral parameter $z_t$ follows the characteristic of the complex Burgers equation $\partial_t m_t(z)=m_t(z)\partial_z m_t(z)$ that reaches the target $z_*$ at time $1$. Since $m_t(z_t)$ is constant along this characteristic and $m_1=m_{\rm sc}$ is the Stieltjes transform of the semicircle law, we have
\begin{equation} 
 \dot z_t=-m_t(z_t)=-m_{\rm sc}(z_*),\qquad
 z_t=z_*+(1-t)m_{\rm sc}(z_*).
\label{eq:zt-flow}
\end{equation}
The advantage of this choice is that, in the evolution of $G_t=(H_t-z_t\Id)^{-1}$, the term $\dot z_t G_t^2\,\dd t$ cancels the leading part of the It\^o correction $G_t\diag(S\diag G_t)G_t\,\dd t$. The remaining drift is $G_t\diag(\boldsymbol r_t)G_t\,\dd t$, where
\[
 (\boldsymbol r_t)_x=\sum_y S_{xy}\bigl((G_t)_{yy}-m_{\rm sc}(z_*)\bigr).
\]
To control the resolvent along the flow, Dubova and Yang compared $S^{1/2}\cL S^{1/2}$ with a deterministic diffusion profile, where $\cL_{xy}=|(G_t)_{xy}|^2$. With a slight abuse of notation, we call $\cL$ an $\cL$-loop.\footnote{The formal definition in \eqref{eq:Lloops} includes an additional normalization factor $\eta_t$. In~\cite{DYYY25_d3,YY_25,DYYY25,2D_Band}, similar definitions of an $\cL$-loop also include a local average over both vertices $x$ and $y$.}

To extend the results of \cite{DY} to bandwidths $W$ just above the conjectured critical scale, the main challenge is to close a stochastic bootstrap argument for the resolvent flow. The idea is to impose a priori bounds on a collection of \emph{observables} and stop the flow the first time any of these bounds is saturated. Assuming the bounds hold up to the stopping time, we prove that, with high probability, all the observables satisfy strictly stronger bounds throughout the same time interval. By continuity of the sample paths, none of the original bounds can then be saturated before the end of the flow. The key to the proof is therefore to choose the observables and the bounds on them so that this improvement is possible.

A natural choice of observables is suggested by the evolution of $\boldsymbol r_t$. Each component of $\boldsymbol r_t$ is a centered resolvent loop of length one. Its evolution involves loops of length two, including $\cL$-loops, whose evolution in turn involves longer loops. Here a resolvent loop of length $n$ is a trace of a cyclic product of $n$ resolvents with diagonal matrices between them. The resulting hierarchy of evolution equations, reminiscent of the BBGKY hierarchy in many-body dynamics, raises the question of how to control longer loops in terms of shorter ones. For 1D RBMs, Yau and Yin~\cite{YY_25} introduced deterministic approximations to the resolvent loops, which they called \emph{primitive loops}.
By tracking the differences between the resolvent loops and their primitive counterparts, Yau and Yin were able to close the hierarchy at a sufficiently high order for $W\ge N^{1/2+\varepsilon}$ with any fixed $\varepsilon>0$. Erd\H{o}s and Riabov~\cite{erdHos2025zigzag} also tracked open chains of resolvents, the analogues of loops obtained by leaving the two endpoints free. Their argument closes the hierarchy for chains of length at most $K$, where $K\ge8$ is a fixed even integer.

This approach was extended to two dimensions in~\cite{DYYY25} and to all dimensions $d\ge3$ in~\cite{DYYY25_d3}. In dimensions $d\ge3$, an additional difficulty is to capture the pointwise spatial decay of the $\cL$-loops. That is, on intermediate length scales, the diffusion profile exhibits the same $|x|^{2-d}$ decay as the Green's function of the Laplacian. To recover this decay, Dubova, Yang, Yau, and Yin~\cite{DYYY25_d3} combined the analysis of the loop hierarchy with diagrammatic expansions based on Gaussian integration by parts. More recently, Lai and Yang~\cite{2D_Band} found a way to close the flow in 2D at the level of one- and two-loop observables. They expressed resolvent loops as traces of products of resolvent blocks and used H\"older's inequality for Schatten norms to bound each trace by a product of norms of the individual blocks. Interpolating between the operator and Hilbert--Schmidt (HS) norms of these blocks then allowed them to control longer loops without tracking their evolution.

\subsubsection{Choosing observables} 

It is natural to ask whether the loop approach developed for RBMs extends to Anderson models at weak disorder. Such an extension is possible in the regime of polynomially small disorder \eqref{eq:coupling2}, although several technical issues remain to be resolved. However, it is less clear how to adapt this approach to the regime of fixed weak disorder considered in~\cite{OpenAI2026AbsolutelyContinuous}.
That paper therefore uses a different set of observables, drawing on both the RBM literature and the self-consistent approach developed by Black, Drogin, and Hern\'andez~\cite{BDH2025}.
In our view, the key is to choose observables that capture enough spatial information to close the bootstrap without the pointwise decay estimates for $\cL$-loops or the diagrammatic expansions used to derive them in~\cite{DYYY25_d3}. We now offer our interpretation of why \cite{OpenAI2026AbsolutelyContinuous} chose these observables.

We use the same flow approach as for RBMs. Let $B(t)=(B_y(t))_y$ be a vector of independent standard Brownian motions. Since only the diagonal entries evolve, the variance profile of $\diag B(t)$ corresponds to $S_{xy}=\delta_{xy}$ in the RBM setting. In the characteristic flow \eqref{eq:zt-flow}, we replace $m_{\rm sc}(z_*)$ by the solution $m(z_*)$ of the self-consistent equation \eqref{eq:self} and rescale time by the disorder variance $\lambda^2$. More precisely, given the target $z_*$, we set
\[
 H_t=\Delta_0+\lambda\diag B(t),\qquad
 z_t=z_*+\lambda^2(1-t)m(z_*),\qquad
 \eta_t=\frac{\im z_t}{\im m(z_*)}.
\]
For the moment, let $\mathcal G_t=(H_t-z_t\Id)^{-1}$ and write $\boldsymbol r_t=\diag\mathcal G_t-m(z_*)\one$. 
Following \cite{BDH2025}, we approximate $\mathcal G_t$ and its diagonal entries by $M(z_*)$ and $m(z_*)$, respectively, as defined in \eqref{eq:comparison} and \eqref{eq:self}. With the above choice of $z_t$, both deterministic approximations remain constant along the flow.

To motivate the choice of observables and the a priori bounds in \eqref{eq:running-row}--\eqref{eq:running-sharp}, we first ask what information about $\mathcal G_t$ we need to control $\|\boldsymbol r_t\|_\infty$ down to the spectral scale $N^{-1+\e}$.
First, it is natural to track the off-diagonal entries of $\mathcal G_t-M(z_*)$ as well. With a slight abuse of notation, we now include the normalization factor $\eta_t$ in the definition of $\cL$, as in \eqref{eq:Lloops}. Writing
\[
 \cL^+_{xy}=\eta_t(\mathcal G_t)_{xy}^2,\qquad
 \cL_{xy}=\eta_t|(\mathcal G_t)_{xy}|^2,
\]
we obtain from It\^o's formula
\begin{equation}\label{eq:flow-rt}
 \dd(\boldsymbol r_t)_x
 =\lambda^2\eta_t^{-1}(\cL^+\boldsymbol r_t)_x\,\dd t
   -\lambda\sum_y(\mathcal G_t)_{xy}^2\,\dd B_y(t).
\end{equation}
On any interval over which $\eta_t$ decreases by at most a constant factor, the integral of $\lambda^2/\eta_t$ is at most $\OO(1)$. Thus, to control the drift by Duhamel's principle and Gronwall's inequality, we need only the rough bound $\|\cL^+\|_{\infty\to\infty}\le C$, which follows from Ward's identity and the a priori bound on the diagonal entries. In particular, at this stage we need not track the evolution of either $\cL^+$ or $\cL$ as a matrix.

Controlling the martingale term in \eqref{eq:flow-rt} requires a finer estimate. Let $\mathcal M_{xx}$ denote the martingale part of $(\boldsymbol r_t)_x$. Its quadratic variation satisfies
\begin{equation}\label{eq:fourth-row}
 \frac{\dd[\mathcal M_{xx},\overline{\mathcal M_{xx}}]_t}{\dd t}
 =\lambda^2\sum_y|(\mathcal G_t)_{xy}|^4
 =\lambda^2\eta_t^{-2}(\cL^2)_{xx}.
\end{equation}
Under the a priori bounds on the resolvent entries, Ward's identity gives 
\begin{equation}
 \sum_y|(\mathcal G_t)_{xy}|^4
 \le \max_y|(\mathcal G_t)_{xy}|^2\sum_y|(\mathcal G_t)_{xy}|^2
 \le C\eta_t^{-1}.
\label{eq:fourth-Ward}
\end{equation}
Since $\dd\eta_t=-\lambda^2\,\dd t$, this yields only an $\OO(1)$ bound on the quadratic variation each time the spectral height decreases by a constant factor, which is insufficient to close the bootstrap. The same fourth moment plays a key role in the work of Black, Drogin, and Hern\'andez~\cite{BDH2025}. For independent standard Gaussian potentials $V_y$, the identity $\partial_{V_y}G_{xx}=-\lambda G_{xy}^2$ and the Gaussian Poincar\'e inequality give
\[
 \E|G_{xx}-\E G_{xx}|^2\le\lambda^2\E\sum_y|G_{xy}|^4.
\]
In our setting, we aim to gain an additional small factor of $\eta_t^\delta$ for some fixed $\delta>0$ over \eqref{eq:fourth-Ward}, as in \eqref{eq:running-row}. That is, $\sum_y|(\mathcal G_t)_{xy}|^4\le C\eta_t^{-1+\delta}$ throughout an interval $[t_0,t_1]$ with $\eta_{t_1}=c\eta_{t_0}$ for a constant $1/2\le c\le1$. 

To obtain this gain, we include the normalized fourth moment of each row among our observables and assume the a priori bound
\begin{equation}  
 \eta_t\sum_y|(\mathcal G_t)_{xy}|^4
 =\eta_t^{-1}(\cL^2)_{xx}\le C\eta_t^\delta.
\label{eq:fourth-row-intro}
\end{equation}
Applying It\^o's formula to this observable introduces a cubic term in the drift (see \eqref{eq:fourth-drift}). The direct estimate
\begin{equation}
 (\cL^3)_{xx}
 =\langle\cL\mathbf e_x,\cL(\cL\mathbf e_x)\rangle
 \le\|\cL\|(\cL^2)_{xx}\le C\eta_t^{1+\delta}
\label{eq:apriori-weight-Lap}      
\end{equation}
gives no gain over the a priori bound on $(\cL^2)_{xx}$. To improve the bootstrap bound, we need to gain an additional power of $\eta_t$ by exploiting the spatial structure of the $\cL$-loops. The operator norm estimate discards precisely this information. How can we recover the spatial information? In their study, Black, Drogin, and Hern\'andez~\cite[Eq.~(1.14)]{BDH2025} adapted the $T$-equation of Erd\H{o}s, Knowles, Yau, and Yin~\cite{erdos2013delocalization} to derive an approximate equation for spatial averages of $\E|G_{xy}|^2$. For RBMs in dimensions $d\ge3$, Dubova, Yang, Yau, and Yin~\cite{DYYY25_d3} combined the evolution equations for the $\cL$-loops with diagrammatic expansions based on Gaussian integration by parts to recover their precise spatial decay. Although one could try to extend this approach to the Anderson model, doing so would introduce considerable technical difficulties. What we find particularly ``magical'' about the approach in~\cite{OpenAI2026AbsolutelyContinuous} is that one can indeed extract the spatial information needed to close the bootstrap by tracking the evolution of the pseudoinverse $\mathscr L^\dagger$ of a weighted Laplacian $\mathscr L$ constructed from the $\cL$-loops.

To see how Ward's identity leads to the weighted Laplacian in \eqref{eq:weight-Laplacian}, suppose for simplicity that $\cL\one=\one$, where $\one$ is the all-ones vector. Then $\mathscr L=\Id-\cL$ is a graph Laplacian with edge weights $\cL_{xy}$.
For each site $x$, let $\mathbf e_x$ be the corresponding coordinate vector and set $f=\cL\mathbf e_x-N^{-1}\one$. Since $f\perp\one$, applying the inequality $(1-a)^{-1}\ge1+a$ to the eigenvalues of $\cL$ on $\one^\perp$ gives
\[
 (\cL^3)_{xx}-N^{-1}
 =\langle f,\cL f\rangle
 \le\langle f,\mathscr L^\dagger f\rangle-\|f\|_2^2,
 \qquad \|f\|_2^2=(\cL^2)_{xx}-N^{-1}.
\]
This inequality explains why we need two estimates on $\mathscr L^\dagger$. In \eqref{eq:running-rough}, we compare $\mathscr L^\dagger$ from above and below with $\Id+\eta_0\eta_t\Delta^\dagger$ on $\one^\perp$, where $\Delta^\dagger$ is the pseudoinverse of the standard graph Laplacian on $\Z^d$. An upper bound with a generic constant in front of $\Id$ would leave an error of order $\|f\|_2^2$, as large as the bound we seek to improve. We therefore impose the sharper upper bound \eqref{eq:running-sharp}, in which the coefficient of $\Id$ in this simplified setting is $1+\OO(\eta_t^\nu)$. The leading term then cancels with $-\|f\|_2^2$, leaving
\[
 (\cL^3)_{xx}\le N^{-1}+C\eta_t^\nu\|f\|_2^2
 +C\omega\eta_t\langle f,\Delta^\dagger f\rangle.
\]
For $d\ge3$, the last term is bounded using the interpolation inequality \eqref{eq:neutral-interpolation} below, which gives
\[
 \langle f,\Delta^\dagger f\rangle
 \le C_d\|f\|_1^{4/d}\|f\|_2^{2-4/d}.
\]
Here $\|f\|_1\le C$ by Ward's identity, and $\|f\|_2^2\le C\eta_t^{1+\delta}$ by \eqref{eq:apriori-weight-Lap}. Together, these estimates yield $(\cL^3)_{xx}\le C\eta_t^{1+\delta+\nu}$ under \eqref{eq:cubic-conditions}, a gain of $\eta_t^\nu$ over \eqref{eq:apriori-weight-Lap} for some fixed $\nu>0$.
Tracking $\mathscr L^\dagger$ has a further advantage. Passing to the inverse turns the leading quadratic drift of $\mathscr L$ into a linear drift for $\mathscr L^\dagger$ (see \eqref{eq:spatial-D-sde} and \eqref{eq:spatial-X-sde}). As in~\cite{2D_Band}, we can then use Duhamel's principle and Gronwall's inequality to close the bootstrap without tracking the evolution of longer loops.

\begin{remark} \label{remark:why-Laplacian}
It is not entirely clear to us what motivated the introduction of $\mathscr L^\dagger$ in~\cite{OpenAI2026AbsolutelyContinuous}, and we are unaware of any earlier work that uses this observable in the same way. We offer the following heuristic interpretation of this choice. In the simplified setting above, quantum diffusion suggests that, at low momenta, $\cL$ should be approximated by a translation-invariant kernel $\cL_{\rm diff}$ with Fourier coefficient
\[
 \wh{\cL}_{\rm diff}(p)=\frac{\eta_t}{\eta_t+a(p)},
 \qquad a(p)=D\wh{\Delta}(p),
\]
where $D>0$ is the diffusion coefficient and $a(p)\sim D|p|^2$ as $p\to0$. For $\mathscr L_{\rm diff}=\Id-\cL_{\rm diff}$, we then have
\begin{equation}  
 \wh{\mathscr L_{\rm diff}^\dagger}(p)
 =\pb{1-\wh{\cL}_{\rm diff}(p)}^{-1}
 =1+{\eta_t}/{a(p)},\qquad p\ne0.
\label{eq:inv-L-intro}   
\end{equation}
Thus, on $\one^\perp$, the pseudoinverse of $\mathscr L_{\rm diff}$ is simply $\Id+(\eta_t/D)\Delta^\dagger$. Establishing the diffusive profile directly in the site basis can require delicate pointwise estimates on the $\cL$-loops, as in the analysis of RBMs in~\cite{yang2021delocalization,yang2022delocalization}. In our view, the appeal of $\mathscr L^\dagger$ is that the quadratic form bounds in \eqref{eq:running-rough} and \eqref{eq:running-sharp} capture precisely the two features of the diffusion profile needed in the argument above, namely the leading identity term and the spatial decay encoded by $\Delta^\dagger$. This allows us to avoid using pointwise estimates on the individual $\cL$-loops.
\end{remark}

\subsubsection{The diagonal correction and frozen intervals}

Applying Gronwall's inequality to \eqref{eq:flow-rt} over the entire interval $[0,1]$ would introduce an integrating factor \smash{$({\eta_0}/{\eta_1})^C$} for a constant $C>0$, which can be too large for the bootstrap to close. We therefore follow the standard multiscale argument in random matrix theory and decrease the imaginary part of $z_t$ in dyadic steps. As in \eqref{eq:def-tj}, we divide $[0,1]$ into intervals $[t_j,t_{j+1}]$ so that $\eta_{t_{j+1}}=\eta_{t_j}/2$ except possibly on the last interval. The integrating factor on each interval is then at most $\OO(1)$. 

There is another difficulty. In the stochastic bootstrap for RBMs, the a priori bounds on the observables grow as $\eta_t$ decreases. In the current setting, however, some of the bounds become more stringent. For instance, \eqref{eq:fourth-row-intro} requires $\eta_t^\delta$, and the term $\eta_t/a(p)$ in \eqref{eq:inv-L-intro} decreases linearly in $\eta_t$. But the errors in the local law for $\boldsymbol{r}_t$ accumulate along the flow, and simply restarting the estimates at $t_j$ keeps the earlier fluctuations in the drift. 
For example, in the fourth-moment estimate \eqref{eq:fourth-bracket}, the factor \smash{$\eta_t^{-\delta/4}$} multiplying $\|\boldsymbol r_t\|_\infty$ can turn a negligible error at one scale into a diverging factor at a later scale.

Following \cite{OpenAI2026AbsolutelyContinuous}, we absorb the diagonal fluctuations accumulated up to time $t_j$ into a correction to the spectral parameter. More precisely, on $[t_j,t_{j+1}]$ we set
\begin{equation}
 Z_t=z_t\Id+\eta_t\diag\bigl(u_j-m(z_*)\one\bigr),\qquad
 \mathcal G_t=(H_t-Z_t)^{-1},\qquad u_j=\diag\mathcal G_{t_j}.
\label{eq:Zt-intro}      
\end{equation}
Since $Z_{t_j}$ itself depends on $u_j$, the last identity is a self-consistent equation for $u_j$. We call $[t_j,t_{j+1}]$ a \emph{frozen interval} because we keep $u_j$ fixed throughout the interval. Thus
\[
 \dot Z_t=\dot z_t\Id+\dot\eta_t\diag\bigl(u_j-m(z_*)\one\bigr)
 =-\lambda^2\diag u_j.
\]
The residual $\boldsymbol r_t=\diag\mathcal G_t-u_j$ therefore satisfies the same evolution equation \eqref{eq:flow-rt} with $\boldsymbol r_{t_j}=0$. Integrating from $t_j$ to $t$, we see that only changes in the resolvent since $t_j$ contribute to the drift.

At each interior endpoint $t_j$, we update the correction by solving the self-consistent equation in \eqref{eq:Zt-intro}, so that the next interval starts with $\boldsymbol r_{t_j}=0$. To see why we track $\re\cL^+(t)$ in \eqref{eq:running-row}, consider the map $u_j\mapsto\diag\mathcal G_{t_j}$.
By the resolvent identity, its derivative in the direction $v$ is
\smash{\(
 \eta_{t_j}\diag\bigl(\mathcal G_{t_j}\diag(v)\mathcal G_{t_j}\bigr)
 =\cL^+(t_j)v.
\)}
To control each reset and keep the accumulated correction small enough, we need a bound on $\|(\Id-\cL^+(t_j))^{-1}\|$. The upper bound on $\re\cL^+(t_j)$ in \eqref{eq:running-row} gives a positive lower bound on the real part of $\Id-\cL^+(t_j)$. Finally, at $t=1$, we remove the diagonal correction to recover the local law for the original resolvent $G(z_*)=(H-z_*\Id)^{-1}$. As shown in \Cref{lem:physical-conversion}, the resolvent identity and Ward's identity readily complete this last step.

\subsubsection{The zig-zag argument}

For general disorder, we follow the zig-zag strategy of Erd\H{o}s and Riabov~\cite{erdHos2025zigzag}, alternating between a Brownian flow (the \emph{zig}) and a Green's function comparison (the \emph{zag}).

Each zig starts at time $t_j$ with disorder law $\mu$ satisfying \eqref{eq:moment-bounds} below and coupling strength $\lambda\sqrt{t_j}$. We run the Brownian flow until time $t_{j+1}$ and then reset the diagonal correction. Conditional on the initial Hamiltonian, the estimates for the frozen interval in the Gaussian case apply without change. The Brownian increment adds a variance of $\lambda^2(t_{j+1}-t_j)=\eta_{t_{j+1}}$ at each site. Thus, with $r=\lambda\sqrt{t_{j+1}}$, the random potential at a given site $x$ now has the law of
\[
 \lambda\sqrt{t_j}\,V_x+\lambda\sqrt{t_{j+1}-t_j}\,g_x
 =r\bigl(e^{-T_j/2}V_x+\sqrt{1-e^{-T_j}}\,g_x\bigr),
 \qquad T_j=\log(t_{j+1}/t_j)\asymp\eta_{t_{j+1}}/r^2,
\]
where $V_x\sim\mu$ and $g_x$ is an independent standard Gaussian. The expression in parentheses is the Ornstein--Uhlenbeck (OU) flow at time $T_j$ started from $V_x$. In the zag step, we keep $z_{t_{j+1}}$ and $r$ fixed and use Green's function comparison along this flow to transfer the bounds from the Gaussian-divisible law at time $T_j$ back to $\mu$ at time zero. This gives the initial bounds for the next zig.

To see why the comparison error is small, recall that the OU flow preserves the first two moments of $\mu$.
The first possible moment mismatch occurs at third order and has magnitude
\[
 r^3(1-e^{-3T_j/2})|\E V_x^3|\le C r^3T_j.
\]
Estimating the derivatives at each site separately and then summing would cost a factor of $N$. The key is to use Ward's identity to sum the derivatives over the sites, which reduces this factor to $\eta_{t_{j+1}}^{-1}$.
Writing $\eta=\eta_{t_{j+1}}$, we thus gain a factor \smash{$\smash{r^3T_j/\eta\asymp r}$} in \eqref{bd:eq:B}. 
For sufficiently small $\delta>0$, this gain absorbs both the logarithmic factors and the additional factor $\eta^{-3\delta}$ arising from differentiating the cutoffs three times.

Finally, we mention that GPT devised a simpler Green's function comparison than we had anticipated. It proposed using the nested cutoffs for the canonical state constructed in \Cref{lem:cutoff}. Comparing their expectations gives the required high-probability bounds directly, without having to compare arbitrarily high moments of the resolvent observables. 

\subsubsection{Bulk universality}

The \emph{three-step strategy} is a standard approach to proving GOE or GUE universality in the bulk for a wide class of random matrix ensembles. It originated in the study of Wigner matrices and was subsequently extended to generalized Wigner matrices~\cite{ErdPecRamSchYau2010,ErdSchYau2011,erdHos2012local,erdHos2012bulk}. For a systematic account, see the monograph by Erd\H{o}s and Yau~\cite{erdHos2017dynamical}. 
The first step of this strategy is to establish a local law for the resolvent of the original ensemble. In the second step, one evolves the matrix by Brownian motion for a short time, which amounts to adding a small independent GOE or GUE matrix. The rapid local relaxation of Dyson Brownian motion~\cite{Dyson1962BM,ErdSchYau2011,LanYau2015,LANDON20191137} then yields bulk universality for the perturbed ensemble. In the third step, one uses Green's function comparison to show that removing the Gaussian perturbation leaves the limiting bulk eigenvalue statistics unchanged.

For the Anderson model, our local law provides the first step, and the fixed-energy universality theorem of Landon, Sosoe, and Yau~\cite{LANDON20191137} provides the input for the second. The main difficulty, both for RBMs and for the Anderson model, lies in the third step. A GOE or GUE perturbation has positive variance in every entry, whereas the randomness of a band matrix is concentrated near the diagonal and that of the Anderson Hamiltonian is confined to the diagonal. This mismatch in the variance profiles invalidates the comparison. We discuss two approaches to this difficulty that have emerged in the literature.

\medskip

\noindent\emph{From QUE to bulk universality.}
Xu, Yang, Yau, and Yin~\cite[Proposition~4.17]{Xu:2024aa} observed that QUE controls the contribution of this variance mismatch. To see how the cancellation arises, let $S$ be the variance profile of a random band matrix of bandwidth $W$, normalized so that $\sum_y S_{xy}=1$, and let $(\psi_i)$ be an orthonormal eigenbasis of the matrix. Expanding the resolvents in this basis, we encounter centered sums of the form
\[
 \sum_y\left(S_{xy}-\frac1N\right)\overline{\psi_i(y)}\psi_j(y)
 =\sum_y S_{xy}\overline{\psi_i(y)}\psi_j(y)-\frac{\delta_{ij}}{N}.
\]
For each $x$, the weights $(S_{xy})_y$ average the eigenvector products over many sites. For nearby bulk eigenvalues, quantitative QUE on the scale of the bandwidth thus yields a gain of $W^{-c}$ over the scale $N^{-1}$ for some constant $c>0$. This observation underlies the comparison in dimension one~\cite{YY_25,erdHos2025zigzag}, in dimension two~\cite{DYYY25}, and in dimensions $d\ge3$~\cite{DYYY25_d3}.

For the Anderson model, however, the variance profile of the disorder is $S=\Id$. The spatial average therefore reduces to a single term, and the centered sum becomes $\psi_i(x)\psi_j(x)-\delta_{ij}/N$. Even for a vector uniformly distributed on the unit sphere in $\mathbb R^N$, the square of a single coordinate has mean and standard deviation both of order $N^{-1}$. Thus the QUE estimate \eqref{eq:que-general-compression} below for deterministic observables does not yield the required gain at a single site.

\medskip
\noindent\emph{Microscopic loop equations.}
A similar difficulty arises in the approach to bulk universality via microscopic loop equations. For positive rational $\beta$, Bourgade and Huang~\cite{BourgadeHuang2026Loops} characterized the $\mathrm{Sine}_\beta$ process by a hierarchy of equations for products of microscopic Stieltjes transforms. As explained in~\cite[Remark~2.9]{BourgadeHuang2026Loops}, deriving these equations by integration by parts for a general variance profile $S$ again requires replacing $\sum_y S_{xy}G_{yy}$ by $N^{-1}\Tr G$. Indeed, expanding the resolvent of the band matrix in its eigenbasis gives
\[
 \sum_y S_{xy}G_{yy}(z)-\frac1N\Tr G(z)
 =\sum_i\frac{1}{\lambda_i-z}
 \left(\sum_y S_{xy}|\psi_i(y)|^2-\frac1N\right).
\]
For the Anderson model, $S=\Id$, so this replacement would require controlling $G_{xx}(z)-N^{-1}\Tr G(z)$ at the microscopic spectral scale $\im z\asymp N^{-1}$. Our local law alone does not yield the required cancellation.

For the adjacency matrix of a random regular graph of fixed degree, He, Huang, and Wang~\cite{HeHuangWang2026} proved GOE bulk universality by deriving microscopic loop equations from graph switchings. For the same model, OpenAI~\cite{OpenAI2026RegularGraphs} combined graph switchings with the orthogonal invariance of Gaussian eigenvector coordinates to generate a GOE perturbation of the eigenvalues near a fixed bulk energy. This construction allowed them to apply the fixed-energy universality theorem of Landon, Sosoe, and Yau~\cite{LANDON20191137}. OpenAI~\cite{OpenAI2026RegularGraphDisorder} subsequently extended this approach to the Anderson model with weak uniform disorder on random regular graphs. We next explain how we adapt this approach to the Anderson model on the torus.

\medskip
\noindent\emph{Generating a deformed GOE via a change of basis.}
Following~\cite{OpenAI2026RegularGraphDisorder}, we seek to generate a deformed GOE in a small spectral window around a fixed bulk energy $E$ by perturbing the site potentials. This would allow us to apply the fixed-energy universality theorem of Landon, Sosoe, and Yau~\cite{LANDON20191137}. In the usual three-step strategy, a full matrix Brownian motion adds an independent GOE perturbation. Here we run the diagonal Brownian flow again for a time $\tg=N^{-1+\gamma}$, where $\gamma>0$ is sufficiently small and $N^{-1}\ll\tg\ll\lambda^2$. 
We start the flow from $H(0)=\Delta_0+\sqrt{\lambda^2-\tg}\,V$, so that at time $\tg$ the single-site variance is $\lambda^2$. By the same Green's function comparison argument along the OU flow as in the zig-zag strategy, removing the Gaussian component preserves the limiting bulk eigenvalue statistics on the scale $N^{-1}$. It therefore suffices to prove fixed-energy GOE universality for $H(\tg)$.

To generate a deformed GOE, we single out the final Brownian increment of duration $t$ and condition on the \emph{background Hamiltonian} $\mathcal H:=H(\tg-t)$. We can then write
\[
 H(\tg)=\mathcal H+\sqrt t\,\diag(g),
\]
where $g=(g_x)_x$ is independent of $\mathcal H$ and has independent standard Gaussian entries. Let $(\psi_i)$ be a real orthonormal eigenbasis of $\mathcal H$. In this basis, the background Hamiltonian is diagonal, while the final increment is represented by a matrix $X$ whose entries are jointly centered Gaussian conditional on $\mathcal H$. More precisely,
\[
 X_{ij}=\sqrt t\sum_x g_x\psi_i(x)\psi_j(x),\qquad
 \E[X_{ij}X_{kl}\mid\mathcal H]=\frac tN T_{ijkl},\qquad
 T_{ijkl}:=N\sum_x\psi_i(x)\psi_j(x)\psi_k(x)\psi_l(x).
\]
The key observation is that the spatial averaging lost in the QUE approach when $S=\Id$ reappears in the covariance of $X$. The price we pay is that we now have to control spatial averages of products of four eigenvector entries instead of two. Our goal is to couple the eigenvalues of $H(\tg)$ near the fixed bulk energy $E$ with those of a deformed GOE up to an error of $\oo(N^{-1})$. Since the conditional law of $X$ is Gaussian, we can compare its restriction to a small spectral window around $E$ with a deformed GOE
by comparing their covariance matrices, indexed by pairs $(i,j)$ and $(k,l)$.

To see why we restrict the comparison to a small spectral window, recall that once we condition on $\mathcal H$, the matrix $X$ depends linearly on only $N$ independent Gaussian variables. Its law is therefore supported on a subspace of dimension at most $N$, whereas a GOE perturbation has a density on the $N(N+1)/2$-dimensional space of real symmetric matrices.
Since we are interested in the local eigenvalue statistics near $E$, we compare the increments in the eigenbasis of $\mathcal H$ restricted to the window
\[
 \mathsf J=[E-N^{-1+\e},E+N^{-1+\e}],\qquad
 I_{\mathsf J}=\{i:\lambda_i(\mathcal H)\in\mathsf J\},
\]
where $\e>0$ is a sufficiently small constant. With high probability, this window contains $n=|I_{\mathsf J}|\asymp N^\e$ background eigenvalues. We compare $(X_{ij})_{i,j\in I_{\mathsf J}}$ with
\[
 Y=\sqrt{t/N}\,O+\sqrt t\,\bar g\,\Id,\qquad
 \bar g=N^{-1}\sum_x g_x,
\]
where $O$ is an $n\times n$ GOE matrix independent of $\mathcal H$ and $\bar g$, with diagonal variance $2$ and off-diagonal variance $1$. The conditional covariances of the entries of $Y$ are given by $\p{t/N} W_{ijkl}$, where 
\[
W_{ijkl}:=\frac Nt\,\E[Y_{ij}Y_{kl}\mid\mathcal H]
 =\delta_{ij}\delta_{kl}+\delta_{ik}\delta_{jl}+\delta_{il}\delta_{jk}.
\]
The key estimate, proved in \Cref{lem:goe-absolute}, is that for some constant $c>0$, uniformly in $0<t\le\tg/4$,
\[
 \E\sum_{i,j,k,l\in I_{\mathsf J}}|T_{ijkl}-W_{ijkl}|^2\le N^{-c}.
\]
By Markov's inequality, the sum above is at most $N^{-c/2}$ except on a set of background Hamiltonians of probability at most $N^{-c/2}$. On the remaining good backgrounds, the Gaussian relative entropy formula and Pinsker's inequality bound the total variation distance between the two conditional laws by $CN^{-c/4}$. Hence, by maximal coupling, the two matrices agree exactly with conditional probability at least $1-CN^{-c/4}$ (see \Cref{lem:goe-deformed-window}).

It remains to account for the coupling to the background eigenvalues outside $\mathsf J$. For $t=N^{-1+\delta}$ with $\delta>0$ sufficiently small, the Schur complement argument in \Cref{lem:goe-exterior-reduction} shows that their effect near $E$ reduces to a scalar shift, say $a_N\Id$, up to an eigenvalue error of at most $N^{-1-\nu}$ for some $\nu>0$. On the event that the coupling succeeds, the resulting deformed GOE is
\[
 \diag\bigl(\lambda_i(\mathcal H)\bigr)_{i\in I_{\mathsf J}}
 +\sqrt{t/N}\,O
 +\bigl(\sqrt t\,\bar g + a_N \bigr)\Id.
\]
Applying the fixed-energy universality theorem of Landon, Sosoe, and Yau~\cite[Theorem~2.2]{LANDON20191137} then yields the desired GOE statistics for $H(\tg)$.

\subsection{Organization of the paper}
\Cref{sec:main-results} states our main results, including local laws for Gaussian and general disorder, complete delocalization and quantum unique ergodicity (QUE) of the bulk eigenvectors, and fixed-energy GOE statistics for the bulk eigenvalues. The proofs are organized into two parts.

In the first part (\Crefrange{sec:flow}{sec:averaging}), we prove the local law for Gaussian disorder. In \Cref{sec:flow}, we introduce the Brownian flow and a diagonal correction that we hold fixed on each time interval. In \Cref{sec:frozen}, we close the bootstrap argument on each such interval and show that resetting the correction at the right endpoint preserves the bounds needed to start the next interval. We establish the initial bounds for the free resolvent of the lattice Laplacian in \Cref{app:free} and iterate the estimates over successive intervals in \Cref{sec:averaging} to obtain the local law.

The second part (\Crefrange{part:general}{sec:que-general-proof}) treats general disorder. In \Cref{part:general}, we develop the zig-zag argument, which alternates between the frozen Brownian flow (the zig step) and Green's function comparison (the zag step). We use this argument in \Cref{sec:pf-general-local} to prove the local law for general disorder.
In \Cref{sec:goe-general}, we reduce the analysis of eigenvalue statistics in a narrow window around a fixed bulk energy to the corresponding problem for a deformed GOE matrix. We then apply the fixed-energy universality theorem of Landon, Sosoe, and Yau~\cite{LANDON20191137} and transfer the resulting GOE statistics to the original model by Green's function comparison. In \Cref{sec:goe-covariance-errors}, we prove the covariance estimates needed for the reduction. Finally, in \Cref{sec:que-general-proof}, we use the resolvent loop estimates from the covariance analysis to establish QUE for the bulk eigenvectors.

\subsection{Use of AI}\label{sec:AI}

We used OpenAI's ChatGPT and Codex, with \mbox{GPT-6 Astra} and \mbox{GPT-6.2 Astra}, to develop the proofs and prepare this manuscript.

We began by asking Codex to draft a proof of the local law for the finite-volume Anderson model in dimensions $d\ge3$ under \eqref{eq:coupling2}, based on the proofs in \cite{OpenAI2026AbsolutelyContinuous}. That work treats uniform disorder by revealing the digits of the site potentials one at a time. We asked Codex to consider Gaussian disorder instead and to use a Brownian flow, an approach more familiar to us. The first draft established the local law on part of the bulk spectrum. We found that the same argument already allowed for logarithmically small disorder as in \eqref{eq:coupling}. We then asked GPT to extend the proof to the full bulk spectrum. The only additional input needed was a set of estimates on the resolvent of the free Laplacian, uniform throughout the bulk at spectral scales above $\lambda^2$. We prove these initialization estimates in \Cref{app:free}. This completed the proof of \Cref{thm:local}.

Our next goal was to establish GOE statistics under Gaussian disorder. As discussed above, we spent considerable time exploring two approaches, the method used in \cite{Xu:2024aa} to prove bulk universality for RBMs and the loop equations of \cite{BourgadeHuang2026Loops}. 
Unfortunately, neither approach yielded a proof. We then studied \cite{OpenAI2026RegularGraphDisorder} and adapted its main ideas to the Anderson model. This led to the proof presented here. In particular, we had to adapt the arguments for several key resolvent estimates to our setting, as detailed in \Cref{sec:goe-covariance-errors}.

Our final goal in this part of the series was to extend the Gaussian results to general disorder with finite moments of all orders, a standard assumption in random matrix theory. We began with two bounded distributions, the uniform and Bernoulli laws. For uniform disorder, we tried to adapt the digit-revealing procedure of \cite{OpenAI2026AbsolutelyContinuous}. For Bernoulli disorder, we suggested that GPT try the Bernoulli flow introduced by Henheik and Knowles~\cite{HenheikKnowles2026Bernoulli}.
Even with the help of both \mbox{GPT-6 Astra} and \mbox{GPT-6.2 Astra}, we were unable to reach the desired spectral scale $N^{-1+\e}$ using either method.
We also asked GPT to explore other approaches without specifying a method. It proposed several flows that recover the original disorder distribution, but none of them yielded the estimates we needed. 
We then thought of the zig-zag strategy developed for RBMs in \cite{erdHos2025zigzag}. We first checked on paper how this strategy might apply to our problem and then suggested it to GPT. GPT worked out the details and devised the simpler Green's function comparison described above.

After working through the proofs ourselves, we streamlined the arguments, rewrote them in our own words, and reorganized the exposition to make the logic of the whole proof easier to follow.

\subsection*{Acknowledgments}  
The research of Fan Yang is supported in part by the National Key R\&D Program of China (No.~2023YFA1010400) and NSFC (No.~12526201). 

\section{Main results}\label{sec:main-results}

Fix $d\ge 3$. We consider a $d$-dimensional discrete torus $\bT_L^d:=(\Z/L\Z)^d$ with side length $L$ and $N=L^d$ sites. Let $|\cdot|_1$ denote the periodic $\ell^1$-distance (i.e., the graph distance) on $\bT_L^d$.
Define the Anderson Hamiltonian $H$ on this lattice as
\begin{equation}\label{eq:model}
 H=\Delta_0+\lambda\diag(V_x),\qquad \text{with}\qquad 
 (\Delta_0f)(x)=-\sum_{|e|_1=1}f(x+e).
\end{equation}
Note that the spectral band of the free operator $\Delta_0$ is given by $[-2d,2d]$. Let \smash{$(\psi_i)_{i=1}^N$} be a real orthonormal eigenbasis of $H$, with corresponding eigenvalues $(\lambda_i)_{i=1}^N$. 

For $z=E+\ii\eta\in\C_+$, define the Green's function (or resolvent) of $H$ as
\begin{equation}\label{eq:Green}
 G(z)=(H-z)^{-1}.
\end{equation}
We will prove a local law for $G(z)$ with deterministic approximation 
\begin{equation}\label{eq:comparison}
M(z)=M_\lambda(z):=(\Delta_0-z-\lambda^2m(z))^{-1},
 \end{equation}
where $m(z)\in\C_+$ is the unique solution of the self-consistent equation
\begin{equation}\label{eq:self}
 m(z)=m_\lambda(z)=N^{-1}\Tr M(z),\qquad z\in \C_+.
\end{equation}
Its existence and uniqueness follow from the standard theory of free convolution with a semicircular distribution and, more generally, from the theory of quadratic vector equations; see \cite{Biane,Quadratic_vector}. By translation invariance, $M_{xx}\equiv m$ for all $x$. The dispersion relation for $\Delta_0$ and the finite momentum grid are given by 
\begin{equation}
 e_d(p):=-2\sum_{j=1}^d\cos p_j,\qquad
 \mathscr K_L:=(2\pi L^{-1}\Z^d)\cap[-\pi,\pi)^d .
\label{eq:momentum-lattice}  
\end{equation}
For a function $f$ on $\mathscr K_L$, define its normalized average by
\begin{equation}\label{eq:momentum-grid-average}
 \av_L f:=\frac{1}{L^d}\sum_{p\in\mathscr K_L}f(p)
 =\frac{1}{N}\sum_{p\in\mathscr K_L}f(p).
\end{equation}
The corresponding finite-volume and continuum Stieltjes transforms are
\begin{equation}
 m_{0,L}(z)=N^{-1}\sum_{p\in\mathscr K_L}(e_d(p)-z)^{-1},
 \qquad m_0(z)=\frac1{(2\pi)^d}\int_{[-\pi,\pi]^d}\frac{\dd p}{e_d(p)-z}, \quad z\in \C_+.
\label{eq:Fourier-m}
\end{equation}

Our first result establishes a local law for $G(z)$ in dimensions $d\ge 3$ under Gaussian disorder. We work in the weak-disorder regime and assume that, for some fixed $\varepsilon_\lambda>0$, the coupling strength $\lambda$ satisfies
\begin{equation}\label{eq:coupling}
 L^{-1/2+\varepsilon_\lambda}\le\lambda\le(\log N)^{-2},\qquad
 0<\varepsilon_\lambda<1/2.
\end{equation}
The lower bound on $\lambda$ is mild and simply imposes the diffusive scale condition $\lambda^{-2}\ll L$, so the linear system size $L$ exceeds the mean free path. The upper bound on $\lambda$ in \eqref{eq:coupling} determines the scale of the lower bound on the localization length. 

\begin{theorem}[Local law for Gaussian disorder]\label{thm:local}
Fix $d\ge3$, $\kappa,\fd\in(0,1)$, and a constant $\delta_0$ satisfying
\begin{equation}\label{eq:delta-choice}
 3/4<\delta_0<1.
\end{equation}
Assume \eqref{eq:model} and \eqref{eq:coupling}. Suppose the $V_x$ are independent standard Gaussian random variables. There is a constant $\zeta_0>0$, depending only on $d,\kappa,\fd,\varepsilon_\lambda$, such that the following holds. For every fixed $D>0$, there exists a constant $C_{D}>0$ such that 
\begin{equation}\label{eq:local-law}
 \sup_{\substack{|E|\le 2d-\kappa,\ N^{-1+\fd}\le\eta\le 1}}
 \|G(E+\ii\eta)-M(E+\ii\eta)\|_{\max}
 \le C_{D}\left\{\lambda^{\delta_0}\sqrt{\log N}\log(2/\lambda) +N^{-\zeta_0}\right\}
\end{equation}
with probability at least $1-N^{-D}$ for all sufficiently large $N$. 
\end{theorem}

We next state a local law for general disorder distributions with finite moments of all orders. We assume that, for some constant $\varepsilon_\lambda>0$, the coupling strength $\lambda$ lies in the following polynomial weak-disorder regime: 
\begin{equation}\label{eq:coupling2}
 L^{-1/2+\varepsilon_\lambda}\le\lambda\le N^{-\varepsilon_\lambda}.
\end{equation}

\begin{theorem}[Local law for general disorder]\label{thm:general-local}
Fix $d\ge3$ and $\kappa,\fd\in(0,1)$. Assume \eqref{eq:model} and \eqref{eq:coupling2}. 
Suppose the $V_x$ are independent real random variables with a common fixed law $\mu$ satisfying
\begin{align}\label{eq:moment-bounds}
 \E V_x=0,\qquad \E V_x^2=1,\qquad
 \E|V_x|^p<\infty\quad\text{for every }p\ge1.
\end{align}
There exists a constant $\zeta_1>0$, depending only on
$d,\kappa,\fd,\varepsilon_\lambda$, such that for every fixed $D>0$ there is a constant $C_D>0$ for which
\begin{equation}\label{eq:general-local-law}
 \sup_{\substack{|E|\le2d-\kappa,\ N^{-1+\fd}\le\eta\le1}}
 \|G(E+\ii\eta)-M(E+\ii\eta)\|_{\max}
 \le C_{D}\lambda^{\zeta_1}
\end{equation}
with probability at least $1-N^{-D}$ for all sufficiently large $N$.
\end{theorem}

We prove this result using a zig-zag strategy that alternates the Brownian flow from the proof of \Cref{thm:local} with Green's function comparison. See \Cref{part:general,sec:pf-general-local}. An immediate corollary of the local laws is the complete delocalization of the bulk eigenvectors of $H$.

\begin{corollary}[Complete delocalization]\label{cor:bulk-eigenvectors}

Assume the hypotheses of \Cref{thm:local} or \Cref{thm:general-local}. Fix $\kappa\in(0,1)$.
For every fixed $\epsilon,D>0$ and all sufficiently large $N$,
\begin{equation}\label{eq:delocalization}
 \mathbb P\left(
 \max_{|\lambda_k|\le2d-\kappa}\|\psi_k\|_\infty^2
 \le N^{-1+\epsilon}\right)\ge1-N^{-D}.
\end{equation}
\end{corollary}

\begin{proof}
Choose $0<c<\min\{\epsilon,1\}$ and set $\eta=N^{-1+c}$.
The local laws in \Cref{thm:local,thm:general-local}, together with the bound $|m(z)|=\OO(1)$ from \Cref{lem:scalar} below, imply
\[
 \sup_{|E|\le2d-\kappa}\max_x\im G_{xx}(E+\ii\eta)\le C
\]
with probability at least $1-N^{-D}$. By the spectral decomposition, $|\psi_k(x)|^2\le\eta\im G_{xx}(\lambda_k+\ii\eta)$.
Thus, for every bulk eigenvector, $\|\psi_k\|_\infty^2\le CN^{-1+c}\le N^{-1+\epsilon}$ for sufficiently large $N$. 
\end{proof}

We next show that, at each fixed bulk energy, the local eigenvalue statistics of the models in \Cref{thm:general-local} converge to those of the GOE. Let $p_{{\rm GOE},N}$ denote the symmetrized joint eigenvalue density of an $N\times N$ GOE matrix with off-diagonal variance $1/N$ and diagonal variance $2/N$. For $1\le n\le N$, its $n$-point correlation function for ordered tuples of distinct indices is
\[
 p_{\rm GOE}^{(n)}(y_1,\ldots,y_n)
 :=\frac{N!}{(N-n)!}\int_{\R^{N-n}}p_{{\rm GOE},N}(y_1,\ldots,y_N)\,\dd y_{n+1}\cdots\dd y_N.
\]
The GOE comparison is made at energy zero, where the semicircle density is $1/\pi$.

\begin{theorem}[Fixed-energy GOE statistics for general disorder]\label{thm:goe-general}
Assume the hypotheses of \Cref{thm:general-local}. For every fixed energy $E$ with $|E|\le 2d-\kappa$, every fixed integer $n\ge1$, and every $O\in C_c^\infty(\R^n)$,
\begin{equation}\label{eq:goe-limit}
 \lim_{N\to\infty}\E\!\sum_{i_1,\ldots,i_n}^{\ne}
  O \left(\bigl(N\rho_d(E)(\lambda_{i_a}-E)\bigr)_{a=1}^n\right)
 =\lim_{N\to\infty}\left(\frac{\pi}{N}\right)^n\!\int_{\R^n}O(x)\,p_{\rm GOE}^{(n)}\!\left(\frac{\pi x}{N}\right)\,\dd x.
\end{equation}
Here $\sum^{\ne}$ runs over all $(i_1,\ldots,i_n)\in\{1,\ldots,N\}^n$ with $i_a\ne i_b$ for all $a<b$, and $\rho_d(E)=\pi^{-1}\im m_0(E+\ii0)$ is the free density from \eqref{eq:Fourier-m}. The same limit holds if $\rho_d(E)$ is replaced by the deterministic finite-volume density $\rho_N'(E)=\pi^{-1}\im m(E+\ii0)$ from \eqref{eq:self}.
\end{theorem}

Finally, we prove a quantum unique ergodicity estimate for bulk eigenvectors. 

\begin{theorem}[Fixed-energy quantum unique ergodicity for general disorder]\label{thm:que-general-fixed}
Assume the hypotheses of \Cref{thm:general-local}. There exist constants $c_{\rm QUE},C>0$ such that the following estimates hold for all sufficiently large $N$.
Fix a deterministic energy $E$ with $|E|\le 2d-\kappa$, set $w=N^{-1+c_{\rm QUE}}$, and let $P=\mathbf1_{[E-w,E+w]}(H)$.
For every deterministic real diagonal matrix $A$ with $\|A\|\le1$, its centered part $A^\circ:=A-N^{-1}\Tr(A)\Id$ satisfies
\begin{equation}\label{eq:que-general-compression}
 \E\|P A^\circ P\|_{\rm HS}^2\le C N^{-3c_{\rm QUE}},
 \qquad
 \Pp\bigl(\|P A^\circ P\|_{\rm HS}>N^{-c_{\rm QUE}}\bigr)\le C N^{-c_{\rm QUE}}.
\end{equation}
In particular, with probability at least $1-CN^{-c_{\rm QUE}}$, every orthonormal eigenbasis $(\psi_i)$ of $H$ satisfies
\begin{equation}\label{eq:que-window}
 \left|\langle\psi_i,A\psi_j\rangle-\frac{\Tr A}{N}\delta_{ij}\right|
 \le N^{-c_{\rm QUE}}
 \qquad\text{for all }i,j\text{ with }\lambda_i,\lambda_j\in[E-w,E+w].
\end{equation}
\end{theorem}
For any deterministic subset $S\subset\ZL$, take $A_{xx}=\1_{\{x\in S\}}$. The estimate \eqref{eq:que-window} says that with probability $1-\oo(1)$, the mass \smash{$\sum_{x\in S}|\psi_i(x)|^2$} of every normalized eigenvector $\psi_i$ in this window differs from $|S|/N$ by a small error. In this sense, the $\ell^2$-mass of each bulk eigenvector in the window is approximately uniformly distributed over the lattice.

\section{Flow framework and frozen intervals} \label{sec:flow}

In \Crefrange{sec:flow}{sec:averaging}, we prove \Cref{thm:local}. For $\lambda^{(1-\delta_0)/2}\le \eta \le 1$, the resolvent identity, the Gaussian tail bound, and the resolvent bounds $\|G\|\le \eta^{-1}$ and $\|M\|\le \eta^{-1}$ give, with probability at least $1-N^{-D}$, 
\begin{equation}
 \|G(z)-M(z)\|_{\max}\le  C \eta^{-2} (\lambda\max_x|V_x|+\lambda^2|m|)
 \le C_D(\lambda/\eta^2)\sqrt{\log N} \le C_D \lambda^{\delta_0}\sqrt{\log N}.
\label{eq:initial-local}  
\end{equation}
This is already bounded by \eqref{eq:local-law}. Hence, we focus on the regime $\eta=\oo(1)$ throughout the proof.

\subsection{Flow framework}\label{sec:flow-frozen}

As in previous works on random band matrices \cite{YY_25,DYYY25_d3,DYYY25,erdHos2025zigzag,DY}, we use a Brownian flow to recover the Gaussian disorder. Let \smash{$(B_x(t))_{x\in\bT_L^d}$} be independent standard real Brownian motions, and define the diagonal matrix Brownian motion
\begin{equation}\label{MBM}
 H_t=\Delta_0+\lambda \diag B(t),\qquad H_0=\Delta_0.
\end{equation}
Then $H_{1}$ has the same distribution as the Hamiltonian $H$ defined in \eqref{eq:model}.

\begin{definition}[Flow framework]\label{def_flow}
Fix a target spectral parameter $z_*=E_*+\ii\eta_*$ with $|E_*|\le2d-\kappa$ and $0<\eta_*\le1$. Define the scalar spectral parameter flow by
\begin{equation}\label{eq:zt0}
 z_t:=z_*+\lambda^2(1-t)m(z_*),\qquad 0\le t\le1.
\end{equation}
We also consider a diagonal perturbation of this flow. For a vector $\boldsymbol{\e}\in\C^N$ satisfying $\|\bepsilon\|_\infty=\oo(1)$, define 
\begin{equation}\label{eq:zt}
 Z_t:=z_t\Id+\frac{\im z_t}{\im m(z_*)}m(z_*)\diag\boldsymbol{\e}.
\end{equation}
In the proof, we will partition the time interval $[0,1]$ into a sequence of deterministic \emph{frozen intervals}. On each interval, $\boldsymbol{\e}$ is measurable with respect to the initial history and remains fixed; it may be updated at the interval endpoints. The imaginary part and derivative of $Z_t$ on each frozen interval are given by\footnote{Obtaining these simple forms is the main reason for including the factor $m(z_*)/\im m(z_*)$ before $\diag\bepsilon$ in \eqref{eq:zt}. In particular, the expression for $\im Z_t$ simplifies the subsequent application of Ward's identity.} 
\begin{equation}\label{eta}
 \im Z_t=\eta_t  \diag \pa{\wt\boldeta},
 \qquad
 \partial_tZ_t=-\lambda^2m(z_*)(\Id+\diag\boldsymbol{\e}).
\end{equation}
In particular, $\im Z_t$ is positive definite when $\|\boldsymbol{\e}\|_\infty=\oo(1)$. For simplicity, we abbreviate 
\begin{equation}\label{eta0}\wt\boldeta=\im[m(z_*)(\one+\boldsymbol{\e})],\qquad \eta_t=\frac{\im z_t}{\im m(z_*)}= \frac{\eta_*}{\im m(z_*)}+\lambda^2(1-t). \end{equation} 
We then define the corresponding \emph{frozen resolvent flow} and \emph{diagonal resolvent residual} by
\begin{equation}\label{self_Gt}
 \mathcal G_t:=(H_t-Z_t)^{-1},\qquad
 \boldsymbol{r}_t:=\diag\mathcal G_t-m(z_*)(\one+\boldsymbol{\e}).
\end{equation}
Here $\diag\mathcal G_t$ denotes the vector of diagonal entries of $\mathcal G_t$, and $\1$ is the vector whose entries are all equal to one. 
Following the literature on random band matrices, we will also refer to the entries of $ \boldsymbol{r}_t$ as \emph{light-weights}. 
Within each frozen interval, It\^o's formula and \eqref{eta} give
\begin{equation}\label{eq:SDE_Gt}
 \dd\mathcal G_t
 =-\lambda\mathcal G_t\diag(\dd B(t))\mathcal G_t
  +\lambda^2\mathcal G_t\diag(\boldsymbol{r}_t)\mathcal G_t\,\dd t.
\end{equation}
\end{definition}

\medskip

We initialize the flow with $\boldsymbol{\e}=0$, so that $\mathcal G_0=M(z_*)$. If $\boldsymbol{\e}$ remains zero, then we have $\mathcal G_1=G(z_*)$. In the proof, we divide the flow into frozen intervals and update $\boldsymbol{\e}$ at their endpoints by imposing zero residual at the next initial time.
Each update is measurable with respect to the history. At the terminal time $t=1$, we have 
\[
 Z_1=z_*\Id+\eta_1m(z_*)\diag\boldsymbol{\e}.
\]
At this endpoint, the resolvent identity gives
\[
 G(z_*)-\mathcal G_1=-G(z_*)\bigl(Z_1-z_*\Id\bigr)\mathcal G_1 .
\]
We can use this identity to show readily that \(\|G(z_*)-\mathcal G_1\|_{\max}\le C\|\boldsymbol{\varepsilon}\|_\infty\) provided the correction \(\boldsymbol{\varepsilon}\) is small and a local law for $\mathcal G_1$ is established.

The frozen intervals correspond to a multiplicatively decreasing sequence of scales for $\eta_t$, as in standard proofs of local laws for random matrices. Here, ``frozen'' means that the correction $\bepsilon$ remains fixed within each interval.
For $\eta_*\ge C_*\lambda^2$, where $C_*>0$ is sufficiently large, we use the single frozen interval $[0,1]$ with $\bepsilon=0$. In the more challenging regime $\eta_*\le C_*\lambda^2$, we partition the flow into dyadic scales. Specifically, define
\begin{equation}  
J:=\min\{j\ge0:2^{-j}\eta_0\le\eta_1\},
\qquad
\eta_{t_j}=(2^{-j}\eta_0)\vee\eta_1,
\quad j=0,\ldots,J.
\label{eq:def-tj}    
\end{equation}
The frozen intervals are $[t_j,t_{j+1}]$ for $j=0,\ldots,J-1$. On each interval, we propagate the initial estimates at $t_j$ to $t_{j+1}$ through a bootstrap argument based on the analysis of \eqref{eq:SDE_Gt}. We will refer to $t_j$, $1\le j\le J-1$, as interior endpoints. At each interior endpoint, we update $\bepsilon$ to restore zero residual, ensuring that the estimates needed to initiate the next bootstrap remain valid. Iterating over these intervals, we extend the initial local law \eqref{eq:initial-local} down to the nearly microscopic scale $N^{-1+\fc}$ and obtain \eqref{eq:local-law}.

\subsection{Deterministic estimates}

In this subsection, we collect estimates for the deterministic scalars and matrices defined in \eqref{eq:comparison}, \eqref{eq:self}, and \eqref{eq:Fourier-m}. The first lemma follows from \cite[Lemmas~3.1 and~A.1]{ESY2007} and \cite[Lemma A.3]{BDH2025}; for completeness, we also give a direct proof of boundedness and the derivative estimate.

\begin{lemma} \label{freecontinuum}
Fix $d\ge 3$. The Stieltjes transform $m_0(z_0)$ defined in \eqref{eq:Fourier-m} is bounded in $\C_+$ and has continuous upper boundary values. Its boundary imaginary part is strictly positive on $(-2d,2d)$. Moreover, for $0<\eta \le1$,
\begin{equation}\label{freecontinuumbounds}
 \sup_{E\in \R}|m_0'(E+\ii \eta)|\le C_d\eta^{-1/2}.
\end{equation}
\end{lemma}
\begin{proof}
In the notation of \cite{ESY2007}, the change of variables $p=2\pi q$ gives $m_0(E+\ii\eta)=-\frac12\Theta_{\eta/2}(d+E/2)$. Lemma~A.1 of that reference gives convergence to a $1/2$-H\"older continuous boundary function, while Lemma~3.1 gives boundedness on the spectrum and strict positivity of $-\im\Theta$ in its interior. Alternatively, \cite[Lemma~A.3]{BDH2025} gives boundedness of the free density of states for $d\ge3$ and a strictly positive lower bound on every compact subinterval of $(-2d,2d)$. These imply the corresponding boundary properties of $m_0$ on $[-2d,2d]$. 

We next verify boundedness in $\C_+$ and \eqref{freecontinuumbounds} directly. The Laplace transform gives
\[
 m_0(E+\ii\eta )=\ii\int_0^\infty e^{\ii E s-\eta s}J_0(2s)^d\,ds,\qquad 
J_0(2s):=\frac{1}{2\pi}\int_{-\pi}^{\pi}e^{2\ii s\cos p}\,\dd p,
\]
where \(J_0\) is the Bessel function of the first kind of order zero. Since 
\begin{equation}\label{eq:J0_bound}
|J_0(x)|\le C(1+|x|)^{-1/2}, 
\end{equation}
for $d\ge3$, the integral is absolutely convergent even at $\eta=0$ and uniformly bounded in $E\in\mathbb R$ and $\eta\ge0$. Applying the dominated convergence theorem, we also get continuity up to the real axis. Differentiating under the integral for $\eta>0$, we obtain
$$|m_0'(E+\ii \eta)| \le C\int_0^\infty s(1+s)^{-d/2}e^{-\eta s}ds\le C\eta^{-1/2},$$
which proves \eqref{freecontinuumbounds}.  \end{proof}

We next estimate the error in approximating lattice averages by continuum integrals.

\begin{lemma}[Discrete lattice approximation]\label{lem:analytic-grid}
Let $d\ge1$ be fixed and let $z_0=E+\ii \eta$ with $E\in \R$, $0<\eta\le1$, and $\eta L\ge1$. Consider a finite product of translated resolvents $(e_d(p+q)-z_0)^{-1}$ and $(e_d(p+q)-\overline{z_0})^{-1}$, together with a fixed number of parameter derivatives.
More precisely, consider expressions of the form
\[
 F(p):=\partial_E^a\partial_\eta^b
 \prod_{j=1}^r\partial_{q_j}^{\gamma_j}
 \left[\prod_{j=1}^r
 \frac{1}{e_d(p+q_j)-E-\ii\sigma_j\eta}\right],
 \qquad \sigma_j\in\{-1,1\},\quad q_j\in[-\pi,\pi]^d,
\]
where the integers $r\ge1$, $a,b\ge0$, and the multi-indices $\gamma_j\in\{0,1,2,\ldots\}^d$ are fixed.
Then
\begin{equation}\label{freequadrature}
 \left|\av_L F-\frac{1}{(2\pi)^d}\int F(p)\,\dd p\right|
 \le C\eta^{-A}e^{-c\eta L},
\end{equation}
where the constants $c,C,A>0$ depend only on $d$ and the fixed product and derivative orders, and are uniform in $E$ and the translations $q_1,\ldots,q_r$.
The estimate also holds with $F(p)$ replaced by $F_k(p):=e^{-\ii k\cdot p}F(p)$, uniformly for $k\in\Z^d$ with $\|k\|_\infty\le L/2$.
\end{lemma}
\begin{proof}
We analytically continue the momentum variable $p$ to $\mathbb C^d$. For $|\im p_j|\le c_d\eta$, $j=1,\ldots,d$, the imaginary part of $e_d(p)$ has modulus at most $\eta/2$. Both functions $(e_d(p+q)-z_0)^{-1}$ and $(e_d(p+q)-\overline{z_0})^{-1}$ are holomorphic in this strip and bounded by $2/\eta$ in modulus.
Then, the products and finitely many derivatives are bounded by $C\eta^{-A}$ for constants $C,A>0$. For $n\in\mathbb Z^d$, define
\[
 \widehat F(n):=\frac1{(2\pi)^d}
 \int_{[-\pi,\pi]^d}F(p)e^{-\ii n\cdot p}\,\dd p.
\]
We set $\delta=c\eta$ with a sufficiently small $0<c<c_d$, and shift the contour in each coordinate to $p_j=u_j-\ii\delta\operatorname{sgn}(n_j)$. To justify each shift, we apply Cauchy's theorem to the rectangle between the original and shifted contours. The integrand $F(p)e^{-\ii n\cdot p}$ is $2\pi$-periodic in each coordinate,
so the integrals over the two vertical sides cancel.
Writing $\operatorname{sgn}(n)=(\operatorname{sgn}(n_1),\ldots,\operatorname{sgn}(n_d))$, we obtain
\[
 \absb{\widehat F(n)}\le e^{-\delta|n|_1}\frac1{(2\pi)^d}  \int_{[-\pi,\pi]^d}
 \absa{F\bigl(p-\ii\delta\operatorname{sgn}(n)\bigr)
 e^{-\ii n\cdot p}}\dd p \le C\eta^{-A}e^{-c\eta|n|_1}.
\]
To compute $\av_L F_k$, we use that
\(
L^{-d}\sum_{p\in\mathscr K_L}e^{\ii n\cdot p}
 =\mathbf1_{\{n\in L\mathbb Z^d\}}
\) for $ n\in\mathbb Z^d$.
Thus 
\[
 \av_L F_k=\sum_{n\in\mathbb Z^d}\widehat F(k+Ln),
 \qquad \frac{1}{(2\pi)^d}\int F_k(p)\,\dd p=\widehat F(k).
\]
For $|k|_\infty\le L/2$, we have $|k+Ln|_1\ge L|n|_1/2$. Since $\eta L\ge1$, it follows that
\[
 \left|\av_L F_k-\frac{1}{(2\pi)^d}\int F_k(p)\,\dd p\right|
 \le\sum_{n\in\mathbb Z^d\setminus\{0\}}|\widehat F(k+Ln)|
 \le C\eta^{-A}\sum_{n\in\mathbb Z^d\setminus\{0\}}
 e^{-c\eta L|n|_1/2}
 \le C\eta^{-A}e^{-c'\eta L},
\]
which proves \eqref{freequadrature}.
\end{proof}

Combining the above two lemmas, we readily obtain the following  estimates for $m(z)$ and \(M(z)\).
\begin{lemma} \label{lem:scalar}
Fix $d\ge 3$. For any fixed $\kappa\in(0,1)$, there exists a constant $C_\kappa>0$ such that \( m(z)=N^{-1}\Tr M(z)\) satisfies the following estimates for all $|E|\le 2d-\kappa$ and $0<\eta\le 1$:
\begin{align}\label{eq:scalarbounds}
& |m(E+\ii\eta)|\le C_\kappa,\qquad C_\kappa^{-1}\le\im m(E+\ii\eta)\le C_\kappa,\qquad |m'(z)|\le C_\kappa(\lambda^2+\eta)^{-1/2},\\
      \label{eq:scalar-derivatives}
&\|M(z)\|_{\max}\le C_\kappa,\qquad  \|M'(z)\|\le C_\kappa(\lambda^2+\eta)^{-2}.
\end{align}
\end{lemma}
\begin{proof}

By \Cref{freecontinuum,lem:analytic-grid} and \eqref{eq:coupling}, the empirical spectral measure of $\Delta_0$ satisfies uniformly on $|E|\le2d-\kappa$ the bulk regularity assumptions for the short-time semicircular free-convolution estimates. Hence, \eqref{eq:scalarbounds} follows immediately from \cite[Lemma~7.2]{LanYau2015} and \cite[Lemma~A.1]{LANDON20191137}; see also the general bulk stability result \cite[Lemma~3.3]{BaoErdosSchnelli}.\footnote{
These works treat polynomially small $\lambda$ as in \eqref{eq:coupling2}. Their arguments extend readily to logarithmically small $\lambda$ as in \eqref{eq:coupling}.}
For \eqref{eq:scalar-derivatives}, let $w:=z+\lambda^2m(z)$. By \eqref{eq:scalarbounds}, $\im w\asymp\lambda^2+\eta$. 
Differentiating the self-consistent equation \eqref{eq:self} gives
\begin{equation}     
 m'(z)=\frac{m'_{0,L}(w)}{1-\lambda^2m'_{0,L}(w)},\qquad
 M'(z)=(1+\lambda^2m'(z))M(z)^2.
\label{eq:m'M'}
\end{equation}
If $\im w \ge1$, we have $|m'_{0,L}(w)|\le (\im w)^{-2}\le1$. If $\im w\le1$, then \Cref{freecontinuum,lem:analytic-grid} gives for some constants $c_1,C_1,C>0$, 
\begin{equation}
 |m'_{0,L}(w)|
 \le |m'_0(w)|+|m'_{0,L}(w)-m'_0(w)|
 \le C(\im w)^{-1/2}+C(\im w)^{-C_1}e^{-c_1 L\im w} \le 2C(\im w)^{-1/2},
\label{eq:m0'} 
\end{equation}
where the second inequality uses that $\im w\gtrsim \lambda^2 \ge L^{-1+2\e_\lambda}$ by \eqref{eq:coupling}. 
Hence, in either case, we have 
\begin{equation}\label{eq:m0L-derivative-bound}
 |m'_{0,L}(w)|\le C(\lambda^2+\eta)^{-1/2},\qquad  \lambda^2|m'_{0,L}(w)|=\oo(1).
\end{equation}
Inserting these bounds into \eqref{eq:m'M'} yields the last estimate in \eqref{eq:scalarbounds} and that $\|M'\|\le 2\|M\|^2$. 
Together with the fact $\|M(z)\|\le (\im w)^{-1}\le C(\lambda^2+\eta)^{-1}$, it proves the second estimate in \eqref{eq:scalar-derivatives}.

To prove the first bound in \eqref{eq:scalar-derivatives}, write $M(z)=(\Delta_0-w)^{-1}$. If $\im w\ge1$, then $\|M(z)\|\le (\im w)^{-1}\le 1$ suffices. Suppose now that
$0<\im w<1$. The free resolvent on $\Z^d$ has kernel
\begin{equation}
 \mathcal R_{xy}(w):=(\Delta_{0,\mathbb Z^d}-w)^{-1}_{xy}
=\frac{1}{(2\pi)^d}\int_{[-\pi,\pi]^d}
\frac{e^{-\mathrm i p\cdot (y-x)}}{e_d(p)-w}\,\mathrm dp,\qquad x,y\in\Z^d.
\label{eq:infty-resolvent-def}   
\end{equation}
Taking $q=2$ and the coordinate vectors $\mathbf e_x$ and $\mathbf e_y$ as the two multiplication weights in the resolvent estimate of Korotyaev and M{\o}ller \cite[Theorem~1.3(a)]{KorotyaevMoller2019}, we get 
\begin{equation}      
 \sup_{w\in\C_+}\sup_{x,y\in\Z^d}|\mathcal R_{xy}(w)|\le C_d,\qquad d\ge3.
\label{eq:max-Rw}
\end{equation}
For $x,y\in\bT_L^d$, let $k$ be a representative of $y-x$ with $\|k\|_\infty\le L/2$. Applying \Cref{lem:analytic-grid} to $e^{-\ii k\cdot p}(e_d(p)-w)^{-1}$ then yields
\(
 M_{xy}(z)=\mathcal R_{0k}(w)+\OO(N^{-D})
\)
uniformly in $x,y$ for every fixed $D>0$. Together with \eqref{eq:max-Rw}, this proves $\|M(z)\|_{\max}\le C_\kappa$.\end{proof}

\subsection[Two-loop observables]{Two-loop observables}
We first recall the classical \emph{Ward identity}. Given any Hermitian matrix $\cal A$, define its resolvent as $R(z):=(\cal A-z)^{-1}$ for $z= E+ \ii \eta\in \C_+$. Then, with the algebraic identity $R-R^*=2\ii \eta RR^*=2\ii \eta R^*R$, we get the Ward identity:
\begin{equation}\label{eq_Ward0}
R^*R=RR^*=\frac{R-R^*}{2\ii \eta}=\eta^{-1}\im R .
\end{equation}
Taking the $(y,y)$ entry gives
\begin{equation}\label{eq_Ward}
\sum_x |R_{xy}( z)|^2 =\sum_x |R_{yx}( z)|^2 = {\im R_{yy}(z) }/{ \eta}.
\end{equation}
A similar calculation gives the following generalization of Ward's identity for a diagonal spectral parameter $Z$:
\begin{equation}\label{eq_Ward_gen}
(\cal A-Z)^{-1}\pa{\im Z} (\cal A-Z^*)^{-1}=(\cal A-Z^*)^{-1}\pa{\im Z}(\cal A-Z)^{-1} = \im (\cal A-Z)^{-1}  .
\end{equation}

Fix a time $t\in[0,1]$ and consider $\mathcal G_t$ from \eqref{self_Gt}, with the correction vector $\boldsymbol{\e}$ fixed and satisfying $\|\bepsilon\|_{\infty}=\oo(1)$. Define the matrices $\cL^+$ and $\cL$ formed with pairs of resolvent entries, which are also referred to as \emph{two-loop observables} in the study of random band matrices:
\begin{equation}  
 \cL^+_{xy}=\eta_t[(\mathcal G_t)_{xy}]^2,\qquad
 \cL_{xy}=\eta_t|(\mathcal G_t)_{xy}|^2.
\label{eq:Lloops}
\end{equation}
We then define the operator
\begin{equation}
 \mathscr{L}:=\diag\bigl(\wt\boldeta\odot\diag(\im\mathcal G_t)\bigr)
       -\diag(\wt\boldeta)\cL\diag(\wt\boldeta).
\label{eq:weight-Laplacian}
\end{equation}
It is a symmetric matrix. Moreover, by \eqref{eta} and Ward's identity \eqref{eq_Ward_gen}, we have 
\begin{equation}\label{eq:schur-test}
\cL^\top \wt\boldeta=\cL\wt\boldeta=\diag\p{\im\mathcal G_t},  
\end{equation}
which gives $\mathscr{L}\one=0$. Hence, $ \mathscr{L}$ can be regarded as a \emph{weighted Laplacian operator} and it defines the following energy form weighted by $\cL$:
\[
 \langle f,\mathscr{L}f\rangle=\frac12\sum_{i,j}\wt\eta_i\cL_{ij}\wt\eta_j|f_i-f_j|^2.
\]
Note that Ward's identity \eqref{eq:schur-test} implies 
\begin{equation}\label{wardmodulus-inf}
     \|\cL^+\|_{\infty\to\infty}\le\|\cL\|_{\infty\to\infty}\le C(1+\|\boldsymbol r_t\|_\infty).
\end{equation}  
Since $\cL$ is symmetric and has nonnegative entries, the Schur test with \eqref{eq:schur-test} also yields
\begin{equation}\label{wardmodulus}
 \|\cL^+\|\le\|\cL\|\le\max_i \wt\eta_i^{-1}{\im(\mathcal G_t)_{ii}}  \le 1 + C\|\boldsymbol{r}_t\|_\infty.
\end{equation}
At the initial time $t=0$, we take $\boldsymbol{\e}=0$ and have $\mathcal G_0=M(z_*)=(\Delta_0-z_0)^{-1}$ and $\boldsymbol{r}_0=0$. Thus, \eqref{wardmodulus} gives $\|\cL^+(0)\|\le\|\cL(0)\|\le1$. Using Fourier series, we also obtain the following bound on $\re \cL^+(0)$.

\begin{lemma}   
There exists a constant $\e>0$ such that if $\eta_0\le \e$, then uniformly for $|E|\le 2d-\kappa$, 
\begin{equation}\label{initialsigned}
 \re \cL^+(0)\preceq \pa{\frac12+
 C\sqrt{\eta_0}  }\Id
 \preceq\frac34\Id,
\end{equation}
where $C>0$ is an absolute constant, and ``$\preceq$'' means inequality in the Loewner order.    
\end{lemma}
\begin{proof}
In the notation of \eqref{eq:Fourier-m}, we have $m(z_*)=N^{-1}\sum_{p\in\mathscr K_L}(e_d(p)-z_0)^{-1}$, and Ward's identity gives
\begin{equation}    
 \frac{\eta_0}{N}\sum_{p\in\mathscr K_L} |e_d(p)-z_0|^{-2}=1.
\label{eq:Ward-free}  
\end{equation}
Consequently, we bound the Fourier coefficient of $\re\cL^+(0)$ at any $q\in \mathscr K_L$ as
\begin{align*}
 &\frac{\eta_0}{N}\re \sum_{p\in\mathscr K_L}\frac{1}{(e_d(p)-z_0) (e_d(p+q)-z_0)} \le \frac{\eta_0}{N} \sum_{p\in\mathscr K_L}\re\frac{1}{e_d(p)-z_0}\re\frac{1}{e_d(p+q)-z_0}\\
 &\qquad\le\frac{\eta_0}{N}\sum_{p\in\mathscr K_L}\left(\re\frac{1}{e_d(p)-z_0}\right)^2
 =\frac12+\frac{\eta_0}{2}\re m'_{0,L}(z_0),
\end{align*}
where the first inequality uses $\im (e_d(p)-z_0)^{-1}\ge 0$, the second one follows from Cauchy--Schwarz, and the third step uses the identity $2(\re w)^2=|w|^2+\re(w^2)$ for any $w\in \C$ and \eqref{eq:Ward-free}. The derivative $\re m'_{0,L}(z_0)$ is bounded by \smash{$C(\im z_0)^{-1/2}$} due to \eqref{eq:m0'}. This proves \eqref{initialsigned}.
\end{proof}

\subsection{Reset bounds} 

We reset at the beginning of each frozen interval, absorbing the small residual $\boldsymbol{r}_{t_0}$ into $\bepsilon$ so that $\boldsymbol{r}_{t_0}=0$ immediately after the reset. In particular, \eqref{wardmodulus} gives $\|\cL^+(t_0)\|\le\|\cL(t_0)\|\le1$, providing the initial condition for the subsequent evolution. These resets allow us to repeat the frozen-interval argument inductively as the imaginary part of the spectral parameter decreases. To carry out this induction, we must show that each reset introduces only a small error and preserves all required bootstrap estimates. We first bound the resolvent of $\cL^+$ before and after a reset.

\begin{lemma}
\label{mobius}
Let $t_0\in[0,1]$ be a reset time, and suppose $\|\cL^+\p{t_0}\|\le1$ and $\re \cL^+\p{t_0}\preceq r_*\Id$ for some $r_*<1$. For any $0<a\le1$, let
\begin{equation}
 f_a(\cL^+\p{t_0}):=a\cL^+\p{t_0}\pa{\Id-(1-a)\cL^+\p{t_0}}^{-1}.
\label{eq:def-f}
\end{equation}
Then we have 
\begin{equation}\label{mobiusbounds}
 \|f_a(\cL^+\p{t_0})\|\le1,\qquad
 \re f_a(\cL^+\p{t_0})\preceq\frac{ar_*}{1-(1-a)r_*}\Id.
\end{equation}
\end{lemma}
\begin{proof}
The case $a=1$ is immediate, so we assume $a<1$ throughout the proof. The Neumann series expansion of $ f_a(\cL^+\p{t_0})$ together with the identity \smash{$a\sum_{n\ge0}(1-a)^n=1$} immediately gives the first operator-norm bound in \eqref{mobiusbounds}. For the second bound, set $A=\Id-(1-a)\cL^+\p{t_0}$. Then $[1-(1-a)r_*]\Id\preceq \re A$, which gives $$\|A^{-1}\|\le[1-(1-a)r_*]^{-1}.$$
Using $f_a(\cL^+\p{t_0})=a(1-a)^{-1}(A^{-1}-\Id)$ and that $\re A^{-1}\preceq \|A^{-1}\| \Id$, we get the second bound in \eqref{mobiusbounds}. 
\end{proof}

\begin{lemma}  \label{semigroup}
Fix $t_0\in[0,1]$. There exists a constant $\fc\in(0,1)$ such that the following holds if $\eta_{t_0}\le \fc$ and $\|\bepsilon\|_{\infty}\le \fc$. 
Assume $\|\boldsymbol{r}_{t_0}\|_\infty\le C_0\eta_{t_0}^{c_0}$ for some constants $C_0, c_0>0$, and $\re \cL^+\preceq r_*\Id$ for a fixed $r_*<1$. Then
\begin{equation}\label{resetinverse}
 \|(\Id-\cL^+)^{-1}\|_{\infty\to\infty}\le C\log\pa{ {2}/{\eta_{t_0}}}.
\end{equation}
\end{lemma}

\begin{proof}
Let $A=(\Id+\cL^+)/2$. By \eqref{wardmodulus} and the assumptions,
\[
 \|A\|^2\le\frac{1+2r_*+\|\cL^+\|^2}{4}
 \le\frac{1+r_*}{2}+C\eta_{t_0}^{c_0}.
\]
Since $r_*<1$, choosing $\fc$ sufficiently small gives $\|A\|\le\rho$ for some constant $\rho<1$. Combining \eqref{eq:schur-test} with the assumed bound on $\|\boldsymbol{r}_{t_0}\|_\infty$, we obtain the weighted Schur estimate $\cL\wt\boldeta\le (1+C\eta_{t_0}^{c_0})\wt\boldeta$ entrywise. 
Moreover, the weights are all of order 1. Combining this with the inequality \( |A^n_{xy}|\le 2^{-n}(\Id+\cL)^n_{xy}\), we obtain 
\begin{equation}
 \|A^n\|_{\infty\to\infty}\le C\exp(Cn\eta_{t_0}^{c_0}).
\label{eq:An-bound}
\end{equation}
In particular, these norms are uniformly bounded for
$0\le n\le n_0:=\lceil C_1\log(2/\eta_{t_0})\rceil$ for a constant $C_1>0$.

We next show that $\|A^{n_0}\|_{\infty\to\infty}\le1/2$ for sufficiently large $C_1$. The proof is similar to that of the Combes--Thomas estimate. For a fixed $x\in \ZL$, let $W$ be a diagonal matrix with $W_{yy}=\exp[-c_1\eta_{t_0}\operatorname{dist}(x,y)]$. Conjugation by this operator gives 
\[W\mathcal G_{t_0}^{-1}W^{-1}- \mathcal G_{t_0}^{-1}=W\Delta_0W^{-1}-\Delta_0=:\mathcal E, \quad \text{with}\quad \|\mathcal E\|\le Cc_1\eta_{t_0}. \]
For sufficiently small fixed $c_1>0$, combining the identity $W\mathcal G_{t_0}W^{-1}=\mathcal G_{t_0}(\Id+\mathcal E\mathcal G_{t_0})^{-1}$ with Ward's identity, we obtain 
\begin{align*}
 \sum_y|\cL^+_{xy}|e^{2c_1\eta_{t_0}\operatorname{dist}(x,y)}
 =\eta_{t_0}\sum_y|(W\mathcal G_{t_0}W^{-1})_{xy}|^2=\eta_{t_0}\sum_y\absa{[ \mathcal G_{t_0}(\Id+\mathcal E\mathcal G_{t_0})^{-1}]_{xy}}^2 \le 4\eta_{t_0} \sum_y|(\mathcal G_{t_0})_{xy}|^2 \le C.
\end{align*}
This yields $\sum_y|A_{xy}|e^{2c_1\eta_{t_0}\operatorname{dist}(x,y)} \le C$.
Together with the triangle inequality for the distance, it gives 
\[ \sum_y|(A^k)_{xy}|e^{2c_1\eta_{t_0}\operatorname{dist}(x,y)}\le \pB{{\max_{y'}\sum_y|A_{y'y}|e^{2c_1\eta_{t_0}\operatorname{dist}(y',y)}}}^{k} \le C_2^k  ,\quad \forall k\in \N,\]
for a constant $C_2>1$ that does not depend on $C_1$. 
Combining this estimate with the bound $\|A\|\le \rho<1$, we get 
\begin{align*}
  \|A^{n_0}\|_{\infty\to\infty} &\le \max_x \sum_{y:|y-x|\le R} |A^{n_0}_{xy}| + \max_x e^{-2c_1\eta_{t_0}R} \sum_{y:|y-x|> R} |A^{n_0}_{xy}|e^{2c_1\eta_{t_0}\operatorname{dist}(x,y)} \\
  &\le C\rho^{n_0}R^{d/2}+e^{-2c_1\eta_{t_0}R}C_2^{n_0}  .   
\end{align*}
We take $R=C_3n_0/\eta_{t_0}$ for a constant $C_3>(\log C_2)/(2c_1)$. For large enough $C_1$, the right-hand side (RHS) is bounded by $1/2$, giving that $\|A^{n_0}\|_{\infty\to\infty}\le 1/2$.  
This bound together with \eqref{eq:An-bound} gives 
\[
 (\Id-\cL^+)^{-1}
 =\frac12\left(\sum_{n=0}^{n_0-1}A^n\right)(\Id-A^{n_0})^{-1}\implies \|(\Id-\cL^+)^{-1}\|_{\infty\to\infty}\le Cn_0\le C\log(2/\eta_{t_0}).
\]
This concludes \eqref{resetinverse}.
\end{proof}

\begin{lemma}
      \label{prop:reset}
Suppose that the assumptions of \Cref{semigroup} hold.
Fix $0<\fc_0<c_0$. For sufficiently small $\eta_{t_0}$, there exists a correction vector $\xi \in \C^{N}$ with $\|\xi\|_\infty\le \eta_{t_0}^{\fc_0}$ such that 
\begin{equation}
 \diag \mathcal G_{t_0}'(\xi)=m(z_*)(\one+\boldsymbol{\e})+\xi,\quad \text{where}\quad \mathcal G_{t_0}'(\xi):=(H_{t_0}-Z_{t_0}-\eta_{t_0}\diag\xi)^{-1}.
\label{eq:self-update}
\end{equation}
For this $\xi$, write $\wt\boldeta'=\im(m(z_*)(\one+\boldsymbol{\e})+\xi)$ and define $(\cL^{+})'$ and $\mathscr L'$ by \eqref{eq:Lloops} and \eqref{eq:weight-Laplacian} with $\mathcal G_{t_0}'$ and $\wt\boldeta'$. Then, there exists a constant $C>0$ such that 
\begin{align}
 &\|\mathcal G_{t_0}'-\mathcal G_{t_0}\|_{\max}+\|(\cL^{+})'-\cL^+\|\le C\|\xi\|_\infty,
 \label{eq:reset-entry}\\
&\max_i\|(\mathcal G_{t_0}'-\mathcal G_{t_0})_{i\bullet}\|_4\le C\eta_{t_0}^{-1/4}\|\xi\|_\infty,
 \label{eq:reset-row}\\
 &(1-C\|\xi\|_\infty)\mathscr{L}\preceq \mathscr{L}'\preceq(1+C\|\xi\|_\infty)\mathscr{L}.
 \label{eq:reset-form}
\end{align}
\end{lemma}

\begin{proof}
By the resolvent identity 
\begin{align}
 \mathcal G_{t_0}'(\xi)- \mathcal G_{t_0}=\eta_{t_0} \mathcal G_{t_0}\diag(\xi)\mathcal G_{t_0}'(\xi),\label{eq:resolvent-exp}     
\end{align}
 we have
\begin{equation}
\diag\mathcal G_{t_0}'(\xi)-\diag\mathcal G_{t_0}
 =\cL^+\xi+\mathcal Q(\xi),
 \qquad
 \mathcal Q(\xi):=\eta_{t_0}\diag\bigl[
 \mathcal G_{t_0}\diag(\xi)(\mathcal G_{t_0}'(\xi)-\mathcal G_{t_0})\bigr].
\label{eq:Gt0}
\end{equation}
For a sufficiently small fixed radius \(r>0\), the remainder satisfies
\begin{equation}
 \|\mathcal Q(\xi)\|_\infty\le C\|\xi\|_\infty^2,\qquad
 \|\mathcal Q(\xi)-\mathcal Q(\zeta)\|_\infty
 \le C(\|\xi\|_\infty+\|\zeta\|_\infty)\|\xi-\zeta\|_\infty,
\label{eq:Lip-constant}
\end{equation}
for all \(\xi,\zeta\) in the \(\ell^\infty\)-ball \(\mathcal B(0,r)\), with \(C>0\) independent of \(r\). These estimates follow from the resolvent identity and Cauchy--Schwarz, using Ward's identity to bound the \(\ell^2\)-norms of the rows and columns of \(\sqrt{\eta_{t_0}}\mathcal G_{t_0}'(\xi)\) uniformly over \(\xi\in\mathcal B(0,r)\) by a constant.

Inserting $\diag\mathcal G_{t_0}=m(z_*)(\one+\boldsymbol{\e})+\boldsymbol r_{t_0}$ and \eqref{eq:self-update} into \eqref{eq:Gt0}, we get the self-consistent equation 
\begin{equation}
 \xi=(\Id-\cL^+)^{-1}\{\boldsymbol r_{t_0}+\mathcal Q(\xi)\}.
\label{eq:govern-xi}
\end{equation}
We show that this equation has a unique solution on the $\ell^\infty$-ball $\mathcal B(0,\eta_{t_0}^{\fc_0})$. In fact, by \Cref{semigroup} and \eqref{eq:Lip-constant}, the Lipschitz constant of the RHS on $\|\xi\|_\infty\le\eta_{t_0}^{\fc_0}$ is at most $C\eta_{t_0}^{\fc_0}\log(2/\eta_{t_0})<1/2$. Moreover, by \Cref{semigroup} and \eqref{eq:Lip-constant} again, the norm of the RHS of \eqref{eq:govern-xi} is at most
\[
 \|(\Id-\cL^+)^{-1}\{\boldsymbol r_{t_0}+\mathcal Q(\xi)\}\|_{\infty}\le C\log\pa{2/{\eta_{t_0}}}
 \left(\eta_{t_0}^{c_0}+\eta_{t_0}^{2\fc_0}\right)
 \le\eta_{t_0}^{\fc_0}
\]
for sufficiently small $\eta_{t_0}$, since $0<\fc_0<c_0$. The contraction principle with the iteration starting from $0$ therefore gives a unique correction in this ball satisfying \eqref{eq:self-update}. Absorbing the quadratic term on the RHS of \eqref{eq:govern-xi} into the LHS also gives that the solution satisfies
\begin{equation}
 \|\xi\|_\infty\le C\log\pa{2/{\eta_{t_0}}} \|\boldsymbol r_{t_0}\|_\infty.
\label{eq:govern-xi2}
\end{equation}

Similar calculations based on the resolvent identity, Ward's identity, and the operator-norm bound $\|\cal G_{t_0}'\|\le C\eta_{t_0}^{-1}$ give   
$$\|\mathcal G_{t_0}'-\mathcal G_{t_0}\|_{\max}\le C\|\xi\|_\infty,\qquad 
\|(\mathcal G_{t_0}'-\mathcal G_{t_0})_{i\bullet}\|_2\le C\eta_{t_0}^{-1/2}\|\xi\|_\infty.$$
These two bounds together imply \eqref{eq:reset-row}. In addition, applying the Cauchy--Schwarz inequality to $(\cL^+)'-\cL^+=\eta_{t_0}(\mathcal G_{t_0}'-\mathcal G_{t_0})\odot(\mathcal G_{t_0}'+\mathcal G_{t_0})$, we obtain 
\[ 
 \sum_j\left|(\cL^+)_{ij}'-\cL^+_{ij}\right|=\sum_j\left|(\cL^+)_{ji}'-\cL^+_{ji}\right|\le\eta_{t_0}\|(\mathcal G_{t_0}'-\mathcal G_{t_0})_{i\bullet}\|_2
 \left(
 \|(\mathcal G_{t_0}')_{i\bullet}\|_2
 +\|(\mathcal G_{t_0})_{i\bullet}\|_2
 \right) \le C\|\xi\|_\infty.
\]
By Schur's test, this gives the operator estimate for $\|(\cL^{+})'-\cL^+\|$ in \eqref{eq:reset-entry}. For \eqref{eq:reset-form}, given a real vector $f$, we can write
\begin{equation}\label{eq:Lf-representation}
\mathscr{L}(f)=\frac{\eta_{t_0}}{2}\|\diag(\wt\boldeta)^{1/2}[\diag(f),\mathcal G_{t_0}]\diag(\wt\boldeta)^{1/2}\|_{\mathrm{HS}}^2.
\end{equation}
From the identity \( [f,(\mathcal G_{t_0}')^{-1}] =[f,\mathcal G_{t_0}^{-1}]\), we get that 
\[ [f,\mathcal G_{t_0}']=-\mathcal G_{t_0}'[f,\mathcal G_{t_0}^{-1}]
       \mathcal G_{t_0}' =\mathcal G_{t_0}'\mathcal G_{t_0}^{-1}
   [f,\mathcal G_{t_0}]
   \mathcal G_{t_0}^{-1}\mathcal G_{t_0}'=(\Id-\eta_{t_0}\mathcal G_{t_0}\diag\xi)^{-1}[f,\mathcal G_{t_0}]
                     (\Id-\eta_{t_0}(\diag\xi) \mathcal G_{t_0})^{-1}.
\]
This, together with \eqref{eq:Lf-representation} and the bound $\|\eta_{t_0}\mathcal G_{t_0}\|=\OO(1)$, shows \eqref{eq:reset-form}.
\end{proof}

\subsection{Martingale concentration}
Our proof uses the following continuous-time analogue of the matrix Freedman inequality; see \cite[Theorem~1.2 and Corollary~1.3]{Tropp2011Freedman} for the discrete-time version. 

\begin{lemma}[A Freedman-type inequality for matrix martingales]
\label{lem:matrix-maximal}
Let \(B_\alpha\) be independent standard real Brownian motions and let \(\cA_\alpha\) be predictable \(n_1\times n_2\) complex matrices. Define
\[
 N_t:=\sum_\alpha\int_0^t\cA_\alpha\,\dd B_\alpha,\qquad
 V_t^{\rm L}:=\int_0^t\sum_\alpha\cA_\alpha\cA_\alpha^*\,\dd s,\qquad
 V_t^{\rm R}:=\int_0^t\sum_\alpha\cA_\alpha^*\cA_\alpha\,\dd s .
\]
Then, for any \(R,v_*>0\), we have 
\begin{equation}\label{eq:matrix-tail}
 \Pp\!\left(\exists\,t\le T:\ \|N_t\|\ge R,\
     \max(\|V_t^{\rm L}\|,\|V_t^{\rm R}\|)\le v_*\right)
 \le(n_1+n_2)e^{-R^2/(2v_*)}.
\end{equation}
\end{lemma}
\begin{proof}
Introduce the Hermitization of $N_t$ as 
\[
 \mathcal H_\alpha:=\begin{pmatrix}0&\cA_\alpha\\\cA_\alpha^*&0\end{pmatrix},
 \qquad Y_t:=\sum_\alpha\int_0^t \mathcal H_\alpha\,\dd B_\alpha,\qquad
 V_t:=\int_0^t\sum_\alpha \mathcal H_\alpha^2\,\dd s
     =\diag(V_t^{\rm L},V_t^{\rm R}).
\]
For any Hermitian matrices \(X\) and \(H\), the second directional derivative of \(\Tr(e^X)\) in the direction \(H\) satisfies
\begin{equation}  
 D^2(\Tr\exp)(X)[H,H]=\left.\frac{\dd^2}{\dd t^2}\Tr(e^{X+tH})\right|_{t=0}
 =\int_0^1\Tr(e^{(1-s)X}He^{sX}H)\,\dd s\le\Tr(e^XH^2).
\label{eq:second-derv-exp}    
\end{equation}
To see the last inequality, choose an orthonormal eigenbasis $\{e_i\}$ of \(X\) with \( Xe_i=x_i e_i\) and \(h_{ij}:=\langle e_i,H e_j\rangle\). Then, for \(0\le s\le1\), Jensen's inequality gives
 \begin{align*}
 \Tr(e^{(1-s)X}He^{sX}H)
 &=\sum_{i,j}e^{(1-s)x_i+s x_j}|h_{ij}|^2\le\sum_{i,j}\bigl((1-s)e^{x_i}+s e^{x_j}\bigr)|h_{ij}|^2
 =\Tr(e^XH^2).
 \end{align*}
For any \(\vartheta>0\), define $S_t:=\Tr\exp(\vartheta Y_t-\vartheta^2V_t/2)$ and introduce the stopping time \(\tau:=T\wedge\inf\{t\ge0:\|N_t\|\ge R\}.\) 
By \eqref{eq:second-derv-exp} and It\^o's formula, \(S_t\) is a nonnegative supermartingale with $S_0=n_1+n_2$. Applying optional stopping at \(\tau\le T\)
gives \(\E S_\tau\le S_0=n_1+n_2\). On the event
\( \mathcal E=\{\exists\,t\le T:\ \|N_t\|\ge R,\ V_t\preceq v_*\Id\},\) the first crossing satisfies \(\|N_\tau\|=R\) by continuity and
\(V_\tau\preceq v_*\Id\) by monotonicity. Since \(\lambda_{\max}(Y_\tau)=\|N_\tau\|\), we obtain
\[
 e^{\vartheta R-\vartheta^2v_*/2}\Pp(\mathcal E)
 \le \E[\mathbf 1_{\mathcal E}S_\tau]\le n_1+n_2 .
\]
Taking \(\vartheta=R/v_*\) proves the claim.
\end{proof}

\section{Analysis of the flow on frozen intervals}\label{sec:frozen}

Throughout this section, we fix a frozen interval and, with a slight abuse of notation, denote it by $[t_0,t_1]\subset[0,1]$ with $\eta_{t_0}=\oo(1)$. This interval represents one of the intervals $[t_j,t_{j+1}]$ defined in \eqref{eq:def-tj}. We fix $\bepsilon$ conditional on the history at $t_0$ and consider the resolvent flow \eqref{self_Gt}, together with the weighted Laplacian $\mathscr{L}$ defined in \eqref{eq:weight-Laplacian}.
For a symmetric positive semidefinite matrix $A$, let $A^\dagger$ denote its Moore--Penrose pseudoinverse. In particular, $\mathscr{L}^\dagger$ vanishes on $\operatorname{span}\{\one\}$ and coincides with the inverse of $\mathscr{L}$ on $\one^\perp$. Similarly, $\Delta^\dagger$ denotes the pseudoinverse of the graph Laplacian $\Delta=\Delta_0+2d\Id$. Let $P_{\one^\perp}=\Id-N^{-1}\one\one^\top$ be the orthogonal projection onto $\one^\perp$.

\subsection{Stopping conditions}
On each frozen interval we choose $0<\delta<1$ and set
\begin{equation}\label{eq:interval-exponents}
 \nu:=\delta/7.
\end{equation}
To close the bootstrap estimates, we assume that
\begin{equation}\label{eq:interval-smallness}
 \sqrt{\log N}\,\eta_{t_0}^{\nu}=\oo(1)
\end{equation}
uniformly over the intervals under consideration. Let $0<\omega\equiv\omega_N\le1$ be a deterministic control parameter for the current interval. We require that
\begin{equation}\label{eq:cubic-conditions}
 N^{-1}\le \eta_t^{1+\delta+\nu},\qquad
 \omega\eta_t^{1-2(1+\delta)/d-\nu}\le C,
\end{equation}
throughout $[t_0,t_1]$ for a fixed constant $C>0$.

At the initial time $t_0$, assume the following bounds for some constants $c_0,C_0>0$.
\begin{align}
& \boldsymbol{r}_{t_0}=0,\quad
  \re\cL^+(t_0)\preceq3\Id/4,\quad
  \max_x\eta_{t_0}^2\sum_y|(\mathcal G_{t_0})_{xy}|^4
  \le\eta_{t_0}^{1+\delta},
  \label{eq:row-input}\\
& c_0(P_{\one^\perp}+\eta_0\eta_{t_0}\Delta^\dagger)
  \preceq\mathscr L^\dagger(t_0)
  \preceq C_0(P_{\one^\perp}+\eta_0\eta_{t_0}\Delta^\dagger),
  \label{eq:rough-input}\\
& \mathscr L^\dagger(t_0)
  \preceq(1+\eta_{t_0}^\nu)
  P_{\one^\perp}\diag(\wt\boldeta)^{-2}P_{\one^\perp}
  +C_0\omega\eta_{t_0}\Delta^\dagger.
  \label{eq:sharp-input}
\end{align}
We take $c_0$ small and $C_0$ large enough that $c_0\Id\preceq\diag(\wt\boldeta)^{-2}\preceq C_0\Id$ uniformly, which is possible by \eqref{eq:scalarbounds} and $\|\bepsilon\|_\infty=\oo(1)$.
Keeping $c_0,C_0$ fixed, we impose the following running bounds on the current frozen interval.
\begin{align}
& \|\boldsymbol r_t\|_\infty\le\eta_{t_0}^\nu,\quad
  \re\cL^+(t)\preceq \frac 7 8\Id,\quad
  \max_x\eta_t^2\sum_y|(\mathcal G_t)_{xy}|^4
  \le 2\eta_t^{1+\delta},
  \label{eq:running-row}\\
& \frac{c_0}{2}(P_{\one^\perp}+\eta_0\eta_t\Delta^\dagger)
  \preceq\mathscr L^\dagger(t)
  \preceq2C_0(P_{\one^\perp}+\eta_0\eta_t\Delta^\dagger),
  \label{eq:running-rough}\\
& \mathscr L^\dagger(t)
  \preceq(1+2\eta_t^\nu)
  P_{\one^\perp}\diag(\wt\boldeta)^{-2}P_{\one^\perp}
  +2C_0\omega\eta_t\Delta^\dagger.
  \label{eq:running-sharp}
\end{align}
We stop at the first violation of \eqref{eq:running-row}--\eqref{eq:running-sharp} and define the principal stopping time by 
\begin{equation}\label{eq:frozen-stopping-time}
 \tau:=t_1\wedge\inf\bigl\{
 t\in[t_0,t_1]:
 \text{one of the bounds in (\ref{eq:running-row})--(\ref{eq:running-sharp}) fails}
 \bigr\},\qquad \inf\varnothing=+\infty.
\end{equation}
All stochastic integrands below are stopped by inserting $\mathbf{1}_{\{t<\tau\}}$.
In \Cref{prop:interval}, we prove that the running bounds hold throughout $[t_0,t_1]$ outside an event of small conditional probability. At an interior endpoint $t_1$, we apply an adapted reset to restore the initial conditions \eqref{eq:row-input}--\eqref{eq:sharp-input} for the next interval, with the exponents prescribed by \Cref{lem:exponent-rule} and the constants $c_0,C_0$ modified by relative factors \smash{$1+\OO_D(\sqrt{\log N}\,\eta_{t_0}^{2\nu})$}. 
Since these relative errors are summable over successive frozen intervals, their cumulative effect remains bounded throughout the flow.
We emphasize that the factors $1/2$ and $2$ in the running bounds provide stopping margins; the bootstrap argument yields sharper estimates, so these factors do not accumulate as losses at successive resets. 

Our proofs use the following interpolation inequality for the pseudoinverse of $\Delta$.
\begin{lemma}[Inverse Laplacian interpolation]
      \label{lem:neutral}
For $d\ge3$, there exists a constant $C_d>0$ such that for any vector $v\perp\one$ on $\bT_L^d$, 
\begin{equation}\label{eq:neutral-interpolation}
 \langle v,\Delta^{\dagger}v\rangle
 \le C_d\|v\|_1^{4/d}\|v\|_2^{2-4/d}.
\end{equation}
\end{lemma}
\begin{proof}
Recalling the definition of $e_d(p)$ in \eqref{eq:momentum-lattice}, we can write 
\[
\langle v,\Delta^\dagger v\rangle
=\sum_{p\in\mathscr{K}_L\setminus\{0\}}
\frac{|\widehat v(p)|^2}{2d+e_d(p)},\qquad \wh v(p):=\frac{1}{\sqrt{N}}\sum_x v_x e^{-\ii p\cdot x}.
\]
Splitting the sum at $0<r\le 1$ and using $|\widehat v(p)|\le N^{-1/2}\|v\|_1$ and $2d+e_d(p)\asymp |p|^2$, we obtain that 
\begin{align*}
      \absa{\langle v,\Delta^\dagger v\rangle}\le \frac C N \|v\|_1^2\sum_{0<|p|\le r} \frac{1}{|p|^2} +\frac C {r^2}\sum_{ |p|> r} |\widehat v(p)|^2 \le C\|v\|_1^2r^{d-2}+ Cr^{-2}\|v\|_2^2.
\end{align*}
Optimizing over $r$ with $r=(\|v\|_2/\|v\|_1)^{2/d}$, we conclude \eqref{eq:neutral-interpolation}.\end{proof}

\subsection{Bootstrap for $\boldsymbol r_t$ and $\cL^+$}

In this subsection, we close the bootstrap bounds for
$\boldsymbol r_t$ and $\re\cL^+(t)$, the first two bounds in \eqref{eq:running-row}. We begin with two technical lemmas.

\begin{lemma}
      \label{lem:cubic-overlap}
Suppose $\|\boldsymbol{\e}\|_\infty+\eta_{t_0}=\oo(1)$. Then, under the assumptions \eqref{eq:interval-exponents} and \eqref{eq:cubic-conditions}, the following estimate holds on $\{t\le\tau\}$:
\begin{equation}\label{eq:cubic-overlap}
 \begin{aligned}
 (\cL^3)_{xx}
 &\le C\hbb{\eta_t^{2+\nu}\sum_y|(\mathcal G_t)_{xy}|^4
 +\omega\eta_t^{3-4/d}\pB{\sum_y|(\mathcal G_t)_{xy}|^4}^{1-2/d}
 +N^{-1}} \le C\eta_t^{1+\delta+\nu}.
 \end{aligned}
\end{equation}
\end{lemma}

\begin{proof}
On $\{t\le\tau\}$, the bounds
\eqref{eq:running-row}--\eqref{eq:running-sharp} hold, including at $t=\tau$ by continuity. Since $\eta_{t_0}/2\le\eta_t\le\eta_{t_0}$, 
\begin{equation}
 \|\im\p{\diag\mathcal G_t}-\wt\boldeta\|_\infty
 =\|\im\boldsymbol r_t\|_\infty
 \le\eta_{t_0}^{\nu}\le2^{\nu}\eta_t^{\nu}.
\label{eq:ImGii}
\end{equation}
Under the assumption $\|\boldsymbol{\e}\|_\infty=\oo(1)$, we have $c\le\wt\eta_x\le C$. Together with \eqref{eq:ImGii}, this yields $c/2\le\im(\mathcal G_t)_{xx}\le2C$. These bounds will be used tacitly in the following proof.

Corresponding to \eqref{eq:weight-Laplacian}, let 
\begin{align}\label{eq:decompse-L12}
\mathscr{L}_1=\diag[\wt\boldeta\odot \diag\p{\im\mathcal G_t}],\qquad \mathscr{L}_2=\diag(\wt\boldeta)\cL \diag(\wt\boldeta).      
\end{align}
For fixed $x\in \ZL$, we abbreviate
\[f_y:=\cL_{xy}/\wt\eta_y, \qquad 
b:=(\one^\top \mathscr{L}_1f)/(\Tr \mathscr{L}_1),\qquad 
v:=\mathscr{L}_1(f-b\one)\perp\one,\qquad S:=\mathscr{L}_1^{-1/2}\mathscr{L}_2\mathscr{L}_1^{-1/2}.\]
By Ward's identity, we have $\|f\|_1\le C$, which gives $|b|\le C/N$ since $\Tr \mathscr{L}_1\asymp N$. Since $\mathscr{L}\1=0$ and $\mathscr{L}> 0$ on $\1^c$, the symmetric matrix $S$ has eigenvalue 1 on \smash{$\mathscr{L}_1^{1/2}\one$} and eigenvalues strictly below 1 on its orthogonal complement. 
Since $(1-a)^{-1}\ge1+a$ for $a<1$, we have $\Id+S\preceq (\Id-S)^{-1}$ on $(\mathscr L_1^{1/2}\one)^\perp$. Evaluating this inequality at \smash{$\mathscr L_1^{-1/2}w$} gives
\begin{equation}\label{eq:laplacian-inverse-lower}
 w^\top\mathscr L^\dagger w
 \ge w^\top\mathscr L_1^{-1}w
   +(\mathscr L_1^{-1}w)^\top\mathscr L_2(\mathscr L_1^{-1}w),
 \qquad w\perp\one .
\end{equation}
Taking $w=v$, we obtain
\begin{align*}
 \avg{v, \mathscr{L}^{\dagger}v}
 &\ge \avg{f, \mathscr{L}_1f}-2b^2\Tr \mathscr{L}_1+\avg{f, \mathscr{L}_2f} =\avg{f, \mathscr{L}_1f}-2b^2\Tr \mathscr{L}_1+(\cL^3)_{xx}.
\end{align*}
Together with \eqref{eq:running-sharp}, this yields
\begin{align}
 (\cL^3)_{xx} &\le  (1+2\eta_t^\nu)
 \avg{v, \diag(\wt\boldeta)^{-2}v}  
  +2C_0\omega\eta_t \avg{v,\Delta^\dagger v}  - \avg{f, \mathscr{L}_1f} + 2b^2\Tr \mathscr{L}_1 \notag\\
 & \le C\eta_t^\nu\avg{f, \mathscr{L}_1f} + 2C_0\omega\eta_t \avg{v,\Delta^\dagger v} + C/N,\label{eq:bound-L3xx}
\end{align}
where we used $b^2\Tr \mathscr{L}_1\le C/N$ and $v^\top \mathscr{L}_1^{-1}v=f^\top \mathscr{L}_1f-b^2\Tr \mathscr{L}_1$. Indeed, \eqref{eq:ImGii} gives $\diag(\wt\boldeta)^{-2}\preceq(1+C\eta_t^\nu)\mathscr{L}_1^{-1}$, so the coefficient of $\avg{f,\mathscr{L}_1f}$ is bounded by $(1+2\eta_t^\nu)(1+C\eta_t^\nu)-1\le C'\eta_t^\nu$. By definition and the bounds $\|\mathscr{L}_1\|\le C$, $\|f\|_1\le C$, and $|b|\le C/N$, we have 
\[
\|v\|_2^2\le \|\mathscr L_1\|\,v^\top\mathscr L_1^{-1}v\le C f^\top\mathscr L_1f\le C\eta_t^2\sum_y|(\mathcal G_t)_{xy}|^4,\qquad  \|v\|_1\le C.
\]
Applying \eqref{eq:neutral-interpolation} and these bounds to the RHS of \eqref{eq:bound-L3xx}, we obtain the first inequality in \eqref{eq:cubic-overlap}. The second inequality uses the last bound in \eqref{eq:running-row} along with the conditions in \eqref{eq:cubic-conditions}. \end{proof}

\begin{lemma}
      \label{lem:weighted-row}
For each $x\in\ZL$, define
\[
 \mathcal D_x:=\sqrt{\eta_t}\,\diag((\mathcal G_t)_{x\bullet}),\qquad
 \mathscr G_x:=\sqrt{\eta_t}\,\mathcal D_x\mathcal G_t .
\]
Under the hypotheses of \Cref{lem:cubic-overlap}, uniformly in $x$ and for $t\le\tau$, we have
\begin{equation}\label{eq:weighted-row-interpolation}
 \|\mathscr G_x\|_{1\to2}^2\le C\eta_t^{1+\delta},\qquad
 \|\mathscr G_x\|_{2\to2}^2\le C\eta_t^{4\nu},\qquad
 \|\mathscr G_x\|_{4/3\to2}^2\le C\eta_t^{(1+\delta+{4\nu})/2}.
\end{equation}
\end{lemma}
\begin{proof}
By Cauchy--Schwarz and \eqref{eq:running-row}, we have 
\[
 \|\mathscr G_x\|_{1\to2}^2
 =\max_y\sum_{y'}\cL_{xy'}\cL_{y'y} \le \max_y\sum_{y'}\cL_{yy'}^2\le 2\eta_t^{1+\delta}.
\] 
For the $2\to2$ bound, Ward's identity \eqref{eq_Ward_gen} and $\wt\eta_y\asymp1$ give
\[
 \|\mathscr G_x\|^2
 \le C\|\mathcal D_x(\im\mathcal G_t)\mathcal D_x^*\|
 \le C\|\mathcal D_x\mathcal G_t\mathcal D_x^*\|_{\rm HS}.
\]
Using \eqref{eq:Lloops} and \eqref{eq:cubic-overlap}, we obtain
\[
 \|\mathcal D_x\mathcal G_t\mathcal D_x^*\|_{\rm HS}^2
 =\eta_t^{-1}\sum_{y,y'}\cL_{xy}\cL_{yy'}\cL_{y'x}
 =\eta_t^{-1}(\cL^3)_{xx}\le C\eta_t^{\delta+\nu}=C\eta_t^{8\nu}.
\]
The last operator bound follows from the interpolation inequality \(
\|\mathscr G_x\|_{4/3\to2}^2
\le \|\mathscr G_x\|_{1\to2}  \|\mathscr G_x\|_{2\to2}.\)
\end{proof}

Recall the SDE \eqref{eq:SDE_Gt}. Denote the martingale term in it by 
\begin{equation}     
\dd\mathcal M(t):=-\lambda\mathcal G_t\diag(\dd B(t))\mathcal G_t.\label{eq:dMt}
\end{equation}
Combining \eqref{eq:SDE_Gt} with It\^o's formula gives the following SDEs for $\boldsymbol{r}_t$ and $\cL^+$:
\begin{align}
 \dd\boldsymbol{r}_t&=\lambda^2\eta_t^{-1}\cL^+\boldsymbol{r}_t\,\dd t + \diag\p{\dd\mathcal M},
 \label{eq:lag-sde}\\
 \dd \cL^+&=\lambda^2\eta_t^{-1}\qa{-\cL^++(\cL^+)^2}\dd t+\lambda^2\mathcal W^+(t)\,\dd t+\dd\mathcal N.
 \label{eq:K-sde}
\end{align}
Here $\lambda^2\eta_t^{-1}(\cL^+)^2\dd t$ is the It\^o correction, the light-weight drift is defined by
\begin{equation}\label{eq:signed-residual-drift}
 \mathcal W^+(t):=2\eta_t\mathcal G_t\odot
 \bigl(\mathcal G_t\diag(\boldsymbol r_t)\mathcal G_t\bigr),
\end{equation}
and the martingale is
\[
 \dd\mathcal N:=\lambda\sum_x \mathcal{A}_x\dd B_x,\quad
 \mathcal{A}_x=-2\eta_t\diag((\mathcal G_t)_{\bullet x})\mathcal G_t\diag((\mathcal G_t)_{x \bullet })=-2\mathcal D_x\mathcal G_t\mathcal D_x.
\]
As in the study of random band matrices, we will compare \eqref{eq:K-sde} with a ``deterministic propagator'' (conditioning on the history up to time $t_0$) defined by the following equation:
\begin{equation}
 \partial_t \Theta_{t_0}^+(t)=\lambda^2\eta_t^{-1}\qa{-\Theta_{t_0}^+(t) +(\Theta_{t_0}^+(t))^2}, \qquad \Theta_{t_0}^+(t_0)=\cL^+(t_0).
\label{eq:primitve-L+}
\end{equation}
Recalling \eqref{eq:def-f}, we obtain 
$$\Theta_{t_0}^+(t)=f_{\eta_t/\eta_{t_0}}(\cL^+(t_0)).$$ 

Using Cauchy--Schwarz, Ward's identity, and $\|\mathcal G_t\|\le C\eta_t^{-1}$, we obtain that 
\[ \sum_{y}|\mathcal W^+_{yx}|= \sum_{y}|\mathcal W^+_{xy}|\le 2\eta_t\|(\mathcal G_t)_{x\bullet}\|_2\|(\mathcal G_t\diag(\boldsymbol r_t)\mathcal G_t)_{x\bullet}\|_2 \le C\|\boldsymbol{r}_t\|_\infty/\eta_t.\]
By Schur's test, this yields the drift error bound
\begin{equation}\label{eq:drift-W}
  \|\mathcal W^+(t)\|\le C\|\boldsymbol{r}_t\|_\infty/\eta_t    .
\end{equation}
We next control the quadratic variation of the martingales.

\begin{lemma}[Quadratic variation bounds]\label{lem:frozen-noise}
Suppose $\|\boldsymbol{\e}\|_\infty+\eta_{t_0}=\oo(1)$ and that the assumptions \eqref{eq:interval-exponents} and \eqref{eq:cubic-conditions} hold. Then, on $\{t\le \tau\}$, we have, for all $x,y\in \ZL$,
\begin{equation}\label{eq:frozen-brackets}
 \partial_t[\mathcal M_{xy}]_t \le C\lambda^2\eta_t^{-1+\delta},\qquad
 \sum_x \mathcal{A}_x\mathcal{A}_x^*+\sum_x \mathcal{A}_x^*\mathcal{A}_x\preceq C\eta_t^{-1+{4\nu}}\Id.
\end{equation}
\end{lemma}
\begin{proof}
By Cauchy--Schwarz and the third bound in \eqref{eq:running-row}, 
\[
 \frac{\dd[\mathcal M_{xy}]_t}{\dd t}
 =\lambda^{2}\sum_{y'}|\mathcal G_{xy'}\mathcal G_{y'y}|^2
 \le \lambda^{2}\pB{\sum_{y'}|\mathcal G_{xy'}|^4}^{1/2}\pB{\sum_{y'}|\mathcal G_{yy'}|^4}^{1/2} \le C\lambda^{2}\eta_t^{-1+\delta}.
\]
For the second bound, 
by \Cref{lem:weighted-row} and the symmetry of $\mathcal G_t$, we have $\|\mathcal G_t\mathcal D_x\|^2=\|\mathcal D_x\mathcal G_t\|^2 \le C\eta_t^{-1+{ 4\nu}}$. Since $\mathcal D_x$ is diagonal, it follows that
\[
 \mathcal A_x\mathcal A_x^*+\mathcal A_x^*\mathcal A_x
 \le C\eta_t^{-1+{ 4\nu}}\mathcal D_x^*\mathcal D_x .
\]
Summing over \(x\) completes the proof, since the \(y\)-th diagonal entry of \(\sum_x\mathcal D_x^*\mathcal D_x\) equals \(\eta_t\sum_x|(\mathcal G_t)_{xy}|^2\), which is uniformly bounded by the Ward identity \eqref{eq:schur-test} and the assumption \(\|\boldsymbol{\e}\|_\infty=\oo(1)\).
\end{proof}

We are now ready to establish the bootstrap estimates for the residual $\boldsymbol r_t$ and the $\cL^+$-loop. Let $\mathcal F_{t_0}$ denote the history up to $t_0$, and let $\Omega_{\mathrm{in}}\in\mathcal F_{t_0}$ be the event that the entrance conditions \eqref{eq:row-input}--\eqref{eq:sharp-input} hold. Throughout the remainder of this section, we condition on \(\mathcal F_{t_0}\) and assume that $\Omega_{\mathrm{in}}$ holds.

\begin{proposition}[Bootstrap estimates for $\boldsymbol r_t$ and $\cL^+$]\label{prop:tracking-closure}
Suppose $\|\boldsymbol{\e}\|_\infty+\eta_{t_0}=\oo(1)$ and
$\eta_{t_1}/\eta_{t_0}\in[1/2,1]$. Assume \eqref{eq:interval-exponents}--\eqref{eq:cubic-conditions} and the initial conditions \eqref{eq:row-input}--\eqref{eq:sharp-input}.
For every fixed $D>0$, there exists a constant $C_D>0$ such that outside an event of conditional probability at most $N^{-D}$, 
\begin{align}\label{eq:scalar-increment}
 &\sup_{t_0\le t\le\tau}\|\boldsymbol r_t\|_\infty+
 \sup_{t_0\le t\le\tau}\|\mathcal G_t-\mathcal G_{t_0}\|_{\max}
 \le C_D \sqrt{\log N}\,\eta_{t_0}^{\delta/2},\\
\label{eq:tracking}
& \sup_{t_0\le t\le\tau}
 \|\cL^+(t)-\Theta_{t_0}^+(t)\|
 \le C_D \sqrt{\log N}\,\eta_{t_0}^{ 2\nu}.
\end{align}
Under \eqref{eq:interval-smallness}, these estimates strictly improve the first two running bounds in
\eqref{eq:running-row}. Furthermore, if $\tau=t_1$ and $\eta_{t_1}/\eta_{t_0}=1/2$, then
\begin{equation}\label{eq:tracking2}
 \re\cL^+(t_1)\preceq \pa{3/5+C_D \sqrt{\log N}\,\eta_{t_0}^{ 2\nu}}\Id.
\end{equation}
\end{proposition}
\begin{proof}
We condition on $\mathcal F_{t_0}$ and work on $\Omega_{\mathrm{in}}$. Since \smash{$\int_{t_0}^{t_1}\lambda^2\eta_u^{-1}\dd u\le\log2$}, by \Cref{lem:frozen-noise}, each stopped entry martingale $\mathcal M_{xy}(t)-\mathcal M_{xy}(t_0)$ has total quadratic variation at most $C\eta_{t_0}^\delta$, and the martingale $\mathcal N$ stopped at $\tau$ has both quadratic variations bounded by \smash{$C\eta_{t_0}^{4\nu}\Id$}. Hence \eqref{eq:matrix-tail} and a union bound give a constant $C_D>0$ such that, with conditional probability at least $1-N^{-D}$,
\begin{align}
 \max_{x,y}\sup_{t_0\le t\le\tau}
 |\mathcal M_{xy}(t)-\mathcal M_{xy}(t_0)|
 &\le C_D \sqrt{\log N}\,\eta_{t_0}^{\delta/2},\label{eq:martingale-e1}\\
 \sup_{t_0\le t\le\tau}\|\mathcal N(t)-\mathcal N(t_0)\|
 &\le C_D \sqrt{\log N}\,\eta_{t_0}^{2\nu}.\label{eq:martingale-e2}
\end{align}

Using $\boldsymbol r_{t_0}=0$ and \eqref{wardmodulus-inf}, the integral form of \eqref{eq:lag-sde} gives 
\begin{equation}\label{eq:lag-sde2} \|\boldsymbol r_{t\wedge\tau}\|_\infty \le C\int_{t_0}^{t\wedge\tau}\frac{\lambda^2}{\eta_s} \|\boldsymbol r_{s}\|_\infty\dd s + \max_x |\mathcal M_{xx}(t\wedge\tau)-\mathcal M_{xx}(t_0)|. \end{equation}
Applying Gronwall's inequality yields
\begin{equation}\label{eq:residual-bound1}
 \sup_{t_0\le t\le\tau}\|\boldsymbol r_t\|_\infty
 \le C\max_x\sup_{t_0\le t\le\tau}
 |\mathcal M_{xx}(t)-\mathcal M_{xx}(t_0)|
 \le C_D \sqrt{\log N}\,\eta_{t_0}^{\delta/2}.
\end{equation}
By Ward's identity, we have $\|\mathcal G_t\diag(\boldsymbol r_t)\mathcal G_t\|_{\max} \le C\eta_t^{-1}\|\boldsymbol r_t\|_\infty$ on $\{t\le \tau\}$. Then, integrating \eqref{eq:SDE_Gt} and applying \eqref{eq:martingale-e1} prove \eqref{eq:scalar-increment}.

For \eqref{eq:tracking}, we compare $\cL^+(t)$ with \eqref{eq:primitve-L+}. The initial condition $\boldsymbol r_{t_0}=0$ and \eqref{wardmodulus} imply $\|\cL^+(t_0)\|\le1$, while \eqref{mobiusbounds} implies $\|\Theta_{t_0}^+(t)\|\le1$. The first bound in \eqref{eq:running-row} together with \eqref{wardmodulus} also gives $\|\cL^+(t)\|\le C$ up to $\tau$. Hence, subtracting \eqref{eq:primitve-L+} from \eqref{eq:K-sde} and using \eqref{eq:drift-W}, we obtain that for all $t\in[t_0,\tau]$,
\begin{align}\label{eq:Gronwall-L+}
 \norma{\cL^+(t)-\Theta_{t_0}^+(t)}\le 
C\int_{t_0}^t \frac{\lambda^2}{\eta_u}\norma{\cL^+(u)-\Theta_{t_0}^+(u)}\dd u
+    C\sup_{t_0\le u \le t}\norma{\boldsymbol{r}_{u}}_\infty   + \norma{\mathcal N(t)-\mathcal N(t_0)}
.
\end{align}
Applying Gronwall's inequality, we obtain that under \eqref{eq:residual-bound1} and \eqref{eq:martingale-e2},
\begin{equation}\label{eq:residual-bound2}
 \sup_{t_0\le t\le\tau}\|\cL^+(t)-\Theta_{t_0}^+(t)\|
 \le C\left(\sup_{t_0\le t\le\tau}
       \|\mathcal N(t)-\mathcal N(t_0)\|
       +\sup_{t_0\le t\le\tau}\|\boldsymbol r_t\|_\infty\right)
 \le C_D \sqrt{\log N}\,\eta_{t_0}^{2\nu},
\end{equation}
which proves \eqref{eq:tracking}.

To see the stopping margins, note that \eqref{eq:interval-smallness} implies $C_D \sqrt{\log N}\,\eta_{t_0}^{\delta/2}=\oo(\eta_{t_0}^{\nu})$ and $C_D \sqrt{\log N}\,\eta_{t_0}^{2\nu}=\oo(1)$. Moreover, \eqref{mobiusbounds} with $a=\eta_{t}/\eta_{t_0}$ and $r_*=3/4$ gives
\[
 \re\cL^+(t)\preceq
 \left(\frac{3\eta_t}{\eta_{t_0}+3\eta_t}
                    +C_D \sqrt{\log N}\,\eta_{t_0}^{ 2\nu}\right)\Id.
\]
This stays strictly below $7\Id/8$ and gives \eqref{eq:tracking2} when $\eta_{t_1}/\eta_{t_0}=1/2$. 
\end{proof}

\subsection{Bootstrap for the fourth moment of each row}

For $x\in \ZL$, let 
\begin{align}\label{eq:fourth-rho-def}
\varrho_x(t)=\eta_t^{1-\delta}\sum_y|(\mathcal G_t)_{xy}|^4.
\end{align} 
Combining \eqref{eq:SDE_Gt} with It\^o's formula gives the following SDE:
\begin{equation}\label{eq:fourth-sde}
 \dd\varrho_x=
       -\p{1-\delta}\lambda^2\eta_t^{-1} \varrho_x\dd t+\lambda^2b_x\dd t+\dd\mathcal N^{(4)}_x.
\end{equation}
With the abbreviation $Z(t)=\eta_t\mathcal G_t\diag(\boldsymbol r_t)\mathcal G_t$, the drift term is given by 
\begin{equation}\label{eq:fourth-drift}
 \begin{aligned}
 b_x(t)=
 &~\frac{4}{\eta_t^{1+\delta}}\sum_y\cL_{xy}(t)
       \re\left(\overline{(\mathcal G_t)_{xy}}Z_{xy}(t)\right)
 +\frac{2}{\eta_t^{2+\delta}}\sum_y\cL_{xy}(t)(\cL(t)^2)_{xy}
 \\
 &~+ {4}{\eta_t^{1-\delta}}\sum_{y,y'}
   \left\{\re\left(\overline{(\mathcal G_t)_{xy}}
                (\mathcal G_t)_{xy'}(\mathcal G_t)_{y'y}\right)\right\}^2.
 \end{aligned}
\end{equation}
The martingale term is defined as 
\begin{equation}\label{eq:fourth-martingale}
 \dd\mathcal N^{(4)}_x(t)
 =-4\lambda\eta_t^{-\delta}\sum_{y'}
 \re\left[
   \sum_y 
   \cL_{xy}
   \overline{(\mathcal G_t)_{xy}}(\mathcal G_t)_{xy'}(\mathcal G_t)_{y'y}
 \right]\dd B_{y'}(t).
\end{equation}
The drift and the quadratic variations of the martingale are bounded as follows. 
\begin{lemma}
      \label{lem:fourth-dynamics}
Under the hypotheses of \Cref{lem:cubic-overlap}, the following estimates hold on $\{t\le \tau\}$:
\begin{equation}\label{eq:fourth-bracket}
 |b_x|\le C\eta_t^{-1}(\eta_t^\nu+\eta_t^{-\delta/4}\|\boldsymbol r_t\|_\infty),\qquad
 \partial_t [\mathcal N^{(4)}_x]_t \le C\lambda^2\eta_t^{-1+{2\nu}}.
\end{equation}
\end{lemma}
\begin{proof}
Since $\cL$ is real symmetric, we have
\[
 \sum_y\cL_{xy}(\cL^2)_{xy}=(\cL^3)_{xx},\qquad
 \sum_{y,y'}|(\mathcal G_t)_{xy}|^2
       |(\mathcal G_t)_{xy'}|^2|(\mathcal G_t)_{y'y}|^2
 =\eta_t^{-3}(\cL^3)_{xx}.
\]
Thus the last two terms in \eqref{eq:fourth-drift} are nonnegative
and their sum is at most
\(
 6\eta_t^{-2-\delta}(\cL^3)_{xx}
 \le C\eta_t^{-1+\nu},
\)
where the last inequality follows from \Cref{lem:cubic-overlap}.
For the first term, by Ward's identity and $\|\mathcal G_t\|\le C/\eta_t$,
\[
 \|Z_{x\bullet}(t)\|_\infty\le C\|\boldsymbol r_t\|_\infty,
 \qquad
 \|Z_{x\bullet}(t)\|_2\le C\eta_t^{-1/2}\|\boldsymbol r_t\|_\infty \  \implies \ \|Z_{x\bullet}(t)\|_4 \le C\eta_t^{-1/4}\|\boldsymbol r_t\|_\infty.
\]
Using H\"older's inequality and the third bound in \eqref{eq:running-row}, we get 
\begin{align*}
 \absbb{\frac{4}{\eta_t^{1+\delta}}\sum_y\cL_{xy}(t)
       \re\left(\overline{(\mathcal G_t)_{xy}}Z_{xy}(t)\right)}
 &\le C\eta_t^{-\delta} \pB{\sum_y|(\mathcal G_t)_{xy}|^4}^{3/4}
       \|Z_{x\bullet}(t)\|_4 \le C\eta_t^{-1-\delta/4}\|\boldsymbol r_t\|_\infty.
\end{align*}
Combining these estimates proves the bound on $b_x$ in
\eqref{eq:fourth-bracket}.
For the quadratic variation, define the vector $v$ with $v_y=\sqrt{\eta_t}\cL_{xy}(t)\overline{(\mathcal G_t)_{xy}}$.
For the matrix $\mathscr G_x$ from \Cref{lem:weighted-row}, we have
\[
 (\mathscr G_xv)_{y'}
 =\eta_t^{3/2}\sum_y\cL_{xy}(t)
       \overline{(\mathcal G_t)_{xy}}
       (\mathcal G_t)_{xy'}(\mathcal G_t)_{y'y}.
\]
With this notation, we bound the quadratic variation density of the martingale in \eqref{eq:fourth-martingale} by
\begin{align*}
 \partial_t[\mathcal N_x^{(4)}]_t
&\le 16\lambda^2\eta_t^{-3-2\delta}\|\mathscr G_xv\|_2^2 \le 16\lambda^2\eta_t^{-3-2\delta}\|\mathscr G_x\|_{4/3\to 2}^2\|v\|_{4/3}^2 
\le C\lambda^2\eta_t^{-3-2\delta}
       \eta_t^{(1+\delta+{4\nu})/2}\|v\|_{4/3}^2\\
 &\le C\lambda^2\eta_t^{-2\delta+(1+\delta+{4\nu})/2}
       \pB{\sum_y|(\mathcal G_t)_{xy}|^4}^{3/2}
 \le C\lambda^2\eta_t^{-1+{2\nu}}.
\end{align*}
Here the third inequality follows from \eqref{eq:weighted-row-interpolation}, the fourth uses the identity 
\smash{\(
 \|v\|_{4/3}^2
 =\eta_t^3(\sum_y|(\mathcal G_t)_{xy}|^4)^{3/2},
\)}
and the last follows from the third bound in \eqref{eq:running-row}. 
This proves the second bound in \eqref{eq:fourth-bracket}.
\end{proof}
Applying \Cref{lem:fourth-dynamics} to control the terms in \eqref{eq:fourth-sde}, we obtain the following bootstrap estimate.

\begin{proposition}[Bootstrap estimate for the fourth moment of each row]\label{prop:row-closure}
Under the assumptions of \Cref{prop:tracking-closure}, for every fixed $D>0$, there exists a constant $C_D>0$ such that outside an event of conditional probability at most $N^{-D}$,
\begin{equation}\label{eq:row-tracking}
 \max_x\sup_{t_0\le t\le\tau}
 \left|\varrho_x(t)-
       \left({\eta_t}/{\eta_{t_0}}\right)^{1-\delta}\varrho_x(t_0)\right|
 \le C_D\sqrt{\log N}\,\eta_{t_0}^\nu.
\end{equation}
Consequently, the third bound in \eqref{eq:running-row} holds strictly up to $\tau$. If $\tau=t_1$ and $\eta_{t_1}/\eta_{t_0}=1/2$, then
\begin{equation}\label{eq:row-margin}
 \max_x\varrho_x(t_1)\le 2^{-(1-\delta)}+ C_D\sqrt{\log N}\,\eta_{t_0}^\nu.
\end{equation}
In particular, for $\e_\delta:=1-2^{-(1-\delta)}>0$, the RHS is at most $1-3\e_\delta/4$.
\end{proposition}
\begin{proof}
Multiplying \eqref{eq:fourth-sde} by the integrating factor $\eta_t^{-1+\delta}$ and integrating up to \(t\wedge\tau\), we obtain
\begin{align}
 \varrho_x(t\wedge\tau)=\p{\eta_{t\wedge\tau}/\eta_{t_0}}^{1-\delta}\varrho_x(t_0)+\lambda^2\eta_{t\wedge\tau}^{1-\delta}\int_{t_0}^{t\wedge\tau}\eta_u^{-1+\delta}b_x(u)\dd u
 +\eta_{t\wedge\tau}^{1-\delta}\int_{t_0}^{t\wedge\tau}\eta_u^{-1+\delta}\dd\mathcal N^{(4)}_x(u).\label{temp}
\end{align}
Combining \eqref{eq:scalar-increment} and \eqref{eq:fourth-bracket} bounds the absolute value of the drift term in \eqref{temp} by $C_D(\eta_{t_0}^\nu+\sqrt{\log N}\,\eta_{t_0}^{\delta/4})$.
Applying \eqref{eq:matrix-tail} with the quadratic variation bound in \eqref{eq:fourth-bracket} and taking a union bound over $x$, we obtain the bound \smash{$C_D\sqrt{\log N}\,\eta_{t_0}^{\nu}$} for the martingale term.
Both estimates hold uniformly in $x$ and $t\in[t_0,t_1]$ with conditional probability at least $1-N^{-D}$.
Since $\delta/4>{\nu}$, combining these estimates yields \eqref{eq:row-tracking}. By \eqref{eq:interval-smallness}, the error is $\oo(1)$. If $\tau=t_1$ and $\eta_{t_1}=\eta_{t_0}/2$, evaluating \eqref{eq:row-tracking} at $t=t_1$ and using $\max_x\varrho_x(t_0)\le1$ from \eqref{eq:row-input} gives \eqref{eq:row-margin}.
\end{proof}

\subsection{
Bootstrap for $\mathscr L^\dagger$}
Combining \eqref{eq:SDE_Gt} with It\^o's formula, we derive the following SDE for $\mathscr{L}$:
\begin{align}
 \dd \mathscr{L}&=\lambda^2
       \qa{\eta_t^{-1}\pa{\mathscr{L}-\mathscr{L}\diag(\wt\boldeta)^{-2}\mathscr{L}}+\mathcal E}\dd t+ \lambda\sum_x\mathscr{L}^x\dd B_x.
       \label{eq:spatial-D-sde}
\end{align}
Here, $\mathscr{L}^x$, $x\in \ZL$, and $\mathcal E$ are real symmetric matrices with $\mathscr{L}^x\one=0$ and $\mathcal{E}\one=0$: for $y\ne y'$,
\begin{align}\label{eq:spatial-noise-coefficients}
\mathscr{L}^{x}_{yy'}&= 2\eta_t\wt\eta_y\wt\eta_{y'} \re\qa{\overline{(\mathcal G_t)_{yy'}}(\mathcal G_t)_{yx}(\mathcal G_t)_{xy'}}\\
      \label{eq:spatial-drift-error}
\mathcal E_{yy'} &=-2\eta_t\wt\eta_y\wt\eta_{y'}
 \re\qa{\overline{(\mathcal G_t)_{yy'}}
 \bigl(\mathcal G_t\diag(\boldsymbol r_t)\mathcal G_t\bigr)_{yy'}} -\qa{\wt\eta_{y'}\im(\boldsymbol r_t)_y
             +\wt\eta_y\im(\boldsymbol r_t)_{y'}}
 |(\mathcal G_t)_{yy'}|^2,
\end{align}
and $\mathscr{L}^{x}_{yy}=-\sum_{y'\ne y}\mathscr{L}^{x}_{yy'}$ and $\mathcal E_{yy}=-\sum_{y'\ne y}\mathcal E_{yy'}.$
Combining \eqref{eq:spatial-D-sde} with It\^o's formula, we obtain 
\begin{align}
 \dd \mathscr{L}^{\dagger}&= \lambda^2
       \qa{\eta_t^{-1}\pa{P_{\one^\perp}\diag(\wt\boldeta)^{-2}P_{\one^\perp}-\mathscr{L}^{\dagger}}+\mathcal B}\dd t-\lambda\sum_x\mathscr{L}^{\dagger}\mathscr{L}^x\mathscr{L}^{\dagger}\dd B_x,
       \label{eq:spatial-X-sde}
\end{align}
where the drift $\mathcal B$ is defined by
\begin{align}
 \mathcal B&=-\mathscr{L}^{\dagger}\mathcal E\mathscr{L}^{\dagger}+\sum_x\mathscr{L}^{\dagger}\mathscr{L}^x\mathscr{L}^{\dagger}\mathscr{L}^x\mathscr{L}^{\dagger}.
       \label{eq:spatial-Ito-correction}
\end{align}
To bound the drifts and quadratic variations of the martingales, we need the following lemma.

\begin{lemma}
      \label{lem:spatial-squares}
Under the hypotheses of \Cref{lem:cubic-overlap}, the following estimates hold on $\{t\le\tau\}$ for every real vector $f$:
\begin{align}
 & \sum_x\|\mathscr{L}^xf\|_2^2\le C\eta_t^{-1+4\nu}\mathscr{L}(f),\quad  \sum_x\|\mathscr{L}^xf\|_1^2\le C\eta_t^{-2}\mathscr{L}(f),
 \quad \sum_x \mathscr{L}^x\mathscr{L}^{\dagger}\mathscr{L}^x\preceq C\eta_t^{-1+4\nu}\mathscr{L}.
       \label{eq:spatial-square-energy}
\end{align}
\end{lemma}
\begin{proof}
Define the vectors $\mathbf u_y$ with $\mathbf u_y\p{y'}=\wt\eta_{y'}\overline{(\mathcal G_t)_{yy'}}(f_y-f_{y'})$.
Then, \(
 |(\mathscr{L}^xf)_y|\le C\eta_t|(\mathcal G_t)_{yx}|\,|(\mathcal G_t\mathbf u_y)_x|\). Summing the square of this bound and using \Cref{lem:weighted-row}, we get  
\begin{align*}
\sum_x|(\mathscr L^xf)_y|^2
&\le C\eta_t^2\sum_x
|(\mathcal G_t)_{yx}|^2
|(\mathcal G_t\mathbf u_y)_x|^2 =C\|\mathscr G_y\mathbf u_y\|_2^2 \le C\eta_t^{4\nu}\|\mathbf u_y\|_2^2.
\end{align*}
Summing over $y$ and using $\sum_y\|\mathbf u_y\|_2^2\le C\eta_t^{-1}\mathscr{L}(f)$ prove the first bound in \eqref{eq:spatial-square-energy}. For the $\ell^1$-norm bound, applying Ward's identity and Cauchy--Schwarz, we get 
\[
 \sum_x\|\mathscr{L}^xf\|_1^2
 \le C\eta_t^2\sum_x\pB{\sum_y|(\mathcal G_t)_{yx}|\,|(\mathcal G_t\mathbf u_y)_x|}^2
 \le C\eta_t\sum_y\|\mathcal G_t\mathbf u_y\|_2^2\le C\eta_t^{-2}\mathscr{L}(f).
\]

Note that every $\mathscr{L}^xf$ lies in $ \one^\perp$. Hence, applying \Cref{lem:neutral} and using H\"older's inequality, we obtain
\[
 \sum_x\langle \mathscr{L}^xf,\Delta^{\dagger}\mathscr{L}^xf\rangle
 \le C\pB{\sum_x\|\mathscr{L}^xf\|_1^2}^{2/d}
      \pB{\sum_x\|\mathscr{L}^xf\|_2^2}^{1-2/d}
 \le C\eta_t^{-1-\frac{2}{d}+{4\nu}\pa{1-\frac{2}{d}}}\mathscr{L}(f),
\]
where the second step uses the first two bounds in \eqref{eq:spatial-square-energy}.
By \eqref{eq:running-sharp}, we have
\(
 \mathscr{L}^{\dagger}\preceq C\bigl(\Id+\omega\eta_t\Delta^{\dagger}\bigr)
\) on $\one^\perp$.
Applying this bound to the vectors $\mathscr{L}^xf$ gives
\begin{align*}
 \sum_x\langle\mathscr{L}^xf,\mathscr{L}^{\dagger}\mathscr{L}^xf\rangle
 &\le C\sum_x\|\mathscr{L}^xf\|_2^2
 +C\omega\eta_t\sum_x\langle\mathscr{L}^xf,\Delta^{\dagger}\mathscr{L}^xf\rangle\\
 &\le C\eta_t^{-1+4\nu}
 \pa{1+\omega\eta_t^{1-2(1+4\nu)/d}}\mathscr{L}(f) \le C\eta_t^{-1+4\nu}\mathscr{L}(f),
\end{align*}
where the last step follows from \eqref{eq:cubic-conditions} since $4\nu<\delta$. This concludes \eqref{eq:spatial-square-energy}.
\end{proof}

\begin{lemma} \label{lem:inverse-spatial}
Under the hypotheses of \Cref{lem:cubic-overlap}, the following estimates hold on $\{t\le \tau\}$:
\begin{equation}\label{eq:spatial-X-error}
{\pm\mathcal E}\preceq C\eta_t^{-1}\|\boldsymbol{r}_t\|_\infty \mathscr{L},\qquad  {\pm\mathcal B}\preceq C\eta_t^{-1}(\|\boldsymbol{r}_t\|_\infty+\eta_t^{4\nu})\mathscr{L}^{\dagger}.
\end{equation}
Let $\mathcal M^{\rm inv}$ denote the martingale part of
\eqref{eq:spatial-X-sde}, starting at zero at $t_0$. 
Its quadratic variation density satisfies
\begin{equation}\label{eq:spatial-X-bracket}
 \partial_t\langle\mathcal M^{\rm inv}\rangle_t
 =\lambda^2\sum_x\bigl(\mathscr L^\dagger\mathscr L^x\mathscr L^\dagger\bigr)^2
 \preceq C\lambda^2\eta_t^{-1+4\nu}
       \|\mathscr L^\dagger\|\mathscr L^\dagger,\qquad \forall t_0\le t \le \tau .
\end{equation}
Under the running bound \eqref{eq:running-rough} and $\eta_t/\eta_{t_0}\in[1/2,1]$, the martingale $\mathscr L(t_0)^{1/2}\mathcal M^{\rm inv}\mathscr L(t_0)^{1/2}$
satisfies the normalized bound
\begin{equation}\label{eq:spatial-X-bracket-normalized}
 \partial_t\left\langle\mathscr L(t_0)^{1/2}\mathcal M^{\rm inv}
                  \mathscr L(t_0)^{1/2}\right\rangle_t
 =\lambda^2\sum_x\bigl(\mathscr L(t_0)^{1/2}\mathscr L^\dagger
          \mathscr L^x\mathscr L^\dagger\mathscr L(t_0)^{1/2}\bigr)^2 \preceq C\lambda^2\eta_t^{-1+ 4\nu}P_{\one^\perp}.
\end{equation}
\end{lemma}
\begin{proof}

We first bound $\mathcal E$. For a real vector $f$, the zero-row-sum condition of $\mathcal E$ and \eqref{eq:spatial-drift-error} give
\begin{align}
 \langle f,\mathcal Ef\rangle
 &=\eta_t\sum_{y,y'}\wt\eta_y\wt\eta_{y'}
 \re\qa{\overline{(\mathcal G_t)_{yy'}}
 \bigl(\mathcal G_t\diag(\boldsymbol r_t)\mathcal G_t\bigr)_{yy'}}
 (f_y-f_{y'})^2\notag\\
 &\quad+\frac12\sum_{y,y'}
 \qa{\wt\eta_{y'}\im(\boldsymbol r_t)_y
       +\wt\eta_y\im(\boldsymbol r_t)_{y'}}
 |(\mathcal G_t)_{yy'}|^2(f_y-f_{y'})^2.\label{eq:fEf}
\end{align}
The absolute value of the second sum is at most $C\eta_t^{-1}\|\boldsymbol r_t\|_\infty\mathscr L(f)$. 
For the first sum, we write 
\begin{align*}
 &(f_y-f_{y'})
 \bigl(\mathcal G_t\diag(\boldsymbol r_t)\mathcal G_t\bigr)_{yy'} =\sum_x(f_y-f_x)(\mathcal G_t)_{yx}
 (\boldsymbol r_t)_x(\mathcal G_t)_{xy'} 
 +\sum_x(\mathcal G_t)_{yx}(\boldsymbol r_t)_x
 (\mathcal G_t)_{xy'}(f_x-f_{y'}).
\end{align*}
Summing the squares of the RHS and applying the operator norm bound $\|\mathcal G_t\|\le C\eta_t^{-1}$ to each sum gives
\begin{align*}
 &\sum_{y,y'}(f_y-f_{y'})^2
 \absa{\bigl(\mathcal G_t\diag(\boldsymbol r_t)\mathcal G_t\bigr)_{yy'}}^2 \le C\eta_t^{-2} \|\boldsymbol r_t\|_\infty^2
 \sum_{y,x}|(\mathcal G_t)_{yx}|^2(f_y-f_{x})^2\le C{ \eta_t^{-3}} \|\boldsymbol r_t\|_\infty^2 \mathscr{L}(f).
\end{align*}
Combining this bound with Cauchy--Schwarz, we again bound the absolute value of the first sum in \eqref{eq:fEf} by $C\eta_t^{-1}\|\boldsymbol r_t\|_\infty\mathscr L(f)$. This proves the first estimate in \eqref{eq:spatial-X-error}.
Conjugating this form bound on $\mathcal E$ by $\mathscr L^\dagger$ and using $\mathscr L^\dagger\mathscr L\mathscr L^\dagger=\mathscr L^\dagger$, we get
\(
 { \pm\mathscr L^\dagger\mathcal E\mathscr L^\dagger}
 \preceq C\eta_t^{-1}\|\boldsymbol r_t\|_\infty\mathscr L^\dagger.
\)
For the second term in \eqref{eq:spatial-Ito-correction}, \Cref{lem:spatial-squares} gives
\[
 0\preceq\sum_x\mathscr L^\dagger\mathscr L^x\mathscr L^\dagger
              \mathscr L^x\mathscr L^\dagger
 \preceq C\eta_t^{-1+4\nu}\mathscr L^\dagger.
\]
These estimates prove the bound for $\mathcal B$ in \eqref{eq:spatial-X-error}.
For the quadratic variation, by $(\mathscr L^\dagger)^2\preceq\|\mathscr L^\dagger\|\mathscr L^\dagger$, \eqref{eq:spatial-square-energy} implies
\begin{align*}
 \sum_x(\mathscr L^\dagger\mathscr L^x\mathscr L^\dagger)^2
 &=\mathscr L^\dagger
   \pB{\sum_x\mathscr L^x(\mathscr L^\dagger)^2\mathscr L^x}
   \mathscr L^\dagger 
 \preceq C\eta_t^{-1+4\nu}
       \|\mathscr L^\dagger\|\mathscr L^\dagger.
\end{align*}
Multiplying by $\lambda^2$ proves \eqref{eq:spatial-X-bracket}. 
Finally, the running bound \eqref{eq:running-rough} and $\eta_t\asymp\eta_{t_0}$ imply $\mathscr L^\dagger(t)\asymp\mathscr L^\dagger(t_0)$ on $\one^\perp$. Consequently, by \eqref{eq:spatial-square-energy} and \eqref{eq:running-rough}, we obtain 
\begin{align*}
 \sum_x\bigl(\mathscr L(t_0)^{1/2}\mathscr L^\dagger
          \mathscr L^x\mathscr L^\dagger\mathscr L(t_0)^{1/2}\bigr)^2 
 &\preceq C\mathscr L(t_0)^{1/2}\mathscr L^\dagger
 \pB{\sum_x\mathscr L^x\mathscr L^\dagger\mathscr L^x}
 \mathscr L^\dagger\mathscr L(t_0)^{1/2} \\
 &\preceq C\eta_t^{-1+4\nu}
 \mathscr L(t_0)^{1/2}\mathscr L^\dagger\mathscr L(t_0)^{1/2}
 \preceq C\eta_t^{-1+4\nu}P_{\one^\perp}.
\end{align*}
Multiplying by $\lambda^2$ proves
\eqref{eq:spatial-X-bracket-normalized}.
\end{proof}
We now establish the bootstrap estimate for $\mathscr{L}^\dagger$. For this purpose, we again compare it with a ``deterministic propagator'' (conditioning on the history up to time $t_0$) defined by the following equation corresponding to \eqref{eq:spatial-X-sde}: 
\begin{equation}      
 \partial_t \vartheta_{t_0}(t)= \lambda^2
       \eta_t^{-1}\pa{P_{\one^\perp}\diag(\wt\boldeta)^{-2}P_{\one^\perp}- \vartheta_{t_0}(t) },\qquad \vartheta_{t_0}(t_0)=  \mathscr L^\dagger(t_0) .
\label{eq:primitve-Ldag}
\end{equation}
It is easy to solve this equation to get  
\begin{equation}  
\vartheta_{t_0}(t)
=
\frac{\eta_t}{\eta_{t_0}}\mathscr L^\dagger(t_0)
+
\left(1-\frac{\eta_t}{\eta_{t_0}}\right)
P_{\one^\perp}\diag(\widetilde{\boldsymbol\eta})^{-2}P_{\one^\perp}.
\label{eq:primitve-Ldag2}
\end{equation}

\begin{proposition}[Inverse Laplacian closure]\label{prop:spatial-closure}
Under the hypotheses of \Cref{prop:tracking-closure}, for every fixed $D>0$, there exists a constant $C_D > 0$ such that outside an event of conditional probability at most $N^{-D}$, the following comparison holds for all $t\in[t_0,\tau]$:
\begin{equation}\label{eq:input-interpolation}
 \pa{1-C_D \sqrt{\log N}\,\eta_{t_0}^{2\nu}}\vartheta_{t_0}(t)
 \preceq
 \mathscr L^\dagger(t)\preceq \pa{1+C_D \sqrt{\log N}\,\eta_{t_0}^{2\nu}}\vartheta_{t_0}(t).
\end{equation}
These bounds, together with \eqref{eq:primitve-Ldag2} and the initial conditions \eqref{eq:rough-input} and \eqref{eq:sharp-input}, imply that on this event the bounds \eqref{eq:running-rough} and \eqref{eq:running-sharp} hold strictly on $\one^\perp$ up to $\tau$.
\end{proposition}
\begin{proof}
Subtracting \eqref{eq:primitve-Ldag} from \eqref{eq:spatial-X-sde}, multiplying by the integrating factor $\eta_t^{-1}$, and integrating from $t_0$ to $t\wedge\tau$, we get 
\begin{equation}
 \mathscr L^\dagger(t\wedge\tau)-\vartheta_{t_0}(t\wedge\tau)
 =\lambda^2 \eta_{t\wedge\tau} \int_{t_0}^{t\wedge\tau}\frac{\mathcal B_u}{\eta_u}\dd u-  \eta_{t\wedge\tau} \sum_x\int_{t_0}^{t\wedge\tau} \frac{\lambda \mathscr L^\dagger(u)\mathscr{L}^x(u)\mathscr L^\dagger(u)}{\eta_u} \dd B_x(u) .
\label{eq:Linv-integral}
\end{equation}
We then conjugate this equation by $\mathscr L(t_0)^{1/2}$, as in \eqref{eq:spatial-X-bracket-normalized}, to measure the error relative to $\mathscr L^\dagger(t_0) $.
The quadratic variation bound
\eqref{eq:spatial-X-bracket-normalized} gives
\begin{align*}
 &\left\langle\int_{t_0}^{\bullet\wedge\tau}
       \eta_u^{-1}\mathscr L(t_0)^{1/2}\dd\mathcal M^{\rm inv}(u)
       \mathscr L(t_0)^{1/2}\right\rangle_{t_1} \preceq C\pa{\lambda^2\int_{t_0}^{t_1}
       \eta_u^{-3+4\nu}\dd u} P_{\one^\perp}
 \preceq C\eta_{t_0}^{-2+{4\nu}}P_{\one^\perp},
\end{align*}
where we used $\eta_{t_1}\ge  \eta_{t_0}/2$.
Applying \Cref{lem:matrix-maximal} at threshold $C_D\sqrt{\log N}\,\eta_{t_0}^{-1+ 2\nu}$ bounds the second term on the RHS of \eqref{eq:Linv-integral} by \smash{$C_D \sqrt{\log N}\,\eta_{t_0}^{2\nu}$} with conditional probability at least $1-N^{-D-2}$. By \eqref{eq:spatial-X-error} and \eqref{eq:scalar-increment}, the first drift term on the RHS of \eqref{eq:Linv-integral} is bounded by 
\[
 C_D\left(\sqrt{\log N}\,\eta_{t_0}^{\delta/2}+\eta_{t_0}^{ 4\nu}\right)
 \le C_D\sqrt{\log N}\,\eta_{t_0}^{ 2\nu} 
\]
with conditional probability at least $1-N^{-D-2}$.
Combining the above martingale and drift estimates, we obtain from \eqref{eq:Linv-integral} that 
\[
 \sup_{t_0\le t\le\tau}
 \bigl\|\mathscr L(t_0)^{1/2}
 \bigl(\mathscr L^\dagger(t)-\vartheta_{t_0}(t)\bigr)
 \mathscr L(t_0)^{1/2}\bigr\|
 \le C_D\sqrt{\log N}\,\eta_{t_0}^{2\nu}
\]
with probability at least $1-2N^{-D-2}$. Since $\eta_t/\eta_{t_0}\ge1/2$, the first term in \eqref{eq:primitve-Ldag2} gives $\vartheta_{t_0}(t)\succeq\tfrac12\mathscr L^\dagger(t_0)$. 
Thus, for any $f\in\one^\perp$, applying the above bound to $\mathscr L(t_0)^{-1/2}f$ gives
\[
 \bigl|\langle f,(\mathscr L^\dagger(t)-\vartheta_{t_0}(t))f\rangle\bigr|
 \le C_D\sqrt{\log N}\,\eta_{t_0}^{2\nu}
 \langle f,\vartheta_{t_0}(t)f\rangle,
\]
which gives \eqref{eq:input-interpolation}.
\end{proof}

\subsection{Closing the bootstrap and resetting the correction}

We combine \Cref{prop:tracking-closure,prop:row-closure,prop:spatial-closure} to close the bootstrap argument on $[t_0,t_1]$. If $t_1$ is an interior endpoint, we still need to restore the initial bounds for the next interval. This is the purpose of the reset in \Cref{prop:reset}.

\begin{proposition}[Closure of the dynamics on frozen intervals]\label{prop:interval}
Suppose that \eqref{eq:interval-exponents}--\eqref{eq:cubic-conditions} hold and that the initial state satisfies \eqref{eq:row-input}--\eqref{eq:sharp-input}. Assume also that $\|\boldsymbol{\e}\|_\infty+\eta_{t_0}=\oo(1)$ and $\eta_{t_1}/\eta_{t_0}\in[1/2,1]$. Fix $D>0$. There exist a constant $C_D>0$ and an exceptional event $\mathcal E_{\rm int}$ with
\begin{equation}\label{eq:interval-failure}
 \mathbb P\bigl(\mathcal E_{\rm int}\mid
       { \mathcal F_{t_0}}\bigr)\le N^{-D}{ \quad\text{on }\ \Omega_{\mathrm{in}}}
\end{equation}
such that outside $\mathcal E_{\rm int}$, we have $\tau=t_1$, and the estimates \eqref{eq:scalar-increment}, \eqref{eq:tracking}, \eqref{eq:row-tracking}, and \eqref{eq:input-interpolation} hold throughout $[t_0,t_1]$.
If $\eta_{t_1}=\eta_{t_0}/2$, the reset of \Cref{prop:reset} at $t_1$ is also well defined on $\mathcal E_{\rm int}^c$. Writing primes for the quantities after the reset, we have
\begin{align}
 &\boldsymbol r'_{t_1}=0,\qquad
 \re(\cL^+)'(t_1)\preceq\tfrac34\Id,\qquad
 \max_x\varrho'_x(t_1)\le1-\tfrac12\epsilon_\delta,\label{eq:reset-sharp-error0}\\
 &\|\boldsymbol{\e}'-\boldsymbol{\e}\|_\infty
 +\|\mathcal G'_{t_1}-\mathcal G_{t_1}\|_{\max}
 \le C_D\sqrt{\log N}\,\eta_{t_0}^{\delta/2}
             \log\p{2/\eta_{t_0}},\label{eq:reset-sharp-error}
\end{align}
where $\epsilon_\delta:=1-2^{-(1-\delta)}>0$.
The reset also restores the bounds for the inverse weighted Laplacian: on $\one^\perp$,
\begin{equation}\label{eq:inverse-Lap-reset}      
\begin{aligned}
 &c_0'\bigl(P_{\one^\perp}+\eta_0\eta_{t_1}\Delta^\dagger\bigr)
 \preceq (\mathscr L')^\dagger(t_1)
 \preceq C_0'\bigl(P_{\one^\perp}+\eta_0\eta_{t_1}\Delta^\dagger\bigr),\\
 &(\mathscr L')^\dagger(t_1)
 \preceq(1+\eta_{t_1}^\nu)
 P_{\one^\perp}\diag(\wt\boldeta')^{-2}P_{\one^\perp}
 +C_0'\omega\eta_{t_1}\Delta^\dagger,
\end{aligned}
\end{equation}
where $c_0'$ and $C_0'$ can be chosen to satisfy
\[
 c_0'\ge\bigl(1-C_D\sqrt{\log N}\,
                  \eta_{t_0}^{ 2\nu}\bigr)c_0,
 \qquad
 C_0'\le\bigl(1+C_D\sqrt{\log N}\,
                  \eta_{t_0}^{ 2\nu}\bigr)C_0.
\]
\end{proposition}

\begin{proof}
Applying \Cref{prop:tracking-closure,prop:row-closure,prop:spatial-closure} at probability depth $D+1$ and taking a conditional union bound gives \eqref{eq:interval-failure}. On the resulting event, all the running bounds in \eqref{eq:running-row}--\eqref{eq:running-sharp} hold strictly up to $\tau$. Continuity therefore gives $\tau=t_1$, and all the asserted estimates hold throughout $[t_0, t_1]$.
 
At an interior endpoint, where $\eta_{t_1}/\eta_{t_0}=1/2$, \Cref{prop:reset}, \eqref{eq:govern-xi2}, and \eqref{eq:interval-smallness} give
\begin{equation}
 \|\xi\|_\infty
 \le C_D\sqrt{\log N}\,\eta_{t_0}^{\delta/2}
       \log\p{2/\eta_{t_0}}
 =\oo\pb{\sqrt{\log N}\,\eta_{t_0}^{ 2\nu}}
 =\oo\p{\eta_{t_0}^{\nu}}.
\label{eq:xi-bound}
\end{equation}
Together with the reset rule, \eqref{eq:reset-entry}, \eqref{eq:scalar-increment}, and \eqref{eq:tracking2}, this proves the first two assertions in \eqref{eq:reset-sharp-error0} and the increment bound \eqref{eq:reset-sharp-error}. For the third assertion in \eqref{eq:reset-sharp-error0}, Minkowski's inequality, \eqref{eq:row-margin}, and \eqref{eq:reset-row} yield
\[
 \eta_{t_1}^{(1-\delta)/4}\|\mathcal G'_{i\bullet}\|_4
 \le(1-3\epsilon_\delta/4)^{1/4}
       +C\eta_{t_1}^{-\delta/4}\|\xi\|_\infty
 \le(1-\epsilon_\delta/2)^{1/4},
\]
where the last inequality follows from \eqref{eq:interval-smallness}. 
Finally, \eqref{eq:reset-form} shows that both $\mathscr L^\dagger$ and $P_{\one^\perp}\diag(\wt\boldeta)^{-2}P_{\one^\perp}$ change by relative factors $1+\OO(\|\xi\|_\infty)$. Combining this with \eqref{eq:input-interpolation} and \eqref{eq:xi-bound} proves \eqref{eq:inverse-Lap-reset}.
\end{proof}

\section{Initial estimates for the free resolvent}\label{app:free} 

This section establishes the deterministic initialization estimates for the frozen flow of \Cref{sec:flow,sec:frozen}. Throughout, we fix $d\ge3$ and use the initial spectral parameter $z_0$ from \eqref{eq:zt0} and the initial scale $\eta_0$ from \eqref{eta0}. Write
\[
 z_0=E+\ii\eta,\qquad
 E=E_*+\lambda^2\re m(z_*),\qquad
 \eta=\eta_0\im m(z_*),
\]
and assume that $\eta_0=\oo(1)$ and $L\eta_0\ge N^{\rho_0}$ for some small fixed constant $\rho_0>0$. By \Cref{lem:scalar}, we have $|m(z_*)|\le C$ and $\im m(z_*)\asymp1$, which gives $\eta\asymp\eta_0$ and $|E|\le2d-\kappa/2$. For $p\in\mathscr K_L$, set $R(p):=(e_d(p)-z_0)^{-1}$, where $\mathscr K_L$ and $e_d$ are defined in \eqref{eq:momentum-lattice}. Then \eqref{eq:self} gives $m(z_*)=\av_L R(p)$, and the Ward identity \eqref{eq:Ward-free} yields
\begin{equation}\label{freewardnormalization}
 \eta_0\av_L|R(p)|^2=1.
\end{equation}

\subsection{Initialization for $\mathscr L^\dagger$}
Recall that at $t=0$, $G=(\Delta_0-z_0)^{-1}$ and
$\cL_{ij}=\eta_0|G_{ij}|^2$, with Fourier coefficient 
\begin{equation}\label{freeconvolutionsymbols}
 \widehat{\cL}(q)=\eta_0\operatorname{av}_L R(p)\overline{R(p+q)}. 
\end{equation}
Since $R(-p)=R(p)$, the change of variables $p\mapsto-p-q$ shows that \smash{$\widehat{\cL}(q)$} is real. Moreover, \eqref{freewardnormalization} gives \smash{$\widehat{\cL}(0)=1$}, and the Cauchy--Schwarz inequality yields \smash{$|\widehat{\cL}(q)|\le1$}. 
Let $\cL_\infty(q)$ denote the continuum analogue of \smash{$\widehat{\cL}(q)$}, obtained by replacing $\av_L$ with the normalized integral \smash{$(2\pi)^{-d}\int_{[-\pi,\pi]^d}\dd p$}. By \Cref{lem:analytic-grid}, the resulting error is at most $C\eta_0^{-A}e^{-c\eta_0 L}$, which is negligible in all estimates below under the assumption $L\eta_0\ge N^{\rho_0}$.

\begin{lemma}  \label{freealternating}
For every fixed $d\ge3$, the following bounds hold uniformly for $|E|\le 2d-\kappa/2$ and $q\in \mathscr{K}_L\setminus\{0\}$:
\begin{equation}\label{freealternatingbound}
 |\widehat{\cL}(q)|\le C\sqrt{\eta_0/|q|}\log(2/\eta_0).
\end{equation}
\begin{equation}\label{freefullgap}
 c\min(1,|q|^2/\eta_0^2)\le1-\widehat{\cL}(q)
                         \le C\min(1,|q|^2/\eta_0^2).
\end{equation}
\end{lemma}
\begin{proof}
For $\eta>0$, the following representations
\[
R(p)=\ii\int_0^\infty e^{-\eta u}e^{-\ii u(e_d(p)-E)}\,\dd u,\qquad 
\overline{R(p+q)}
=-\ii\int_0^\infty e^{-\eta v}e^{\ii v(e_d(p+q)-E)}\,\dd v
\]
are absolutely convergent. Substituting these into $\cL_\infty(q)$, applying Fubini's theorem, and integrating in each momentum coordinate give
\begin{align*}
 \cL_\infty(q)=\eta_0\int_0^\infty\!\int_0^\infty
 e^{-\eta(u+v)}e^{\ii E(u-v)}
 \prod_{j=1}^dJ_0\!\left(2\sqrt{(u-v)^2+ 4uv\sin^2(q_j/2)}\right)\dd u\,\dd v.
\end{align*}
Set $s=u+v$ and $w=u-v$. For at least one coordinate, $|\sin(q_j/2)|\ge c|q|$, so the corresponding Bessel argument is at least $cs|q|$; all other arguments are at least $2|w|$. 
Applying \eqref{eq:J0_bound}, we obtain
\[
 |\cL_\infty(q)|\le C\eta_0\int_0^\infty e^{-\eta s}(1+s|q|)^{-1/2}
 \left(\int_{-s}^s(1+|w|)^{-(d-1)/2}\,\dd w\right)\dd s.
\]
The inner integral is bounded by $C\log(2+s)$ for all $d\ge3$. Using $(1+s|q|)^{-1/2}\le(s|q|)^{-1/2}$ and rescaling $s$ by $\eta^{-1}$, we obtain
\[
 |\cL_\infty(q)|\le C\frac{\eta_0}{\sqrt{\eta|q|}}\log(2/\eta)
 \le C\sqrt{\eta_0/|q|}\log(2/\eta_0),
\]
where the last inequality follows from $\eta\asymp\eta_0$. Applying \Cref{lem:analytic-grid} now gives \eqref{freealternatingbound}.

We next prove \eqref{freefullgap}. Since $\widehat{\cL}(0)=1$ and $\widehat{\cL}(q)$ is real, we have the identity
\begin{equation}\label{freegapidentity}
 1-\widehat{\cL}(q)= \widehat{\cL}(0)-\widehat{\cL}(q)=\frac{\eta_0}{2}\operatorname{av}_L|R(p)-R(p+q)|^2.
\end{equation}
Applying the resolvent identity, $|e_d(p+q)-e_d(p)|\le C|q|$, $|R|\le C/\eta_0$, and \eqref{freewardnormalization}, we obtain $1-\widehat{\cL}(q)\le C|q|^2/\eta_0^2$. Combining this with $1-\widehat{\cL}(q)\le2$ proves the upper bound. For the lower bound, we use 
\[
 \mathcal L_\infty(0)-\mathcal L_\infty(q)
 =\frac{\eta_0}{2(2\pi)^{d}}\int|R(p)-R(p+q)|^2\,\dd p .
\]
For $q\ne 0$, let $v=q/|q|$ and $\theta=\arccos(-E/(2d))$. Choose $p_j^*=\operatorname{sgn}(v_j)\theta$ when $v_j\ne0$, and $p_j^*=\theta$ when $v_j=0$. Then $e_d(p^*)=E$ and
\[
 v\cdot\nabla e_d(p^*)  =2\sin\theta\sum_j|v_j|\ge c>0,
\]
uniformly in $|E|\le 2d-\kappa/2$. Bounded second derivatives allow us to choose a fixed small $r>0$, depending only on $d$ and $\kappa$, such that \( v\cdot\nabla e_d(p)\ge c\) for  \(p\in B_{2r}(p^*),\) where $B_{2r}(p^*)$ denotes a ball of radius $2r$ in the momentum torus.
By the implicit function theorem, the subset
\(
 P=\{p\in B_r(p^*):|e_d(p)-E|\le\eta_0\}
\)
has volume $|P|\ge c\eta_0$ for sufficiently small $\eta_0$. For $0<|q|\le r$ and $p\in P$, the segment $p+s q$, $0\le s\le1$, lies in $B_{2r}(p^*)$. Consequently,
\[
 e_d(p+q)-e_d(p)\ge c|q|,\qquad
 |e_d(p)-z_0|\le C\eta_0,\qquad |e_d(p+q)-z_0|\le C(\eta_0+|q|).
\]
The resolvent identity therefore gives
\[
 \mathcal L_\infty(0)-\mathcal L_\infty(q)
 \ge c\eta_0 |P|\frac{|q|^2}{\eta_0^2(\eta_0+|q|)^2}
 \ge c\frac{|q|^2}{(\eta_0+|q|)^2}.
\]
Together with \Cref{lem:analytic-grid}, this yields $1-\widehat{\cL}(q)\ge c\min\{1,|q|^2/\eta_0^2\} $ for $|q|\le r$. For $|q|\ge r$, \eqref{freealternatingbound} gives $|\widehat{\cL}(q)|<1/2$ since $\eta_0=\oo(1)$. This proves \eqref{freefullgap}.\end{proof}

The preceding lemma yields the following initialization bounds. Since $\mathscr{L}=(\im m(z_*))^2(\Id-\cL)$ at time 0, it suffices to estimate $(\Id-\cL)^\dagger$.

\begin{lemma}
      \label{freegap}
For every fixed $d\ge3$, the following bounds hold on $\1^\perp$:
\begin{align}
 & c(P_{\1^\perp}+\eta_0^2\Delta^{\dagger})\preceq \pa{\Id-\cL}^{\dagger}\preceq C(P_{\1^\perp}+\eta_0^2\Delta^{\dagger}),
 \label{freeinitialrough}\\
 & \pa{\Id-\cL}^{\dagger}\preceq(1+\eta_0^{\nu_{0}}) P_{\1^\perp} +C\eta_0^{3/2}\Delta^{\dagger},
 \qquad 0<\nu_{0}<1/6.
 \label{freeinitialsharp}
\end{align}
\end{lemma}
\begin{proof}
For $q\in\mathscr K_L\setminus\{0\}$, the Fourier eigenvalues of $(\Id-\cL)^\dagger$ are $(1-\widehat{\cL}(q))^{-1}$. The corresponding eigenvalues of $\Delta$ satisfy $4|q|^2/\pi^2\le 2d+e_d(q)\le|q|^2$. Thus \eqref{freefullgap} immediately implies \eqref{freeinitialrough}.

To prove the sharper upper bound \eqref{freeinitialsharp}, set $\iota=\log(2/\eta_0)\ge1$. We first claim that
\begin{equation}\label{eq:free-inverse-excess}
 \pb{1-\widehat{\cL}(q)}^{-1}
 \le1+C\left(\iota\sqrt{\eta_0/|q|}+\eta_0^2/|q|^{2}\right),\qquad q\in \mathscr{K}_L\setminus\{0\}.
\end{equation}
To see this, choose a sufficiently large fixed constant $K$. If $|q|\ge K\eta_0\iota^2$, then \eqref{freealternatingbound} gives $|\widehat{\cL}(q)|\le1/2$ for sufficiently small $\eta_0$, and hence
\[
 \pb{1-\widehat{\cL}(q)}^{-1}-1
 \le2|\widehat{\cL}(q)|\le C \iota\sqrt{\eta_0/|q|}.
\]
If $|q|<K\eta_0\iota^2$, then \eqref{freefullgap} gives $(1-\widehat{\cL}(q))^{-1}\le C(1+\eta_0^2/|q|^{2})$.
Since $\iota\sqrt{\eta_0/|q|}>K^{-1/2}$, increasing the constant $C$ proves \eqref{eq:free-inverse-excess} in this case as well.

By Young's inequality, \( C \iota\sqrt{\eta_0/|q|} 
 \le \eta_0^{\nu_{0}}/2+C \eta_0^{-3\nu_{0}}\iota^4\eta_0^2/|q|^{2}\). Combining this with \eqref{eq:free-inverse-excess} and the Fourier eigenvalue bounds for $\Delta$, we obtain
\begin{equation}\label{eq:free-sharp-quantitative}
 (\Id-\cL)^{\dagger}\preceq(1+\eta_0^{\nu_{0}})P_{\1^\perp}  +C\eta_0^{2-3\nu_{0}}\iota^4\Delta^{\dagger}.
\end{equation}
For $0<\nu_0<1/6$, we have $\eta_0^{2-3\nu_0}\iota^4=\oo(\eta_0^{3/2})$. This proves \eqref{freeinitialsharp}.
\end{proof}

\subsection{Initial bound on the fourth moment of each row}
We establish the initialization bound for $\eta_0^2\sum_y|G_{xy}|^4$.

\begin{lemma}\label{freefourthrows}
For every fixed $d\ge3$ and $0<\gamma<1$, the following bound holds uniformly for $|E|\le 2d-\kappa/2$: 
\begin{equation}\label{freerowbound}
 \max_x \eta_0^2\sum_y|G_{xy}|^4\le C_{d,\gamma}\eta_0^{2-\gamma}.
\end{equation}
\end{lemma}
\begin{proof}
By Fourier orthogonality and successive applications of \Cref{lem:analytic-grid} to the resulting products of resolvents, it suffices to estimate the fourth moment of the kernel $\mathcal R_x\equiv \mathcal R_{0x}$ from \eqref{eq:infty-resolvent-def}. We claim that
\begin{equation}  
\sum_{x\in\Z^d}|\mathcal R_x(z_0)|^4\le C_{d,\gamma}\eta_0^{-\gamma} ,
\label{eq:infty-resolvent}   
\end{equation}
where $z_0=E+\ii\eta$. The approximation error is exponentially small under the assumption $L\eta_0\ge N^{\rho_0}$.

We first consider $d\ge4$. With the identity
\(
\p{a-E-\mathrm i\eta}^{-1}
=\mathrm i\int_0^\infty e^{-\eta t}e^{\mathrm iEt}e^{-\mathrm iat}\,\mathrm d t,
\)
we can write 
\[
\mathcal R_x(z_0)
=\mathrm i\int_0^\infty e^{-\eta t}e^{\mathrm iEt}
\prod_{j=1}^d
\left[\frac1{2\pi}\int_{-\pi}^{\pi}
e^{-\mathrm ip_jx_j}e^{2\mathrm it\cos p_j}\,\mathrm dp_j\right]\mathrm dt.
\]
Writing $\mathcal R_\bullet(z_0):=(\mathcal R_x(z_0))_{x\in\Z^d}$, we obtain by Minkowski's inequality
\begin{equation}
 \|\mathcal R_\bullet(z_0)\|_{\ell^4}
 \le\int_0^\infty e^{-\eta t}
       \pB{\sum_{n\in\Z}|J_n(2t)|^4}^{d/4}\dd t,
       \qquad  
\mathrm i^nJ_n(2t)=\frac1{2\pi}\int_{-\pi}^{\pi}
e^{-\mathrm inp}e^{2\mathrm i t\cos p}\,\mathrm dp,
\label{eq:Bessel-n}
\end{equation}
where $J_n$ is the Bessel function of the first kind of order $n$. Using this integral representation and Fourier inversion, we obtain
\begin{align*}
\sum_nJ_n(2t)^2e^{\mathrm in\theta}
&=\frac1{2\pi}\int_{-\pi}^{\pi}
e^{2\mathrm it\cos p}
\sum_n\mathrm i^{-n}J_n(2t)e^{\mathrm in(\theta-p)}
\,\mathrm dp =\frac1{2\pi}\int_{-\pi}^{\pi}
e^{2\mathrm it[\cos p-\cos(\theta-p)]}\,\mathrm dp\\
&=\frac1{2\pi}\int_{-\pi}^{\pi}
e^{-4\mathrm it\sin(\theta/2)\sin(p-\theta/2)}\,\mathrm dp =J_0\!\left(4t\sin(\theta/2)\right).
\end{align*}
Thus, by Parseval's identity and the elementary bound \eqref{eq:J0_bound}, we have
\[
 \sum_n|J_n(2t)|^4
 =\frac1{2\pi}\int_{-\pi}^{\pi}
      |J_0(4t\sin(\theta/2))|^2\dd\theta
 \le C\frac{\log(2+t)}{1+t}.
\]
Substituting this estimate into \eqref{eq:Bessel-n} gives
\[
 \|\mathcal R_\bullet(z_0)\|_{\ell^4}
 \le
 \begin{cases}
 C\log^2(2/\eta),&d=4,\\
 C_d,&d\ge5.
 \end{cases}
\]
Since any fixed power of $\log(2/\eta)$ is bounded by $C_\gamma\eta^{-\gamma}$, this proves \eqref{eq:infty-resolvent} for $d\ge4$.

Now let $d=3$ and fix $\beta>4$. We use the estimate
\begin{equation}\label{eq:free-volume-lbeta}
 \|\mathcal R_\bullet(z_0)\|_{\ell^\beta(\Z^3)}
 \le C_\beta\log(2/\eta),
\end{equation}
whose proof is given below. By Parseval's identity and \Cref{freecontinuum},
\[
 \|\mathcal R_\bullet(z_0)\|_{\ell^2}^2
 =\frac1{(2\pi)^3}\int_{[-\pi,\pi]^3}
 \frac{\dd p}{(e_3(p)-E)^2+\eta^2}
 =\frac{\im m_0(E+\ii\eta)}{\eta}\le\frac C\eta.
\]
Let $\theta=(\beta-4)/(2\beta-4)$, so that $1/4=\theta/2+(1-\theta)/\beta$.
Applying H\"older's inequality, we get
\[
 \|\mathcal R_\bullet(z_0)\|_{\ell^4}^4
 \le \|\mathcal R_\bullet(z_0)\|_{\ell^2}^{4\theta}
      \|\mathcal R_\bullet(z_0)\|_{\ell^\beta}^{4(1-\theta)}
 \le C_\beta\eta^{-(\beta-4)/(\beta-2)}
       \log^{2\beta/(\beta-2)}(2/\eta)\le C_\gamma\eta^{-\gamma},
\]
where in the last step we choose $\beta$ sufficiently close to $4$ so that $(\beta-4)/(\beta-2)<\gamma$. This concludes \eqref{eq:infty-resolvent} for $d=3$.
\end{proof}

\begin{proof}[\bf Proof of \eqref{eq:free-volume-lbeta}] 

We estimate the Fourier integral for $\mathcal R_x(z_0)$ in \eqref{eq:infty-resolvent-def} for $d=3$, with \smash{$e_3(p)=-2\sum_{j=1}^3\cos p_j$}. We use the following elementary oscillatory integral estimate, which follows from integration by parts. Let $\phi$ be a real $C^2$ function on an interval $I$ satisfying $|\phi''|\ge A>0$. Then, for any $g\in C^1(\overline I)$,
\begin{equation}\label{eq:free-volume-oscillation}
 \left|\int_I e^{\ii\phi(u)}g(u)\,\dd u\right|
 \le C A^{-1/2}\left(\|g\|_\infty+\int_I|g'(u)|\,\dd u\right).
\end{equation}

Let $U$ be a momentum coordinate neighborhood of diameter $\OO(r)$, where $0<r\le1$, on which $\partial_3e_3\ne 0$. Choose $U$ sufficiently small that the map $p\mapsto(p_1,p_2,e_3(p))$ is one-to-one on $U$. The inverse function theorem then gives the change of variables
\begin{equation}   
 (p_1,p_2,p_3)\longmapsto(p_1,p_2,\lambda=e_3(p)),
 \quad p_3=h(p',\lambda),\quad p'=(p_1,p_2),
 \quad \dd p=\frac{\dd p'\,\dd\lambda}
 {|\partial_3e_3(p',h(p',\lambda))|}.
\label{coordinate-change} 
\end{equation}
Choose a cutoff $\chi\in C_c^\infty(U)$ satisfying $0\le\chi\le1$ and $|\nabla_p\chi|\le C/r$. The cutoffs will form a partition of unity, as specified below. This localization allows us to use a single inverse function branch and a fixed direction for the second-derivative estimate on each region. 
Choose $\chi$ so that its support in the new coordinates is compactly contained in $\square_\chi\times I_\chi$, where $\square_\chi$ is a $p'$-rectangle with side lengths $\OO(r)$ and $I_\chi$ is a $\lambda$-interval of length $\OO(r)$. We require this product to lie within the domain of the inverse map $h$. The gradient bound on $\chi$, together with the uniform bound on $\nabla_{p'}h$ established below, implies
\begin{equation}
 \left|\nabla_{p'}\bigl[\chi(p',h(p',\lambda))\bigr]\right|
 \le C/r.
\label{eq:gradient-p}
\end{equation}
For $x=(x',x_3)\in\Z^3$, with $x'=(x_1,x_2)$, define
\[
 b(p',\lambda):=\frac{\chi(p',h(p',\lambda))}
 {|\partial_3e_3(p',h(p',\lambda))|},\qquad
 K_\lambda(x):=\frac1{(2\pi)^3}
 \int e^{-\ii(x'\cdot p'+x_3 h(p',\lambda))}b(p',\lambda)\,\dd p'.
\]
Extend $b$ by zero outside $\square_\chi\times I_\chi$ and set $K_\lambda=0$ for $\lambda\notin I_\chi$. By \eqref{coordinate-change} and Fubini's theorem, the localized resolvent satisfies
\begin{equation}
\mathcal R_{\chi,x}(z_0)
:=\frac1{(2\pi)^3}\int_{[-\pi,\pi]^3}
\frac{e^{-\mathrm ip\cdot x}\chi(p)}
{e_3(p)-E-\mathrm i\eta}\,\mathrm dp=\int_{-6}^6
 \frac{K_\lambda(x)}{\lambda-E-\ii\eta}\,\dd\lambda.
\label{eq:local-resolvent}
\end{equation}

Now, suppose there exist a fixed unit vector $v\in\R^2$ and fixed parameters $a,\alpha>0$, which may depend on $r$, such that
\begin{equation}
|b|+r|\nabla_{p'}b|\le Ca,\qquad
 |\partial_v^2h|\ge C^{-1}\alpha>0,\qquad \alpha r^2\le1,
\label{eq:derivative-assm}
\end{equation}
throughout $\square_\chi\times I_\chi$. Fix $\lambda\in I_\chi$ and $x_3\ne0$, and integrate first along lines parallel to $v$. By \eqref{eq:derivative-assm}, the second derivative of the phase $-x'\cdot p'-x_3h(p',\lambda)$ along each line has modulus at least $|x_3|\alpha$. For $y\in v^\perp$, set $\Gamma_y=(y+\R v)\cap\square_\chi$.
Since each nonempty segment $\Gamma_y$ has length $\OO(r)$, \eqref{eq:derivative-assm} also gives
\[\|b(\bullet,\lambda)\|_{L^\infty(\Gamma_y)}+\|\partial_v b(\bullet,\lambda)\|_{L^1(\Gamma_y)} \le Ca,\] 
where the $L^1$-norm is taken with respect to length along the line. Applying \eqref{eq:free-volume-oscillation} on each segment and integrating in the transverse direction, over a set of length $\OO(r)$, yields \( |K_\lambda(x)|\le  C ar(|x_3|\alpha)^{-1/2}.\) Combining this with the trivial bound $|K_\lambda(x)|\le Car^2$, which also holds for $x_3=0$, we obtain
\begin{equation}
 \sup_{x'}|K_\lambda(x',x_3)|
 \le Car^2(1+|x_3|\alpha r^2)^{-1/2}.
\label{eq:sup-K-bound}
\end{equation}
Applying Parseval's identity in the two variables $p'$ gives  
\begin{equation}
 \sum_{x'\in\Z^2}|K_\lambda(x',x_3)|^2
 \le C\int|b(p',\lambda)|^2\,\dd p'\le Ca^2r^2.
\label{eq:int-K-bound}
\end{equation}
Multiplying \eqref{eq:int-K-bound} by the $(\beta-2)$-th power of \eqref{eq:sup-K-bound} and summing over $x_3\in\Z$, we get
\begin{align}
 \|K_\lambda\|_{\ell^\beta}^\beta
 &\le Ca^\beta r^{2\beta-2}
 \sum_{x_3\in\Z}(1+|x_3|\alpha r^2)^{-(\beta-2)/2}
 \le C_\beta a^\beta r^{2\beta-4} /\al.
 \label{eq:free-volume-patch}
\end{align}
Applying Minkowski's inequality to \eqref{eq:local-resolvent} and using \eqref{eq:free-volume-patch}, we obtain
\begin{equation}\label{eq:free-volume-local-resolvent}
 \|\mathcal R_{\chi,\bullet}(z_0)\|_{\ell^\beta}
 \le C_\beta a r^{2-4/\beta}\alpha^{-1/\beta}\int_{-6}^6\frac{\dd\lambda}{\sqrt{(\lambda-E)^2+\eta^2}} \le C_\beta a r^{2-4/\beta}\alpha^{-1/\beta}
 \log(2/\eta).
\end{equation}
To prove \eqref{eq:free-volume-lbeta}, it remains to construct a partition of unity whose patches satisfy \eqref{eq:derivative-assm}, with parameters $r_\chi,a_\chi,\alpha_\chi$ such that
\begin{equation}
 \sum_\chi
 a_\chi r_\chi^{2-4/\beta}\alpha_\chi^{-1/\beta}
 \le C_\beta.
\label{eq:sum-patches}
\end{equation}
The conclusion then follows by summing \eqref{eq:free-volume-local-resolvent} over all patches.

For a general momentum point $p$, define $s_j(p)=\sin p_j$, $c_j(p)=\cos p_j$, $s(p)=\max_j|s_j(p)|$, and $c(p)=\max_j|c_j(p)|$. Fix a reference point $p_*$ in the patch with $s(p_*)>0$ and permute the coordinates so that $|s_3(p_*)|=s(p_*)$. This coordinate choice remains fixed throughout the patch.
At a general point $p=(p',h(p',\lambda))$, set
$t_i(p)=s_i(p)/s_3(p)$. Implicit differentiation of
$e_3(p',h(p',\lambda))=\lambda$ gives
\begin{equation}
   \partial_i h=-t_i,\qquad
 D_{p'}^2h=-\frac1{s_3}\cal A(p',h(p',\lambda)),\quad 
 \cal A:=\begin{pmatrix}
 c_1+c_3t_1^2&c_3t_1t_2\\
 c_3t_1t_2&c_2+c_3t_2^2
 \end{pmatrix}.
\label{eq:gradient-h}
\end{equation}
Evaluating at $p_*$ with $\lambda_*=e_3(p_*)$, we have the inequality
\[
 \frac{c(p_*)}{5s(p_*)}
 \le\max_{i,j}|\partial_{ij}h(p_*',\lambda_*)|
 \le\frac{2c(p_*)}{s(p_*)}.
\]
The upper bound is trivial. To see the lower bound, note that our choice of coordinates at $p_*$ gives $|t_i|\le1$ and $|c_i|\ge|c_3|$. If $|t_1t_2|\ge1/4$, then $|\cal A_{12}|\ge|c_3|/4$. Otherwise, $|t_i|<1/2$ for some $i$, and $|\cal A_{ii}|\ge|c_i|-|c_3|/4\ge3|c_3|/4$. This gives $|c_3|\le4\max|\cal A_{ij}|$, and $|c_i|\le|\cal A_{ii}|+|c_3|\le 5\max|\cal A_{ij}|$, proving the lower bound.
For any real symmetric $2\times 2$ matrix $\cal A$, one can check directly that 
\[\max_{i,j}|\cal A_{ij}| \le 2 \max_{v\in \{(1,0),\, (0,1),\, (1,1)/\sqrt2\}} |v\cal A  v^\top |.\]
Consequently, we can choose $v$ as one of the three directions so that 
\begin{equation}
|\partial_v^2h(p_*',\lambda_*)|\ge c(p_*)/[10s(p_*)].\label{eq:curvature-h} 
\end{equation}
The direction $v$ is then fixed on the patch. Away from $p_*$, the exact inequalities $|t_i|\le1$ and $|c_i|\ge|c_3|$ need not hold. However, we choose the patch small enough that $|s_3(p)|\asymp s(p_*)$, the graph slopes remain bounded, and the selected directional second derivative is bounded from below by $\e c(p_*)/s(p_*)$ for a constant $\e>0$. 

The only exceptional sets are the two finite sets
\[
 \mathcal S=\{p:s(p)=0\},\qquad \mathcal C=\{p:c(p)=0\}.
\]
Choose fixed, pairwise disjoint small neighborhoods of their points. Outside these neighborhoods, both $s(p)$ and $c(p)$ are bounded below, so we can cover the remaining region by finitely many patches of fixed size. 
Near a point of $\mathcal S$, we decompose the punctured neighborhood (with the point in $\mathcal S$ removed) into smooth dyadic annuli of radii $r_j=r_0 2^{-j}$, where $s(p)\asymp r_j$ and $c(p)\asymp1$. Near a point of $\mathcal C$, use the same annular decomposition, where $s(p)\asymp1$ and $c(p)\asymp r_j$. Each annulus can be covered by a bounded number of regions of diameter $\e r_j$, with a fixed sufficiently small constant $\e >0$. We then take a nonnegative smooth partition of unity subordinate to these regions, with cutoffs satisfying $|\nabla\chi|\le C/r_j$.

On patches outside the neighborhoods of $\mathcal S\cup\mathcal C$, the uniform bounds $|s_3(p)|\gtrsim1$ and $c(p)\gtrsim1$, together with \eqref{eq:gradient-p} and the directional Hessian bound \eqref{eq:curvature-h}, imply \eqref{eq:derivative-assm} with $a\asymp\alpha\asymp1$. Since these patches have fixed size, we have
\(
 a r^{2-4/\beta}\alpha^{-1/\beta}\le C.
\)
For a patch in a dyadic annulus of radius comparable to $r_j$, we take $a\asymp\alpha\asymp r_j^{-1}$ near $\mathcal S$, and $a\asymp1$, $\alpha\asymp r_j$ near $\mathcal C$. These choices give, respectively,
\[
 a r_j^{2-4/\beta}\alpha^{-1/\beta}
 \le C r_j^{1-3/\beta},
 \qquad
 a r_j^{2-4/\beta}\alpha^{-1/\beta}
 \le C r_j^{2-5/\beta}.
\]
Both bounds are summable in $j$ for $\beta>4$. Since each annulus requires only a uniformly bounded number of patches, summing over all patches proves \eqref{eq:sum-patches}. Finally, \eqref{eq:free-volume-local-resolvent} and the triangle inequality yield \eqref{eq:free-volume-lbeta}.
\end{proof}

\section{Local law for Gaussian disorder}\label{sec:averaging}

In this section, we prove \Cref{thm:local}. We first establish the free initial bounds using the results in \Cref{app:free}, then treat the regime $\eta_*\ge c_*\lambda^2$ using a single frozen flow, and finally apply \Cref{prop:interval} iteratively at smaller heights.
Since the RHS of \eqref{eq:local-law} decreases as $\delta_0$ increases, we may assume throughout the proof that $7/8<\delta_0<1$. By \eqref{eq:coupling},
\begin{equation}\label{eq:optimized-kappa}
 \sqrt{\log N}\,\lambda^{2\delta_0/7}
 \le (\log N)^{1/2-4\delta_0/7}=\oo(1).
\end{equation}
Thus, when $\eta_0\asymp\lambda^2$ and $\nu=\delta_0/7$, the smallness condition \eqref{eq:interval-smallness} holds at the initial scale.

\begin{proposition}[Initial estimates]\label{freeinitproved}
Let \(0<\delta_0<1\) and \(0<\nu<3/20\). Assume $\eta_0=\oo(1)$ and $L\eta_0\ge N^{\rho_0}$ for some fixed $\rho_0>0$. Uniformly for $|E|\le2d-\kappa$, the initial free resolvent $\mathcal G_0=M(z_*)$ satisfies $\|\cL^+(0)\|\le1$ and $\re\cL^+(0)\preceq \tfrac{3}{4}\Id$, as well as \eqref{eq:rough-input} at $t_0=0$ with a strict margin.
Moreover, for suitable constants $c_0,C_0>0$,
\begin{equation}\label{eq:strong-free-start}
 \eta_0^2\sum_j|(\mathcal G_0)_{ij}|^4\le \eta_0^{1+\delta_0}/10,\qquad
 \mathscr{L}^{\dagger}(0)\preceq \pb{1+\eta_0^{3/20}}\qb{\im m(z_*)}^{-2}\Id +C_0\eta_0^{3/2}\Delta^{\dagger}.
\end{equation}
These estimates imply the entrance bounds \eqref{eq:row-input}--\eqref{eq:sharp-input} with $\omega=\sqrt{\eta_0}$.
\end{proposition}
\begin{proof}
The bounds on $\|\cL^+(0)\|$ and $\re\cL^+(0)$ follow from \eqref{wardmodulus}, using $\boldsymbol r_0=0$, and \eqref{initialsigned}, respectively. The bound \eqref{eq:rough-input} at $t_0=0$ follows from \eqref{freeinitialrough} in \Cref{freegap}, where we can choose $c_0$ smaller and $C_0$ larger to obtain a margin. 
The first bound in \eqref{eq:strong-free-start} follows from \Cref{freefourthrows} with $0<\gamma<1-\delta_0$. For the second bound, we apply \eqref{freeinitialsharp} with $\nu_0=3/20$ and use $\wt{\boldeta}=\im m(z_*)\one$.
Since $\nu<3/20$, we have a strict margin in the first term on the RHS of \eqref{eq:sharp-input}. Enlarging $C_0$ if necessary gives a strict margin in the second term as well.
\end{proof}

\begin{proposition}\label{prop:large-height-local}

In the setting of \Cref{thm:local}, fix $\delta_0\in(7/8,1)$ and $c_*>0$. For every fixed $D>0$, there exists a constant $C_D>0$ such that the following holds. For every $z_*=E_*+\ii\eta_*$ satisfying $|E_*|\le 2d-\kappa$ and $c_*\lambda^2\le\eta_*\le\lambda^{(1-\delta_0)/2}$, we have
\begin{equation}\label{eq:local-large-eta}
 \Pp\pa{\|G(z_*)-M(z_*)\|_{\max}\le C_{D}\lambda^{\delta_0}\sqrt{\log N}}\ge 1-N^{-D}.
\end{equation}
\end{proposition}
\begin{proof}

At these spectral heights, we can run the flow all the way to $t=1$ without resetting.
In particular, throughout the flow, $\eta_t=\eta_1+(1-t)\lambda^2\asymp\eta_0$. We take $\boldsymbol\e=0$, $\delta=\delta_0$, and $\omega=\sqrt{\eta_0}$ in \Cref{def_flow} and stop the flow at $\tau$ as in \eqref{eq:frozen-stopping-time}. With the initial bounds of \Cref{freeinitproved}, we can now follow the proof of \Cref{prop:interval}.
Since $\eta_t\asymp\eta_0$, all integrating factors in that proof remain comparable to their initial values. Likewise, \eqref{eq:running-rough} gives $\mathscr L^\dagger(t)\asymp\mathscr L^\dagger(0)$ on $\one^\perp$ up to $\tau$, which is all we need for the proof of \eqref{eq:spatial-X-bracket-normalized}.

When integrating the quadratic variation bounds, we retain the dependence on $\lambda$ and $\eta_0$ by using
\[
 \int_0^1\frac{\lambda^2}{\eta_t}\,\dd t
 =\log\frac{\eta_0}{\eta_1}\asymp\frac{\lambda^2}{\eta_0}.
\]
Set $q=\lambda\sqrt{\log N/\eta_0}$. We apply \Cref{lem:matrix-maximal} with the quadratic variation bounds \eqref{eq:frozen-brackets}, \eqref{eq:fourth-bracket}, and \eqref{eq:spatial-X-bracket-normalized}. It follows that, with probability at least $1-N^{-D}$, the following estimates hold simultaneously for all $0\le t\le\tau$:
\begin{align*}
 \max_{x,y}\bigl|\mathcal M_{xy}(t)-\mathcal M_{xy}(0)\bigr|
 \le C_D q\,\eta_0^{\delta_0/2},\qquad
 &\bigl\|\mathcal N(t)-\mathcal N(0)\bigr\|
 \le C_D q\,\eta_0^{2\nu},\\
 \eta_t^{1-\delta_0}\max_x\left|\int_0^t\eta_u^{-1+\delta_0}\,\dd\mathcal N_x^{(4)}(u)\right|
 \le C_D q\,\eta_0^\nu,\qquad
 &\eta_t\left\|\mathscr L(0)^{1/2}
 \left(\int_0^t\eta_u^{-1}\,\dd\mathcal M^{\rm inv}(u)\right)
 \mathscr L(0)^{1/2}\right\|
 \le C_D q\,\eta_0^{2\nu}.
\end{align*}
The first row bounds the martingale increments in \eqref{eq:dMt} and \eqref{eq:K-sde}, while in the second row, we have included the integrating factors from \eqref{temp} and \eqref{eq:Linv-integral}, respectively.
We then apply Gronwall's inequality as in the proof of \Cref{prop:tracking-closure} to obtain that with probability at least $1-N^{-D}$,
\begin{equation}\label{eq:running-large-eta}
 \sup_{t\le\tau}\bigl(\|\boldsymbol r_t\|_\infty+\|\mathcal G_t-\mathcal G_0\|_{\max}\bigr)
 \le C_D q\eta_0^{\delta_0/2},\qquad
 \sup_{t\le\tau}\|\cL^+(t)-\Theta_0^+(t)\|\le C_D q\eta_0^{2\nu}.
\end{equation}
Combining \eqref{eq:running-large-eta} with \eqref{eq:fourth-bracket} and \eqref{eq:spatial-X-error}, we bound the drift terms in \eqref{temp} and \eqref{eq:Linv-integral}, respectively, by
\[
 C_D\frac{\lambda^2}{\eta_0}\bigl(\eta_0^\nu+q\eta_0^{\delta_0/4}\bigr)
 \qquad\text{and}\qquad
 C_D\frac{\lambda^2}{\eta_0}\bigl(q\eta_0^{\delta_0/2}+\eta_0^{4\nu}\bigr).
\]
Since $\eta_0\ge\lambda^2$ and $\nu=\delta_0/7$, we have $q\eta_0^\nu\le\lambda^{2\nu}\sqrt{\log N}=\oo(1)$ by \eqref{eq:optimized-kappa}. Combining the drift and martingale estimates, we conclude that the total error in $\varrho_x$ is $\oo(1)$ uniformly in $x$ and that the relative error in $\mathscr L^\dagger(t)$ is $\oo(\eta_t^\nu)$. 
Together with \eqref{mobiusbounds} and \eqref{eq:primitve-Ldag2}, these estimates strictly improve the running bounds \eqref{eq:running-row}--\eqref{eq:running-sharp}, and hence $\tau=1$ by continuity. Applying \eqref{eq:running-large-eta} at $t=1$ and using \smash{$q\eta_0^{\delta_0/2}\le\lambda^{\delta_0}\sqrt{\log N}$}, we conclude \eqref{eq:local-large-eta}.
\end{proof}

It remains to deal with the case $\eta_*\le c_*\lambda^2$. We choose $\delta_j$, $\nu_j$, and $\omega_j$ as follows on each frozen interval. Note that $\delta_j$ and $\nu_j$ are nonincreasing in $j$. This relaxes the initial conditions \eqref{eq:row-input}--\eqref{eq:sharp-input} at resets while keeping the errors summable.

\begin{definition}[Choice of exponents]\label{lem:exponent-rule}
Set $\delta_f:=\fd/8$. On each frozen interval $[t_j,t_{j+1}]$, take $\nu_j=\delta_j/7$ and
\begin{equation}\label{eq:reset-exponents}
 (\delta_j,\omega_j)=
 \begin{cases}
 \displaystyle\left(\frac{\delta_0}{4}\left(1+3\frac{\log\eta_0}{\log\eta_{t_j}}\right),\sqrt{\eta_0}\right),
      & \eta_{t_j}>N^{-1/3},\\[2mm]
 (\delta_f,1), & \eta_{t_j}\le N^{-1/3}.
 \end{cases}
\end{equation}
\end{definition}

To see how this choice yields geometric decay above the cutoff, substitute $\eta_{t_j}=2^{-j}\eta_0$ into \eqref{eq:reset-exponents}. For $\eta_{t_j}>N^{-1/3}$, we obtain
\begin{equation}\label{eq:geometric-budgets}
 \eta_{t_j}^{\delta_j}
 =\eta_0^{3\delta_0/4}\eta_{t_j}^{\delta_0/4}
 =\eta_0^{\delta_0}2^{-j\delta_0/4}.
\end{equation}
Since $\nu_j=\delta_j/7$ and $\eta_0\asymp\lambda^2$, this identity and \eqref{eq:optimized-kappa} imply \eqref{eq:interval-smallness} above the cutoff. For $\eta_{t_j}\le N^{-1/3}$, the same condition follows from \smash{$\eta_{t_j}^{\nu_j}\le N^{-\delta_f/21}$}. 
The first bound in \eqref{eq:cubic-conditions} above the cutoff follows from \smash{$\eta_t\ge\eta_{t_j}/2>N^{-1/3}/2$} and $1+\delta_j+\nu_j<3$. Below the cutoff, it follows from $\eta_t\ge\eta_1\gtrsim N^{-1+\fd}$ and $(1-\fd)(1+8\delta_f/7)<1$. For the second inequality, we only need to verify it for the worst case $d=3$. Above the cutoff, $\eta_t\asymp\eta_{t_j}$ and \eqref{eq:geometric-budgets} give
\[
 \sqrt{\eta_0}\,\eta_t^{1/3-17\delta_j/21}
 \le C\eta_0^{5/6-17\delta_0/21}2^{-j(1/3-17\delta_0/84)}\le C.
\]
Below the cutoff, $\omega_j=1$ and $1/3-17\delta_f/21>0$, so the bound follows immediately.

\begin{lemma}[Iteration on frozen intervals]\label{prop:iteration}
Suppose $\eta_*\le c_*\lambda^2$ and $\eta_1\gtrsim N^{-1+\fd}$. For any fixed $0<\zeta_0<\delta_f/6$ and $D>0$, there exists a constant $C_D>0$ such that, for all sufficiently large $N$, with probability at least $1-N^{-D}$,
\begin{equation}\label{eq:iteration-bound}
 \|\boldsymbol{\e}\|_\infty+\|\mathcal G_1-M(z_*)\|_{\max}
 \le C_D\qa{\sqrt{\log N}\,\eta_0^{\delta_0/2}\log\p{2/\eta_0}+N^{-\zeta_0}}.
\end{equation}
On the same event, \eqref{eq:scalar-increment}, \eqref{eq:tracking}, \eqref{eq:row-tracking}, and \eqref{eq:input-interpolation} hold simultaneously on all frozen intervals, with the stated error bounds and the exponents specified in \Cref{lem:exponent-rule}.
\end{lemma}
\begin{proof}
We use the flow framework and frozen intervals introduced in \Cref{sec:flow-frozen}, together with the reset rule in \Cref{prop:reset}. The initial state is provided by \Cref{freeinitproved}, with $\boldsymbol\e=0$ and $\mathcal G_0=M(z_*)$. 
We now apply \Cref{prop:interval} at probability depth $D+3$ on each interval, conditional on success on the preceding intervals. On its good event, the relative changes in the constants $c_0,C_0$ in \eqref{eq:rough-input} and \eqref{eq:sharp-input} and the additive errors in $\boldsymbol\e$ and $\mathcal G_t$, measured in $\ell^\infty$-norm, respectively, are bounded by
\[
 \alpha_j=C_D\sqrt{\log N}\,\eta_{t_j}^{ 2\nu_j},\qquad
 \beta_j=C_D\sqrt{\log N}\,\eta_{t_j}^{\delta_j/2}\log\p{2/\eta_{t_j}}.
\]
The bound $\beta_j$ accounts for both the increment along the flow in \eqref{eq:scalar-increment} and the error introduced by the reset in \eqref{eq:reset-sharp-error}.
We sum over the dyadic intervals using \eqref{eq:geometric-budgets} above the cutoff and $\delta_j=\delta_f$ below it. This gives
\begin{align*}
 \sum_j\alpha_j &\le C_D\sqrt{\log N}\bigl(\eta_0^{2\delta_0/7}+N^{-2\delta_f/21}\bigr)=\oo(1),\\
 \sum_j\beta_j &\le C_D\bigl(\sqrt{\log N}\,\eta_0^{\delta_0/2}\log(2/\eta_0)+N^{-\zeta_0}\bigr)=\oo(1).
\end{align*}
Here we used \eqref{eq:optimized-kappa} and the fact that $(\log N)^{3/2}N^{-\delta_f/6}=\oo(N^{-\zeta_0})$ for $\zeta_0<\delta_f/6$.

Suppose the estimates hold on the first $k$ intervals. Since $\sum_{j<k}\alpha_j=\oo(1)$, each of the constants $c_0$ and $C_0$ changes by a factor of $1+\oo(1)$. Summing the increments up to time $t_k$ gives
\[
 \|\boldsymbol\e\|_\infty+\|\mathcal G_t-M(z_*)\|_{\max}
 \le \sum_{j<k}\beta_j=\oo(1),\qquad 0\le t\le t_k.
\]
These bounds are uniform in $k$. Together with the reset margins in \Cref{prop:interval}, they ensure that the entrance conditions hold on the next interval whenever $k<J$. This closes the induction. A union bound over the $\OO(\log N)$ intervals now yields \eqref{eq:iteration-bound}.
\end{proof}

Finally, to complete the local law for the original resolvent $G(z_*)$, we still need to remove the diagonal correction from $Z_1$ in \eqref{eq:zt}.

\begin{lemma}[Removal of the diagonal correction]\label{lem:physical-conversion}
Suppose \( \mathcal G_1=\p{H_1-z_*\Id-\eta_1m(z_*)\diag\boldsymbol{\e}}^{-1}\) satisfies $\max_x|(\mathcal G_1)_{xx}|\le C_1$ for a fixed $C_1>0$, and $\|\boldsymbol{\e}\|_\infty\le\zeta=\oo(1)$. Then
\begin{equation}\label{eq:physical-error}
  \|G(z_*)-\mathcal G_1\|_{\max} \le C\zeta .
\end{equation}
\end{lemma}

\begin{proof}
The resolvent identities give
\begin{equation}\label{two-identities}
 G(z_*)=\mathcal G_1
    \bigl(\Id+\eta_1 m(z_*)\diag(\bepsilon)\mathcal G_1\bigr)^{-1},\qquad
 G(z_*)-\mathcal G_1=-\eta_1 m(z_*)\mathcal G_1\diag(\bepsilon)G(z_*).
\end{equation}
Since $c\eta_*\Id\preceq \im Z_1$ and $\eta_1\asymp\eta_*$, we have
$\|\eta_1\mathcal G_1\|\le C$, which gives $\|\eta_1m(z_*)\diag(\bepsilon)\mathcal G_1\|\le C\zeta=\oo(1)$. Hence, the inverse in the first identity is uniformly bounded.
The Ward identity and the diagonal bound yield \smash{$\max_x\|(\mathcal G_1)_{x\bullet}\|_2\le C\eta_*^{-1/2}$.}
The first identity in \eqref{two-identities} gives the same row bound for $G(z_*)$, and symmetry gives the corresponding column bound. Applying Cauchy--Schwarz to the second identity, we therefore obtain
\[
 |(G(z_*)-\mathcal G_1)_{xy}|
 \le \eta_1 |m(z_*)|\,\|\bepsilon\|_\infty
       \|(\mathcal G_1)_{x\bullet}\|_2
       \|G_{\bullet y}(z_*)\|_2
 \le C\zeta.
\]
This proves \eqref{eq:physical-error}.\end{proof}

\begin{proof}[\bf Proof of \Cref{thm:local}]
The regime $\eta_*\ge c_*\lambda^2$ follows from \eqref{eq:initial-local} and \Cref{prop:large-height-local}. For a fixed spectral parameter $z_*=E_*+\ii\eta_*$ satisfying $|E_*|\le 2d-\kappa$ and $N^{-1+\fd}\le \eta_*\le c_*\lambda^2$, we combine \Cref{freeinitproved} with \Cref{prop:iteration,lem:physical-conversion} to obtain \eqref{eq:local-law} at $z=z_*$.

To obtain the uniform estimate in \eqref{eq:local-law}, we choose an $N^{-4}$-net of the spectral domain with cardinality $\OO(N^8)$ and apply the estimate for a fixed spectral parameter at each net point with probability depth $D'>D+10$. A union bound, followed by the resolvent perturbation estimate $\|G(z)-G(z')\|\le |z-z'| \p{\im z \cdot \im z'}^{-1}$,
extends the estimates from the net to the entire spectral domain. We omit the routine details.\end{proof}

In this part, we establish the local law and bulk universality for Anderson models with general disorder in dimensions \(d\ge 3\), proving \Cref{thm:general-local,thm:goe-general}.

\section{The zig-zag strategy and Green's function comparison}\label{part:general}

We prove \Cref{thm:general-local} by Green's function comparison. Fix a target spectral parameter $z_*=E_*+\ii\eta_*$. For $\eta_*\ge C_*\lambda^2$, a single comparison with the Gaussian model, whose local law is given by \Cref{thm:local}, yields the desired estimate up to a fixed small height.
For $\eta_*<C_*\lambda^2$, the error from a single comparison is too large to close the argument. We therefore adapt the zig-zag strategy developed in \cite{erdHos2025zigzag} for random band matrices. 

We start at a spectral height of order $\lambda^2$, where the Gaussian comparison supplies the initial bounds as in \eqref{eq:row-input}--\eqref{eq:sharp-input}.
Each \emph{zig} starts from the original site law $\mu$ satisfying \eqref{eq:moment-bounds}, at a disorder strength $0<r\le\lambda$. We run the Brownian flow of \Cref{sec:flow-frozen} on the frozen interval $[t_j,t_{j+1}]$ until the spectral height $\eta_t$ halves and then reset the diagonal correction. \Cref{prop:interval} controls both the flow and the reset. The Brownian increment increases the site variance. After normalization to unit variance, the endpoint site law is a Gaussian smoothing of $\mu$. In the subsequent \emph{zag} step, we keep both the endpoint spectral parameter and the new disorder strength fixed. Green's function comparison along the Ornstein--Uhlenbeck (OU) flow then transfers the endpoint bounds from the smoothed law back to $\mu$, providing the initial bounds for the next zig. In the final step, we reach the target $z_*$ with disorder strength $\lambda$. 
Removing the diagonal correction then gives the local law for the original model. We now describe the setting of this strategy.

\subsection{The zig-zag strategy}\label{bd:sec:strategy}

Throughout this section, we choose the exponents
\begin{equation}\label{eq:gen-exponents}
 0<\delta<\min\left\{\frac1{20},
 \frac{\varepsilon_\lambda}{20(2-\fd)},
 \frac{\fd}{20(2-\fd)}\right\},\qquad
\nu=\frac{\delta}7.
\end{equation}
Under the polynomial weak-disorder assumption \eqref{eq:coupling2}, these exponents ensure that \eqref{eq:interval-smallness} and \eqref{eq:cubic-conditions} hold uniformly for $N^{-1+\fd}\lesssim\eta\lesssim\lambda^2$ upon setting $\omega=1$ and $\eta_t=\eta_{t_0}=\eta$ in those conditions.

For disorder with single-site variance $r^2$, let $m=m_r(z)$ and $M=M_r(z)$ be defined by \eqref{eq:self} and \eqref{eq:comparison}, respectively, with $\lambda$ replaced by $r$. As in \eqref{eta0}, write $\eta=\im z/\im m$ for the normalized spectral height. The corresponding normalized height at time zero is $\eta_0=\im(z+r^2m)/\im m=\eta+r^2$. Fix $(H,z,r)$. For each vector $v\in\C^N$ for which the inverse below exists, define the corrected resolvent $G_v$ and its residual vector $\boldsymbol r(v)$ by
\[
 G_v:=\bigl(H-z\Id-\eta\diag(v-m\one)\bigr)^{-1},\qquad
 \boldsymbol r(v)_x:= (G_v)_{xx}-v_x .
\]
When the equation $\boldsymbol r(u)=0$ has a solution satisfying $\|u-m\one\|_\infty\le\lambda^\nu$, denote it by $u=u(H,z,r)$. Thus $u=\diag G_u$. We then define the \emph{full canonical state} of $H$ at $(z,r)$ by
\begin{equation}\label{bd:eq:canonical-state}
 \mathcal S(H;z,r):=\bigl(u,G_u,\diag(\im u),\cL,\cL^+,\varrho,\cD^\dagger\bigr).
\end{equation}
The two-loops $\cL$ and $\cL^+$ are given, as in \eqref{eq:Lloops}, by \( \cL_{xy}:=\eta|(G_u)_{xy}|^2\) and \(\cL^+_{xy}:=\eta(G_u)_{xy}^{\,2}.\) As in \eqref{eq:fourth-rho-def} and \eqref{eq:weight-Laplacian}, the normalized fourth moments of the rows and the weighted Laplacian are
\[
 \varrho_x:=\eta^{1-\delta}\sum_y|(G_u)_{xy}|^4,\qquad
 \cD:=\diag(\im u)^2-\diag(\im u)\cL\diag(\im u).
\]
During a zig on $[t_j,t_{j+1}]$, we keep the initial vector $u_j$ fixed while the resolvent $\mathcal G_t$ evolves.
As in \eqref{self_Gt}, we write $\boldsymbol r_t=\diag\mathcal G_t-u_j$ for the residual. The frozen state is canonical whenever $\boldsymbol r_t=0$. This holds at $t_j$ by the choice of $u_j$. At $t_{j+1}$, the reset in \Cref{prop:reset} restores this condition.

We call $H$ \emph{admissible} and write $H\in\mathcal U(z,r;\mathfrak a_N,c_0,C_0)$ if its canonical state \eqref{bd:eq:canonical-state} exists and satisfies
\begin{align}
 &\|G_u-M\|_{\max}\le\mathfrak a_N,\quad \re\cL^+\preceq 3\Id/4,\quad \max_x\varrho_x\le1,
 \label{bd:eq:entry-signed-row-tests}\\
 &c_0(P_{\one^\perp}+\eta_0\eta\Delta^\dagger)\preceq\cD^\dagger
        \preceq C_0(P_{\one^\perp}+\eta_0\eta\Delta^\dagger),
 \label{bd:eq:rough-spatial-test}\\
 &\cD^\dagger\preceq (1+\eta^\nu)P_{\one^\perp}\diag(\im u)^{-2}P_{\one^\perp}+C_0\eta\Delta^\dagger .
 \label{bd:eq:sharp-spatial-test}
\end{align}
The spatial bounds \eqref{bd:eq:rough-spatial-test} and \eqref{bd:eq:sharp-spatial-test} correspond to \eqref{eq:rough-input} and \eqref{eq:sharp-input}, respectively, with $\omega=1$.
At each endpoint where we compare site laws, the Brownian evolution and reset establish these admissibility conditions with a strict margin. The subsequent zag transfers admissibility back to the original disorder law $\mu$, providing the initial conditions for the next zig. The zig-zag argument proceeds in four steps.

\begin{enumerate}
\item \emph{Initialize (\Cref{gn:prop:coarse}).}
At a normalized spectral height $\eta\asymp\lambda^2$, a single Green's function comparison with Gaussian disorder (\Cref{cor:general-large-height}) yields an admissible state for $\mu$.

\item \emph{Lower the spectral height in the zig (\Cref{bd:lem:zig}).}
On each full interval, run the frozen Brownian flow until the spectral height halves, then reset the correction.

\item \emph{Recover the original law in the zag (\Cref{bd:lem:short-zag}).}
At the same spectral parameter and single-site variance,  transfer admissibility from the Brownian endpoint back to $\mu$ to start the next zig.

\item \emph{Reach the target (\Cref{bd:lem:terminal}).}
On the last interval, reset at the endpoint and perform the final zag at $(z_*,\lambda)$. We then remove the diagonal correction to get the local law for the original resolvent. 
\end{enumerate}
For the Gaussian initialization in the first step, we use the following consequence of the proof of \Cref{prop:large-height-local}.

\begin{lemma}[Gaussian initialization]\label{cor:general-large-height}
In the setting of \Cref{thm:general-local}, suppose that the diagonal entries of $V$ are independent standard Gaussian variables. Fix $0<\delta_{\rm G}<1$ and $0<\nu_{\rm G}<\min\{\delta_{\rm G}/3,3/20\}$. Let $z$ be a bulk spectral parameter with $c_z \lambda^2\le\eta:=\im z/\im m(z)\le\eta_{\rm c}$, where $c_z,\eta_{\rm c}>0$ are sufficiently small constants, and set $\eta_0:=\eta+\lambda^2$.
Run the Brownian flow of \Cref{def_flow} on $[0,1]$. For every fixed $D>0$, with probability at least $1-N^{-D}$, the reset at $t=1$ yields a canonical state as in \eqref{bd:eq:canonical-state} for which all of the following estimates hold. The entrywise error satisfies
\[
 \|G_u-M(z)\|_{\max}+\|u-m(z)\one\|_\infty
 \le C_D\lambda\,\eta_0^{(\delta_{\rm G}-1)/2}\sqrt{\log N}\log(2/\eta_0).
\]
The $\cL^+$-loop and the fourth moments of the rows satisfy, for some constant $c>0$,
\begin{equation}      
 \re\cL^+\preceq(3/4-c)\Id,\qquad
 \max_x\eta^{1-\delta_{\rm G}}\sum_y|(G_u)_{xy}|^4\le1-c.
\label{eq:tests-with-margin}
\end{equation}
The spatial bounds \eqref{bd:eq:rough-spatial-test} and \eqref{bd:eq:sharp-spatial-test} hold with this choice of $\eta_0$, exponent $\nu=\nu_{\rm G}$, and constants $c_0,C_0>0$.
\end{lemma}
\begin{proof}
We follow the proof of \Cref{prop:large-height-local} with $\delta=\max\{\delta_{\rm G},9/10\}$ and $q=\lambda\sqrt{(\log N)/\eta_0}$. For sufficiently small $\eta_{\rm c}$, the free resolvent estimates in \Cref{app:free} and \eqref{initialsigned} give the required initial bounds with strict margins.
These margins are uniform for $\eta_0\le 2\eta_{\rm c}$. As in the proof of \Cref{prop:large-height-local}, we retain the factor $\lambda^2/\eta_0$ in the drift integrals. This yields a total error of \smash{$\OO_D(q\eta_0^{\delta/7})$} in the normalized fourth moment of each row and a relative error of \smash{$\OO_D(q\eta_0^{2\delta/7})$} in the inverse Laplacian.
Since $\eta_0\ge\lambda^2$ and $0<\nu_{\rm G}<2\delta/7$, the definition of $q$ and \eqref{eq:coupling2} give
\[
 q\eta_0^{\delta/7}\le\sqrt{\log N}\,\lambda^{2\delta/7}=\oo(1),\qquad
 q\eta_0^{2\delta/7-\nu_{\rm G}}
 \le\sqrt{\log N}\,\lambda^{4\delta/7-2\nu_{\rm G}}=\oo(1).
\]
Thus the error in each row is $\oo(1)$, and the relative error in the inverse Laplacian is $\oo(\eta_0^{\nu_{\rm G}})=\oo(\eta^{\nu_{\rm G}})$ since $\eta\asymp\eta_0$.
At $t=1$, combining \eqref{eq:govern-xi2} with \eqref{eq:running-large-eta} gives \smash{$\|\xi\|_\infty\le C_D q\eta_0^{\delta/2}\log(2/\eta_0)\ll \eta^{\delta/4}$}.
Hence \eqref{eq:reset-entry}--\eqref{eq:reset-form} preserve the strict margins, and the stated estimates follow from $\delta\ge\delta_{\rm G}$.
\end{proof}
The main goal of this section is to establish the Green's function comparison result in \Cref{bd:prop:zag}, which supplies the main input to the zag step. Its proof relies on \Cref{lem:cutoff}, which constructs smooth tests for the full canonical state and bounds their derivatives after summation over all sites $x\in\ZL$. These bounds control the error in the comparison. We now set up the notation needed to state \Cref{bd:prop:zag}.

Fix $z,r,c_0,C_0$ and an entry budget $\mathfrak a_N\le\lambda^\nu$. Let $\mathcal U=\mathcal U(z,r;\mathfrak a_N,c_0,C_0)$ denote the set of Hamiltonians whose canonical state \eqref{bd:eq:canonical-state} exists and satisfies \eqref{bd:eq:entry-signed-row-tests}--\eqref{bd:eq:sharp-spatial-test}.
To normalize the spatial bounds on $\cD^\dagger$, define
\[
 \mathscr A=P_{\one^\perp}+\eta_0\eta\Delta^\dagger,\qquad
 \mathscr A_{\sharp}=(\im m)^{-2}P_{\one^\perp}+C_0\eta\Delta^\dagger.
\]
Both matrices are positive definite on $\one^\perp$. We take their inverse square roots on $\one^\perp$ and extend them by zero on $\operatorname{span}\{\one\}$.
Define two scalar tests $\mathscr J_1,\mathscr J_2$ and four Hermitian matrix tests $\mathscr J_3,\mathscr J_4,\mathscr J_5, \mathscr J_6$ by
\begin{equation}\label{bd:eq:normalized-tests}
\begin{aligned}
 \mathscr J_1&:=\|G_u-M_r\|_{\max}-\mathfrak a_N,\qquad
 \mathscr J_2:=\max_x\varrho_x-1,\qquad
 \mathscr J_3:=\re\cL^+-\tfrac34\Id,\\
 \mathscr J_4&:=c_0P_{\one^\perp}-\mathscr A^{-1/2}\cD^\dagger\mathscr A^{-1/2},\qquad 
 \mathscr J_5:=\mathscr A^{-1/2}\cD^\dagger\mathscr A^{-1/2}-C_0P_{\one^\perp},\\
 \mathscr J_6&:=\mathscr A_{\sharp}^{-1/2}
 \bigl(\cD^\dagger-(1+\eta^\nu)P_{\one^\perp}\diag(\im u)^{-2}P_{\one^\perp}
       -C_0\eta\Delta^\dagger\bigr)
 \mathscr A_{\sharp}^{-1/2}.
\end{aligned}
\end{equation}
For $0\le\tau\le1$, let $\mathcal U_{\tau}$ be the set of Hamiltonians whose canonical state exists and satisfies
\[
 \max\{\mathscr J_1,\mathscr J_2\}\le-\tau,\qquad
 \mathscr J_3\preceq-\tau\Id,\qquad
 \mathscr J_i\preceq-\tau P_{\one^\perp}\quad (i=4,5,6).
\]
Here $\preceq$ denotes the Loewner order for Hermitian matrices.
Thus $\mathcal U_\tau$ imposes a margin of $\tau$ in each admissibility condition, and $\mathcal U_\tau\subseteq\mathcal U_0=\mathcal U$.

\begin{proposition}[Green's function comparison]\label{bd:prop:zag}
Let $V=\diag(V_x)$ and $g=\diag(g_x)$ be independent diagonal matrices indexed by $\ZL$.
Assume that the $V_x$ are i.i.d.\ with law $\mu$ satisfying \eqref{eq:moment-bounds} and that the $g_x$ are independent standard real Gaussian variables. Fix $c_r\lambda\le r\le\lambda$ for a constant $c_r>0$ and define
\begin{align}
 H_s:=\Delta_0+r\bigl(e^{-s/2}V+\sqrt{1-e^{-s}}\,g\bigr),
 \quad 0\le s<\infty,\qquad \text{and}\qquad 
 H_\infty:=\Delta_0+rg.\label{eq:disorder-interpolation}
\end{align}
Fix a cutoff $N^{\beta_{\rm cut}}$ for $|V_x|$, where
\begin{equation}\label{gn:eq:coefficient-threshold}
 0<\beta_{\rm cut}\le\varepsilon_\lambda/10,
\end{equation}
and $\varepsilon_\lambda$ is the coupling exponent in \eqref{eq:coupling2}. Fix a comparison time $0<T\le\infty$ and an admissibility margin $0<\tau_0\le1$. For any fixed positive integers $p$ and $k_0$, and a fixed tail exponent $K>0$, there exist positive constants $C_p$, $C_{\mu,p,k_0}$, and $C_{\mu,p,k_0,K}$ such that, whenever
\(
 (\log N)^{C_p}\p{rN^{\beta_{\rm cut}}}/\p{\tau_0\eta^\delta}=\oo(1),
\)
\begin{equation}\label{bd:eq:comparison}
 \Pp(H_0\notin\mathcal U)
 \le\bigl(\Pp(H_T\notin\mathcal U_{\tau_0})+\mathcal E_2\bigr)\sum_{q=0}^{k_0-1}\frac{\mathcal E_1^q}{q!}
                  +\frac{\mathcal E_1^{k_0}}{k_0!},
\end{equation}
where the comparison errors $\mathcal E_1,\mathcal E_2\ge0$ satisfy
\begin{align}
 \mathcal E_1&\le C_{\mu,p,k_0}\min\{T,1\}\frac{(\log N)^{C_p}}{\eta}\pa{\frac{r}{\tau_0\eta^\delta}}^3,
       \label{bd:eq:B}\\
 \mathcal E_2&\le C_{\mu,p,k_0,K}\min\{T,1\}\,N(\log N)^{C_p}
 \ha{\pa{\frac{r}{\tau_0\eta^\delta}}^{p+3}+N^{-\beta_{\rm cut}K}\pa{\frac{r}{\tau_0\eta^\delta}}^3}.
       \label{bd:eq:E}
\end{align}
\end{proposition}

Roughly speaking, \Cref{bd:prop:zag} shows that if the matrix $H_T$ with Gaussian-divisible disorder is admissible with margin $\tau_0$ with high probability, then the original matrix $H_0$ is also admissible with high probability, provided the comparison errors are sufficiently small.

\subsection{Ward's identity and spatial bounds}

To prove \Cref{bd:prop:zag}, we differentiate the terms defining $\mathscr J_1,\ldots,\mathscr J_6$ with respect to each diagonal entry $H_{xx}$ and sum over $x$. We first use the Ward identity to bound both the contribution of a single site $x$ to the spatial form and the sum over all sites. We state these estimates in slightly greater generality because we also use them elsewhere in the paper.

Let $\eta$ denote the normalized spectral scale, and let $\wt\boldeta=(\wt\eta_x)_x$ satisfy $0<c\le\wt\eta_x\le C$ for every $x$. Let $H=\Delta_0+V_H$ for an arbitrary real diagonal matrix $V_H$. For a diagonal matrix $Z$ with $\im Z=\eta\diag(\wt\boldeta)$, define the resolvent
\( G=(H-Z)^{-1}.\) 
We assume the entrywise bound
\begin{equation}\label{eq:general-entry-bound}
 \|G\|_{\max}\le C.
\end{equation}
This bound holds for every admissible canonical state at the couplings $r\asymp\lambda$ used in the iteration. Indeed, \Cref{lem:scalar} at coupling $r$ and the entry bound in \eqref{bd:eq:entry-signed-row-tests} give $\|G_u\|_{\max}\le\mathfrak a_N+C_\kappa$.

As in \eqref{eq:Lloops} and \eqref{eq:weight-Laplacian}, define the two-loops and the weighted Laplacian by
\[
 \cL_{xy}:=\eta|G_{xy}|^2,\qquad \cL_{xy}^+:=\eta (G_{xy})^2,
\qquad 
 \cD= \diag\bigl(\wt\boldeta\odot\diag(\im G)\bigr) 
      -\diag\pa{\wt\boldeta}\cL\diag\pa{\wt\boldeta}.
\]
The Ward identity \eqref{eq_Ward_gen} takes the form $ G\diag\p{\wt\boldeta}G^*  =G^*\diag\p{\wt\boldeta}G =\im G/\eta.$ Taking the $(x,x)$ entry gives
\begin{equation}\label{eq:ward-rows}
 \sum_y\wt\eta_y|G_{xy}|^2
 =\sum_y\wt\eta_y|G_{yx}|^2
 ={\im G_{xx}}/{\eta} \implies \cL\wt\boldeta=\cL^\top\wt\boldeta=\diag(\im G) \implies \cD\one=0.
\end{equation}
As in \eqref{eq:rough-input}, we assume the following upper bound on $\cD^\dagger$ in the sense of quadratic forms:
\begin{equation}\label{eq:inverse-envelope}
 \cD^\dagger\preceq C(P_{\1^\perp}+b\Delta^\dagger),\qquad 0\le b\le C\eta_0\eta,\quad 0<\eta_0\le C.
\end{equation}
By the Fourier representation of $\Delta^\dagger$, we have, for all $x,y\in \ZL$,
\begin{equation}\label{eq:conjugate-v-f}
|\Delta^\dagger_{xy}|\le\Delta^\dagger_{00},\quad  \Delta^\dagger_{00}=N^{-1}\sum_{p\in\mathscr K_L\setminus\{0\}}(2d+e_d(p))^{-1}\le\begin{cases}C_d,&d\ge3,\\ C\log(2L),&d=2.\end{cases} .
\end{equation}
For any vector $f$, set $F=\diag(f)$. Since $[F,G]_{ij}=(f_i-f_j)G_{ij}$, the quadratic form of $\cD$ admits the commutator representation
\begin{equation}\label{gn:eq:commutator-energy}
 \frac \eta2\|\diag\pa{\wt\boldeta}^{1/2}[F,G]\diag\pa{\wt\boldeta}^{1/2}\|_{\rm HS}^2
 =\frac\eta2\sum_{i,j}\wt\eta_i\wt\eta_j|G_{ij}|^2|f_i-f_j|^2=\langle f,\cD f\rangle.
\end{equation}

\begin{lemma}
      \label{gn:lem:families}
Fix $d\ge 3$. In the above setting, under the assumptions \eqref{eq:general-entry-bound} and \eqref{eq:inverse-envelope}, we have 
\begin{equation}\label{eq:diagonal-newtonian}
 \|\diag(v)(\cD^\dagger+\Id-P_{\1^\perp})\diag(\bar v)\|
 \le C(\|v\|_\infty^2+b\|v\|_2^2)
\end{equation}
for every vector $v$. For each site $x\in \ZL$, set $g_x:=G\mathbf e_x$ and define the weighted Laplacian $T_x$ by
\[
 \begin{aligned}
 (T_x)_{yy'}:=\begin{cases}
 -\eta\wt\eta_y\wt\eta_{y'}|(g_x)_y|^2|(g_x)_{y'}|^2,
       & \text{if}\ y\ne y',\\
 \eta\wt\eta_y|(g_x)_y|^2
       \sum_{y'\ne y}\wt\eta_{y'}|(g_x)_{y'}|^2,  & \text{if}\ y=y'.
 \end{cases}
 \end{aligned}
\]
Each $T_x$ is positive semidefinite and satisfies $T_x\one=0$. Moreover, there exists a constant $C>0$ such that the following bounds hold in the sense of quadratic forms:
\begin{equation}\label{gn:eq:positive-families}
 0\preceq T_x\preceq C\cD,\qquad \sum_xT_x\preceq C\eta^{-1}\cD.
\end{equation}
\end{lemma}
\begin{proof}
The entrywise bound in \eqref{eq:conjugate-v-f} and the Cauchy--Schwarz inequality give 
\begin{align*}
 \langle f,\diag(v)\Delta^\dagger\diag(\bar v)f\rangle
 &\le\Delta^\dagger_{00}\Big(\sum_i|v_i f_i|\Big)^2
 \le\Delta^\dagger_{00}\|v\|_2^2\|f\|_2^2 .
\end{align*}
Conjugating \eqref{eq:inverse-envelope} by $\diag(v)$ and using $\Delta^\dagger_{00}\le C_d$ for $d\ge 3$, we obtain \eqref{eq:diagonal-newtonian}.

To prove \eqref{gn:eq:positive-families}, note that by \eqref{eq:general-entry-bound} and the Ward identity \eqref{eq:ward-rows}, we have $\|g_x\|_\infty\le C$ and $\|g_x\|_2^2\le C\eta^{-1}$. Then, applying \eqref{eq:diagonal-newtonian} with $v=|g_x|$, we obtain 
\begin{equation}\label{eq:column-inverse-sandwich}
 \|\diag(|g_x|)\cD^\dagger\diag(|g_x|)\|
 \le C\bigl(\|g_x\|_\infty^2+b \|g_x\|_2^2\bigr)\le C.
\end{equation}
For every vector $f$, the quadratic form of $T_x$ satisfies
\begin{equation}\label{eq:positive-family-energy}
 \langle f,T_x f\rangle =\frac{\eta}{2}\sum_{y,y'}\wt\eta_y\wt\eta_{y'} |G_{yx}|^2|G_{y'x}|^2|f_y-f_{y'}|^2 =(\im G_{xx})\min_{c\in\C}\sum_y\wt\eta_y|G_{yx}|^2|f_y-c|^2,
\end{equation}
where the second step uses the following identity, obtained by writing $f_y-f_{y'}=\p{f_y-c}-\p{f_{y'}-c}$ and using \eqref{eq:ward-rows}:
\[
(\operatorname{Im}G_{xx})\sum_y \widetilde\eta_y|G_{yx}|^2|f_y-c|^2
-\frac{\eta}{2}\sum_{y,y'}\wt\eta_y\wt\eta_{y'} |G_{yx}|^2|G_{y'x}|^2|f_y-f_{y'}|^2
= \eta\absB{\sum_y\widetilde\eta_y|G_{yx}|^2(f_y-c)}^2.
\]
Taking $c=0$ in \eqref{eq:positive-family-energy} gives $\langle f,T_x f\rangle\le C\|\diag(|g_x|)f\|_2^2$. Conjugating this form bound by $(\cD^\dagger)^{1/2}$ and applying \eqref{eq:column-inverse-sandwich}, we obtain $T_x\preceq C\cD$ on the range of $\cD$. If $f\in\ker\cD$, then \eqref{gn:eq:commutator-energy} gives $f_y=f_x$ whenever $G_{yx}\ne0$. Taking $c=f_x$ in \eqref{eq:positive-family-energy} therefore gives $\langle f,T_x f\rangle=0$. Since $T_x$ is positive semidefinite, it vanishes on $\ker\cD$, and hence $0\preceq T_x\preceq C\cD$ on the whole space.

Finally, for arbitrary $f$, taking $c=f_x$ in \eqref{eq:positive-family-energy} and summing over $x$, we get 
\[
 \sum_x\langle f,T_x f\rangle
 \le C\sum_{x,y}\wt\eta_x\wt\eta_y|G_{yx}|^2|f_y-f_x|^2
 = 2C {\eta}^{-1}\langle f,\cD f\rangle ,
\] where the last equality follows from \eqref{gn:eq:commutator-energy}.
This proves the second bound in \eqref{gn:eq:positive-families}.
\end{proof}

\subsection{Green's function comparison along the Ornstein--Uhlenbeck flow}

The interpolation in \eqref{eq:disorder-interpolation} admits an OU representation at each fixed time. Let $(X_s)_{s\ge0}$ be the diagonal matrix-valued process satisfying
\[
 \dd X_s=-\tfrac12 X_s \dd s+\dd \mathbf B_s,\quad X_0=V,
\]
where $\mathbf B_s$ is diagonal and its diagonal entries are independent standard Brownian motions, independent of $V$. Then $\Delta_0+rX_s$ has the same law as $H_s$ for each $s\ge0$ and converges in distribution to $H_\infty$ as $s\to\infty$.

For a diagonal matrix $X$, let $\partial_x$ denote the partial derivative with respect to its $x$-th diagonal entry. The OU generator at site $x$ acts on a smooth test function $F$ by $\mathcal A_xF(X)=(\partial_x^2 F (X)-X_{xx}\partial_xF(X))/2$. Since the entries of $X_s$ evolve independently, It\^o's formula gives, for any sufficiently regular test function \(\phi\),
\begin{equation}
\left.\frac{\dd}{\dd s}\E\phi(X_s)\right|_{s=0}=\sum_x \E[(\mathcal A_x\phi)(V)].\label{eq:OU-generator}
\end{equation}

\begin{lemma}
      \label{bd:lem:kernel} 
Let $X$ have law $\mu$, with zero mean, unit variance, and finite moments of all orders. Define 
\begin{equation}\label{bd:eq:kernel}
 K_{\mu}^{(3)}(v):=\frac12\int_{[v,\infty)}[1-x(x-v)]\,\mu(\dd x),
 \qquad v\in\R.
\end{equation}
Let $(\mathcal A\phi)(x)=\tfrac12(\phi''(x)-x\phi'(x))$. For every smooth function $\phi:\R\to\R$ whose first three derivatives have at most polynomial growth,
\begin{equation}\label{bd:eq:peano}
 \E_\mu\mathcal A\phi(X)
       =\int_{\R}K_{\mu}^{(3)}(v)\phi'''(v)\dd v,
 \qquad \int_{\R}K_{\mu}^{(3)}(v)\dd v=-\frac14\E_\mu X^3.
\end{equation}
Moreover, for every $q\ge0$,
\begin{equation}\label{bd:eq:kernel-moments}
 \int_{\R}(1+|v|)^q|K_{\mu}^{(3)}(v)|\dd v
       \le \frac12\E_\mu(1+|X|)^{q+3}.
\end{equation}
\end{lemma}
\begin{proof}
Taylor's expansion at zero gives
\[
 \phi''(X)=\phi''(0)+\int_0^X\phi'''(v)\dd v,\qquad
 \phi'(X)=\phi'(0)+X\phi''(0)
                    +\int_0^X(X-v)\phi'''(v)\dd v.
\]
Substituting into the generator and using $\E_\mu X=0$ and $\E_\mu X^2=1$, we obtain
\[
 \E_\mu\qa{\mathcal A\phi(X)}
 =\frac12\E_\mu\int_0^X[1-X(X-v)]\phi'''(v)\dd v.
\]
Since $\E_\mu[1-X(X-v)]=0$ for every $v\in \R$, the kernel in \eqref{bd:eq:kernel} satisfies
\begin{equation}      
 2K_{\mu}^{(3)}(v)
 =\E_\mu\!\left[(1-X(X-v))
   \bigl(\one_{\{v\le X\}}-\one_{\{v\le0\}}\bigr)\right].
\label{eq:K-3rd-kernel}
\end{equation}
Applying Fubini's theorem now gives the first identity in \eqref{bd:eq:peano}, and taking $\phi(x)=x^3/6$ gives the second identity. For \eqref{bd:eq:kernel-moments}, observe that the two indicators in \eqref{eq:K-3rd-kernel} differ
precisely on the interval $\min(0,X)<v\le\max(0,X)$. This interval has length $|X|$, and on it we have $|v|\vee |X-v|\le |X|$. Taking absolute values and applying Fubini's theorem, we obtain
\[
 \int_{\R}(1+|v|)^q|K_{\mu}^{(3)}(v)|\,\dd v
 \le \tfrac12\E_\mu\!\left[|X|(1+|X|)^q(1+X^2)\right]
 \le \tfrac12\E_\mu(1+|X|)^{q+3}.
\]
This concludes \eqref{bd:eq:kernel-moments}.\end{proof}

By \eqref{eq:OU-generator} and \Cref{bd:lem:kernel}, bounding the comparison errors in the proof of \Cref{bd:prop:zag} reduces to estimating the sums of site derivatives over $x\in\ZL$. The following proposition provides these estimates for smooth cutoffs associated with the tests in \eqref{bd:eq:normalized-tests}.

\begin{proposition}[Canonical nested cutoffs]\label{lem:cutoff} 
Fix $0<\tau_0\le1$. Recall the sets $\mathcal U$ and $\mathcal U_{\tau_0}$ defined by the tests $\mathscr J_1,\ldots,\mathscr J_6$ in \eqref{bd:eq:normalized-tests}. 
For every fixed integer $k_0\ge 1$, there exist smooth $[0,1]$-valued functions $F_0,\ldots,F_{k_0}$ on the affine space of Hamiltonians $H$ for which $H-\Delta_0$ is real diagonal such that the following holds. 
\begin{itemize}
\item $F_0\equiv1$, $F_j=0$ on $\mathcal U_{\tau_0}$ for $1\le j\le k_0$, and $F_{k_0}=1$ outside $\mathcal U$. For $1\le j\le k_0$, $F_{j-1}=1$ on $\supp F_j$. 
\item For each site $x\in\ZL$, write
\begin{equation}    
 \partial_x^k F_j(H)=\left.\frac{\dd^k}{\dd t^k}F_j(H+tP_x)\right|_{t=0},  \qquad P_x=\mathbf e_x\mathbf e_x^\top,
\label{eq:partial-xk-F}  
\end{equation}
where $\mathbf e_x$ is the standard basis vector at site $x$. For every fixed integer $k\ge2$ and $1\le j\le k_0$, there exist constants $C_k,C_{k,k_0}>0$ such that 
\begin{align}
 \absbb{\sum_{x\in\ZL}a_x\partial_x^kF_j(H)}
 &\le C_{k,k_0}(\log N)^{C_k}\eta^{-1}(\tau_0\eta^\delta)^{-k}F_{j-1}(H),
 \qquad |a_x|\le1,\label{bd:eq:cutoff-sum}\\
 |\partial_x^kF_j(H)|&\le C_{k,k_0}(\log N)^{C_k}(\tau_0\eta^\delta)^{-k}.
 \label{bd:eq:cutoff-one}
\end{align}
\end{itemize}
The bounds hold for every $H$ and every choice of coefficients $a_x$ with $|a_x|\le1$, which may depend on $H$. 
\end{proposition}

\begin{proof}[\bf Proof of \Cref{bd:prop:zag}]

Let $F_0,\ldots,F_{k_0}$ be the cutoffs from \Cref{lem:cutoff}
associated with $\mathcal U_{\tau_0}\subset\mathcal U$. Applying \eqref{eq:OU-generator} and \Cref{bd:lem:kernel} at each site $x$, then expanding the third derivative about $H_s$ through order $p-1$, we obtain
\begin{align}\notag     
 \frac{\dd}{\dd s}\E F_j(H_s)
 &=r^3e^{-3s/2}\sum_x\E\int K_{\mu}^{(3)}(v)
   \partial_x^3F_j(H_s+r e^{-s/2}(v-V_x)P_x)\dd v\\
   &=\sum_{q=0}^{p-1}\frac{(r e^{-s/2})^{q+3}}{q!}
   \sum_x \E\!\left[c_q(V_x)\partial_x^{q+3}F_j(H_s)\right]+R_{j,p}(s).     \label{bd:eq:source}  
\end{align}
Here the Taylor coefficients are
\begin{equation}\label{gn:eq:direct-coefficients}
 c_q(V_x)= \int_{\R}K_{\mu}^{(3)}(v)(v-V_x)^q\dd v,
 \quad 0\le q<p,
\end{equation}
and Taylor's integral formula gives the remainder
\[
 R_{j,p}(s)
 =\frac{(r e^{-s/2})^{p+3}}{(p-1)!}
   \sum_x\E\int_{\R}K_{\mu}^{(3)}(v)(v-V_x)^p \int_0^1(1-t)^{p-1}
   \partial_x^{p+3}F_j\bigl(H_s+t r e^{-s/2}(v-V_x)P_x\bigr)\,\dd t\,\dd v.
\]
By \eqref{bd:eq:kernel-moments} and the moment bounds on $V_x$, for each fixed $q\ge0$ we have
\begin{equation}\label{eq:moment-of-K3}
\int_{\R}|K_{\mu}^{(3)}(v)|\,|v-V_x|^q\dd v\le C_{\mu,q}(1+|V_x|)^q,\qquad \E\int_{\R}|K_{\mu}^{(3)}(v)|\,|v-V_x|^q\dd v\le C_{\mu,q}.
\end{equation} 

We estimate the first Taylor sum in \eqref{bd:eq:source} by splitting the coefficient $c_q(V_x)$ at $|V_x|=N^{\beta_{\rm cut}}$. By \eqref{eq:moment-of-K3}, $|c_q(V_x)|\one_{\{|V_x|\le N^{\beta_{\rm cut}}\}} \le C_{q}N^{q\beta_{\rm cut}}$. Applying \eqref{bd:eq:cutoff-sum} gives
\begin{equation}\label{eq:Taylor1}
 \begin{aligned}
 &\left|(r e^{-\frac s 2})^{q+3}\sum_x\E\!\left[
 c_q(V_x)\1_{\{|V_x|\le N^{\beta_{\rm cut}}\}}\partial_x^{q+3}F_j(H_s)\right]\right| \le \frac{C (\log N)^{C_p}}{N^{3\beta_{\rm cut}}\eta} \left(\frac{r e^{-\frac s 2}N^{\beta_{\rm cut}}}{\tau_0\eta^\delta}\right)^{q+3}
 \E F_{j-1}(H_s).
 \end{aligned}
\end{equation}
On $\{|V_x|> N^{\beta_{\rm cut}}\}$, we have that for any fixed $K>0$,
\begin{equation}\label{gn:eq:coefficient-tails}
 \E[(1+|V_x|)^q\one_{\{|V_x|>N^{\beta_{\rm cut}}\}}]
 \le 2^qN^{-\beta_{\rm cut}K}\E|V_x|^{q+K}.
\end{equation}
Combining this estimate with \eqref{eq:moment-of-K3} and the individual derivative bound \eqref{bd:eq:cutoff-one}, we find
\begin{align}\label{eq:Taylor2}
\absbb{(r e^{-s/2})^{q+3}\sum_x \E\!\left[c_q(V_x)\1_{|V_x|> N^{\beta_{\rm cut}}}\partial_x^{q+3}F_j(H_s)\right]}&\le C(\log N)^{C_p} N^{1-\beta_{\rm cut}K} \pa{\frac{r}{\tau_0\eta^\delta}}^{q+3}e^{-(q+3)s/2}.\end{align}
For the remainder $R_{j,p}(s)$, we apply \eqref{bd:eq:cutoff-one} at the shifted Hamiltonian and get 
\[
\left|\partial_x^{p+3}F_j\!\left(H_s+t r e^{-s/2}(v-V_x)P_x\right)\right|
\le C (\log N)^{C_p}(\tau_0\eta^\delta)^{-(p+3)}.
\]
Using \eqref{eq:moment-of-K3} with $q=p$ and summing over the $N$ sites yields
\begin{equation}\label{eq:Taylor3}
|R_{j,p}(s)|\le C(\log N)^{C_p} N
\left(\frac{r e^{-s/2}}{\tau_0\eta^\delta}\right)^{p+3}.
\end{equation}

Since $rN^{\beta_{\rm cut}}\le\tau_0\eta^\delta$, summing \eqref{eq:Taylor1} and \eqref{eq:Taylor2} with weights $1/q!$ and applying \eqref{eq:Taylor3}, we get 
\begin{align}\label{eq:Fj-derivative-bound}
 \left|\frac{\dd}{\dd s}\E F_j(H_s)\right|
 &\le e^{-3s/2}\bigl(b_1\E F_{j-1}(H_s)+b_2\bigr),\end{align}
where $b_1,b_2\ge 0$ satisfy 
\begin{align*}
 b_1&\le C (\log N)^{C_p} \eta^{-1}\pa{\frac{r}{\tau_0\eta^\delta}}^3, \quad b_2\le C(\log N)^{C_p} N
 \hbb{\pa{\frac{r}{\tau_0\eta^\delta}}^{p+3} +N^{-\beta_{\rm cut}K}\pa{\frac{r}{\tau_0\eta^\delta}}^3 }.
\end{align*}
For $i=1,2$ and $0\le s\le T$, define
\[
 \mathcal E_i(s):=b_i\int_s^T e^{-3t/2}\,\dd t
 =\frac23 b_i(e^{-3s/2}-e^{-3T/2}),\qquad
 \mathcal E_i:=\mathcal E_i(0)\le b_i\min\{T,1\}.
\]
This gives \eqref{bd:eq:B} and \eqref{bd:eq:E}. For $1\le j\le k_0$, the cutoff $F_j$ vanishes on $\mathcal U_{\tau_0}$ and takes values in $[0,1]$. Hence $\E F_j(H_T)\le\Pp(H_T\notin\mathcal U_{\tau_0})$. Integrating \eqref{eq:Fj-derivative-bound} from $s$ to $T$ gives
\begin{align*}
 \E F_j(H_s)&\le \Pp(H_T\notin\mathcal U_{\tau_0})+\mathcal E_2  +\int_s^T b_1 e^{-3t/2}\E F_{j-1}(H_t)\,\dd t .
\end{align*}
This inequality also holds at $T=\infty$ by taking the limit $T\to \infty$. 

Since $\mathcal E_1'(t)=-b_1e^{-3t/2}$ and $\mathcal E_1(T)=0$, for each integer $k\ge0$ we have
\[
 \int_s^T b_1 e^{-3t/2}\frac{\mathcal E_1(t)^k}{k!}\,\dd t
 =-\int_s^T\frac{\dd}{\dd t}
       \frac{\mathcal E_1(t)^{k+1}}{(k+1)!}\,\dd t
 =\frac{\mathcal E_1(s)^{k+1}}{(k+1)!},\quad k\ge 0.
\]
Starting from $\E F_0(H_s)=1$, induction on $j$ therefore yields
\[
 \E F_j(H_s)
 \le \bigl(\Pp(H_T\notin\mathcal U_{\tau_0})+\mathcal E_2\bigr)
 \sum_{q=0}^{j-1}\frac{\mathcal E_1(s)^q}{q!}
 +\frac{\mathcal E_1(s)^j}{j!}.
\]
Taking $j=k_0$ and $s=0$ gives \eqref{bd:eq:comparison}, since
$F_{k_0}=1$ outside $\mathcal U$ and hence
$\Pp(H_0\notin\mathcal U)\le\E F_{k_0}(H_0)$.
\end{proof}

\subsection{Proof of \Cref{lem:cutoff}}

To prove \Cref{lem:cutoff}, we differentiate the quantities defining the canonical tests in \eqref{bd:eq:normalized-tests} along the one-site perturbation $H\mapsto H+tP_x$. We bound both the maximum over $x$ of the resulting derivatives and their sums over $x$ with bounded coefficients. We then use these estimates to construct the cutoffs. We begin with bounds on the derivatives of this state, referred to as \emph{canonical derivatives}, with respect to a single diagonal entry $H_{xx}$.

\begin{lemma}[Canonical derivatives]\label{gn:lem:canonical}

Fix $z$ and $r$. Let $u$ solve $u=\diag G_u(H)$ with $\|u-m\one\|_\infty\le\lambda^\nu$, and write $G=G_u(H)$. Suppose that, for fixed constants $0<c_1\le C_1$, $\|G\|_{\max}\le C_1$, $\max_x\varrho_x\le C_1$, and $\re\cL^+\preceq 7\Id/8$, and that \eqref{bd:eq:rough-spatial-test} and \eqref{bd:eq:sharp-spatial-test} hold with $c_1,C_1$ in place of $c_0,C_0$. Then 
\begin{equation}\label{gn:eq:canonical-linearization}
 \|(\Id-\cL^+)^{-1}\|_{\infty\to\infty}\le C\log N ,
\end{equation}
and the following statements hold.
\begin{enumerate}

\item For every fixed integer $k\ge1$, the $k$-th derivatives, evaluated at $H$, satisfy the following bounds uniformly in $x\in\ZL$:
\begin{align}
 &\|\partial_x^k u\|_\infty
 \le C_k(\log N)^{2k-1},\quad \max_y|\partial_x^k\varrho_y|
 \le C_k\eta^{-\delta}(\log N)^{2k},\label{gn:eq:canonical-u-row-derivatives}\\
 &\max\left\{\|\partial_x^k G\|_{\max},\,
             \|\partial_x^k\cL^+\|,\,
             \max_{\ell\in\{4,5,6\}}\|\partial_x^k\mathscr J_\ell\|\right\}
 \le C_k(\log N)^{2k} .\label{gn:eq:canonical-matrix-derivatives}
\end{align}

\item The vector $u$ is the unique solution of $v=\diag G_v(H)$ in the ball $\|v-m\one\|_\infty\le\lambda^\nu$. It depends smoothly on the real diagonal entries of the Hamiltonian near $H$. There exists a constant $c_*>0$ such that, for every $x\in\ZL$, the local solution branch $\tau\mapsto u(H+\tau P_x)$ extends holomorphically to a neighborhood of the disk $|\tau|\le r_*:=c_*(\log N)^{-2}$. On this disk, the increment $\nabla_x u(\tau):=u(H+\tau P_x)-u(H)$ satisfies
\begin{equation}\label{gn:eq:canonical-increment}
 \|\nabla_x u(\tau)\|_\infty\le C|\tau|\log N .
\end{equation}

\item For real $t$ near zero, let $\cD_x(t)$ be the weighted Laplacian \eqref{eq:weight-Laplacian} of the canonical state at $H+tP_x$. It extends holomorphically to a neighborhood of the disk $|\tau|\le r_*$, and 
\begin{align}
 \|G_{u(H+\tau P_x)}(H+\tau P_x)\|_{\max}
 \le C,\quad
 \big\|\cD^{-1/2}\bigl(\cD_x(\tau)-\cD\bigr)\cD^{-1/2}\big\|
 &\le C|\tau|\log N. \label{gn:eq:canonical-continued-bounds}
\end{align}
\end{enumerate} 

\end{lemma}

The next two lemmas, \Cref{bd:lem:correction,bd:lem:operators}, bound the sums over all sites $x$ of the derivatives of the scalar and matrix quantities appearing in the canonical tests, respectively.

\begin{lemma}[Site sums for scalar derivatives]\label{bd:lem:correction}
In the setting of \Cref{gn:lem:canonical}, for every fixed $k\ge1$, we have 
\begin{equation}\label{bd:eq:entry-sum}
 \max_y\sum_x|\partial_x^k u_y|
   +\max_{y,y'}\sum_x|\partial_x^k G_{yy'}|
   +\eta^\delta\max_y\sum_x|\partial_x^k\varrho_y|
   \le C_k\eta^{-1}(\log N)^{2k}.
\end{equation}
For $|\tau|\le c_*(\log N)^{-2}$, the increments $\nabla_x u(\tau)=u(H+\tau P_x)-u(H)$ along the branch of \Cref{gn:lem:canonical} satisfy
\begin{equation}\label{bd:eq:v-families}
 \max_y\sum_x |(\nabla_x u(\tau))_y|\le C|\tau|(\log N)/\eta.
\end{equation}
\end{lemma}

A family $(A_x)_x$ of operators between two fixed Hilbert spaces satisfies the $(1,2,\infty)$-family bounds at scale $K\ge1$ if, for some constant $\fC>0$,
\begin{equation}\label{bd:eq:family-class}
 \max_x\|A_x\|\le \fC,\qquad
 \sup_{|a_x|\le1}\normB{\sum_x a_x A_x}\le \fC K,\qquad
 \normB{\sum_x A_x A_x^*}+\normB{\sum_x A_x^* A_x}\le \fC K.
\end{equation}

\begin{lemma}[Site sums for matrix derivatives]\label{bd:lem:operators}
Assume the hypotheses of \Cref{gn:lem:canonical}. For each fixed integer $k\ge1$, there exists $C_k>0$ such that, for every
\[
 Q\in\bigl\{\cL^+,\,\diag(\im u)^{-2}, \,\mathscr J_3,\,\mathscr J_4,\,\mathscr J_5,\,\mathscr J_6\bigr\},
\]
the family $\bigl((\log N)^{-2k}\partial_x^k Q\bigr)_x$ satisfies \eqref{bd:eq:family-class} at scale $K=\eta^{-1}$. At the same scale, the family
\begin{equation}
 \bigl((\log N)^{-2k}\cD^{1/2}(\partial_x^k\cD^\dagger)\cD^{1/2}\bigr)_x
\label{eq:norm-inver-Laplacian}
\end{equation}
satisfies \eqref{bd:eq:family-class} on $\one^\perp$. 
\end{lemma}

The six admissibility tests in \eqref{bd:eq:normalized-tests} can be expressed as a single upper bound on the largest eigenvalue of a Hermitian block matrix $A(H)$. This eigenvalue can fail to depend smoothly on the diagonal entries of $H$.
On the admissible set, $(\Id-A(H))^{-1}$ is positive definite and has operator norm $(1-\lambda_{\max}(A(H)))^{-1}$. Inspired by our recent work \cite{2D_Band}, we approximate this operator norm by the Schatten $q$-norm for large $q$ and use its $q$-th power to construct smooth cutoffs.

\begin{lemma}[Site derivatives of a Schatten norm cutoff]\label{bd:lem:spectral-cutoff}
Let $A(H)$ be a Hermitian matrix that depends smoothly on the diagonal entries of $H$. Fix integers $q\ge1$ and $k\ge2$. On the open set where $\lambda_{\max}(A(H))<1$, define
\(
 T_q(A):=\|(\Id-A)^{-1}\|_{S_q}^{\,q}=\Tr(\Id-A)^{-q}.
\)
Let $\chi\colon [0,\infty)\to[0,1]$ be smooth, with bounded derivatives through order $k$, and constant on $[1,\infty)$. Define $F(H)=\chi(T_q(A(H)))$.
Suppose that, for some $B\ge1$ and $K\ge1$, the family $\bigl(B^{-1}\partial_x^l A(H)\bigr)_x$ satisfies \eqref{bd:eq:family-class} at scale $K$ for every $1\le l\le k$. Then
\begin{equation}  
 \max_x|\partial_x^k F(H)|\le C_{k,\chi}(qB)^k,\qquad
 \sup_{|a_x|\le1}\absB{\sum_x a_x\partial_x^k F(H)}
 \le C_{k,\chi}K(qB)^k,
\label{eq:derv-FH}    
\end{equation}
where the constant $C_{k,\chi}>0$ depends only on $k$, the derivative bounds for $\chi$, and the constant in \eqref{bd:eq:family-class}.
\end{lemma}

We now apply these lemmas to prove \Cref{lem:cutoff} and give their proofs in the following subsections.

\begin{proof}[\bf Proof of \Cref{lem:cutoff}]
On the canonical branch of \Cref{gn:lem:canonical}, define the Hermitian block matrix
\[
 U:=\bigoplus_{x,y\in\ZL}
 \begin{pmatrix}
  0 & (G_u-M_r(z))_{xy}\\
  \overline{(G_u-M_r(z))_{xy}} & 0
 \end{pmatrix}.
\]
Each block has eigenvalues $\pm|(G_u-M_r(z))_{xy}|$, so $\lambda_{\max}(U)=\|G_u-M_r(z)\|_{\max}$. Let
\[
 A(H):=\tau_0^{-1}\Bigl[
 (U-\mathfrak a_N\Id)\oplus(\diag(\varrho)-\Id)
 \oplus\mathscr J_3\oplus\mathscr J_4\oplus\mathscr J_5\oplus\mathscr J_6
 \Bigr],
\]
where the last three blocks act on $\one^\perp$. The largest eigenvalues of $U-\mathfrak a_N\Id$ and $\diag(\varrho)-\Id$ are $\mathscr J_1$ and $\mathscr J_2$, respectively. Thus all six tests in \eqref{bd:eq:normalized-tests} hold exactly when $\lambda_{\max}(A(H))\le0$, and on $\mathcal U_{\tau_0}$ we have the stronger bound $\lambda_{\max}(A(H))\le-1$. Let $n$ be the dimension of $A(H)$ and set $q=\lceil\log_2(4n)\rceil$. On $\mathcal U$, the matrix $\Id-A(H)$ is positive definite, so we have
\begin{equation}   
 [1-\lambda_{\max}(A(H))]^{-q}
 \le T_q(A(H))=\Tr(\Id-A(H))^{-q}
 \le n[1-\lambda_{\max}(A(H))]^{-q}.
\label{eq:spectral-bounds}   
\end{equation}
In particular, $T_q(A(H))\le n2^{-q}\le1/4$ on $\mathcal U_{\tau_0}$. We choose closed intervals $[a_j,b_j]\subset(1/4,1)$, $1\le j\le k_0$, with $b_j<a_{j+1}$ for $j<k_0$. For each $j$, let $\chi_j:[0,\infty)\to[0,1]$ be a smooth nondecreasing function that vanishes on $[0,a_j]$ and equals 1 on $[b_j,\infty)$. These choices depend only on $k_0$. Let $F_0\equiv1$ and, for $1\le j\le k_0$, define 
\[
 F_j(H):=
 \begin{cases}
  \chi_j(T_q(A(H))), & H\in\mathcal U,\\
  1,                 & H\notin\mathcal U.
 \end{cases}
\]
Since $T_q(A(H))\le1/4<a_j$ on $\mathcal U_{\tau_0}$, each $F_j$ with $j\ge1$ vanishes there. If $j\ge2$ and $F_j(H)>0$, then either $H\notin\mathcal U$ or $T_q(A(H))>a_j>b_{j-1}$. In either case $F_{j-1}=1$ on $\supp F_j$.

To verify that $F_j$ is smooth across $\partial\mathcal U$, suppose that $H_\ell\to H$ and $F_j(H_\ell)<1$. Then $H_\ell\in\mathcal U$ and $T_q(A(H_\ell))<b_j$. The lower bound in \eqref{eq:spectral-bounds} therefore gives
\smash{\(
 \lambda_{\max}(A(H_\ell))<1-b_j^{-1/q}<0.
\)}
Thus all tests in \eqref{bd:eq:normalized-tests} hold with a common positive margin, uniformly in $\ell$. This margin persists in the limit, and the limiting correction satisfies
\[
 \|u-m\one\|_\infty
 \le \|G_u-M_r(z)\|_{\max}<\mathfrak a_N\le\lambda^\nu.
\]
By \Cref{gn:lem:canonical}, the canonical branch extends smoothly to a neighborhood of $H$,
so the strict margins imply $H\in\operatorname{int}\mathcal U$. It follows that $F_j$ is identically one near $\partial\mathcal U$, so its extension is smooth.

Fix $1\le l\le k$ and $f\in\{G_{yy'},\eta^\delta\varrho_y\}$. The bounds in \eqref{gn:eq:canonical-u-row-derivatives} and \eqref{gn:eq:canonical-matrix-derivatives} and the absolute sum in \eqref{bd:eq:entry-sum} give
\begin{equation}
 \sum_x|\partial_x^l f|^2
 \le \Bigl(\max_x|\partial_x^l f|\Bigr)\sum_x|\partial_x^l f|
 \le C_k\eta^{-1}(\log N)^{4l}.
\label{eq:square-derv-bound}
\end{equation}
Each $2\times2$ block of $\partial_x^\ell U$ has off-diagonal entries $\partial_x^\ell G_{yy'}$ and its complex conjugate, so its square is $|\partial_x^\ell G_{yy'}|^2\Id$. 
The norm of a block diagonal matrix is the maximum of the norms of its blocks. Taking this maximum after summing over $x$ gives, for $1\le\ell\le k$,
\begin{align*}
 \max_x\|\partial_x^\ell U\|
 &=\max_{x,y,y'}|\partial_x^\ell G_{yy'}|
 \le C_k(\log N)^{2\ell},\\
 \sup_{|a_x|\le1}\normB{\sum_x a_x\partial_x^\ell U}
 &\le\max_{y,y'}\sum_x|\partial_x^\ell G_{yy'}|
 \le C_k\eta^{-1}(\log N)^{2\ell},\\
 \normB{\sum_x(\partial_x^\ell U)^2}
 &=\max_{y,y'}\sum_x|\partial_x^\ell G_{yy'}|^2
 \le C_k\eta^{-1}(\log N)^{4\ell}.
\end{align*}
Here we used \eqref{gn:eq:canonical-matrix-derivatives}, \eqref{bd:eq:entry-sum}, and \eqref{eq:square-derv-bound}, respectively. 
For the diagonal block, $\partial_x^\ell\varrho_y=\eta^{-\delta}\partial_x^\ell(\eta^\delta\varrho_y)$. Applying \eqref{gn:eq:canonical-u-row-derivatives}, \eqref{bd:eq:entry-sum}, and \eqref{eq:square-derv-bound} to $\eta^\delta\varrho_y$ gives
\begin{align*}
 \max_x\|\partial_x^\ell\diag(\varrho)\|
 &=\eta^{-\delta}\max_{x,y}|\partial_x^\ell(\eta^\delta\varrho_y)|
 \le C_k\eta^{-\delta}(\log N)^{2\ell},\\
 \sup_{|a_x|\le1}\normB{\sum_x a_x\partial_x^\ell\diag(\varrho)}
 &\le\eta^{-\delta}\max_y\sum_x|\partial_x^\ell(\eta^\delta\varrho_y)|
 \le C_k\eta^{-1-\delta}(\log N)^{2\ell},\\
 \normB{\sum_x\bigl(\partial_x^\ell\diag(\varrho)\bigr)^2}
 &=\eta^{-2\delta}\max_y\sum_x|\partial_x^\ell(\eta^\delta\varrho_y)|^2
 \le C_k\eta^{-1-2\delta}(\log N)^{4\ell}.
\end{align*}
Thus, with
\(
 B=C_k(\tau_0\eta^\delta)^{-1}(\log N)^{2k},
\)
the family
\[
 \left((B\tau_0)^{-1}\partial_x^\ell
 \bigl[(U-\mathfrak a_N\Id)\oplus(\diag(\varrho)-\Id)\bigr]\right)_x
\]
satisfies \eqref{bd:eq:family-class} at scale $K=\eta^{-1}$. By \Cref{bd:lem:operators}, the same holds for $\bigl((B\tau_0)^{-1}\partial_x^\ell\mathscr J_i\bigr)_x$ for $3\le i\le6$. Taking the direct sum, we obtain the required bounds for \smash{$\bigl(B^{-1}\partial_x^\ell A(H)\bigr)_x$}.

We finally apply \Cref{bd:lem:spectral-cutoff} with $\chi=\chi_j$. Since $n=\OO(N^2)$, we have $q=\OO(\log N)$. Hence \eqref{eq:derv-FH} gives
\[
 \max_x|\partial_x^k F_j(H)|
 +\eta\sup_{|a_x|\le1}\absB{\sum_x a_x\partial_x^k F_j(H)}
 \le C_{k,k_0}(qB)^k
 \le C_{k,k_0}{(\log N)^{2k^2+k}}/{(\tau_0\eta^\delta)^k}
\]
on $\mathcal U\cap\supp F_j$. Since $F_{j-1}=1$ on $\supp F_j$ and $F_j$ is constant outside $\mathcal U$, this proves \eqref{bd:eq:cutoff-one} and \eqref{bd:eq:cutoff-sum} on $\supp F_j$, and hence completes the proof of \Cref{lem:cutoff}.
\end{proof}

\subsection{Proof of \Cref{bd:lem:spectral-cutoff}} 

Fix $H$ with $\lambda_{\max}(A(H))<1$ and abbreviate $A=A(H)$ and $R=(\Id-A)^{-1}$. Since $R$ is positive definite, $T_q(A)=\Tr R^q>0$. If $T_q(A)\ge1$, we trivially have $\partial_x^k F(H)=0$. We may therefore assume that $\Tr R^q<1$, which implies $\|R\|<1$.
For a smooth function $\Phi$ of a Hermitian matrix $A$, denote its directional derivative in a Hermitian direction $X$ by
\[
 \mathscr{D}\Phi(A)[X]:=\left.\frac{\mathrm d}{\mathrm dt}\Phi(A+tX)\right|_{t=0}.
\]
Along the perturbation $H\mapsto H+tP_x$, the chain rule gives $\partial_x[\Phi(A(H))]=\mathscr{D}\Phi(A)[\partial_x A(H)]$. Moreover, by the resolvent identity, we have $\mathscr{D}R(A)[X]=RXR$, which gives $\mathscr{D}T_q(A)[X]=q\Tr(R^{q+1}X)$.
Applying the derivatives in the order $X_1,\ldots,X_k$ and fixing $X_1$ as the first direction in cyclic order, we get 
\begin{equation}\label{eq:multi-diff-Tq}
 \mathscr{D}^kT_q(A)[X_1,\ldots,X_k]
 =q\sum_{\substack{\sigma\in S_k\\ \sigma(1)=1}}
     \ \sum_{\substack{p_1,\ldots,p_k\ge1\\ p_1+\cdots+p_k=q+k}} W_{\sigma,p}(R),\ \  
 W_{\sigma,p}(R):=\Tr\!\left(R^{p_1}X_{\sigma(1)}\cdots R^{p_k}X_{\sigma(k)}\right).
\end{equation}
Here $S_k$ is the permutation group on $\{1,\ldots,k\}$, and the double sum has $(k-1)!\binom{q+k-1}{k-1}$ terms.

Fix $k\ge2$ and a term $W_{\sigma,p}(R)$ in \eqref{eq:multi-diff-Tq}. For each eigenvalue $\lambda$ of $R$, let $\mathcal P_\lambda$ denote its spectral projection and define $R_{<\lambda}:=\sum_{\mu<\lambda}\mu \mathcal P_\mu$ and $R_{\le\lambda}:=R_{<\lambda}+\lambda \mathcal P_\lambda$. Since $p_j\ge1$, we have $R_{\le\lambda}^{p_j}-R_{<\lambda}^{p_j}=\lambda^{p_j}\mathcal P_\lambda$. Then we can derive the telescoping identity
\begin{align*}
 &W_{\sigma,p}(R_{\le\lambda})-W_{\sigma,p}(R_{<\lambda})   =\sum_{j=1}^k\lambda^{p_j}\Tr\!\left[
 \left(\prod_{i=1}^{j-1}R_{\le\lambda}^{p_i}X_{\sigma(i)}\right)
 \mathcal P_\lambda X_{\sigma(j)}
 \left(\prod_{i=j+1}^{k}R_{<\lambda}^{p_i}X_{\sigma(i)}\right)\right].
\end{align*}
Set $\mathcal X:=\max_{1\le i\le k}\|X_i\|$ and $\sigma(0):=\sigma(k)$. In the $j$-th trace, write $\mathcal P_\lambda=\mathcal P_\lambda^2$ and use cyclicity to place $\mathcal P_\lambda X_{\sigma(j)}$ and $X_{\sigma(j-1)}\mathcal P_\lambda$ at the two ends of the product. Then applying Cauchy--Schwarz with the Hilbert--Schmidt norm to these factors and bounding the remaining factors in operator norm, we get 
\begin{align*}
 &\bigl|W_{\sigma,p}(R_{\le\lambda})-W_{\sigma,p}(R_{<\lambda})\bigr| \le\sum_{j=1}^k\lambda^{p_j}\Bigl(\prod_{i\ne j}\lambda^{p_i}\Bigr)
 \mathcal X^{k-2}\|\mathcal P_\lambda X_{\sigma(j)}\|_{\rm HS}
 \|X_{\sigma(j-1)}\mathcal P_\lambda\|_{\rm HS} \le\lambda^{q+k}\mathcal X^{k-2}\sum_{j=1}^k\Tr(\mathcal P_\lambda X_j^2).
\end{align*}
The last inequality uses $\sum_i p_i=q+k$ and $2ab\le a^2+b^2$. 
Summing over $\lambda$ and using $R^{q+k}\preceq R^q$, we obtain
\[
 |W_{\sigma,p}(R)|\le\mathcal X^{k-2}\sum_{j=1}^k\Tr(R^{q+k}X_j^2)
 \le\mathcal X^{k-2}\sum_{j=1}^k\Tr(R^qX_j^2).
\]
Since $q(k-1)!\binom{q+k-1}{k-1}=q(q+1)\cdots(q+k-1)\le C_k q^k$, it follows that
\begin{equation}\label{gn:eq:spectral-derivative}
 |\mathscr{D}^kT_q(A)[X_1,\ldots,X_k]|
 \le C_k q^k\mathcal X^{k-2}\sum_{j=1}^k\Tr(R^q X_j^2),\qquad k\ge2.
\end{equation}

Take $\fC\ge1$ to be the common constant in \eqref{bd:eq:family-class} for the family $(X_{x,l})$ where $1\le l\le k$ and $X_{x,l}:=B^{-1}\partial_x^l A(H)$. Set \(
 b_x^2:=\sum_{l=1}^k\Tr(R^q X_{x,l}^2).\)
The maximum and square-sum bounds in \eqref{bd:eq:family-class} then give
\begin{equation}  
 \max_x b_x^2\le k\fC^2,\qquad
 \sum_x b_x^2=\sum_{r=1}^k\Tr\Bigl(R^q\sum_x X_{x,r}^2\Bigr)\le k\fC K,
\label{eq:bx-max-L2}
\end{equation}
since each $X_{x,r}$ is Hermitian and $\Tr R^q\le1$.
Using $\mathscr{D}T_q(A)[X]=q\Tr(R^{q+1}X)$, Cauchy--Schwarz, and the absolute sum bound in \eqref{bd:eq:family-class}, we get
\begin{equation} 
|\mathscr{D}T_q(A)[X_{x,l}]|\le q b_x,\qquad 
 \sup_{|a_x|\le1}\absB{\sum_x a_x \mathscr{D}T_q(A)[X_{x,l}]}
 \le q\Tr(R^{q+1})\sup_{|a_x|\le1}\normB{\sum_x a_x X_{x,l}}
 \le \fC q K .
\label{eq:bx-max-L1}
\end{equation}
The chain rule for $F(H)=\chi(T_q(A(H)))$ gives a sum of terms of the form
\[
 B^h\chi^{(s)}(T_q(A))\prod_{a=1}^s
 \mathscr{D}^{j_a}T_q(A)[X_{x,l_{a,1}},\ldots,X_{x,l_{a,j_a}}],
 \qquad
 \sum_{a=1}^s j_a=h,\qquad \sum_{a=1}^s\sum_{i=1}^{j_a}l_{a,i}=k.
\]
Each of the $h$ matrix directions contributes one factor of $B$ because $\partial_x^l A(H)=B X_{x,l}$. For $h=1$, the unique term is $L_x:=B\chi'(T_q(A))\mathscr{D}T_q(A)[X_{x,k}]$. By \eqref{eq:bx-max-L2} and \eqref{eq:bx-max-L1}, we have 
\begin{equation}
  \max_x|L_x|\le B\|\chi'\|_\infty q\max_x b_x\le C qB,\qquad
 \sup_{|a_x|\le1}\absB{\sum_x a_xL_x}\le C qBK.
\label{eq:linear-Lx}
\end{equation}
For $h\ge2$, each factor in the product satisfies, by \eqref{gn:eq:spectral-derivative}--\eqref{eq:bx-max-L1},
\[
 \bigl|\mathscr{D}^jT_q(A)[X_{x,l_1},\ldots,X_{x,l_j}]\bigr|
 \le q b_x \1_{j=1} + C q^j b_x^2 \1_{j\ge 2} \le Cq^j.\]
If some $j_a\ge2$, we retain $b_x^2$ from that factor. If all $j_a=1$, we retain $b_x$ from each of two factors. Then
\[
 \prod_{a=1}^s
 \bigl|\mathscr{D}^{j_a}T_q(A)[X_{x,l_{a,1}},\ldots,X_{x,l_{a,j_a}}]\bigr|\le C q^h b_x^2.\]
Multiplying it by $B^h|\chi^{(s)}(T_q(A))|$ and summing over the terms with $2\le h\le k$ gives
$|\partial_x^k F(H)-L_x|\le C_{k,\chi}(qB)^k b_x^2$, since $qB\ge1$. Hence, applying \eqref{eq:bx-max-L2} and \eqref{eq:linear-Lx}, we obtain
\begin{align*}
 \max_x|\partial_x^k F(H)|
 &\le \max_x|L_x|+C (qB)^k\max_x b_x^2
 \le C (qB)^k,\\
 \sup_{|a_x|\le1}\absB{\sum_x a_x\partial_x^k F(H)}
 &\le \sup_{|a_x|\le1}\absB{\sum_x a_xL_x}
       +C (qB)^k\sum_x b_x^2
 \le C K(qB)^k,
\end{align*}
which proves \eqref{eq:derv-FH}.

\subsection{Proof of \Cref{gn:lem:canonical}}
To estimate higher derivatives of the canonical tests $\mathscr J_i$, we extend the site perturbation parameter $\tau$ to a complex neighborhood of zero. The following lemma gives the uniform bounds on the resolvents and the spatial Laplacian needed to apply Cauchy's formula.

\begin{lemma}[Holomorphic perturbations]  \label{gn:lem:complex}
In the setting of \Cref{gn:lem:families}, assume
\eqref{eq:general-entry-bound} and \eqref{eq:inverse-envelope}. There exist constants $\rho_*,C>0$ such that the following estimates hold for every $x\in\ZL$, $a,b\in\C^N$, and $\tau\in\C$ satisfying $\mathfrak r:=\|a\|_\infty+\|b\|_\infty+|\tau|\le\rho_*$. Define
\begin{equation}
 R_+:=(G^{-1}+\tau P_x-\eta\diag a)^{-1},\quad
 R_-:=(\bar G^{-1}+\tau P_x-\eta\diag b)^{-1},\quad \wt\boldeta^{(a,b)}:=\wt\boldeta+(a-b)/(2i).
     \label{eq:wteta-i-ab}
\end{equation}
The perturbed resolvents satisfy
\begin{equation}
\|R_\pm\|_{\max}\le C, \quad \|R_\pm\|\le C/\eta,\quad \max_i\|(R_\pm)_{i\bullet}\|_2 \le C\eta^{-1/2}.\label{eq:Rpm-bound}
\end{equation} 
As in \eqref{eq:weight-Laplacian}, define the complex symmetric Laplacian $\cD_{a,b,\tau}$ by its zero row sums and its off-diagonal entries \smash{$(\cD_{a,b,\tau})_{ij}=-\eta\wt\eta_i^{(a,b)}\wt\eta_j^{(a,b)}(R_+)_{ij}(R_-)_{ij}$}. Then $\cD_{a,b,\tau}$ depends holomorphically on $(a,b,\tau)$ and satisfies
\begin{align}
 \|\cD^{-1/2}(\cD_{a,b,\tau}-\cD)\cD^{-1/2}\|\le C\mathfrak r,\qquad 
 \|\cD^{1/2}\cD_{a,b,\tau}^{\dagger}\cD^{1/2}\|\le2,\label{gn:eq:complex-inverse}
\end{align}
where the inverses are taken on $(\ker\cD)^\perp=\one^\perp$.\end{lemma}

\begin{proof}
Since the torus is connected and $G^{-1}=H-Z$ has the same off-diagonal entries as $\Delta_0$, neither $G^{-1}$ nor $G$ admits a nontrivial block decomposition up to a permutation of the sites. By \eqref{gn:eq:commutator-energy}, any $f\in\ker\cD$ satisfies $f_i=f_j$ whenever $G_{ij}\ne0$. Thus $f$ is constant, and $\ker\cD=\operatorname{span}\{\one\}$.
We first prove \eqref{eq:Rpm-bound} for $R_+$. 
With $g_x=G\mathbf e_x$ and $\gamma=\tau/(1+\tau G_{xx})$, the Sherman--Morrison formula gives
\begin{equation}\label{eq:def-Rx}
    R_x:=(G^{-1}+\tau P_x)^{-1}=G-\gamma g_x g_x^\top.
\end{equation}
By \eqref{eq:general-entry-bound}, we may choose $\rho_*$ small enough that $|\tau G_{xx}|\le 1/2$, so $|\gamma|\le 2|\tau|$. Moreover, \eqref{eq:general-entry-bound} and the Ward identity give $\|g_x\|_\infty\le C$ and $\|g_x\|_2\le C\eta^{-1/2}$. It then follows from \eqref{eq:def-Rx} that $R_x$ satisfies the same entrywise, operator, and $\ell^2$-row bounds as $G$:
\begin{equation}
\|R_x\|_{\max}\le C, \quad \|R_x\| \le C \eta^{-1},\quad \max_y \|(R_x)_{y\bullet}\|_{2}\le C\eta^{-1/2}.\label{eq:Rx-bounds}
\end{equation}
Set \( B_1=(\Id-\eta R_x\diag(a))^{-1}\) and \(B_2=(\Id-\eta\diag(a)R_x)^{-1}.\) The resolvent identity gives
\begin{equation}\label{eq:R+resolvent}
 R_+=B_1 R_x=R_x B_2,\qquad R_+-R_x=\eta R_x\diag(a)R_+.
\end{equation}
By \eqref{eq:Rx-bounds}, both $\eta R_x\diag(a)$ and $\eta\diag(a)R_x$ have operator norm at most $C\|a\|_\infty$.
After decreasing $\rho_*$ if necessary, we use the Neumann series for $B_1$ and $B_2$ to obtain
\begin{equation}
   \|B_1-\Id\|+\|B_2-\Id\|\le C\|a\|_\infty.\label{eq:B1-B2}   
\end{equation} 
The representation $R_+=R_xB_2$ gives the operator and $\ell^2$-row bounds for $R_+$. Then, from the second identity of \eqref{eq:R+resolvent}, we obtain
\[|(R_+-R_x)_{yy'}|\le\eta\|(R_x)_{y\bullet}\|_2\|a\|_\infty\|(R_+)_{\bullet y'}\|_2\le C\|a\|_\infty.\]
Together with \eqref{eq:Rx-bounds}, this proves \eqref{eq:Rpm-bound} for $R_+$. The same argument with $\bar G$ and $b$ gives the bounds for $R_-$. These inverse formulas also show that $R_\pm$ depend holomorphically on $(a,b,\tau)$. The entries of $\cD_{a,b,\tau}$ are then holomorphic by definition.

It remains to prove \eqref{gn:eq:complex-inverse}. For $F=\diag f$, write $\En(f)=\langle f,\cD f\rangle$. By \eqref{gn:eq:commutator-energy}, $\|[F,G]\|_{\rm HS}\le C\eta^{-1/2}\En(f)^{1/2}$. For the rank-one perturbation, the definition of $T_x$, the lower bound on $\wt\eta_i$, and \eqref{gn:eq:positive-families} give
\[
 \eta\|[F,g_x g_x^\top]\|_{\rm HS}^2
 =\eta\sum_{i,j}|f_i-f_j|^2|(g_x)_i(g_x)_j|^2
 \le C\langle f,T_x f\rangle\le C \En(f).
\]
Since $[F,\diag(a)]=0$, we have $[F,R_+^{-1}]=[F,R_x^{-1}]$. Applying the inverse commutator identity and using \eqref{eq:R+resolvent}, we obtain
\begin{equation}
 [F,R_+]=R_+R_x^{-1}[F,R_x]R_x^{-1}R_+ =B_1[F,R_x]B_2.
\label{eq:resolvent-FR}   
\end{equation}
Substituting $[F,R_x]=[F,G]-\gamma[F,g_xg_x^\top]$ and using \eqref{eq:B1-B2} and $|\gamma|\le 2|\tau|$, we obtain
\begin{equation}
 \|[F,R_+]-[F,G]\|_{\rm HS}\le C\mathfrak r\,\eta^{-1/2}\sqrt{\En(f)}.
\label{eq:F-R-commutator}
\end{equation}
The same estimate holds for $[F,R_-]-[F,\bar G]$. By the definition of $\cD_{a,b,\tau}$, we can write
\begin{equation}
 \langle f,\cD_{a,b,\tau}h\rangle
 =-\frac12\sum_{i\ne j}(\cD_{a,b,\tau})_{ij}
   (\bar f_i-\bar f_j)(h_i-h_j)=\frac{\eta}{2}\sum_{i,j}\wt\eta_i^{(a,b)}\wt\eta_j^{(a,b)}
 [\diag\bar f,R_+]_{ij}[\diag h,R_-]_{ij}.
\label{eq:weight-Lab}   
\end{equation}
At $(a,b,\tau)=0$, this expression equals  $\langle f,\cD h\rangle$. Since $|\wt\eta_i^{(a,b)}\wt\eta_j^{(a,b)}-\wt\eta_i\wt\eta_j|\le C\mathfrak r$, subtracting the two expressions and applying Cauchy--Schwarz together with \eqref{eq:F-R-commutator} gives 
\[
 |\langle f,(\cD_{a,b,\tau}-\cD)h\rangle|
 \le C\mathfrak r\,\En(f)^{1/2}\En(h)^{1/2}.
\]
Hence, on $(\ker\cD)^\perp$, 
\(
 \big\|\cD^{-1/2}\cD_{a,b,\tau}\cD^{-1/2}-\Id\big\|\le C\mathfrak r.
\)
Choosing $\rho_*$ so that $C\rho_*\le 1/2$, we may invert $\q{\Id+\p{\cD^{-1/2}\cD_{a,b,\tau}\cD^{-1/2}-\Id}}$ by a Neumann series. This gives the second bound in \eqref{gn:eq:complex-inverse}.\end{proof}

\begin{proof}[\bf Proof of \Cref{gn:lem:canonical}]
Let $G=G_u(H)$. Since $\eta=\im z/\im m$, the weights in \Cref{gn:lem:families} are given by
\begin{equation}\label{eq:wteta-i}
 \wt\eta_i=\eta^{-1}\im[z+\eta(u_i-m)]
 =\im m+\im(u_i-m)=\im u_i.
\end{equation}
By \eqref{eq:scalarbounds} and $\|u-m\one\|_\infty\le\lambda^\nu$, we have $c\le\wt\eta_i\le C$ uniformly in $i$. Since $u=\diag G$, the Ward identity \eqref{eq:ward-rows} gives $\cL\wt\boldeta=\wt\boldeta$.
Applying Schur's test with weights $\wt\eta_i$, we obtain $\|\cL^+\|\le\|\cL\|=1$. Define $A_+=(\Id+\cL^+)/2$. For each $i$, we have \smash{$\sum_j |(A_+)_{ij}|\wt\eta_j
 \le \wt\eta_i,$}
so $A_+$ is a contraction in the weighted norm $\max_i |f_i|/\wt\eta_i$. Since this norm is uniformly equivalent to $\|f\|_\infty$, we have $\|A_+^n\|_{\infty\to\infty}\le C$ for all $n\ge0$.
On the other hand, in the $\ell^2$ norm, $A_+$ is a strict contraction: by $\re\cL^+\preceq\tfrac78\Id$ and $\|\cL^+\|\le1$,
\[
 A_+^*A_+
 =\tfrac14\bigl(\Id+2\re\cL^++(\cL^+)^*\cL^+\bigr)
 \preceq\tfrac14\bigl(1+2\cdot\tfrac78+1\bigr)\Id
 =\tfrac{15}{16}\Id.
\]
Together with $\|A_+^n\|_{\infty\to\infty}\le\sqrt N\,\|A_+\|^n$, this yields
\begin{equation}\label{eq:Anorm-decay}
 \|A_+^n\|_{\infty\to\infty}\le\min\bigl\{C,\sqrt N(15/16)^{n/2}\bigr\}.
\end{equation}
Splitting the Neumann series $(\Id-\cL^+)^{-1}=\tfrac12\sum_{n\ge0}A_+^n$ at $n=\lceil C\log N\rceil$ for a sufficiently large constant $C>0$, we can show \eqref{gn:eq:canonical-linearization} with \eqref{eq:Anorm-decay}. 

Fix $x\in \ZL$ and write $R_+(\tau,h)=(G^{-1}+\tau P_x-\eta\diag h)^{-1}$. The correction $u+h$ solves the canonical equation $u+h=\diag R_+(\tau,h)$ precisely when $h$ is a fixed point of
\[
 \Phi_\tau(h)=h+(\Id-\cL^+)^{-1}\bigl(\diag R_+(\tau,h)-u-h\bigr).
\]
At $h=0$, \eqref{eq:def-Rx} gives $\|\diag(R_+(\tau,0)-G)\|_\infty\le C|\tau|$. Since $u=\diag G$, it follows from \eqref{gn:eq:canonical-linearization} that $\|\Phi_\tau(0)\|_\infty\le C|\tau|\log N$. 
For general $h$, abbreviate $R_+=R_+(\tau,h)$ and let $\mathscr{D}_h(\cdot)[v]$ denote the derivative with respect to $h$ in the direction $v$. We have 
$$\mathscr{D}_h(\diag R_+)[v]=\eta\diag(R_+(\diag v)R_+),$$ 
which equals $\cL^+v$ at $(\tau,h)=(0,0)$. To estimate the difference, we use \eqref{eq:Rpm-bound} to obtain
\[
 \max_y\|(R_+-G)_{y\bullet}\|_2
 \le C\eta^{-1/2}(|\tau|+\|h\|_\infty).
\]
Subtracting the two derivative formulas at $(\tau,h)$ and $(0,0)$, and applying Cauchy--Schwarz, we get
\[
 \|\mathscr{D}_h(\diag R_+)-\cL^+\|_{\infty\to\infty}
 \le C(|\tau|+\|h\|_\infty).
\]
Together with \eqref{gn:eq:canonical-linearization}, this gives
\[
 \|\mathscr{D}_h\Phi_\tau(h)\|_{\infty\to\infty}
 =\bigl\|(\Id-\cL^+)^{-1}
   \bigl(\mathscr{D}_h(\diag R_+)-\cL^+\bigr)\bigr\|_{\infty\to\infty}
 \le C(\log N)(|\tau|+\|h\|_\infty).
\]

Recall that $r_*=c_*(\log N)^{-2}$. On the set
\[
 \mathcal O_{\alpha,c_*}
 :=\bigl\{(\tau,h):|\tau|\le 2r_*,\ \|h\|_\infty\le\alpha/\log N\bigr\},
\]
the preceding estimates give
\[
 \|\mathscr D_h\Phi_\tau(h)\|_{\infty\to\infty}
 \le C\alpha+ {2Cc_*}\p{\log N}^{-1} ,\qquad
 \|\Phi_\tau(0)\|_\infty\le C|\tau|\log N\le {2Cc_*}\p{\log N}^{-1}.
\]
We choose $\alpha>0$ so that $C\alpha\le1/4$, and then $c_*>0$ so that $2Cc_*\le\alpha/2$.
Integrating along the segment joining $h_1$ and $h_2$ in the ball $\|h\|_\infty\le\alpha/\log N$, we obtain
\[
 \|\Phi_\tau(h_1)-\Phi_\tau(h_2)\|_\infty
 \le\tfrac12\|h_1-h_2\|_\infty,\qquad
 \|\Phi_\tau(h)\|_\infty
 \le\frac{\alpha}{2\log N}+\tfrac12\|h\|_\infty
 \le\frac{\alpha}{\log N}.
\]
Thus $\Phi_\tau$ maps the ball $ \mathcal O_{\alpha,c_*}$ into itself and is a contraction. Set $h_0(\tau)=0$ and define iteratively $h_{n+1}(\tau)=\Phi_\tau(h_n(\tau))$. By \Cref{gn:lem:complex}, $R_+(\tau,h)$ is holomorphic in a neighborhood of $\mathcal O_{\alpha,c_*}$.
Hence, each $h_n$ is holomorphic in $\tau$ for $|\tau|<2r_*$. 
By the contraction principle, $\{h_n\}$ converges uniformly on $|\tau|\le2r_*$ to the unique fixed point $\nabla_x u(\tau)$ in the ball. The limit is holomorphic on $|\tau|<2r_*$ and satisfies
\[
 \|\nabla_x u(\tau)\|_\infty
 \le\sum_{n\ge0}2^{-n}\|\Phi_\tau(0)\|_\infty
 \le 2C|\tau|\log N.
\]
This proves \eqref{gn:eq:canonical-increment}.  
At $\tau=0$, any other solution in the stated ball would give a fixed point $h$ with $\|h\|_\infty\le2\lambda^\nu<\alpha/\log N$, so $h=0$ by contraction.
For any direction $w\in\C^N$, we have 
\[
 \left.\frac{\dd}{\dd s}\bigl(u+sw-\diag G_{u+sw}(H)\bigr)\right|_{s=0}
 =w-\eta\diag\bigl(G(\diag w)G\bigr)=(\Id-\cL^+)w .
\]
By \eqref{gn:eq:canonical-linearization}, this Jacobian is invertible. The implicit function theorem gives a smooth local solution as the real diagonal entries of $H$ vary. By local uniqueness, along $H+tP_x$ this solution agrees with $u+\nabla_x u(t)$ for all sufficiently small real $t$.
This proves item~(2) of \Cref{gn:lem:canonical}.

For item~(3), let \( a(\tau)=\nabla_x u(\tau)\) and \(b(\tau)=\overline{\nabla_x u(\bar\tau)}\), both of which are holomorphic. 
Then, \eqref{gn:eq:canonical-increment}
gives, for $|\tau|\le r_*$, \( |\tau|+\|a(\tau)\|_\infty+\|b(\tau)\|_\infty \le C|\tau|\log N\le\rho_*. \)
We may therefore apply \Cref{gn:lem:complex} with these parameters. For real $\tau$, we have $b(\tau)=\overline{a(\tau)}$, so $R_+$ is the corrected resolvent at $H+\tau P_x$ and $R_-=\overline{R_+}$. Thus $\cD_x(\tau):=\cD_{a(\tau),b(\tau),\tau}$ gives the asserted holomorphic continuation of the spatial Laplacian. The bounds in \eqref{gn:eq:canonical-continued-bounds} now follow from \eqref{eq:Rpm-bound} and \eqref{gn:eq:complex-inverse}.

It remains to prove the derivative bounds in
\eqref{gn:eq:canonical-u-row-derivatives} and
\eqref{gn:eq:canonical-matrix-derivatives}. Along the perturbation $H\mapsto H+\tau P_x$, the $k$-th site derivative at $H$ is the $k$-th holomorphic derivative in $\tau$ at zero. Then, applying Cauchy's formula on $|\tau|=r_*$ and using \eqref{gn:eq:canonical-increment}, we obtain the first bound in \eqref{gn:eq:canonical-u-row-derivatives}:
\[
 \|\partial_x^k u\|_\infty
 \le k!r_*^{-k}\sup_{|\tau|=r_*}\|\nabla_x u(\tau)\|_\infty
 \le C_k r_*^{1-k}\log N
 \le C_k(\log N)^{2k-1}.
\]
The holomorphic continuation of $\varrho_y$ is $\eta^{1-\delta}\sum_j((R_+)_{yj}(R_-)_{yj})^2$. By \eqref{eq:Rpm-bound}, its modulus is bounded by
\[
 \eta^{1-\delta}\|R_+\|_{\max}\|R_-\|_{\max}
 \|(R_+)_{y\bullet}\|_2\|(R_-)_{y\bullet}\|_2\le C\eta^{-\delta}.
\]
Another application of Cauchy's formula on $|\tau|=r_*$ gives the second bound in \eqref{gn:eq:canonical-u-row-derivatives}. 
For \eqref{gn:eq:canonical-matrix-derivatives}, the holomorphic continuation $R_+$ of $G$ satisfies $\|R_+\|_{\max}\le C$ by \eqref{gn:eq:canonical-continued-bounds}. The holomorphic continuation of $\cL^+$ is the matrix $(\eta(R_+)_{xy}^2)$. By \eqref{eq:Rpm-bound}, its absolute row and column sums are bounded by $C$,
so Schur's test gives $\|\cL^+\|\le C$. Cauchy's formula therefore yields the bounds on \smash{$\|\partial_x^k G\|_{\max}$ and $\|\partial_x^k\cL^+\|$} as claimed in \eqref{gn:eq:canonical-matrix-derivatives}.

Finally, consider the spatial tests $\mathscr J_4$, $\mathscr J_5$, and $\mathscr J_6$. By \eqref{gn:eq:complex-inverse}, \( \|\cD^{1/2}\cD_x(\tau)^\dagger\cD^{1/2}\|\le 2\) on \(\one^\perp.\) For either $B\in\{\mathscr A,\mathscr A_\sharp\}$, the spatial bounds \eqref{bd:eq:rough-spatial-test} and \eqref{bd:eq:sharp-spatial-test} give $\cD^\dagger\preceq CB$. Hence, on $\one^\perp$,
\( \|\cD^{-1/2}B^{-1/2}\|^2
 =\|B^{-1/2}\cD^\dagger B^{-1/2}\|\le C.\)
It follows that
\[
 \|B^{-1/2}\cD_x(\tau)^\dagger B^{-1/2}\|
 \le \|\cD^{-1/2}B^{-1/2}\|^2
     \|\cD^{1/2}\cD_x(\tau)^\dagger\cD^{1/2}\|
 \le C.
\]
For $\mathscr J_6$, the weights $\im u$ extend holomorphically as \( \wt\boldeta^{(a,b)}  =\im u+\p{a(\tau)-b(\tau)}/\p{2\ii}.\) Since $\im u_i\ge c>0$, the increment bound \eqref{gn:eq:canonical-increment} ensures that \smash{$|\wt\eta_i^{(a,b)}|\ge c/2$} uniformly in $i$ and $|\tau|\le r_*$. Thus \smash{$P_{\1^\perp}\diag(\wt\boldeta^{(a,b)})^{-2}P_{\1^\perp}$} is holomorphic and uniformly bounded on this disk. Since $cP_{\one^\perp}\preceq \mathscr A_\sharp$, it remains bounded after conjugation by \smash{$\mathscr A_\sharp^{-1/2}$}. We have therefore shown that
$\sup_{|\tau|\le r_*}\|\mathscr J_i(\tau)\|\le C$ for $i=4,5,6$. Another application of Cauchy's formula now gives the last bound in \eqref{gn:eq:canonical-matrix-derivatives}.\end{proof}

\subsection{Proof of \Cref{bd:lem:correction}}\label{bd:sec:derivatives}

For $|\tau|\le r_*$, set $U_x:=\diag(\nabla_x u(\tau))$ and, with a slight abuse of notation, $R_x:=(G^{-1}+\tau P_x-\eta U_x)^{-1}$. The canonical equation gives $\nabla_x u(\tau)=\diag(R_x-G)$. Applying the resolvent identity twice yields
\begin{equation}\label{bd:eq:second-resolvent}
 R_x-G=\eta GU_xG+E_x,\qquad
 E_x=-\tau GP_xG+G(\eta U_x-\tau P_x)R_x(\eta U_x-\tau P_x)G.
\end{equation}
To estimate $\sum_x|(E_x)_{yy'}| $, let $S_1=\max_y\sum_x|(U_x)_{yy}|$ and $S_2=\max_y\sum_x|(U_x)_{yy}|^2$. By \eqref{gn:eq:canonical-increment},
\begin{equation}\label{eq:bound-sum-S2}
 S_2\le\bigl(\max_x\|U_x\|\bigr)S_1\le C|\tau|(\log N)S_1.
\end{equation}
Since $U_x$ is diagonal, Ward's identity \eqref{eq:ward-rows} gives, for every $y$,
\begin{equation}\label{bd:eq:weighted-columns}
 \sum_x\|U_xG\mathbf e_y\|_2^2
 =\sum_{y'} |G_{y'y}|^2\sum_x|(U_x)_{y'y'}|^2\le CS_2/\eta.
\end{equation}
For the term with two factors of $U_x$, the bound $\|R_x\|\le C/\eta$ and Cauchy--Schwarz in $x$ give
\[
 \eta^2\sum_x|(GU_xR_xU_xG)_{yy'}|
 \le C\eta\sum_x\|U_xG\mathbf e_y\|_2\,\|U_xG\mathbf e_{y'}\|_2
 \le CS_2
\]
by \eqref{bd:eq:weighted-columns}. Since $P_xR_xP_x=(R_x)_{xx}P_x$ and $|(R_x)_{xx}|\le C$ by \eqref{gn:eq:canonical-continued-bounds}, the terms containing only $P_x$ contribute at most $C(|\tau|+|\tau|^2)\sum_x|G_{yx}G_{xy'}|\le C|\tau|/\eta$ by Ward's identity and Cauchy--Schwarz. 
For the mixed term with $P_x$ to the left of $R_x$, the $\ell^2$-row bound in \eqref{eq:Rpm-bound} yields
\[
 |\tau|\eta\sum_x |G_{yx}(R_xU_xG)_{xy'}|
 \le C|\tau|\sqrt\eta\sum_x |G_{yx}|\,\|U_xG\mathbf e_{y'}\|_2
 \le C|\tau|\sqrt{S_2/\eta},
\]
where the last step uses Cauchy--Schwarz, Ward's identity, and \eqref{bd:eq:weighted-columns}. The other mixed term is its transpose and satisfies the same bound. Combining the above estimates with \eqref{eq:bound-sum-S2}, we obtain
\begin{equation}\label{eq:bound-sum-Ex}
 \max_{y,y'}\sum_x|(E_x)_{yy'}|
 \le C\bigl(S_2+|\tau|/\eta\bigr)
 \le C\bigl(|\tau|(\log N)S_1+|\tau|/\eta\bigr).
\end{equation}

Taking diagonal entries in \eqref{bd:eq:second-resolvent} gives $(\Id-\cL^+)\nabla_x u(\tau)=\diag E_x$.
Summing over $x$ and applying \eqref{eq:bound-sum-Ex} and \eqref{gn:eq:canonical-linearization}, we obtain
\begin{equation}\label{eq:bound-sum-S1}
 S_1\le C(\log N)\max_y\sum_x|(E_x)_{yy}|
 \le C|\tau|(\log N)^2 S_1+C|\tau|(\log N)/\eta  \le \tfrac{1}{2} S_1+C|\tau|(\log N)/\eta .
\end{equation}
In the second step, we have chosen $c_*$ sufficiently small so that $C|\tau|(\log N)^2 \le 1/2$ for $|\tau|\le c_*(\log N)^{-2}$.
Solving this inequality for $S_1$, we conclude \eqref{bd:eq:v-families}. Substituting \eqref{bd:eq:v-families} into \eqref{eq:bound-sum-S2} then yields
\begin{equation}\label{eq:max-S2}
 S_2\le C|\tau|(\log N)S_1\le C|\tau|^2(\log N)^2/\eta .
\end{equation}
For any $y,y'$, applying Cauchy--Schwarz and Ward's identity, we get 
$$\eta\sum_x|(GU_xG)_{yy'}|\le\eta S_1\sum_z|G_{yz}G_{zy'}|\le CS_1.$$
Combining this estimate with \eqref{bd:eq:second-resolvent} and \eqref{eq:bound-sum-Ex} gives
\begin{equation}\label{eq:sum-Rx-G}
 \max_{y,y'}\sum_x|(R_x-G)_{yy'}|\le C|\tau|(\log N)/\eta .
\end{equation}
Cauchy's formula on $|\tau|=r_*$, applied entrywise to $R_x-G$, gives the bound for $\partial_x^k u_y$ and $\partial_x^k G_{yy'}$ in \eqref{bd:eq:entry-sum}.

To estimate the derivatives of $\varrho_y$, fix $y$ and set $\al_{xy'}(\tau)=(R_x(\tau)-G)_{yy'}$. By the resolvent identity $R_x-G=R_x(\eta U_x-\tau P_x)G$,
\[
 \sum_{x,y'}|\al_{xy'}(\tau)|^2
 \le 2\eta^2\sum_x\|R_x\|^2\|U_xG\mathbf e_y\|_2^2
    +2|\tau|^2\sum_x|G_{xy}|^2\|R_x\mathbf e_x\|_2^2
 \le C\eta^{-2},
\]
where the last inequality follows from \eqref{eq:Rpm-bound}, \eqref{bd:eq:weighted-columns}, \eqref{eq:max-S2}, and Ward's identity. The increment of $\eta^\delta\varrho_y$ under $H\mapsto H+\tau P_x$ extends holomorphically as
\[
 h_x(\tau)=\eta\sum_{y'}\left\{
 \bigl[(G_{yy'}+\al_{xy'}(\tau))
       (\bar G_{yy'}+\overline{\al_{xy'}(\bar\tau)})\bigr]^2-|G_{yy'}|^4
 \right\}.
\]
After expansion, the linear terms in $\al$ contribute at most
\(
 C\eta\sum_{y'}|G_{yy'}|^3
 \sum_x\bigl(|\al_{xy'}(\tau)|+|\al_{xy'}(\bar\tau)|\bigr)
 \le C/\eta
\)
to $\sum_x|h_x(\tau)|$, by \eqref{eq:sum-Rx-G} and $\sum_{y'}|G_{yy'}|^3\le C/\eta$. Each remaining term contains at least two $\al$ factors. Bounding the other two factors by \eqref{eq:Rpm-bound}, we bound their total contribution by
\smash{$C\eta\sum_{x,y'}\bigl(|\al_{xy'}(\tau)|^2+|\al_{xy'}(\bar\tau)|^2\bigr)\le C/\eta$}. In sum, we bound $\sum_x|h_x(\tau)|$ by $C/\eta$ uniformly on $\{|\tau|=r_*\}$. Cauchy's formula on $|\tau|\le r_*$ now gives the claimed bound for $\varrho_y$ in \eqref{bd:eq:entry-sum}. 

\subsection{Proof of \Cref{bd:lem:operators}}

Throughout the proof we use \eqref{bd:eq:family-class} at scale $K=\eta^{-1}$. For each matrix function $Q$ in the statement, we estimate the family $\bigl(Q(H+\tau P_x)-Q(H)\bigr)_x$ uniformly for $|\tau|\le r_*$. We will repeatedly use the following elementary claim. We omit its proof.

\begin{claim}[Stability of the $(1,2,\infty)$-family bounds]\label{bd:lem:family-operations}
Suppose that $(A_x)_x$ and $(B_x)_x$ satisfy \eqref{bd:eq:family-class} at scale $K$. Whenever the operations are defined, the following families satisfy \eqref{bd:eq:family-class} at the same scale.
\begin{enumerate}
\item The linear combinations $(a_1A_x+a_2B_x)_x$ for fixed scalars $a_1,a_2$, and the families $(SA_x)_x$ and $(A_xS)_x$ for a fixed bounded operator $S$.
\item The products $(A_xF_xB_x)_x$, provided $\sup_x\|F_x\|\le C$.
\item The inverse increments $\bigl(s^{-1}[(\Id-sA_x)^{-1}-\Id]\bigr)_x$, uniformly for $0<s\le1$ with $ \sup_x\|A_x\|\le (2s)^{-1}$.
\item The families of left and right multiplication operators on Hilbert--Schmidt space, $(Z\mapsto A_xZ)_x$ and $(Z\mapsto ZA_x)_x$.
\end{enumerate}
\end{claim}

For each $x$ and $|\tau|\le r_*$, set \( a_x(\tau)=\nabla_x u(\tau)\), \(b_x(\tau)=\overline{\nabla_x u(\bar\tau)}\), and \(U_x=\diag(a_x(\tau)).\)
With $g_x=G\mathbf e_x$ and $\gamma(x)=\tau/(1+\tau G_{xx})$, \eqref{eq:def-Rx} gives $R_x=G-\gamma(x)g_xg_x^\top$. Let $R_{+,x}$ and $R_{-,x}$ be the corrected resolvents of \Cref{gn:lem:complex} for $(G,a_x)$ and $(\bar G,b_x)$, respectively, and let $B_{1,x},B_{2,x}$ be the factors in \eqref{eq:R+resolvent}. Let $W=\diag(\im u)$. Its holomorphic increment under the site perturbation $H\mapsto H+\tau P_x$ is 
\begin{equation}
 W_x(\tau)-W=\p{U_x(\tau)-\overline{U_x(\bar\tau)}}/{2\ii}.\label{eq:W-continue}
\end{equation}
Note that by \eqref{eq:wteta-i} and the definition of the perturbed weights in \eqref{eq:wteta-i-ab}, \smash{$W_x(\tau)=\diag\bigl(\wt\boldeta^{(a_x(\tau),b_x(\tau))}\bigr)$}. 

\begin{lemma}\label{claim:family-bounds}
Fix $0<|\tau|\le r_*$ and write $s=|\tau|\log N$. The family $(Q_x/s)_x$ satisfies \eqref{bd:eq:family-class} at scale $\eta^{-1}$ for each of the following choices:
\begin{align*}
 Q_x\in\bigl\{U_x,\ \eta GU_x,\ \eta U_xG,\ \eta R_xU_x,\ \eta U_xR_x,\ B_{1,x}-\Id,\ B_{2,x}-\Id,\ \eta(R_{+,x}-G),\ \eta(R_{-,x}-\bar G)\bigr\}.
\end{align*}
The rank-one family $\bigl(\eta(R_x-G)/|\tau|\bigr)_x$ satisfies the same bounds.  
Finally, for each $p\in\{1,-2\}$, the family $\bigl((W_x(\tau)^p-W^p)/s\bigr)_x$ satisfies \eqref{bd:eq:family-class} at scale $\eta^{-1}$.
\end{lemma}
\begin{proof}
The estimates \eqref{gn:eq:canonical-increment} and \eqref{bd:eq:v-families} give $\max_x\|U_x\|\le Cs$ and $\max_y\sum_x|(U_x)_{yy}|\le Cs/\eta$. 
Since $U_x$ is diagonal, the latter bounds its signed sums $\sum_x a_xU_x$, and their product bounds the square sums:
\begin{equation}\label{eq:Ux-square-sum}
 \normB{\sum_x U_x^*U_x}=\normB{\sum_x U_xU_x^*}
 =\max_y\sum_x |(U_x)_{yy}|^2\le Cs^2/\eta.
\end{equation}
Thus $(U_x/s)_x$ satisfies \eqref{bd:eq:family-class}. Multiplying on either side by the operator $\eta G$ and using $\eta \|G\|\le C$, we get the assertions for $\eta GU_x$ and $\eta U_xG$. 

Write $T_x=\eta(G-R_x)=\eta\gamma(x)g_xg_x^\top$. Since $|\gamma(x)|\le2|\tau|$ and $\|g_x\|_2^2\le C/\eta$ by Ward's identity, we have $\|T_x\|\le C|\tau|$. For $|a_x|\le1$, we have
\[
 \normB{\sum_x a_xT_x} =\eta\normB{G\diag\bigl(a_x\gamma(x)\bigr)G} \le C|\tau|/\eta.
\]
Moreover, by Ward's identity,
\[
 \sum_x T_xT_x^*
 =\eta^2\sum_x|\gamma(x)|^2\|g_x\|_2^2g_xg_x^*
 \preceq C\eta|\tau|^2 GG^*  .
\]
Since $T_x^\top=T_x$, we have 
\[
 \normB{\sum_x T_x^*T_x}=\normB{\sum_x T_xT_x^*}
 \le C\eta|\tau|^2\|G\|^2\le C|\tau|^2/\eta.
\]
Together with the individual and signed-sum estimates, this proves \eqref{bd:eq:family-class} for $(T_x/|\tau|)_x$ at scale $\eta^{-1}$. Set $A_{1,x}=\eta R_xU_x$ and $A_{2,x}=\eta U_xR_x$. Since $\eta R_x=\eta G-T_x$ and $\eta\|G\|\le C$, items~(1) and~(2) of \Cref{bd:lem:family-operations} give the same bounds for $(A_{j,x}/s)_x$, $j=1,2$. In particular, $\max_x\|A_{j,x}\|\le Cs<1/2$ for large $N$.  Applying item~(3) to $(A_{j,x}/s)_x$ gives the family bounds for $\bigl((B_{j,x}-\Id)/s\bigr)_x$, where $B_{j,x}=(\Id-A_{j,x})^{-1}$. 
Next, using $R_{+,x}=R_xB_{2,x}$, we obtain 
\[
 \frac{\eta(R_{+,x}-G)}{s}
 =-\frac{|\tau|}{s}\frac{T_x}{|\tau|}
 +\eta G\,\frac{B_{2,x}-\Id}{s}
 -|\tau|\,\frac{T_x}{|\tau|}\frac{B_{2,x}-\Id}{s}.
\]
Since $|\tau|/s=1/\log N$, items~(1) and~(2) of \Cref{bd:lem:family-operations} give the family bounds for all three terms. Applying this estimate at $\bar\tau$ and using $R_{-,x}(\tau)=\overline{R_{+,x}(\bar\tau)}$ yields the same bounds for $\bigl(\eta(R_{-,x}(\tau)-\bar G)/s\bigr)_x$.

Finally, \eqref{eq:W-continue} and the bounds for $U_x$ at $\tau$ and $\bar\tau$ give the desired bounds for $p=1$. For $p=-2$, since $c\le W_{yy}\le C$ and $\|W_x(\tau)-W\|\le Cs=\oo(1)$, the segment joining $W_{yy}$ to $(W_x(\tau))_{yy}$ stays uniformly away from zero. The mean value theorem along this segment then gives
\(
|(W_x(\tau)^{-2}-W^{-2})_{yy} |
 \le C |(W_x(\tau)-W)_{yy}|.
\)
This entrywise estimate transfers all three bounds from $p=1$ to $p=-2$.
\end{proof}

Under the hypotheses of \Cref{gn:lem:canonical}, let $R_{+,x}(\tau)$ denote the continued canonical resolvent at $H+\tau P_x$. The corresponding increment of the signed loop $\cL^+$ is holomorphic in $\tau$ and is given by
\begin{equation}
 L_x(\tau):=\cL^+(H+\tau P_x)-\cL^+(H)
 =\eta\bigl(R_{+,x}(\tau)\odot R_{+,x}(\tau)-G\odot G\bigr).
\label{eq:L+continue}
\end{equation}
Correspondingly, the holomorphic increment of $\mathscr J_3$ is $(L_x(\tau)+L_x(\bar\tau)^*)/2$.

\begin{lemma}\label{bd:lem:signed-loop-increment}
For $0<|\tau|\le r_*$, set $s=|\tau|\log N$. The families $\bigl(L_x(\tau)/s\bigr)_x$ and $\bigl((L_x(\tau)+L_x(\bar\tau)^*)/(2s)\bigr)_x$ satisfy \eqref{bd:eq:family-class} at scale $\eta^{-1}$, uniformly in $\tau$. 
\end{lemma}

\begin{proof}
It suffices to prove the family bounds for $L_x(\tau)/s$. The same argument applies to $L_x(\overline \tau)^*$.
The resolvent identity gives \(R_{+,x}-G=G\mathcal D_x R_{+,x}=R_{+,x}\mathcal D_xG\), where \(\mathcal D_x:=\eta U_x-\tau P_x .\)
Set
\[
 \mathsf f_{xi}:=\bigl\||\mathcal D_x|^{1/2}G\mathbf e_i\bigr\|_2^2
 ,\qquad
 \mathsf f^+_{xi}:=\bigl\||\mathcal D_x|^{1/2}R_{+,x}\mathbf e_i\bigr\|_2^2 .
\]
We claim that
\begin{equation}\label{eq:f+lef}
 \max_{x,i}\mathsf f_{xi}\le Cs,\qquad
 \max_i\sum_x\mathsf f_{xi}\le Cs/\eta,\qquad
 \mathsf f^+_{xi}\le4\mathsf f_{xi}.
\end{equation}
The first two bounds follow from $|(\mathcal D_x)_{jj}|\le\eta|(U_x)_{jj}|+|\tau|\mathbf1_{j=x}$, the entrywise bound $\|G\|_{\max}\le C_1$, Ward's identity, and the bounds \eqref{gn:eq:canonical-increment} and \eqref{bd:eq:v-families} for $U_x$. For the last bound, factor $\mathcal D_x=|\mathcal D_x|^{1/2}\mathbf U_x|\mathcal D_x|^{1/2}$ with $\mathbf U_x$ a diagonal matrix satisfying $\|\mathbf U_x\|\le 1$. The resolvent identity gives
\begin{equation}
 \sqrt{\mathsf f^+_{xi}}\le \sqrt{\mathsf f_{xi}}
 +\bigl\||\mathcal D_x|^{1/2}G|\mathcal D_x|^{1/2}\bigr\|\sqrt{\mathsf f^+_{xi}} .
\label{eq:f+_bound_f}    
\end{equation}
Since $\mathcal D_x$ differs from $\eta U_x$ only at the $x$-th entry, $|\mathcal D_x|^{1/2}=(\eta|U_x|)^{1/2}+\e_N P_x$ with $|\e_N|\le\sqrt{|\tau|}$. Expanding both factors and using $G=G^\top$, we obtain
\begin{align*}
 \bigl\||\mathcal D_x|^{1/2}G|\mathcal D_x|^{1/2}\bigr\|
 &\le \eta\|U_x\|\,\|G\|+|\tau|\,|G_{xx}|
      +2\sqrt{|\tau|\eta\|U_x\|}\,\|G\mathbf e_x\|_2 \le C\bigl(\|U_x\|+|\tau|+\sqrt{|\tau|\|U_x\|}\bigr)<1/2 .
\end{align*}
Here we used $\eta\|G\|\le C$, Ward's identity, and $\|U_x\|\le Cs$. Absorbing the last term in \eqref{eq:f+_bound_f} proves \eqref{eq:f+lef}.

For unit vectors $f_1,f_2\in\C^N$, the symmetry of the resolvents gives
\[
 \langle f_1,L_x f_2\rangle
 =\eta\Tr\!\left[\diag(\overline{f_1})G\mathcal D_x R_{+,x}
                 \diag(f_2)(R_{+,x}+G)\right].
\]
Using the factorization $\mathcal D_x=|\mathcal D_x|^{1/2}\mathbf U_x|\mathcal D_x|^{1/2}$ and the bound $\eta\|R_{+,x}+G\|\le C$ from \eqref{eq:Rpm-bound}, we apply the Cauchy--Schwarz inequality for the Hilbert--Schmidt inner product to obtain
\begin{equation}\label{bd:eq:signed-loop-form}
 |\langle f_1,L_x f_2\rangle|
 \le C\Bigl(\sum_i\mathsf f_{xi}|(f_1)_i|^2\Bigr)^{1/2}
      \Bigl(\sum_i\mathsf f^+_{xi}|(f_2)_i|^2\Bigr)^{1/2} \le Cs,
\end{equation}
where we used \eqref{eq:f+lef} in the second step. Thus, we have $\max_x\|L_x\|\le Cs$. Summing \eqref{bd:eq:signed-loop-form} over $x$, applying Cauchy--Schwarz in $x$, and using \eqref{eq:f+lef}, we obtain
\[
 \sum_x|\langle f_1,L_x f_2\rangle|\le {Cs}/{\eta} \implies 
 \sup_{|a_x|\le1}\Bigl\|\sum_x a_xL_x\Bigr\|\le {Cs}/{\eta}.
\]
Finally, fix a unit vector $f$. Setting $f_2=f$ in \eqref{bd:eq:signed-loop-form} and taking the supremum over unit vectors $f_1$ gives a bound on $\|L_x f\|_2$. Interchanging the roles of $f_1$ and $f_2$ gives the corresponding bound on $\|L_x^* f\|_2$. By \eqref{eq:f+lef}, these bounds yield
\[
 \|L_x f\|_2^2+\|L_x^* f\|_2^2\le Cs\sum_i\mathsf f_{xi}|f_i|^2.
\]
Summing over $x$ and using $\max_i\sum_x\mathsf f_{xi}\le Cs/\eta$, we conclude that
\[
 \Bigl\|\sum_x L_x^*L_x\Bigr\|+\Bigl\|\sum_x L_xL_x^*\Bigr\|\le  {Cs^2}/{\eta}.
\]
Thus $(L_x/s)_x$ satisfies \eqref{bd:eq:family-class} at scale $\eta^{-1}$.
\end{proof}

In the setting of \Cref{gn:lem:canonical}, let $\cD_x(\tau)$ be the continued spatial Laplacian at $H+\tau P_x$. Its holomorphic increment is defined by 
\begin{equation}
 S_x(\tau):=\cD^{1/2}\bigl(\cD_x(\tau)^\dagger-\cD^\dagger\bigr)\cD^{1/2},
\label{eq:Linv-continue}
\end{equation}
where both normalizing factors $\cD^{1/2}$ are evaluated at $H$, and the inverses are taken on $\one^\perp$.

\begin{lemma}
      \label{bd:lem:spatial-inverse-increment}
For $0<|\tau|\le r_*$, set $s=|\tau|\log N$. The family $\bigl(S_x(\tau)/s\bigr)_x$ satisfies \eqref{bd:eq:family-class} on $\one^\perp$ at scale $\eta^{-1}$, uniformly in $\tau$.
\end{lemma}

\begin{proof}
For $f\in\one^\perp$, set $h=\cD^{-1/2}f$ and $(Z_f)_{ij}=\sqrt{\eta/2}\,(h_i-h_j)G_{ij}$. By \eqref{gn:eq:commutator-energy}, $\|Z_f\|_{\rm HS}\le C\|f\|_2$. Define
\[
 c_x:=\frac{\sum_y\wt\eta_y|G_{yx}|^2h_y}{\sum_y\wt\eta_y|G_{yx}|^2}
     =\frac{\eta}{\im G_{xx}}\sum_y\wt\eta_y|G_{yx}|^2h_y, \quad x\in \ZL,
\]
where the second equality follows from Ward's identity. This weighted mean is the unique minimizer in \eqref{eq:positive-family-energy} with $f$ replaced by $h$. With $g_x=G\mathbf e_x$, set
\[
 (v_x(f))_i:=(h_i-c_x)(g_x)_i,\qquad q_x:=\sqrt{\eta/2}\,g_x .
\]
Since $\wt\eta_i$ and $\im G_{xx}$ are bounded below by positive constants, \eqref{eq:positive-family-energy} gives $\|v_x(f)\|_2^2\le C\langle h,T_xh\rangle$ for each $x$. Applying \eqref{gn:eq:positive-families} and using $\langle h,\cD h\rangle=\|f\|_2^2$, we obtain
\begin{equation}
 \max_x\|v_x(f)\|_2^2\le C\|f\|_2^2,\qquad
 \sum_x\|v_x(f)\|_2^2\le C\eta^{-1}\|f\|_2^2 .
\label{eq:vxf-bound}   
\end{equation}
Using Ward's identity, $\sum_xq_xq_x^*=(\eta/2)GG^*$, and $\|G\|\le C/\eta$, we obtain
\begin{equation}
      \max_x\|q_x\|_2\le C, \qquad \normB{\sum_xq_xq_x^*}\le C/\eta.
 \label{eq:qxf-bound}   
\end{equation}
For the rank-one perturbation in \eqref{eq:def-Rx}, define
\begin{equation}
 V_x(f):=v_x(f)q_x^\top-q_xv_x(f)^\top,\qquad
 (V_x(f))_{ij}=\sqrt{\eta/2}\,(h_i-h_j)(g_x)_i(g_x)_j .
\label{eq:define-Vxf}    
\end{equation}
Then $\|V_x(f)\|_{\rm HS}\le 2\|q_x\|_2\|v_x(f)\|_2\le C\|f\|_2$. For any matrix $Y$, we have 
\begin{equation}
 |\Tr(Y^*V_x(f))|
 \le \|(Y-Y^\top)\bar q_x\|_2\,\|v_x(f)\|_2.
\label{eq:Vxf-bound1}   
\end{equation}

We now use these estimates to complete the proof. Write $\gamma_x(\tau)=\tau/(1+\tau G_{xx})$. By the resolvent identity \eqref{eq:resolvent-FR} and the rank-one formula \eqref{eq:def-Rx},
\begin{align*}
 \sqrt{\eta/2}\,[\diag h,R_{+,x}(\tau)]
 &=\sqrt{\eta/2}\,B_{1,x}(\tau)[\diag h,R_x(\tau)]B_{2,x}(\tau) =B_{1,x}(\tau)\bigl(Z_f-\gamma_x(\tau)V_x(f)\bigr)B_{2,x}(\tau).
\end{align*}
Set $\mathcal C_x=\cD^{-1/2}\cD_x(\tau)\cD^{-1/2}$. Substituting this identity into \eqref{eq:weight-Lab} gives, for $f_1,f_2\in\one^\perp$,
\[
 \langle f_1,\mathcal C_x f_2\rangle
 =\left\langle Z_{f_1}-\gamma_x(\bar\tau)V_x(f_1),\,
 \mathcal M_x\bigl(Z_{f_2}-\gamma_x(\tau)V_x(f_2)\bigr)\right\rangle ,
\]
where $\avg{\cdot,\cdot}$ denotes the Hilbert--Schmidt inner product, and $\mathcal M_x$ acts on matrices by
\[
 \mathcal M_x Z:=
 \bigl(B_{1,x}(\bar\tau)^*W_x(\tau)B_{1,x}(\tau)\bigr)\,Z\,
 \bigl(B_{2,x}(\tau)W_x(\tau)B_{2,x}(\bar\tau)^*\bigr).
\]
At $\tau=0$, this operator reduces to $\mathcal M Z=WZW$, and
\[
 \langle Z_{f_1},\mathcal M Z_{f_2}\rangle_{\rm HS}
 =\langle \cD^{1/2}f_1,\cD^\dagger\cD^{1/2}f_2\rangle
 =\langle f_1,f_2\rangle .
\]
Write $\Delta\mathcal M_x=\mathcal M_x-\mathcal M$. Expanding the left and right multiplication factors about their values at $\tau=0$ and applying \Cref{claim:family-bounds} and items~(1), (2), and (4) of \Cref{bd:lem:family-operations}, we obtain the family bounds \eqref{bd:eq:family-class} for $(\Delta\mathcal M_x/s)_x$ at scale $\eta^{-1}$. In particular, $\sup_x\|\mathcal M_x\|\le C$.

To prove the family bounds for $(\mathcal C_x-\Id)/s$, it remains to estimate the remainder terms containing $V_x$. For $f_1,f_2\in\one^\perp$, their sum is
\begin{align*}
 \mathcal E_x(\tau)
 &:=\langle f_1,(\mathcal C_x-\Id)f_2\rangle
    -\langle Z_{f_1},\Delta\mathcal M_x Z_{f_2}\rangle \\
 &=-\overline{\gamma_x(\bar\tau)}\,
       \langle V_x(f_1),\mathcal M_x Z_{f_2}\rangle 
   -\gamma_x(\tau)\,
       \langle Z_{f_1},\mathcal M_x V_x(f_2)\rangle +\overline{\gamma_x(\bar\tau)}\,\gamma_x(\tau)\,
       \langle V_x(f_1),\mathcal M_x V_x(f_2)\rangle .
\end{align*}
In the two terms linear in $V_x$, split $\mathcal M_x=\mathcal M+\Delta\mathcal M_x$. Since $\mathcal M Z_f=WZ_fW$ is skew-symmetric, \eqref{eq:Vxf-bound1} bounds $|\langle\mathcal M Z_{f_1},V_x(f_2)\rangle|$ by
$2\|(\mathcal M Z_{f_1})\bar q_x\|_2\|v_x(f_2)\|_2$, and likewise with $f_1,f_2$ interchanged. For the other contributions, applying Cauchy--Schwarz and using $\|V_x(f)\|_{\rm HS}\le C\|v_x(f)\|_2$ from \eqref{eq:qxf-bound} and \eqref{eq:define-Vxf}, we get 
\begin{equation}\label{eq:remaining-3}
 |\mathcal E_x(\tau)|\le C|\tau|\,p_x(f_1)p_x(f_2),
\end{equation}
where we denote
\[
 p_x(f):=\|v_x(f)\|_2+\|(\mathcal M Z_f)\bar q_x\|_2
       +\|\Delta\mathcal M_x Z_f\|_{\rm HS}+\|\Delta\mathcal M_x^*Z_f\|_{\rm HS}.
\]
By \eqref{eq:vxf-bound}, \eqref{eq:qxf-bound}, the bound $\|Z_f\|_{\rm HS}\le C\|f\|_2$, and the family bounds for $\Delta\mathcal M_x/s$, we have
\begin{equation}\label{eq:pxf-bound}
 \max_x p_x(f)\le C\|f\|_2,\qquad \sum_x p_x(f)^2\le C\eta^{-1}\|f\|_2^2.
\end{equation}

Let $E_x$ be the operator on $\one^\perp$ defined by
$\langle f_1,E_x f_2\rangle=\mathcal E_x(\tau)/s$.
Since $|\tau|\le s$, \eqref{eq:remaining-3} gives
\(
 |\langle f_1,E_x f_2\rangle|\le C p_x(f_1)p_x(f_2).
\)
With the first bound in \eqref{eq:pxf-bound}, we obtain $\max_x\|E_x\|\le C$. For $|a_x|\le1$, Cauchy--Schwarz and the second bound in \eqref{eq:pxf-bound} together give
\[
 \Bigl|\Bigl\langle f_1,\sum_x a_x E_x f_2\Bigr\rangle\Bigr|
 \le C\Bigl(\sum_x p_x(f_1)^2\Bigr)^{1/2}
       \Bigl(\sum_x p_x(f_2)^2\Bigr)^{1/2}
 \le \frac C\eta\|f_1\|_2\|f_2\|_2.
\]
For the two square sums, we repeat the argument following \eqref{bd:eq:signed-loop-form}. That is, we first take the supremum over unit vectors $f_1$ with $f_2=f$, and then over unit vectors $f_2$ with $f_1=f$, to get 
\(
 \|E_x f\|_2+\|E_x^* f\|_2\le C p_x(f).
\)
Squaring and summing over $x$, we obtain
\[
 \sum_x\bigl(\|E_x f\|_2^2+\|E_x^* f\|_2^2\bigr)
 \le C\sum_x p_x(f)^2\le \frac C\eta\|f\|_2^2.
\]
Thus $(E_x)_x$ satisfies \eqref{bd:eq:family-class} at scale $\eta^{-1}$.

Next, let $\mathcal Z$ denote the fixed bounded map $f\mapsto Z_f$. By the definition of $\mathcal E_x(\tau)$, we can write 
\[
 \p{\mathcal C_x-\Id}/{s}
 =\mathcal Z^*\p{\Delta\mathcal M_x/s}\mathcal Z+E_x.
\]
Since $(\Delta\mathcal M_x/s)_x$ satisfies \eqref{bd:eq:family-class}, item~(1) of \Cref{bd:lem:family-operations} gives the same bounds for $((\mathcal C_x-\Id)/s)_x$.
In particular, $\max_x\|\mathcal C_x-\Id\|\le Cs<1/2$, so $\max_x\|\mathcal C_x^{-1}\|\le2$. By \eqref{eq:Linv-continue}, $S_x=\mathcal C_x^{-1}-\Id$ on $\one^\perp$, so we have the identity
\[
 \frac{S_x}{s}
 =-\frac{\mathcal C_x-\Id}{s}
 +\frac{\mathcal C_x-\Id}{s}\,\bigl(s\mathcal C_x^{-1}\bigr)\,\frac{\mathcal C_x-\Id}{s}.
\]
Applying items~(1) and~(2) of \Cref{bd:lem:family-operations}, we obtain the asserted bounds for $(S_x/s)_x$.
\end{proof}

Under the assumptions of \Cref{gn:lem:canonical}, let
\begin{equation}\label{eq:spatial-continue}
 S_{i,x}(\tau):=\mathscr J_i(H+\tau P_x)-\mathscr J_i(H),\qquad i\in\{4,5,6\},
\end{equation}
denote the holomorphic increments of the spatial tests in \eqref{bd:eq:normalized-tests}.

\begin{lemma}\label{bd:lem:spatial-test-increments}
For $0<|\tau|\le r_*$, set $s=|\tau|\log N$. For each $i\in\{4,5,6\}$, the family $\bigl(S_{i,x}(\tau)/s\bigr)_x$ satisfies \eqref{bd:eq:family-class} on $\one^\perp$ at scale $\eta^{-1}$, uniformly in $\tau$.
\end{lemma}
\begin{proof}
For $B\in\{\mathscr A,\mathscr A_\sharp\}$, the upper bounds in \eqref{bd:eq:rough-spatial-test} and \eqref{bd:eq:sharp-spatial-test}, together with the uniform bounds on $\im u$, give $\cD^\dagger\preceq CB$ on $\one^\perp$. Hence
\(
 \|\cD^{-1/2}B^{-1/2}\|^2=\|B^{-1/2}\cD^\dagger B^{-1/2}\|\le C.
\)
By the definition of $S_x(\tau)$ in \eqref{eq:Linv-continue}, we have
\[
 B^{-1/2}\bigl(\cD_x(\tau)^\dagger-\cD^\dagger\bigr)B^{-1/2}
 =B^{-1/2}\cD^{-1/2}S_x(\tau)\cD^{-1/2}B^{-1/2}.
\]
The factors on either side of $S_x(\tau)$ are fixed and bounded. Thus, after division by $s$, the LHS satisfies the family bounds of \Cref{bd:lem:spatial-inverse-increment}. For $B=\mathscr A$, the LHS equals $S_{5,x}(\tau)=-S_{4,x}(\tau)$, which proves the assertion for $i=4,5$. For $B=\mathscr A_\sharp$, by \eqref{bd:eq:normalized-tests}, we can write 
\begin{align*}
 S_{6,x}(\tau)
 &=B^{-1/2}\cD^{-1/2}S_x(\tau)\cD^{-1/2}B^{-1/2} -(1+\eta^\nu)B^{-1/2}P_{\one^\perp}
 \bigl(W_x(\tau)^{-2}-W^{-2}\bigr)P_{\one^\perp}B^{-1/2}.
\end{align*}
After division by $s$, the first term satisfies the family bounds by \Cref{bd:lem:spatial-inverse-increment}. For the second term, we apply \Cref{claim:family-bounds} to the weight increment and use $(\im m)^{-2}P_{\one^\perp}\preceq B$ to bound the fixed factors on either side. This proves the assertion for $i=6$.
\end{proof}

\begin{proof}[\bf Proof of \Cref{bd:lem:operators}]
Fix $k\ge1$. For each matrix function $Q$ in the statement, let $E_x^Q(\tau)=Q(H+\tau P_x)-Q(H)$ denote its holomorphic increment, as in \eqref{eq:W-continue}, \eqref{eq:L+continue}, and \eqref{eq:spatial-continue}. For \eqref{eq:norm-inver-Laplacian}, we take $Q(H')=\cD(H)^{1/2}\cD(H')^\dagger\cD(H)^{1/2}$, so that $E_x^Q(\tau)=S_x(\tau)$ in \eqref{eq:Linv-continue} and the two $\cD^{1/2}$ factors are fixed when differentiating.

By \Cref{claim:family-bounds,bd:lem:signed-loop-increment,bd:lem:spatial-inverse-increment,bd:lem:spatial-test-increments}, the family $\bigl(E_x^Q(\tau)/(|\tau|\log N)\bigr)_x$ satisfies \eqref{bd:eq:family-class} at scale $\eta^{-1}$. Since $|\tau|\log N=c_*/\log N\le1$ on $|\tau|=r_*$, we obtain the following bounds uniformly on this circle.
\begin{align*}
 \max_x\|E_x^Q(\tau)\|\le C,\quad
 \sup_{|a_x|\le1}\Bigl\|\sum_x a_xE_x^Q(\tau)\Bigr\|\le C\eta^{-1},\quad
 \Bigl\|\sum_x E_x^Q(\tau)^*E_x^Q(\tau)\Bigr\|
 +\Bigl\|\sum_x E_x^Q(\tau)E_x^Q(\tau)^*\Bigr\|&\le C\eta^{-1}.
\end{align*}
By Cauchy's formula for the increment, we have 
\[
 \partial_x^k Q(H)=\frac{k!}{r_*^k}\int_0^{2\pi}
 e^{-\ii kt}E_x^Q(r_*e^{\ii t})\,\frac{\dd t}{2\pi}.
\]
Applying the triangle inequality to this integral yields
\[
 \max_x\|\partial_x^k Q(H)\|\le C_k r_*^{-k},\qquad
 \sup_{|a_x|\le1}\Bigl\|\sum_x a_x\partial_x^k Q(H)\Bigr\|
 \le C_k r_*^{-k}\eta^{-1}.
\]
To bound the two square sums, fix a unit vector $v$. Applying Jensen's inequality to Cauchy's formula and summing over $x$, we obtain
\[
 \sum_x\|\partial_x^k Q(H)v\|_2^2
 \le \frac{(k!)^2}{r_*^{2k}}\int_0^{2\pi}
     \sum_x\|E_x^Q(r_*e^{\ii t})v\|_2^2\,\frac{\dd t}{2\pi}
 \le C_k r_*^{-2k}\eta^{-1},
\]
where the last inequality follows from the uniform bound on $\|\sum_x E_x^Q(\tau)^*E_x^Q(\tau)\|$ for $|\tau|=r_*$.
Taking adjoints in Cauchy's formula and using the corresponding bound on $\|\sum_x E_x^Q(\tau)E_x^Q(\tau)^*\|$ gives the same estimate for $\sum_x\|(\partial_x^k Q(H))^*v\|_2^2$.
Taking the supremum over $v$, we obtain
\[
 \Bigl\|\sum_x(\partial_x^k Q(H))^*\partial_x^k Q(H)\Bigr\|
 +\Bigl\|\sum_x\partial_x^k Q(H)(\partial_x^k Q(H))^*\Bigr\|
 \le C_k r_*^{-2k}\eta^{-1}.
\]
Since $r_*^{-k}=c_*^{-k}(\log N)^{2k}$, the estimates above together imply that $\bigl((\log N)^{-2k}\partial_x^k Q(H)\bigr)_x$ satisfies \eqref{bd:eq:family-class} at scale $\eta^{-1}$.
\end{proof}

\section{Local law for general disorder}\label{sec:pf-general-local}

We combine the Gaussian estimates of \Cref{cor:general-large-height} with the Green's function comparison of \Cref{bd:prop:zag} at $T=\infty$ to obtain the initial estimates for general disorder.

\begin{lemma}[Initial canonical state]\label{gn:prop:coarse}
In the setting of \Cref{thm:general-local}, take the exponents in \eqref{eq:gen-exponents} and choose $\beta_{\rm cut}$ as in \eqref{gn:eq:coefficient-threshold}. Fix $b_*>0$, a sufficiently small constant $\eta_{\rm c}\in(0,1)$, and a coupling $c_r\lambda\le r\le\lambda$ for a fixed $c_r>0$. Let $z$ be a bulk spectral parameter with $b_*r^2\le\eta:=\im z/\im m_r(z)\le\eta_{\rm c}$. 
For every fixed $D>0$, there exists a constant $C_D>0$ such that, with probability at least $1-N^{-D}$, the Hamiltonian $H=\Delta_0+rV$ admits a canonical state satisfying
\begin{equation}\label{gn:eq:coarse-entry}
 \|G_u-M_r(z)\|_{\max}+\|u-m_r(z)\one\|_\infty
 \le C_D r^\delta\log N.
\end{equation}
On the same event, $H\in\mathcal U(z,r;\mathfrak a_N,c_0,C_0)$ for some $\mathfrak a_N\le\lambda^\nu$ and constants $c_0,C_0>0$.
\end{lemma}
\begin{proof}

Throughout the proof, we choose \(\varepsilon_\lambda>0\) sufficiently small that \eqref{eq:coupling2} holds with \(\lambda\) replaced by any coupling \(r\asymp\lambda\) under consideration. 
Take $\delta_{\rm G}=11/20$, $\nu_{\rm G}=\delta_{\rm G}/7$, and $\eta_0=\eta+r^2$. Choose $0<c_z\le b_*$ sufficiently small. Then $c_zr^2\le\eta\le\eta_{\rm c}$, so \Cref{cor:general-large-height} applies at coupling $r$. Fix $D'>D+10$. For Gaussian $V$, with probability at least $1-N^{-D'}$, the canonical state satisfies
\[
 \|G_u-M_r(z)\|_{\max}+\|u-m_r(z)\one\|_\infty
 \le C_{D'}r\,\eta_0^{(\delta_{\rm G}-1)/2}\sqrt{\log N}\log(2/\eta_0)
 \le C_{D'}r^{\delta_{\rm G}}(\log N)^{3/2}=\oo(r^\delta).
\]
On the same event, \eqref{eq:tests-with-margin} holds, and the spatial bounds \eqref{bd:eq:rough-spatial-test} and \eqref{bd:eq:sharp-spatial-test} hold with exponent $\nu_{\rm G}>\nu$ and positive constants $c_{\rm G},C_{\rm G}$. We choose $0<c_0<c_{\rm G}$ and $C_0>C_{\rm G}$. Then $\mathscr J_2,\ldots,\mathscr J_5$ hold with a fixed positive margin, while the entry budget $\mathfrak a_N=r^\delta$ gives $\mathscr J_1\le-r^\delta/2$ for all sufficiently large $N$.
Finally, combining the definition of $\mathscr J_6$ in \eqref{bd:eq:normalized-tests} with the Gaussian bound \eqref{bd:eq:sharp-spatial-test}, we obtain, on $\one^\perp$,
\begin{align*}
 \mathscr A_\sharp^{1/2}\mathscr J_6\mathscr A_\sharp^{1/2}
 &\preceq -(\eta^\nu-\eta^{\nu_{\rm G}})P_{\one^\perp}\diag(\im u)^{-2}P_{\one^\perp}
 -(C_0-C_{\rm G})\eta\Delta^\dagger \preceq -c\eta^\nu\mathscr A_\sharp.
\end{align*}
The second inequality follows from $\im u_x\asymp\im m\asymp1$, $C_0>C_{\rm G}$, and $\eta^\nu-\eta^{\nu_{\rm G}}\ge \eta^\nu/2$. Conjugating by \smash{$\mathscr A_\sharp^{-1/2}$} gives $\mathscr J_6\preceq-c\eta^\nu P_{\one^\perp}$. Since $\eta^\nu\gtrsim r^{2\nu}\gg r^\delta$, all six tests hold with a common margin $\tau_0=c_*r^\delta$ for sufficiently small $c_*>0$.
Hence the Gaussian Hamiltonian belongs to $\mathcal U_{\tau_0}$ with probability at least $1-N^{-D'}$.
Applying \Cref{bd:prop:zag} with $T=\infty$ yields
\begin{equation}\label{eq:initial-comparison}
 \Pp(H \notin\mathcal U)
 \le\bigl(N^{-D'}+\mathcal E_2\bigr)\sum_{q=0}^{k_0-1}\frac{\mathcal E_1^q}{q!}
                  +\frac{\mathcal E_1^{k_0}}{k_0!}.
\end{equation}
Since $\tau_0\asymp r^\delta$ and $\eta\gtrsim r^2$, the comparison errors satisfy
\begin{align}
 \mathcal E_1&\le C_{p,k_0}(\log N)^{C_p} r^{3(1-\delta)}\eta^{-1-3\delta}  \le C_{p,k_0}(\log N)^{C_p}r^{1-9\delta},
       \label{gn:eq:coarse-B}\\
 \mathcal E_2&\le C_{\mu,p,k_0,K}N
       (\log N)^{C_p}
       \bigl[r^{(1-3\delta)(p+3)}+N^{-\beta_{\rm cut}K}\bigr].
       \label{gn:eq:coarse-E}
\end{align}
By \eqref{eq:gen-exponents}, both $1-3\delta$ and $1-9\delta$ are positive. Since $r\asymp\lambda\le N^{-\varepsilon_\lambda}$, we may choose $p,K$ sufficiently large and take $k_0$ such that $k_0\varepsilon_\lambda(1-9\delta)>D+2$, ensuring that the RHS of \eqref{eq:initial-comparison} is at most $N^{-D}$. This concludes the proof.
\end{proof}

Fix a bulk target $z_*=E_*+\ii\eta_*$ with $\eta_*\ge N^{-1+\fd}$. Write $m_*=m_\lambda(z_*)$, and assume that $\eta_1:=\eta_*/\im m_*\le\lambda^2/2$. We use the flow of \Cref{def_flow} with a modification of the dyadic schedule in \eqref{eq:def-tj}. We choose the heights backward from the target so that every frozen interval is a full step.\footnote{A full zig step gives the fixed margins in the canonical tests needed for the subsequent zag; see, for example, \eqref{eq:tracking2}. In the Gaussian proof, we do not have this issue because the endpoint at $t=1$ requires no further Green's function comparison.}
More precisely, with $\eta_0=\eta_1+\lambda^2$, define 
\begin{equation}\label{bd:eq:schedule}
 J:=\max\{j\ge1:2^{j-1}\eta_1\le\eta_0/2\},\qquad
 \eta_{t_j}:=2^{J-j}\eta_1,\qquad
 t_j:=1-\lambda^{-2}\p{\eta_{t_j}-\eta_1} ,\quad j=1,\ldots,J.
\end{equation}
Then $\eta_0/4<\eta_{t_1}\le\eta_0/2$ and $1/2\le t_1\le t_J=1$. On each frozen interval $[t_j,t_{j+1}]$, $1\le j<J$, the height decreases from $\eta_{t_j}$ to $\eta_{t_{j+1}}=\eta_{t_j}/2$. Along the characteristic, we have
\begin{equation}\label{bd:eq:fixed-comparison}
 z_{t_j}+\lambda^2t_jm_*=z_*+\lambda^2m_*,\qquad
 \eta_{t_j}+\lambda^2t_j=\eta_0 .
\end{equation}
At time $t_j$, let $H^j=\Delta_0+\lambda\sqrt{t_j}\diag V^j$, where the entries of $V^j$ are i.i.d.\ with law $\mu$. On $[t_j,t_{j+1}]$, define
\[
 H_t:=H^j+\lambda\diag\bigl(B(t)-B(t_j)\bigr),\qquad
 \widehat H^{j+1}:=H_{t_{j+1}},
\]
where the $B_x$ are independent standard real Brownian motions whose increments after $t_j$ are independent of $H^j$. The increase in the single-site variance is $\lambda^2(t_{j+1}-t_j)=\eta_{t_{j+1}}$. For an admissible $H^j$ with canonical solution $u_j$, we keep the correction $m_*\boldsymbol\varepsilon=u_j-m_*\one$ fixed on $[t_j,t_{j+1}]$ and set
\[
 Z_t:=z_t\Id+\eta_t m_*\diag\boldsymbol\varepsilon,\qquad
 \mathcal G_t:=(H_t-Z_t)^{-1},\qquad
 \boldsymbol r_t:=\diag\mathcal G_t-u_j .
\]
Thus $\boldsymbol r_{t_j}=0$. At $t_{j+1}$ we reset the correction for $\widehat H^{j+1}$ before comparing its law with that of $H^{j+1}$.

Let $\mathcal U_j:=\mathcal U(z_{t_j},\lambda\sqrt{t_j};\mathfrak a_{N,j},c_j,C_j)$ denote the admissible set defined by \eqref{bd:eq:entry-signed-row-tests}--\eqref{bd:eq:sharp-spatial-test}. Let $c_1,C_1$ be the spatial constants at $t_1$. Fix $\mathfrak C_0>0$ sufficiently large to provide the required comparison margins, and define the parameters recursively for $1\le j<J$ by
\begin{equation}\label{bd:eq:entry-budget}
\begin{aligned}
 \mathfrak a_{N,1}=C_{\mu,D}\lambda^\delta\log N, \quad \mathfrak a_{N,j+1}=\mathfrak a_{N,j}+\mathfrak C_0\eta_{t_j}^\nu,\quad 
 c_{j+1}=(1-\mathfrak C_0\eta_{t_j}^\nu)c_j, \quad  C_{j+1}=(1+\mathfrak C_0\eta_{t_j}^\nu)C_j .
\end{aligned}
\end{equation}
At spectral height $\eta_{t_{j+1}}$, let $\mathcal U_{j+1,\tau_j}$ denote the set of Hamiltonians satisfying the canonical tests for $\mathcal U_{j+1}$ with margin $\tau_j:=c_*\eta_{t_{j+1}}^\nu$, where $c_*>0$ is a sufficiently small constant.

\begin{lemma}[The Brownian zig and endpoint reset]\label{bd:lem:zig}
Fix $1\le j<J$ and run the frozen flow on $[t_j,t_{j+1}]$ from $H^j$. For every fixed $D'>0$ and every admissible initial state $H^j\in\mathcal U_j$, the reset of \Cref{prop:reset} at $t_{j+1}$ yields \smash{$\widehat H^{j+1}\in\mathcal U_{j+1,\tau_j}$} with conditional probability at least $1-N^{-D'}$. Consequently,
$$\Pp(\widehat H^{j+1}\notin\mathcal U_{j+1,\tau_j})\le \Pp(H^j\notin\mathcal U_j)+N^{-D'}. $$ 
\end{lemma}
\begin{proof}

Condition on an admissible initial state $H^j\in\mathcal U_j$ and freeze the correction $m_*\boldsymbol\varepsilon=u_j-m_*\one$ on $[t_j,t_{j+1}]$. The canonical equation gives $\boldsymbol r_{t_j}=0$. Admissibility and the choice of exponents in \eqref{eq:gen-exponents} ensure that the remaining hypotheses of \Cref{prop:interval} hold. Below we work on the good event in \Cref{prop:interval}, which has conditional probability at least $1-N^{-D'}$.

Since $\eta_{t_{j+1}}=\eta_{t_j}/2$, \eqref{eq:reset-sharp-error0} gives $\boldsymbol r'_{t_{j+1}}=0$ and $\mathscr J_2\le-\epsilon_\delta/2$ after the reset. Moreover, by \eqref{eq:tracking2}, \eqref{eq:reset-entry}, and \eqref{eq:reset-sharp-error}, we have 
\[
 \re(\cL^+)'(t_{j+1})\preceq\bigl(3/5+\oo(1)\bigr)\Id.
\]
Thus both $\mathscr J_2$ and $\mathscr J_3$ hold with a fixed margin. 
Using \eqref{eq:scalar-increment}, \eqref{eq:reset-sharp-error}, and the fact that $\delta/2>2\nu$, we bound the increase in $\|\mathcal G-M\|_{\max}$ over the interval, including the reset, by
\[
 C_{D'}\sqrt{\log N}\,\eta_{t_j}^{\delta/2}\log(2/\eta_{t_j})
 =\oo(\eta_{t_j}^\nu).
\]
Similarly, by \eqref{eq:inverse-Lap-reset}, the relative errors in the lower and upper bounds for the inverse weighted Laplacian are at most $C_{D'}\sqrt{\log N}\,\eta_{t_j}^{2\nu}=\oo(\eta_{t_j}^\nu)$.
The changes in $\mathfrak a_{N,j}$, $c_j$, and $C_j$ prescribed by \eqref{bd:eq:entry-budget} therefore lead to a margin of at least $\tau_j$ in the tests $\mathscr J_1$, $\mathscr J_4$, and $\mathscr J_5$, respectively, for sufficiently small $c_*$.

Finally, for $\mathscr J_6$, the interpolation formula \eqref{eq:primitve-Ldag2} and the bound \eqref{bd:eq:sharp-spatial-test} at $t_j$ give
\begin{align*}
 \vartheta_{t_j}(t_{j+1})
 &=\tfrac12\mathscr L^\dagger(t_j)
   +\tfrac12 P_{\one^\perp}\diag(\im u_j)^{-2}P_{\one^\perp} \preceq (1+\tfrac12\eta_{t_j}^{\nu})P_{\one^\perp}\diag(\im u_j)^{-2}P_{\one^\perp}
   +C_j\eta_{t_{j+1}}\Delta^\dagger .
\end{align*}
Let $\wt\boldeta'$ denote the weights after the reset, and evaluate $\mathscr A_\sharp$ at $t_{j+1}$ with spatial constant $C_{j+1}$. By \eqref{eq:input-interpolation}, \eqref{eq:reset-sharp-error}, and \eqref{eq:reset-form}, the flow and reset errors in the form and weights contribute an error $\oo(\eta_{t_j}^\nu)$ after conjugation by \smash{$\mathscr A_\sharp^{-1/2}$}. Thus \eqref{bd:eq:normalized-tests} and \eqref{bd:eq:entry-budget} give
\begin{align*}
 \mathscr A_\sharp^{1/2}\mathscr J_6\mathscr A_\sharp^{1/2}
 &\preceq -(\eta_{t_{j+1}}^\nu-\tfrac12\eta_{t_j}^\nu)
      P_{\one^\perp}\diag(\wt\boldeta')^{-2}P_{\one^\perp}
      -(C_{j+1}-C_j)\eta_{t_{j+1}}\Delta^\dagger
      +\oo(\eta_{t_j}^\nu)\mathscr A_\sharp\\
 &=-\eta_{t_j}^\nu\Bigl[(2^{-\nu}-\tfrac12)
      P_{\one^\perp}\diag(\wt\boldeta')^{-2}P_{\one^\perp}
      +\mathfrak C_0 C_j\eta_{t_{j+1}}\Delta^\dagger\Bigr]
      +\oo(\eta_{t_j}^\nu)\mathscr A_\sharp .
\end{align*}
Since $2^{-\nu}- 2^{-1}>0$, $\wt\eta'_x\asymp\im m_*$, and $C_j\asymp C_{j+1}$, the operator in brackets dominates
$c\mathscr A_\sharp$ on $\one^\perp$ for some fixed $c>0$.  Conjugating by \smash{$\mathscr A_\sharp^{-1/2}$} therefore yields, for sufficiently small $c_*$,
\[
 \mathscr J_6\preceq -(c-\oo(1))\eta_{t_j}^\nu P_{\one^\perp}
 \preceq -c_*\eta_{t_{j+1}}^\nu P_{\one^\perp}
 =-\tau_jP_{\one^\perp}.
\]

In sum, all six tests hold with the required margin, and
$\widehat H^{j+1}\in\mathcal U_{j+1,\tau_j}$ on the conditional event of \Cref{prop:interval}. This concludes the proof.
\end{proof}

In the zag step, we apply \Cref{bd:prop:zag} to transfer the canonical-state estimates from $\widehat H^{j+1}$ to $H^{j+1}$. The proof uses the exponents
\begin{equation}\label{bd:eq:exponent-gaps}
 \begin{aligned}
 \gamma_1&:=\varepsilon_\lambda-(1-\fd)(\nu+\delta),\qquad
 \gamma_2:=\varepsilon_\lambda-3(1-\fd)(\nu+\delta),\qquad 
 \gamma_3:=\tfrac9{10}\varepsilon_\lambda-(1-\fd)(\nu+\delta),
 \end{aligned}
\end{equation}
all of which are positive since \eqref{eq:gen-exponents} gives $(1-\fd)(\nu+\delta)<\varepsilon_\lambda/35$.

\begin{lemma}[The zag step]\label{bd:lem:short-zag}
For every fixed $D'>0$ and all sufficiently large $N$, the following bound holds uniformly over the frozen intervals $[t_j,t_{j+1}]$, $1\le j<J$.
\begin{equation}\label{eq:short-zag-iteration}
 \Pp\bigl(H^{j+1}\notin\mathcal U_{j+1}\bigr)
 \le (1+N^{-\gamma_2/2})\Pp\bigl(\widehat H^{j+1}\notin\mathcal U_{j+1,\tau_j}\bigr)+N^{-D'-1}.
\end{equation}
\end{lemma}
\begin{proof}
Set $T_j:=\log(t_{j+1}/t_j)$. Since $e^{-T_j}=t_j/t_{j+1}$, the Brownian increment on $[t_j,t_{j+1}]$ gives
\[
 \widehat H^{j+1}\stackrel{d}{=}\Delta_0+\lambda\sqrt{t_{j+1}}
 \bigl(e^{-T_j/2}\diag V^j+\sqrt{1-e^{-T_j}}\,g\bigr),
\]
where $g$ is a diagonal matrix of independent standard Gaussian entries, independent of $V^j$. Since $1/2\le t_j<t_{j+1}\le1$ and $\lambda^2(t_{j+1}-t_j)=\eta_{t_{j+1}}$, we have $T_j\le\log 2$ and $T_j\asymp\eta_{t_{j+1}}/\lambda^2$.

At $z_{t_{j+1}}$, we take $r=\lambda\sqrt{t_{j+1}}$, $\eta=\eta_{t_{j+1}}$, $T=T_j$, and $\tau_0=\tau_j=c_*\eta^\nu$, the margin supplied by \Cref{bd:lem:zig}. The endpoints $H_0$ and $H_T$ in \Cref{bd:prop:zag} then have the laws of $H^{j+1}$ and \smash{$\widehat H^{j+1}$}, respectively. Using $r\asymp\lambda\lesssim N^{-\varepsilon_\lambda}$, $\eta\gtrsim N^{-1+\fd}$, and $\beta_{\rm cut}\le\varepsilon_\lambda/10$, we obtain
\begin{equation}\label{bd:eq:cutoff-smallness}
{r}/\p{\tau_0\eta^\delta}\le CN^{-\gamma_1},\qquad
{rN^{\beta_{\rm cut}}}/\p{\tau_0\eta^\delta}\le CN^{-\gamma_3}.
\end{equation}
The second bound verifies the smallness condition in \Cref{bd:prop:zag} for every fixed $C_p$. Substituting $T\le C\eta/r^2$ and $\tau_0=c_*\eta^\nu$ into \eqref{bd:eq:B}, and using $T\le\log 2$ and \eqref{bd:eq:cutoff-smallness} in \eqref{bd:eq:E}, we obtain
\begin{equation}\label{bd:eq:short-costs}
 \begin{aligned}
 \mathcal E_1&\le C(\log N)^{C_p}r\eta^{-3(\nu+\delta)}
                \le C(\log N)^{C_p}N^{-\gamma_2},\qquad
 \mathcal E_2\le C(\log N)^{C_p}
 \bigl(N^{1-(p+3)\gamma_1}+N^{1-\beta_{\rm cut}K}\bigr).
 \end{aligned}
\end{equation}
Choose $p,K,k_0$ so that $(p+3)\gamma_1>D'+2$, $\beta_{\rm cut}K>D'+2$, and $k_0\gamma_2/2>D'+1$. Then \eqref{bd:eq:short-costs} gives $\mathcal E_1\le N^{-3\gamma_2/4}$ and $\mathcal E_2+\mathcal E_1^{k_0}=\oo(N^{-D'-1})$. Applying \eqref{bd:eq:comparison} proves \eqref{eq:short-zag-iteration}.\end{proof}

Starting from the canonical state supplied by \Cref{gn:prop:coarse}, we iterate \Cref{bd:lem:zig,bd:lem:short-zag} to reach the target parameter $z_*$.

\begin{corollary}[Canonical state at the target]\label{bd:lem:terminal}
Fix a bulk target $z_*=E_*+\ii\eta_*$ with $\eta_*\ge N^{-1+\fd}$ and $\eta_1=\eta_*/\im m_*<\lambda^2/2$.
For every fixed $D>0$, the original Hamiltonian $H=\Delta_0+\lambda V$ in \Cref{thm:general-local} belongs to $\mathcal U_J$ at $(z_*,\lambda)$ with probability at least $1-N^{-D}$, with
$\mathfrak a_{N,J}\le C_{\mu,D}\lambda^{2\nu}$ and $c_J,C_J\asymp1$.
\end{corollary}
\begin{proof}
By \eqref{bd:eq:schedule}, $\eta_{t_1}>\eta_0/4\ge\lambda^2t_1/4$ and $\lambda\sqrt{t_1}\asymp\lambda$. Thus \Cref{gn:prop:coarse} at $r=\lambda\sqrt{t_1}$ gives $\Pp(H^1\notin\mathcal U_1)\le N^{-D-2}$. Since $\eta_{t_1}\le\eta_0/2$ and the heights halve at each step,
\[
 \sum_{k=1}^{J-1}\eta_{t_k}^\nu\le\frac{(\eta_0/2)^\nu}{1-2^{-\nu}}\le C\lambda^{2\nu}   .
\]
Using this bound and $\lambda^\delta\log N=\oo(\lambda^{2\nu})$ in \eqref{bd:eq:entry-budget}, we obtain, for $1\le j\le J$,
\begin{equation}\label{bd:eq:budgets-summed}
 \mathfrak a_{N,j}\le\mathfrak a_{N,J}\le C_{\mu,D}\lambda^{2\nu},\qquad
 1-C\lambda^{2\nu}\le {c_j}/{c_1}\le1\le {C_j}/{C_1}\le1+C\lambda^{2\nu}.
\end{equation}
Iterating \Cref{bd:lem:zig} and \eqref{eq:short-zag-iteration} with $D'=D+2$ over the $J-1$ frozen intervals gives
\[
 \Pp(H^J\notin\mathcal U_J)
 \le (1+N^{-\gamma_2/2})^{J-1}
 \bigl(\Pp(H^1\notin\mathcal U_1)+2(J-1)N^{-D-2}\bigr)
 \le N^{-D},
\]
where the last inequality uses $J=\OO(\log N)$. Since $t_J=1$, $H^J$ has the same law as $H$.
\end{proof}

\begin{proof}[\bf Proof of \Cref{thm:general-local}]
Fix $z_*$ in the spectral domain of \eqref{eq:general-local-law}. For $\eta_1<\lambda^2/2$, we apply \Cref{bd:lem:terminal}. For $\lambda^2/2\le\eta_1\le\eta_{\rm c}$, we apply \Cref{gn:prop:coarse} with $r=\lambda$ and $b_*=1/2$.
In both cases,
\[
 \Pp\pa{\|G_u(z_*)-M(z_*)\|_{\max}+\|u-m(z_*)\one\|_\infty
 \le C_{\mu,D}\lambda^{2\nu}} \ge 1-N^{-D-1}.
\]
Taking $m(z_*)\boldsymbol\varepsilon=u-m(z_*)\one$ in \Cref{lem:physical-conversion} gives the same bound for $\|G(z_*)-M(z_*)\|_{\max}$. For $\eta_1>\eta_{\rm c}$, we repeat the argument in \eqref{eq:initial-local}, using $\lambda N^{\beta_{\rm cut}}\le\lambda^{9/10}$ and the fact that for sufficiently large $p$,
\begin{equation}\label{gn:eq:max-tail}
 \Pp\bigl(\max_x|V_x|>N^{\beta_{\rm cut}}\bigr)
 \le N^{1-p\beta_{\rm cut}}\E|V_x|^p\le N^{-D-2}.
\end{equation}
Applying these pointwise bounds with a sufficiently large probability exponent on an $N^{-C}$-net and then interpolating by the resolvent identity and \eqref{eq:scalar-derivatives} proves
\eqref{eq:general-local-law}.
\end{proof}

\section{Bulk universality for general disorder}\label{sec:goe-general}

Fix $0<\gamma<\min\{\varepsilon_\lambda/4,1/100\}$ and set $t_{\rm GOE}=N^{-1+\gamma}$. Since $\lambda^2\ge L^{-1+2\varepsilon_\lambda}\ge N^{-1/d}$, this choice gives $N^{-1}\ll t_{\rm GOE}\ll\lambda^2$. Take the Brownian motions $B(t)=(B_x(t))_x$ from \eqref{MBM} independent of $V$, and let $\lambda_r^2=\lambda^2-t_{\rm GOE}$ denote the residual variance. We evolve the diagonal disorder from $\lambda_r V$ by setting
\begin{equation}\label{eq:ng-slab}
 H(u):=H(\lambda_r,u)=\Delta_0+\lambda_r V+\diag\bigl(B_x(u)\bigr),\qquad 0\le u\le t_{\rm GOE}.
\end{equation}
The key step is to establish fixed-energy GOE statistics for $H(t_{\rm GOE})$. We then transfer these statistics to the original ensemble $H=H(\lambda,0)$ using the local law of \Cref{thm:general-local} and a Green's function comparison argument as in \Cref{part:general}.

\subsection{Overview of the proof}
Fix a bulk energy $E\in[-2d+\kappa,2d-\kappa]$ as in \Cref{thm:goe-general}. 
To study the eigenvalue statistics of $H(\tg)$ around $E$, we condition on $H(\tg-t)$ and consider the independent Brownian increment over the final time interval of length $t$.
Our goal is to reduce the problem to a diagonal matrix plus a small independent GOE perturbation, to which we can apply the fixed-energy universality theorem of Landon, Sosoe, and Yau~\cite{LANDON20191137}. For this purpose, we work in an eigenbasis of $H(\tg-t)$. In this basis, the background is diagonal, while the increment, which is diagonal in the site basis, has jointly Gaussian entries.
We restrict the increment to the span of the background eigenvectors whose eigenvalues lie in a narrow window around $E$.\footnote{Conditional on the background, the full increment in any fixed basis depends linearly on only $N$ independent Gaussian variables, whereas an $N\times N$ GOE matrix has $N(N+1)/2$ independent entries. On the other hand, the block corresponding to a window containing $n\asymp N^\varepsilon$ levels has only $n(n+1)/2$ distinct matrix entries, far fewer than $N$ for the small $\varepsilon>0$ used here.}
We show that, after subtracting a common Gaussian shift from the diagonal, the conditional law of this block is close in total variation to that of a rescaled GOE matrix. Finally, we use the Schur complement to control the effect of the eigenvalues outside the window. Up to an error of $\oo(N^{-1})$ in the eigenvalues near $E$, this coupling contributes only a small correction.

More precisely, we fix a deterministic time $0\le u<t_{\rm GOE}$ and condition on $H(u)$. Let $(\psi_i)$ be an orthonormal eigenbasis of $H(u)$ with corresponding eigenvalues $(\lambda_i)$. For an interval $\mathsf J$ around $E$, set
\begin{equation} 
 I_{\mathsf J}:=\{i:\lambda_i\in\mathsf J\},\qquad
 \mathsf P_{\mathsf J}= \mathsf P_{\mathsf J}(u):=\mathbf1_{\mathsf J}(H(u))
   =\sum_{i\in I_{\mathsf J}}\psi_i\psi_i^\top,\qquad n:=|I_{\mathsf J}|.
\label{eq:PJu}
\end{equation}
For $0<t\le t_{\rm GOE}-u$, write $B_x(u+t)-B_x(u)=\sqrt t\,g_x$, where the $g_x$ are independent standard real Gaussians, independent of $H(u)$. In the eigenbasis $(\psi_i)$, the increment $\Xi:=H(u+t)-H(u)$ has matrix elements
\[
 X_{ij}:=\langle\psi_i,\Xi\psi_j\rangle
   =\sqrt t\sum_x g_x\psi_i(x)\psi_j(x),\qquad i,j\in I_{\mathsf J}.
\]
Conditional on $H(u)$, they are jointly centered Gaussian random variables, with covariance
\begin{equation}
 \E[X_{ij}X_{kl}\mid H(u)]=\frac{t}{N}T_{ijkl},\qquad
 T_{ijkl}:=N\sum_x\psi_i(x)\psi_j(x)\psi_k(x)\psi_l(x).
\label{eq:Tijkl}      
\end{equation}
Since this covariance determines the conditional law of $X$, the comparison reduces to estimating the fourth-order eigenvector overlaps $T_{ijkl}$.
Write $\bar g=N^{-1}\sum_x g_x$. By orthonormality of $(\psi_i)$, we have 
\begin{equation}
 X_{ij}=\sqrt t\,\bar g\,\delta_{ij} + \sqrt t\sum_x(g_x-\bar g)\psi_i(x)\psi_j(x).
\label{eq:comparison-X}
\end{equation}
The first term shifts every eigenvalue by $\sqrt t\,\bar g$. The vector $(g_x-\bar g)_x$ is independent of $\bar g$ because they are jointly Gaussian and $\E[(g_x-\bar g)\bar g]=0$ for every $x$. We retain the same shift in the comparison matrix
\begin{equation}
 Y:=\sqrt t\,\bar g\,\Id+\sqrt{tn/N}\,O_n,
\label{eq:comparison-Y}
\end{equation}
where, conditional on $H(u)$, $O_n$ is a standard GOE matrix independent of $\bar g$, with off-diagonal variance $1/n$ and diagonal variance $2/n$. Since $\E[\bar g^2]=1/N$, the conditional covariance of $Y$ is
\begin{equation}
 \E[Y_{ij}Y_{kl}\mid H(u)]=\frac{t}{N}W_{ijkl},\qquad
 W_{ijkl}:=\delta_{ij}\delta_{kl}+\delta_{ik}\delta_{jl}+\delta_{il}\delta_{jk}.
\label{eq:covariance-Y}
\end{equation}
Here, the first term $\delta_{ij}\delta_{kl}$ comes from the covariance of the shift.

To estimate the covariance difference $(t/N)(T-W)$, let $A$ be a real symmetric positive semidefinite $N\times N$ matrix, set $B=A^{1/2}$, and define
\begin{equation}\label{eq:fourth-A}
 \begin{aligned}
 \mathcal V(A)
 &:=\sum_{i,j,k,l}\pB{N\sum_x B_{xi}B_{xj}B_{xk}B_{xl}
       -A_{ij}A_{kl}-A_{ik}A_{jl}-A_{il}A_{jk}}^2\\
 &=N^2\sum_{x,y}(A_{xy})^4-6N\sum_x\bigl((A^2)_{xx}\bigr)^2
       +3\bigl(\Tr(A^2)\bigr)^2+6\Tr(A^4).
 \end{aligned}
\end{equation}
To obtain the second line, we expand the square and sum over $i,j,k,l$. Squaring the term quartic in $B$ gives \smash{$N^2\sum_{x,y}(A_{xy})^4$} by $BB^\top=A$. Since $BAB^\top=A^2$, each cross term between the quartic term in $B$ and a quadratic term in $A$ contributes $-2N\sum_x((A^2)_{xx})^2$. The squares of these three terms each give $(\Tr(A^2))^2$, and their three cross terms each give $2\Tr(A^4)$. If $P$ is a real orthogonal projection of rank $n$, then $P^2=P$ and $\Tr P=n$, so
\begin{equation}\label{eq:fourth-P}
 \mathcal V(P)=N^2\sum_{x,y}(P_{xy})^4-6N\sum_x (P_{xx})^2+3n^2+6n.
\end{equation}
For the spectral projection $P=\mathsf P_{\mathsf J}$, this gives the squared covariance error in the normalization of $T$ and $W$,
\begin{equation}\label{eq:goe-projection-error}
 \mathcal V(P)=\sum_{i,j,k,l\in I_{\mathsf J}}|T_{ijkl}-W_{ijkl}|^2.
\end{equation}
To verify the identity, expand the square and use $P_{xy}=\sum_{i\in I_{\mathsf J}}\psi_i(x)\psi_i(y)$. Summing over $i,j,k,l\in I_{\mathsf J}$ gives
\[
 \sum T_{ijkl}^2=N^2\sum_{x,y}P_{xy}^4,\quad
 \sum T_{ijkl}W_{ij kl}
 =3N\sum_x\pB{\sum_{i\in I_{\mathsf J}}\psi_i(x)^2}^2=3N\sum_xP_{xx}^2 ,\quad \sum W_{ijkl}^2=3n^2+6n.
\]
Take $I=[E-\eta_*,E+\eta_*]$ with $\eta_*=N^{-1+\varepsilon}$, and write $G(z)=(H(u)-z\Id)^{-1}$. The spectral theorem gives 
\begin{equation}
      \label{eq:PI-spectral}\mathsf P_I\preceq 2\eta_*\im G(E+\ii\eta_*).
\end{equation} 
Together with \Cref{claim:comparison-Vs} below, this inequality reduces the estimate of $\mathcal V(\mathsf P_I)$ to that of $\mathcal V\bigl(\eta_*\im G(E+\ii\eta_*)\bigr)$. We track this resolvent weight along the Brownian flow and use the resulting covariance estimate, as in the following steps.

\begin{itemize}

\item \emph{Relative covariance estimate.} For $A=\eta_t\im\mathcal G_t$, the first term of $\mathcal V(A)/(N\eta_t)^2$ in \eqref{eq:fourth-A} is the entrywise fourth moment \smash{\( J_4(t)=\eta_t^2\sum_{x,y}((\im\mathcal G_t)_{xy})^4.\)} At the endpoint of the flow, we obtain $J_4(1)\le 3/4+N^{-c}$ for some constant $c>0$ by \eqref{eq:bound-J4} in the proof of \Cref{lem:goe-relative}. The next two terms satisfy
\[
 \frac{-6N\sum_x\bigl((A^2)_{xx}\bigr)^2+3(\Tr A^2)^2}{(N\eta_t)^2}
 =-\frac34+\OO(N^{-c}),
\]
and the last term is $\OO((N\eta_t)^{-1})$. Thus the constant terms cancel in the upper bound for $\mathcal V(A)/(N\eta_t)^2$. Applying \Cref{claim:comparison-Vs} gives $\sqrt{\mathcal V(\mathsf P_I)/(N\eta_*)^2}\le N^{-c'}$ with high probability for some constant $c'>0$, as claimed in \Cref{lem:goe-relative}. Note that \(N\eta_*\) is of the same order as the number of eigenvalues in \(I\). 

\item \emph{Absolute covariance estimate.} Transporting the resolvent weights across scales gives $\E\mathcal V(\mathsf P_{\mathsf J})\le N^{-c}$ for some constant $c>0$ on a narrower window $\mathsf J=[E-h,E+h]$, where $h=N^{-1+\e'}$ for some $0<\e'<\e$ (\Cref{lem:goe-absolute}). Since this bound holds without normalization by $(Nh)^2$, it allows us to compare the conditional Gaussian laws of $(X_{ij})_{i,j\in I_{\mathsf J}}$ and $Y$ in total variation.

\item \emph{Deformed GOE on $\mathsf J$.} At $u=\tg-t$, the Schur complement accounts for the energy levels outside $\mathsf J$ through a scalar shift, up to an error of $\oo(N^{-1})$ in the eigenvalues near $E$ (\Cref{lem:goe-exterior-reduction}). The covariance estimate allows us to couple $X-\sqrt t\,\bar g\,\Id$ and \smash{$\sqrt{tn/N}\,O_n$} so that they agree with probability at least $1-CN^{-c_{\ref{lem:goe-absolute}}/4}$. Then, adding the diagonal matrix of background eigenvalues and restoring the scalar shifts, we get a deformed GOE (\Cref{lem:goe-deformed-window}).

\item \emph{Fixed-energy GOE statistics.} The local law for the resolvent of $H(u)$ shows that the diagonal deformation satisfies the regularity assumption of \cite[Theorem~2.2]{LANDON20191137}. Applying that theorem to the deformed GOE, we obtain the limiting GOE statistics for $H(\tg)$ (\Cref{lem:goe-brownian-endpoint}).

\item \emph{Green's function comparison.}
Finally, we follow the arguments in the proof of \Cref{bd:prop:zag} to show that the expectations of smooth local eigenvalue statistics change by at most $\oo(1)$ (\Cref{lem:goe-product-transfer}). This transfers the GOE correlation limit from $H(\tg)$ to the original ensemble $H=H(\lambda,0)$.
\end{itemize}

\begin{claim}\label{claim:comparison-Vs}
The functional $\mathcal V$ defined in \eqref{eq:fourth-A} is nondecreasing in the Loewner order on real positive semidefinite matrices. More generally, for any two positive semidefinite matrices $A_1,A_2$ and any $c\ge0$,
\begin{equation}\label{eq:goe-weight-comparison}
 A_1\preceq cA_2\quad\Longrightarrow\quad \mathcal V(A_1)\le c^4\mathcal V(A_2).
\end{equation}
\end{claim}
\begin{proof}
For $f_1,f_2,f_3,f_4\in\R^N$, we define the four-linear form $\mathcal Q$ as
 \begin{align}\label{eq:four-linear}
 \mathcal Q(f_1,f_2,f_3,f_4)
 &:=N\sum_x f_1(x)f_2(x)f_3(x)f_4(x)
    -\langle f_1,f_2\rangle\langle f_3,f_4\rangle -\langle f_1,f_3\rangle\langle f_2,f_4\rangle
       -\langle f_1,f_4\rangle\langle f_2,f_3\rangle .
 \end{align}
Let $(\psi_i)$ be an orthonormal eigenbasis of $A$ with corresponding eigenvalues $(a_i)$. Since $A^{1/2}\psi_i=\sqrt{a_i}\,\psi_i$, expressing the squared norm in \eqref{eq:fourth-A} in this basis gives
\begin{equation}
 \mathcal V(A)=\sum_{i,j,k,l}a_i a_j a_k a_l\,
 |\mathcal Q(\psi_i,\psi_j,\psi_k,\psi_l)|^2 .
\label{eq:VA-eigenbasis}    
\end{equation}

Now suppose $A_1\preceq A_2$, and let $(a_i,\psi_i)$ and $(b_i,\phi_i)$ be their respective eigenpairs, with orthonormal eigenbases. For fixed $f_1,f_2,f_3$, the map $f_4\mapsto\mathcal Q(f_1,f_2,f_3,f_4)$ is linear, so it has the form $f_4\mapsto\langle w,f_4\rangle$ for some $w\in\R^N$. The spectral theorem then gives
\[
 \sum_i a_i|\mathcal Q(f_1,f_2,f_3,\psi_i)|^2
 =\langle w,A_1w\rangle
 \le\langle w,A_2w\rangle
 =\sum_i b_i|\mathcal Q(f_1,f_2,f_3,\phi_i)|^2 .
\]
By symmetry, the same inequality holds in each of the four arguments of $\mathcal Q$. Starting from \eqref{eq:VA-eigenbasis} for $A_1$, we replace the weighted sum over $(a_i,\psi_i)$ by the corresponding sum over $(b_i,\phi_i)$ in one argument at a time. Since the weights in the other three arguments are nonnegative, each replacement can only increase the sum. After four replacements, we obtain $\mathcal V(A_1)\le\mathcal V(A_2)$. Applying this inequality to $A_1\preceq cA_2$ and using $\mathcal V(cA_2)=c^4\mathcal V(A_2)$ proves \eqref{eq:goe-weight-comparison}.
\end{proof}

\subsection{Proof of \Cref{thm:goe-general}}

Fix the exponents
\begin{equation}\label{eq:ng-exponents}
 \gamma=\min\left\{\frac{\varepsilon_\lambda}{8},\frac1{200}\right\},\qquad
 \fd=\frac{\gamma}{2},\qquad
 \delta_{\rm in}=\frac{\fd}{80},\qquad
 \nu_{\rm in}=\frac{\delta_{\rm in}}7,\qquad
 \varepsilon_{\max}=\frac{\delta_{\rm in}}4.
\end{equation}
The initial exponents $(\delta_{\rm in},\nu_{\rm in})$ satisfy \eqref{eq:gen-exponents}, so we may use them in \Cref{bd:lem:terminal} to obtain the initial canonical state. We now state the lemmas used in the proof outlined above.

\begin{lemma}[Frozen flow estimates]\label{lem:goe-frozen-input}
Fix $t_{\rm GOE}/2\le u\le t_{\rm GOE}$ and $0<\varepsilon\le\varepsilon_{\max}$, and set $\eta_*=N^{-1+\varepsilon}$. Consider the flow of \Cref{def_flow} with coupling $r=\sqrt{\lambda_r^2+u}$ and target $z_*=E+\ii\eta_*$. At $t_0=\lambda_r^2/r^2$, start the flow from the canonical state of $H(0)$ at $z_{t_0}$. 
By \eqref{eta0}, the normalized spectral height at time $t_0$ is $\eta_{t_0}=\eta_1+u$, where $\eta_1=\eta_*/\im m_r(z_*)$. For each $j\ge0$ with $t_j<1$, define the next endpoint $t_{j+1}$ by
\[
 \eta_{t_{j+1}}=\max\left\{{\eta_{t_j}}/{2},\eta_1\right\},\qquad
 t_{j+1}=1-\frac{\eta_{t_{j+1}}-\eta_1}{r^2}.
\]
At each interior endpoint, we reset the diagonal correction as in \Cref{prop:reset}. Set
\[
 \eta_0=r^2+\eta_1,\qquad \omega=1,\qquad
 \delta_f=5\varepsilon/6,\qquad \nu_f=\delta_f/7.
\]
There exists a constant $\zeta>0$ such that, for every fixed $D>0$, with probability at least $1-N^{-D}$ the estimates of \Cref{prop:interval} hold down to height $\eta_1$ and
\begin{equation}
 \sup_{t_0\le t\le1}\|\mathcal G_t-M_r(z_*)\|_{\max}\le N^{-\zeta}.
\label{eq:Gt-local-GOE}
\end{equation}
\end{lemma}

\begin{proof}
Write $m_*=m_r(z_*)$. Since $r^2t_0=\lambda_r^2$ and $r^2(1-t_0)=u$, the characteristic satisfies
\[
 z_{t_0}=z_*+um_*,\qquad z_{t_0}+\lambda_r^2m_*=z_*+r^2m_*,
 \qquad \eta_{t_0}=\eta_1+u,\qquad \lambda_r^2+\eta_{t_0}=\eta_0.
\]
It follows from \eqref{eq:self} and \eqref{eq:comparison} that $m_{\lambda_r}(z_{t_0})=m_*$ and $M_{\lambda_r}(z_{t_0})=M_r(z_*)$. Under \eqref{eq:ng-exponents}, $\im z_{t_0}\asymp\eta_{t_0}\asymp N^{-1+\gamma}$, so $\im z_{t_0}\ge N^{-1+\fd}$ and $\eta_{t_0}<\lambda_r^2/2$. 
Since $\lambda_r\asymp\lambda$, we may decrease $\varepsilon_\lambda$ slightly, if necessary, so that \eqref{eq:coupling2} holds uniformly for all couplings in $[\lambda_r,\lambda]$ for sufficiently large $N$. As the inequalities in \eqref{eq:gen-exponents} are strict, the exponents $(\delta_{\rm in},\nu_{\rm in})$ chosen in \eqref{eq:ng-exponents} remain admissible. We may thus invoke the local law throughout this range and apply \Cref{bd:lem:terminal} to $H(0)=\Delta_0+\lambda_r V$ at $z_{t_0}$ with exponents $(\delta_{\rm in},\nu_{\rm in})$.
The resulting canonical state has zero residual and satisfies
\[
 \|\mathcal G_{t_0}-M_r(z_*)\|_{\max}\le C_D\lambda_r^{2\nu_{\rm in}}.
\]
Since $\delta_f<\delta_{\rm in}$ and $\nu_f<\nu_{\rm in}$, the admissibility bounds \eqref{bd:eq:entry-signed-row-tests}--\eqref{bd:eq:sharp-spatial-test} for this canonical state imply the initial bounds \eqref{eq:row-input}--\eqref{eq:sharp-input} with $\omega=1$. Condition on this state and run the Brownian flow \eqref{eq:ng-slab}. Since $\eta_t\le\eta_{t_0}\asymp N^{-1+\gamma}$, condition \eqref{eq:interval-smallness} holds uniformly on all frozen intervals. The first inequality in \eqref{eq:cubic-conditions} follows from $\eta_t\ge\eta_1\asymp N^{-1+\varepsilon}$ and
\(
 (1-\varepsilon)(1+\delta_f+\nu_f)
 =(1-\varepsilon)(1+20\varepsilon/21)<1.
\)
The second follows from $1-2(1+\delta_f)/d-\nu_f>0$ for $d\ge3$.

We may therefore apply \Cref{prop:interval} iteratively on the frozen intervals. At each interior endpoint, the reset restores the initial bounds required for the next interval, as in \Cref{bd:lem:zig}. With $D$ replaced by $D+2$, \Cref{bd:lem:terminal} bounds the probability that the initial state is inadmissible by $N^{-D-2}$, and \Cref{prop:interval} gives the same bound on the conditional probability of failure on each interval.
Taking a union bound over the $\OO(\log N)$ steps, we get an event of probability at least $1-N^{-D}$ on which all the estimates hold.

On this good event, let $u_j$ be the canonical vector frozen on $[t_j,t_{j+1}]$. Since $\eta_t\asymp\eta_{t_j}$, \eqref{eq:scalar-increment} gives
\begin{equation}\label{eq:goe-frozen-residual}
 \|\boldsymbol r_t\|_\infty+\|\mathcal G_t-\mathcal G_{t_j}\|_{\max}
 \le C_D\,\eta_t^{\delta_f/2}\sqrt{\log N},
 \qquad \boldsymbol r_t=\diag\mathcal G_t-u_j.
\end{equation}
At each interior endpoint $t_{j+1}$, let $\mathcal G'_{t_{j+1}}$ denote the resolvent after the reset. Since $\eta_{t_{j+1}}=\eta_{t_j}/2$, \eqref{eq:self-update} and \eqref{eq:reset-sharp-error} yield
\begin{equation}\label{eq:goe-reset-increment}
 \|u_{j+1}-u_j\|_\infty+\|\mathcal G'_{t_{j+1}}-\mathcal G_{t_{j+1}}\|_{\max}
 \le C_D\,\eta_{t_{j+1}}^{\delta_f/2}(\log N)^{3/2}.
\end{equation}
Adding the interval and reset increments to the initial error and summing over the dyadic heights, we obtain
\begin{align*}
 \sup_{t_0\le t\le1}\|\mathcal G_t-M_r(z_*)\|_{\max}
 &\le C_D\lambda_r^{2\nu_{\rm in}}
     +C_D(\log N)^{3/2}\sum_j\eta_{t_j}^{\delta_f/2} \le C_D\lambda_r^{2\nu_{\rm in}}
     +C_{D,\varepsilon}(\log N)^{3/2}N^{-(1-\gamma)\delta_f/2}.
\end{align*}
By \eqref{eq:coupling2}, the RHS is at most $N^{-\zeta}$ for some constant $\zeta>0$. This proves \eqref{eq:Gt-local-GOE}.
\end{proof}

\begin{lemma}[Relative covariance error]\label{lem:goe-relative}
Let $u,\varepsilon,\eta_*$ be as in \Cref{lem:goe-frozen-input}, and set $I=[E-\eta_*,E+\eta_*]$.
There exists a constant $c_{\ref{lem:goe-relative}}>0$ such that, for every fixed $D>0$ and all sufficiently large $N$,
\begin{equation}
 \Pp\pa{(N\eta_*)^{-2}\mathcal V(\mathsf P_I(u))\le N^{-c_{\ref{lem:goe-relative}}}}\ge 1-N^{-D}.
\label{eq:scale-Vweight}
\end{equation}
For each fixed $0<\varepsilon_-\le\varepsilon_{\max}$, the estimate holds uniformly for deterministic $u\in[t_{\rm GOE}/2,t_{\rm GOE}]$ and $\varepsilon\in[\varepsilon_-,\varepsilon_{\max}]$. The decay exponent $c_{\ref{lem:goe-relative}}$ may depend on $\varepsilon_-$.
\end{lemma}

\begin{lemma}[Absolute covariance error]\label{lem:goe-absolute}
There exist constants $\e_{\ref{lem:goe-absolute}},c_{\ref{lem:goe-absolute}}>0$ such that, with $h=N^{-1+\e_{\ref{lem:goe-absolute}}}$, every deterministic time $u\in[3t_{\rm GOE}/4,t_{\rm GOE}]$ satisfies
\begin{equation}\label{eq:goe-absolute}
 \E\mathcal V(\mathsf P_{[E-h,E+h]}(u))\le N^{-c_{\ref{lem:goe-absolute}}}.
\end{equation}
\end{lemma}

\begin{lemma}[Schur reduction]\label{lem:goe-exterior-reduction}
Let $h=N^{-1+\e_{\ref{lem:goe-absolute}}}$ with $\e_{\ref{lem:goe-absolute}}$ as in \Cref{lem:goe-absolute}.
There exist constants $0<\delta<\e_{\ref{lem:goe-absolute}}/16$ and $\nu>0$ for which the following holds.
Set $t=N^{-1+\delta}$ and write
\[
 H(t_{\rm GOE})=H(t_{\rm GOE}-t)+\Xi,\qquad
 P=\mathbf1_{[E-h,E+h]}(H(t_{\rm GOE}-t)),\qquad Q=\Id-P.
\]
Here $\Xi=\sqrt t\,g$, where $g$ is a diagonal matrix of independent standard Gaussians, independent of $H(t_{\rm GOE}-t)$ as in \Cref{bd:prop:zag}. Let $\mathcal H_P$ and $\mathcal H_Q$ be the restrictions of $H(t_{\rm GOE}-t)$ to the ranges of $P$ and $Q$, respectively. On the range of $P$, define
\[
 A_P:=\mathcal H_P+P\Xi P-t\re m_{\sqrt{\lambda^2-t}}(E+\ii0)P,
\]
where $m_{\sqrt{\lambda^2-t}}$ is defined by \eqref{eq:self} with $\lambda^2$ replaced by $\lambda^2-t$. For a Hermitian matrix $A$, let $n_A(E')$ count its eigenvalues strictly below $E'$, with multiplicity.
For every fixed $K>0$, with high probability the bounds
\begin{equation}\label{eq:goe-schur-counts}
 n_{A_P}(E'-N^{-1-\nu})
 \le n_{H(t_{\rm GOE})}(E')-n_{\mathcal H_Q}(E)
 \le n_{A_P}(E'+N^{-1-\nu})
\end{equation}
hold simultaneously for all real $E'$ with $|E'-E|\le K/N$.
\end{lemma}

\begin{lemma}[Deformed GOE]\label{lem:goe-deformed-window}
In the setting of \Cref{lem:goe-exterior-reduction}, let $n=\operatorname{rank}P$, let $(\lambda_i)_{|\lambda_i-E|\le h}$ be the eigenvalues of $H(t_{\rm GOE}-t)$ in $[E-h,E+h]$, and set $\bar g=N^{-1}\sum_x g_x$.
With probability at least $1-CN^{-c_{\ref{lem:goe-absolute}}/2}$ over the law of $H(t_{\rm GOE}-t)$, the following coupling is available. Conditional on $H(t_{\rm GOE}-t)$ and $\bar g$, one can couple $A_P$ with a matrix $O_n$ whose conditional law is the standard $n\times n$ GOE, with off-diagonal variance $1/n$ and diagonal variance $2/n$.
In the eigenbasis of $H(t_{\rm GOE}-t)$ on the range of $P$, the identity
\begin{equation}\label{eq:goe-deformed-window}
 \frac{A_P-E P}{h}
 =\diag\!\left(\frac{\lambda_i-E}{h}\right)_{|\lambda_i-E|\le h}
  +\sqrt T\,O_n-v\Id
\end{equation}
holds with conditional probability at least $1-CN^{-c_{\ref{lem:goe-absolute}}/4}$, where
\[
 T=\frac{tn}{Nh^2},\qquad
 v=\frac{t\re m_{\sqrt{\lambda^2-t}}(E+\ii0)-\sqrt t\,\bar g}{h}.
\]
\end{lemma}

\begin{lemma}[GOE statistics at the Brownian endpoint]\label{lem:goe-brownian-endpoint}
For either choice of $\rho\in\{\rho_d(E),\rho_N'(E)\}$ in \Cref{thm:goe-general}, the limit \eqref{eq:goe-limit} holds for $H(t_{\rm GOE})$. Moreover, for every compact interval $\mathsf J$ and every integer $k\ge1$, there exists a constant $C_{\mathsf J,k}>0$ such that 
\begin{equation}      
 \E\!\left[\bigl(\#\{i:N\rho(\lambda_i(H(t_{\rm GOE}))-E)\in\mathsf J\}\bigr)^k\right]
 \le C_{\mathsf J,k}.
\label{eq:moment-Nrho}
\end{equation}
\end{lemma}

To compare the Brownian endpoint with the original Hamiltonian, we use the OU interpolation $H_s$ from \eqref{eq:disorder-interpolation} at coupling $\lambda$. Then $H_0$ has the desired matrix law $H$, and at $T=-\log(1-t_{\rm GOE}/\lambda^2)$, $H_T$ has the same law as $H(t_{\rm GOE})$.

\begin{lemma}[Green's function comparison]\label{lem:goe-product-transfer}
Fix $\rho\in\{\rho_d(E),\rho_N'(E)\}$ as in \Cref{thm:goe-general}. For a real symmetric matrix $B$ with eigenvalues $\lambda_i(B)$, set
$L_f(B):=\sum_i f\bigl(N\rho(\lambda_i(B)-E)\bigr)$.
For every fixed integer $k\ge1$ and $f_1,\ldots,f_k\in C_c^\infty(\R)$, we have
\[
 \left|\E\prod_{j=1}^k L_{f_j}(H_0)-\E\prod_{j=1}^k L_{f_j}(H_T)\right|=\oo(1).
\]
\end{lemma}

We now combine \Cref{lem:goe-brownian-endpoint,lem:goe-product-transfer} to prove \Cref{thm:goe-general}.
\begin{proof}[\bf Proof of \Cref{thm:goe-general}]
Fix $\rho\in\{\rho_d(E),\rho_N'(E)\}$. Since $H_T$ has the same law as $H(t_{\rm GOE})$, \Cref{lem:goe-brownian-endpoint} gives \eqref{eq:goe-limit} for $H_T$. To transfer the limit to $H_0$, we first take $O=f_1\otimes\cdots\otimes f_n$ with $f_1,\ldots,f_n\in C_c^\infty(\R)$. The inclusion--exclusion principle over coincident indices gives
\[
 \sum_{i_1,\ldots,i_n}^{\ne}\prod_{a=1}^n f_a\bigl(N\rho(\lambda_{i_a}(B)-E)\bigr)
 =\sum_{\pi}\prod_{\mathcal C\in\pi}
 \Bigl[(-1)^{|\mathcal C|-1}(|\mathcal C|-1)!\,L_{\prod_{a\in\mathcal C}f_a}(B)\Bigr],
\]
where $\pi$ ranges over the partitions of $\{1,\ldots,n\}$ and $\mathcal C$ over the blocks of $\pi$. Each summand on the right is a constant times a product of smooth linear statistics. By \Cref{lem:goe-product-transfer}, its expectations at $H_0$ and $H_T$ differ by $\oo(1)$. 
For a general $O\in C_c^\infty(\R^n)$, fix a compact interval $\mathsf J$ such that $\supp O$ lies in the interior of $\mathsf J^n$. For each $\epsilon>0$, choose a finite linear combination $O_\epsilon$ of the above tensor products such that $\supp O_\epsilon\subset\mathsf J^n$ and $\|O-O_\epsilon\|_\infty\le\epsilon$.
Choose $\chi\in C_c^\infty(\R)$ with $\chi\ge\mathbf1_{\mathsf J}$. Applying \Cref{lem:goe-product-transfer} with $f_1=\cdots=f_n=\chi$ and using \eqref{eq:moment-Nrho} on a compact interval containing $\supp\chi$, we obtain
\begin{equation}     
 \E L_\chi(H_0)^n=\E L_\chi(H_T)^n+\oo(1)\le C_{\chi,n}.
\label{eq:Lchi} 
\end{equation}
For $s\in\{0,T\}$, the number of ordered $n$-tuples contributing to the approximation error is at most $L_\chi(H_s)^n$. Thus replacing $O$ by $O_\epsilon$ in the expected sum in \eqref{eq:goe-limit} changes it by at most $\epsilon\,\E L_\chi(H_s)^n\le C_{\chi,n}\epsilon$.
Applying the preceding comparison to $O_\epsilon$ by linearity and letting $N\to\infty$ followed by $\epsilon\to0$ completes the proof.
\end{proof}

We defer the proofs of \Cref{lem:goe-relative,lem:goe-absolute} to \Cref{sec:goe-covariance-errors}. In the remainder of this section, we prove \Cref{lem:goe-exterior-reduction,lem:goe-deformed-window,lem:goe-brownian-endpoint,lem:goe-product-transfer}.

\subsection{Schur reduction: Proof of \Cref{lem:goe-exterior-reduction}}\label{sec:goe-exterior}

We use the notation of \Cref{lem:goe-exterior-reduction} and write $\mathcal H=H(t_{\rm GOE}-t)$ and $m(z)=m_{\sqrt{\lambda^2-t}}(z)$. Let $t=N^{-1+\delta}$, where $0<\delta<\e_{\ref{lem:goe-absolute}}/16$ will be chosen below. Then we have $t_{\rm GOE}-t\ge 3t_{\rm GOE}/4$. 
We say that $X_N$ is stochastically dominated by $Y_N$, written as $X_N\prec Y_N$, if, for every fixed $\tau>0$ and $D>0$, $\Pp(|X_N|>N^\tau|Y_N|)\le N^{-D}$ for all sufficiently large $N$.

Fix $c>0$ such that $[E-3c,E+3c]$ lies in the bulk. For each site $x$, let $\mu_x(J)=\langle\mathbf e_x,\mathbf1_J(\mathcal H)\mathbf e_x\rangle$ denote the spectral measure of $\mathcal H$ at $x$. 
We claim that for every fixed $\omega>0$, the bound
\begin{equation}\label{eq:mu-x-J}
 \mu_x(J)\le C\bigl(|J|+N^{-1+\omega}\bigr)
\end{equation}
holds with high probability simultaneously for all sites $x$ and all intervals $J\subset[E-2c,E+2c]$. Indeed, set $\eta=N^{-1+\min\{\omega,\varepsilon_{\max}\}}$. By the spectral theorem and the local law from \Cref{lem:goe-frozen-input,lem:physical-conversion}, we have
\(
 \mu_x([E'-\eta,E'+\eta])
 \le 2\eta\,\im[(\mathcal H-E'-\ii\eta)^{-1}]_{xx}
 \le C\eta
\)
with high probability, uniformly in $x$ and $|E'-E|\le 2c$.
Here, the uniformity in $E'$ follows by taking a union bound over an $N^{-3}$-net of $[E-2c,E+2c]$ and using the resolvent identity to interpolate between net points. Then, covering $J$ by at most $1+|J|/(2\eta)$ intervals of length $2\eta$, we can derive \eqref{eq:mu-x-J}.

Fix $K>0$ and let $|E'-E|\le K/N$.
Since $P$ and $Q$ are complementary spectral projections of $\mathcal H$, the block decomposition of $H(t_{\rm GOE})-E'\Id$ with respect to their ranges is
\begin{equation}\label{eq:block-H}
 H(t_{\rm GOE})-E'\Id
 =\begin{pmatrix}
 \mathscr H_P(E') & P\Xi Q\\
 Q\Xi P & \mathscr H_Q(E')
 \end{pmatrix},
\end{equation}
where the interior and exterior blocks are given by
\[
 \mathscr H_P(E'):=\mathcal H_P+P\Xi P-E'P,\qquad
 \mathscr H_Q(E'):=\mathcal H_Q+Q\Xi Q-E'Q.
\]
We then define the weighted matrices 
\begin{equation} 
 Y=|\mathcal H_P-EP|+N^{-1+\e_{\ref{lem:goe-absolute}}/8}P,\qquad
 W_P=Y^{-1/2},\qquad W_Q=|\mathcal H_Q-EQ|^{-1/2},\qquad W=W_P+W_Q.
\label{eq:def-Y}    
\end{equation}
The regularization term makes $Y$ strictly positive on the range of $P$, so that $W_P$ is well defined.
We regard each weighted matrix and its inverse as acting on the corresponding subspace and extend both by zero to its orthogonal complement. On the range of $Q$, the exterior block $\mathscr H_Q(E')$ satisfies
\[
 W_Q\mathscr H_Q(E')W_Q=S_Q+K_Q(E'),\qquad
 S_Q:=\operatorname{sgn}(\mathcal H_Q-EQ),\qquad
 K_Q(E'):=W_Q\Xi W_Q-(E'-E)W_Q^2.
\]

\begin{lemma}
\label{lem:goe-weighted-resolvent}
With high probability, we have
\begin{align}
 \max_x\|W\mathbf e_x\|^2 \le C\log N, \qquad \Tr W_Q^4 &\le {CN}/{h}. \label{eq:goe-weighted-resolvent0}
\end{align}
Moreover, for each fixed $K>0$,
\begin{align}
 \|W\Xi W\| \prec N^{\delta/2-\e_{\ref{lem:goe-absolute}}/16}, \qquad 
 \sup_{|E'-E|\le K/N}\|K_Q(E')\| \prec\sqrt{{t}/{h}}.
 \label{eq:goe-weighted-resolvent}
\end{align}
Finally, with high probability, for every $E'$ satisfying $|E'-E|\le K/N$, $\mathscr H_Q(E')$ is invertible on the range of $Q$ and has exactly $n_{\mathcal H_Q}(E)$ negative eigenvalues. 

\end{lemma}

\begin{proof}

To prove \eqref{eq:goe-weighted-resolvent0}, choose $0<\omega<\e_{\ref{lem:goe-absolute}}/8$ in \eqref{eq:mu-x-J}. Each eigenvector of $\mathcal H$ with eigenvalue $\lambda$ is also an eigenvector of $W^2$. Note that the corresponding eigenvalue of $W^2$ is at most $2/(|\lambda-E|+N^{-1+\e_{\ref{lem:goe-absolute}}/8})$. Hence, by the spectral theorem,
\[
 \|W\mathbf e_x\|^2
 \le 2\int\frac{\mu_x(\dd\lambda)}{|\lambda-E|+N^{-1+\e_{\ref{lem:goe-absolute}}/8}}
 \le C\log N,
\]
where the last inequality follows by applying \eqref{eq:mu-x-J} on dyadic scales starting at $N^{-1+\e_{\ref{lem:goe-absolute}}/8}$. Similarly, starting at scale $h$, we obtain
\[
 \Tr W_Q^4=\sum_x\int_{|\lambda-E|>h}|\lambda-E|^{-2}\,\mu_x(\dd\lambda)
 \le CN\sum_{j\ge0}(2^jh)^{-1}+CN\le CN/h.
\]
In both estimates, the contribution from $|\lambda-E|>c$ is bounded by $C$ per site. Conditional on $\mathcal H$, by \eqref{eq:goe-weighted-resolvent0}, the variance matrix of the Gaussian series $W\Xi W=\sqrt t\sum_x g_x(W\mathbf e_x)(W\mathbf e_x)^\top$ satisfies
\(
 \E[(W\Xi W)^2\mid\mathcal H]=t\sum_x\|W\mathbf e_x\|^2(W\mathbf e_x)(W\mathbf e_x)^\top
 \preceq Ct(\log N)W^2.
\)
The same estimate holds with $W_Q$ in place of $W$.
Using $\|W\|^2\le N^{1-\e_{\ref{lem:goe-absolute}}/8}$ and $\|W_Q\|^2\le h^{-1}$, we deduce from the Gaussian matrix tail bound that
\[
 \|W\Xi W\|\prec\sqrt t\,\|W\|\le N^{\delta/2-\e_{\ref{lem:goe-absolute}}/16},
 \qquad \|W_Q\Xi W_Q\|\prec\sqrt{t/h}.
\]
Together with
\(
 \sup_{|E'-E|\le K/N}\|(E'-E)W_Q^2\|\le  {K}/\p{Nh}\ll\sqrt{t/h},
\)
these estimates prove \eqref{eq:goe-weighted-resolvent}.

Finally, since $t/h=N^{\delta-\e_{\ref{lem:goe-absolute}}}$ is polynomially small, \eqref{eq:goe-weighted-resolvent} implies that \smash{$\sup_{|E'-E|\le K/N}\|K_Q(E')\|\le 1/2$} with high probability. Since $S_Q^2=Q$, the spectrum of $S_Q$ on the range of $Q$ is contained in $\{-1,1\}$. On this event, Weyl's inequality shows that the perturbation $K_Q(E')$ shifts each eigenvalue by at most $1/2$. Hence, $S_Q+K_Q(E')$ is invertible on the range of $Q$ and its inverse has norm at most $2$. Since $W_Q\mathscr H_Q(E')W_Q=S_Q+K_Q(E')$, $\mathscr H_Q(E')$ is also invertible on the range of $Q$ and
\(
 n_{\mathscr H_Q(E')}(0)=n_{S_Q}(0)=n_{\mathcal H_Q}(E).
\)
\end{proof}

On the high-probability event from the proof of \Cref{lem:goe-weighted-resolvent}, the exterior block $\mathscr H_Q(E')$ in \eqref{eq:block-H} is invertible on the range of $Q$ for every $|E'-E|\le K/N$. For each such $E'$, define
\[
 \Sigma(E'):=P\Xi\mathscr H_Q(E')^{-1}\Xi P,\qquad
 S(E'):=\mathcal H_P+P\Xi P-\Sigma(E').
\]
Since we extend $\mathscr H_Q(E')^{-1}$ by zero on the range of $P$,
the Schur complement of $\mathscr H_Q(E')$ is
\[
 \mathscr H_P(E')-P\Xi Q\mathscr H_Q(E')^{-1}Q\Xi P
 =\mathscr H_P(E')-\Sigma(E')=S(E')-E'P.
\]
Applying the Schur complement formula to \eqref{eq:block-H} gives
\begin{equation}\label{eq:Schur-complement}
 O^\top\bigl(H(t_{\rm GOE})-E'\Id\bigr)O
 =\begin{pmatrix}
 S(E')-E'P & 0\\
 0 & \mathscr H_Q(E')
 \end{pmatrix},\qquad
 O:=\begin{pmatrix}
 P & 0\\
 -\mathscr H_Q(E')^{-1}Q\Xi P & Q
 \end{pmatrix}.
\end{equation}
The block-triangular matrix $O$ is invertible since $P$ and $Q$ act as the identity on their respective ranges. Since the congruence in \eqref{eq:Schur-complement} preserves the number of
negative eigenvalues, counting the two blocks separately and applying \Cref{lem:goe-weighted-resolvent}
to the exterior block, we obtain
\begin{equation}\label{eq:goe-schur-inertia}
 n_{H(t_{\rm GOE})}(E')
 =n_{\mathscr H_Q(E')}(0)+n_{S(E')}(E')
 =n_{\mathcal H_Q}(E)+n_{S(E')}(E').
\end{equation}
Thus \eqref{eq:goe-schur-counts} reduces to comparing $S(E')$ and $A_P$ near $E'$. Their difference is
\begin{equation}\label{eq:SE-AP}
 S(E')-A_P=t\re m(E+\ii0)P-\Sigma(E').
\end{equation}
To estimate \eqref{eq:SE-AP}, we first replace the exterior resolvent in $\Sigma(E')$ by the unperturbed resolvent at $E$. Set
\[
 R_Q:=(\mathcal H_Q-EQ)^{-1}=W_Q S_Q W_Q,\qquad
 \Sigma_0:=P\Xi R_Q\Xi P.
\]
Since $S_Q^{-1}=S_Q$ on the range of $Q$, the resolvent identity gives
\[
 \mathscr H_Q(E')^{-1}-R_Q
 =-W_Q(S_Q+K_Q(E'))^{-1}K_Q(E')S_Q W_Q.
\]
On the high-probability event from the proof of \Cref{lem:goe-weighted-resolvent}, $\|(S_Q+K_Q(E'))^{-1}\|\le2$ uniformly in $E'$. Using $W_P\Xi W_Q=P(W\Xi W)Q$ and \eqref{eq:goe-weighted-resolvent}, we obtain
\begin{equation}\label{eq:compare-Sigmas}
 \begin{aligned}
 \sup_{|E'-E|\le K/N}\|W_P(\Sigma(E')-\Sigma_0)W_P\|
 &\le 2\|W\Xi W\|^2\sup_{|E'-E|\le K/N}\|K_Q(E')\| \prec N^{\delta-\e_{\ref{lem:goe-absolute}}/8}\sqrt{\frac t h}
 \le t\sqrt{\frac N h}.
 \end{aligned}
\end{equation}
The last inequality follows from $Nt=N^\delta$ and
$\delta<\e_{\ref{lem:goe-absolute}}/16$.

We next estimate the fluctuation of $\Sigma_0$ about its conditional mean. Write
\[
 \E_{\mathcal H}[\,\cdot\,]:=\E[\,\cdot\mid\mathcal H],\qquad
 u_x:=W_P\mathbf e_x,\qquad
 \mathbf D_Q:=\sum_x(R_Q)_{xx}\mathbf e_x\mathbf e_x^\top .
\]
Given $\mathcal H$, the matrices $P,W_P,R_Q$ are fixed and the $g_x$
are independent standard Gaussians. Thus
\[
 \E_{\mathcal H}\Sigma_0=tP\mathbf D_QP,\qquad
 Z:=W_P(\Sigma_0-\E_{\mathcal H}\Sigma_0)W_P
 =t\sum_{x,y}(g_xg_y-\delta_{xy})(R_Q)_{xy}u_xu_y^\top .
\]
We apply \cite[Theorem~B.1(i)--(ii)]{erdos2013delocalization} to each entry of $Z$. For the terms with $x=y$, we use part~(i) with the standardized variables $(g_x^2-1)/\sqrt2$. For the terms with $x\ne y$, we use part~(ii). These estimates together give
\[
 |Z_{ab}|^2\prec t^2\sum_{x,y}|(R_Q)_{xy}|^2
                 |(u_x)_a|^2 |(u_y)_b|^2 .
\]
A union bound over $a,b$ allows us to sum these estimates. Since
$\|u_x\|\le\|W\mathbf e_x\|$ and $R_Q^2=W_Q^4$,
\eqref{eq:goe-weighted-resolvent0} yields
\[
 \|Z\|^2\le\|Z\|_{\rm HS}^2
 \prec t^2\sum_{x,y}|(R_Q)_{xy}|^2\|u_x\|^2\|u_y\|^2
 \le Ct^2(\log N)^2\Tr W_Q^4
 \le Ct^2(\log N)^2\frac Nh .
\]
Combining this bound with \eqref{eq:compare-Sigmas} gives
\begin{equation}\label{eq:goe-schur-weighted-fluctuation}
 \sup_{|E'-E|\le K/N}\|W_P(\Sigma(E')-\E_{\mathcal H}\Sigma_0)W_P\|
 \prec t\sqrt{N/h}=N^{\delta-\e_{\ref{lem:goe-absolute}}/2}.
\end{equation}
In view of \eqref{eq:compare-Sigmas} and \eqref{eq:goe-schur-weighted-fluctuation}, estimating the difference in \eqref{eq:SE-AP} now reduces to comparing the conditional mean $\E_{\mathcal H}\Sigma_0$ with $t\re m(E+\ii0)P$.

\begin{lemma}\label{lem:goe-conditional-mean}
There exists a constant $\beta>0$ such that with high probability,
\[
 \bigl\|\E_{\mathcal H}\Sigma_0-t\re m(E+\ii0)P\bigr\|\le t\max_x\bigl|(R_Q)_{xx}-\re m(E+\ii0)\bigr|\le tN^{-\beta}.
\]
\end{lemma}
\begin{proof}
The first inequality follows from $\E_{\mathcal H}\Sigma_0=tP\mathbf D_QP$ and the fact that $P$ is an orthogonal projection.
To prove the second inequality, we compare the sharp spectral cutoff in $R_Q$ with the Poisson regularization of the resolvent at height $h$. 
By the spectral theorem,
\begin{equation}
 (R_Q)_{xx}-\re[(\mathcal H-E-\ii h)^{-1}]_{xx}
 =\int \mathsf{k}_h(v-E)\,\mu_x(\dd v),\qquad \mathsf{k}_h(y):=\frac{\one_{|y|>h}}{y}-\frac{y}{y^2+h^2}.
\label{eq:diff-R-Q}  
\end{equation}
The kernel $\mathsf{k}_h$ is odd and equals $h^2/[y(y^2+h^2)]$ for $|y|>h$. Using the scaling relation $\mathsf{k}_h(y)=h^{-1}\mathsf{k}_1(y/h)$, we obtain
\begin{equation}
 \|\mathsf{k}_h\|_1+h\|\mathsf{k}_h\|_2^2+h\|\mathsf{k}_h\|_\infty
 +h^{-1}\int|y\mathsf{k}_h(y)|\,\dd y\le C.
\label{eq:kh-basic-bounds}   
\end{equation}

For $a>0$, let $p_a(y)=a/[\pi(y^2+a^2)]$ denote the Poisson kernel. To control the error from smoothing $\mu_x$ at height $N^{-1+\e_{\ref{lem:goe-absolute}}/2}$, we first prove that, with high probability, uniformly in $x$ and $|y|\le c$,
\begin{equation}\label{eq:kh-difference}
 \int|\mathsf{k}_h(v-E-y)-\mathsf{k}_h(v-E)|\,\mu_x(\dd v)
 \le Ch^{-1}\bigl(|y|+N^{-1+\e_{\ref{lem:goe-absolute}}/2}\bigr)+Ch^2.
\end{equation}
Let $\nu_h$ denote the total variation measure of $\mathsf{k}_h$. Since $\mathsf{k}_h$ has a jump of size $1/h$ at each of $\pm h$, we have
\[
 \nu_h(\dd u)=|\mathsf{k}_h'(u)|\,\dd u
       +h^{-1}(\delta_{-h}+\delta_h)(\dd u),\qquad
 \nu_h(\R)\asymp h^{-1}.
\]
The absolute difference in \eqref{eq:kh-difference} is bounded by the $\nu_h$-measure of the closed interval with endpoints $v-E-y$ and $v-E$. For fixed $u$, this interval contains $u$ precisely when $v$ lies between $E+u$ and $E+u+y$. Thus, on restricting to $|v-E|\le2c$, the corresponding interval for $v$ is
\[
 J_y(u):=[E-2c,E+2c]\cap[E+u+\min\{0,y\},E+u+\max\{0,y\}].
\]
Since $|J_y(u)|\le |y|$, Fubini's theorem and \eqref{eq:mu-x-J} with $\omega=\e_{\ref{lem:goe-absolute}}/2$ give
\begin{align*}
 \int_{|v-E|\le2c}|\mathsf{k}_h(v-E-y)-\mathsf{k}_h(v-E)|\,\mu_x(\dd v)
 &\le\int_{\R}\mu_x(J_y(u))\,\nu_h(\dd u) \le C\bigl(|y|+N^{-1+\e_{\ref{lem:goe-absolute}}/2}\bigr)\nu_h(\R).
\end{align*}
If $|v-E|>2c$ and $|y|\le c$, then both $|v-E-y|$ and $|v-E|$ exceed $c$. Since $|\mathsf{k}_h(u)|\le h^2/|u|^3$ for $|u|\ge c>h$ and $\mu_x(\R)=1$, this region contributes at most $2h^2/c^3$. Together with $\nu_h(\R)\le C/h$, this proves \eqref{eq:kh-difference}.

Set $a=N^{-1+\e_{\ref{lem:goe-absolute}}/2}$ and recall that $m=m_{\sqrt{\lambda^2-t}}$. By \Cref{lem:goe-frozen-input,lem:physical-conversion} and the same $\e$-net argument, the following bound holds with high probability for $\eta\in\{a,h\}$ and some constant $c'>0$:
\begin{equation}\label{eq:local-law-calH}
 \sup_{x,\,|v-E|\le c}
 \bigl|[(\mathcal H-v-\ii\eta)^{-1}]_{xx}-m(v+\ii\eta)\bigr|\le N^{-c'}.
\end{equation}
By the spectral theorem, $(p_\eta*\mu_x)(v)=\pi^{-1}\im[(\mathcal H-v-\ii\eta)^{-1}]_{xx}$. Taking imaginary parts in \eqref{eq:local-law-calH}, we get
\begin{equation}\label{eq:local-law-calH2}
 \sup_{x,\,|v-E|\le c}
 \bigl|(p_\eta*\mu_x)(v)-\pi^{-1}\im m(v+\ii\eta)\bigr|\le CN^{-c'}.
\end{equation}

We first apply \eqref{eq:local-law-calH2} at height $a$. Since $\mathsf{k}_h$ is odd, $\int_{E-c}^{E+c}\mathsf{k}_h(v-E)\,\dd v=0$. We may therefore subtract the constant $\pi^{-1}\im m(E+\ii a)$ from the smoothed density when integrating against $\mathsf{k}_h(v-E)$ on this interval. By \eqref{eq:local-law-calH2} and the derivative bound in \eqref{eq:scalarbounds}, uniformly in $x$ and $|v-E|\le c$,
\begin{align*}
 \left|(p_a*\mu_x)(v)-\pi^{-1}\im m(E+\ii a)\right|
 &\le CN^{-c'}+\pi^{-1}\left|\im m(v+\ii a)-\im m(E+\ii a)\right| \le CN^{-c'}+\frac{C|v-E|}{\sqrt{\lambda^2-t+a}}.
\end{align*}
For $|v-E|>c>h$, we have $|\mathsf{k}_h(v-E)|\le h^2/c^3$. Since $p_a*\mu_x$ has total mass one, this region contributes at most $h^2/c^3$. Using the bounds on $\mathsf{k}_h$ in \eqref{eq:kh-basic-bounds}, we obtain
\begin{equation}\label{eq:int-convolution}
\begin{aligned}
 \left|\int_{\R}\mathsf{k}_h(v-E)(p_a*\mu_x)(v)\,\dd v\right| \le\left|\int_{E-c}^{E+c}\mathsf{k}_h(v-E)
    \bigl[(p_a*\mu_x)(v)-\pi^{-1}\im m(E+\ii a)\bigr]\,\dd v\right|+Ch^2\\
 \le CN^{-c'}\|\mathsf{k}_h\|_1
    +\frac{C}{\sqrt{\lambda^2-t}}\int_{\R}|y\mathsf{k}_h(y)|\,\dd y+Ch^2
 \le C\left(N^{-c'}+\frac{h}{\sqrt{\lambda^2-t}}+h^2\right).
\end{aligned}
\end{equation}
To remove the smoothing, we integrate \eqref{eq:kh-difference} against $p_a(y)$ for $|y|\le c$ and bound the kernel difference by $2\|\mathsf{k}_h\|_\infty\le C/h$ for $|y|>c$. With Fubini's theorem and the symmetry of $p_a$, we obtain 
\begin{align*}
  \left|\int_{\R}\mathsf{k}_h(v-E)\,\mu_x(\dd v)
 -\int_{\R}\mathsf{k}_h(v-E)(p_a*\mu_x)(v)\,\dd v\right| &\le Ch^2+\frac{C}{h}\int_{|y|\le c}(|y|+a)p_a(y)\,\dd y
          +\frac{C}{h}\int_{|y|>c}p_a(y)\,\dd y\\
 &\le C\left(h^2+\frac{a}{h}\log N\right)
 =C\left(h^2+N^{-\e_{\ref{lem:goe-absolute}}/2}\log N\right).
\end{align*}
Finally, we apply \eqref{eq:local-law-calH} at $\eta=h$ and use \eqref{eq:scalarbounds} to bound $|m(E+\ii h)-m(E+\ii0)|\le Ch/\sqrt{\lambda^2-t}$. Combining these estimates with \eqref{eq:diff-R-Q} and \eqref{eq:int-convolution}, we obtain
\[
 \max_x|(R_Q)_{xx}-\re m(E+\ii0)|
 \le C\left[N^{-c'}+N^{-\e_{\ref{lem:goe-absolute}}/2}\log N
 +\frac{h}{\sqrt{\lambda^2-t}}+h^2\right]\le N^{-\beta}
\]
for some constant $\beta>0$ independent of $\delta$, since
$h/\sqrt{\lambda^2-t}\lesssim N^{-1+\e_{\ref{lem:goe-absolute}}+1/(2d)}$.
This proves the claim.
\end{proof}

With $\beta$ as in \Cref{lem:goe-conditional-mean}, fix $0<\delta<\min\{\e_{\ref{lem:goe-absolute}}/16,\beta/2\}$.
For $|E'-E|\le K/N$ and $1\le j\le\operatorname{rank}P$, set
\[
 A_\theta:=(1-\theta)A_P+\theta S(E'),\qquad
 \lambda_\theta:=\lambda_j(A_\theta),\qquad 0\le\theta\le1.
\]
By Weyl's inequality, $\lambda_\theta$ is Lipschitz in $\theta$. For almost every $\theta$, first-order perturbation theory yields a unit vector $u$ such that
\[
 A_\theta u=\lambda_\theta u,\qquad
 \lambda_\theta'=\langle u,(S(E')-A_P)u\rangle.
\]
Applying \Cref{lem:goe-conditional-mean} and \eqref{eq:goe-schur-weighted-fluctuation} to \eqref{eq:SE-AP} and using $W_PY^{1/2}u=u$, we obtain
\[
 |\lambda_\theta'|\prec tN^{-\beta}+t\sqrt{N/h}\,\langle u,Yu\rangle.
\]
It remains to bound $\langle u,Yu\rangle$. We abbreviate
\(\eta_P:=N^{-1+\e_{\ref{lem:goe-absolute}}/8}\) and \(
 J_P:=\operatorname{sgn}(\mathcal H_P-EP).\)
Using the definition of $A_P$ and $\|W_P\|^2\le\eta_P^{-1}$, we deduce from the same estimates and \eqref{eq:goe-weighted-resolvent} that, uniformly in $E'$ and $\theta$,
\begin{align*}
 \|W_P(A_\theta-\mathcal H_P)W_P\|
 &\le \|W\Xi W\|+{Ct}\|W_P\|^2+\|W_P(S(E')-A_P)W_P\|\\
 &\prec \sqrt{\frac{t}{\eta_P}}+\frac{t}{\eta_P}
 +\frac{tN^{-\beta}}{\eta_P}+t\sqrt{\frac Nh}=\oo(1).
\end{align*}
In particular, the LHS is at most $1/2$ with high probability. By \eqref{eq:def-Y}, $J_P$ commutes with $Y$ and satisfies $J_P(\mathcal H_P-EP)=Y-\eta_P P$. On this high-probability event, the eigenvalue equation, the Cauchy--Schwarz inequality, and $\|J_P\|\le1$ give
\begin{align*}
 \langle u,Yu\rangle-\eta_P
 &=\langle J_Pu,(\mathcal H_P-EP)u\rangle =(\lambda_\theta-E)\langle J_Pu,u\rangle
 -\big\langle J_PY^{1/2}u,W_P(A_\theta-\mathcal H_P)W_PY^{1/2}u\big\rangle\\
 &\le |\lambda_\theta-E|+\|W_P(A_\theta-\mathcal H_P)W_P\|\,\|Y^{1/2}u\|^2 \le |\lambda_\theta-E|+\tfrac12\langle u,Yu\rangle.
\end{align*}
Thus, whenever $|\lambda_\theta-E|\le\eta_P$, we have $\langle u,Yu\rangle\le 4\eta_P$ and hence
\[
 |\lambda_\theta'|\prec tN^{-\beta}+\eta_P t\sqrt{N/h}
 =N^{-1+\delta-\beta}+N^{-1+\delta-3\e_{\ref{lem:goe-absolute}}/8}.
\]

Fix $0<\nu<\min\{\beta,3\e_{\ref{lem:goe-absolute}}/8\}-\delta$.
With high probability, simultaneously for all $j$ and all $|E'-E|\le K/N$, we have $|\lambda_\theta'|<N^{-1-\nu}$ for almost every $\theta$ such that $|\lambda_\theta-E|\le\eta_P$.
On this event, suppose that $\lambda_{\theta_*}=E'$ for some $\theta_*\in[0,1]$.
Integrating from $\theta_*$ in either direction up to the first time $|\lambda_\theta-E|=\eta_P$ gives
\[
 |\lambda_\theta-E'|
 =\absbb{\int_{\theta_*}^{\theta}\lambda_s'\dd s}
 < N^{-1-\nu}<\eta_P-K/N.
\]
Thus the boundary is never reached, and taking $\theta=0$ gives $|\lambda_j(A_P)-E'|<N^{-1-\nu}$. It follows by continuity that $\lambda_j(A_P)$ and $\lambda_j(S(E'))$ lie on the same side of $E'$ whenever $|\lambda_j(A_P)-E'|\ge N^{-1-\nu}$. Thus, counting the indices $j$ and applying \eqref{eq:goe-schur-inertia}, we obtain \eqref{eq:goe-schur-counts}.

\subsection{Deformed GOE: Proof of \Cref{lem:goe-deformed-window}}

We choose $\mathsf J=[E-h,E+h]$ and condition on $\mathcal H=H(\tg-t)$. We work on the event $n=\operatorname{rank}P\asymp Nh$, which holds with high probability by the local law, as shown below \eqref{eq:bound-Imm}. We follow the notation of \eqref{eq:PJu}--\eqref{eq:covariance-Y} with $u=\tg-t$.
In the eigenbasis $(\psi_i)_{i\in I_{\mathsf J}}$ of $\mathcal H$ restricted to the range of $P=\mathsf P_{\mathsf J}(\tg-t)$, the matrix of $P\Xi P$ is $X=(X_{ij})_{i,j\in I_{\mathsf J}}$.
By \eqref{eq:comparison-X} and \eqref{eq:comparison-Y}, $X$ and $Y$ share the same scalar shift $\sqrt t\,\bar g\,\Id$, where $\bar g=N^{-1}\sum_x g_x$. Given $\mathcal H$, the vector $(g_x-\bar g)_x$ and the GOE matrix $O_n$ are both independent of $\bar g$. Thus, conditional on $\mathcal H$ and $\bar g$, both $X$ and $Y$ have Gaussian laws with mean $\sqrt t\,\bar g\,\Id$.
Since $\bar g$ has variance $1/N$, conditioning on $\bar g$ removes precisely the term $(t/N)\delta_{ij}\delta_{kl}$ from the covariance of entries $(i,j)$ and $(k,l)$ in each matrix.

By \eqref{eq:Tijkl} and \eqref{eq:covariance-Y}, the normalized conditional covariance matrices $\mathcal C_X$ and $\mathcal C_Y$ have entries
\begin{align*}
 (\mathcal C_X)_{ij,kl}
 &:=\frac Nt\,\operatorname{Cov}(X_{ij},X_{kl}\mid\mathcal H,\bar g)
 =T_{ijkl}-\delta_{ij}\delta_{kl},\\
 (\mathcal C_Y)_{ij,kl}
 &:=\frac Nt\,\operatorname{Cov}(Y_{ij},Y_{kl}\mid\mathcal H,\bar g)
 =W_{ijkl}-\delta_{ij}\delta_{kl}
 =\delta_{ik}\delta_{jl}+\delta_{il}\delta_{jk}.
\end{align*}
For every real symmetric $n\times n$ matrix $B$, we have $(\mathcal C_Y B)_{ij}=B_{ij}+B_{ji}=2B_{ij}$. Hence $\mathcal C_Y=2\Id$ on the space of real symmetric matrices. Since both covariance matrices vanish on skew-symmetric matrices, \eqref{eq:goe-projection-error} gives
\[
 \|\mathcal C_X-\mathcal C_Y\|_{\rm HS}^2
 =\sum_{i,j,k,l\in I_{\mathsf J}}|T_{ijkl}-W_{ijkl}|^2=\mathcal V(P).
\]

By \eqref{eq:goe-absolute} and Markov's inequality,  $\mathcal V(P)\le N^{-c_{\ref{lem:goe-absolute}}/2}$ holds with probability at least $1-CN^{-c_{\ref{lem:goe-absolute}}/2}$ over the choice of $\mathcal H$.
Fix a realization of $\mathcal H$ satisfying both the rank and covariance bounds. Let $1+s_j$, $1\le j\le n(n+1)/2$, be the eigenvalues of $\mathcal C_X/2$ on the space of real symmetric matrices. Then
\[
 \sum_j s_j^2=\bigl\|\mathcal C_X/2-\Id\bigr\|_{\rm HS}^2
 =\tfrac14\|\mathcal C_X-\mathcal C_Y\|_{\rm HS}^2
 =\tfrac14\mathcal V(P),
\]
so $\max_j|s_j|\le 1/2$ for all sufficiently large $N$. 
Let $\mathsf P$ and $\mathsf Q$ denote the conditional laws of $X$ and $Y$, respectively, given $\mathcal H$ and $\bar g$. Since the two Gaussian laws have the same mean, Pinsker's inequality and the formula for their relative entropy yield
\[
 \|\mathsf P-\mathsf Q\|_{\rm TV}^2
 \le \tfrac12 D_{\rm KL}(\mathsf P\Vert\mathsf Q)
 =\tfrac14\sum_j\bigl(s_j-\log(1+s_j)\bigr)
 \le C\sum_j s_j^2\le C N^{-c_{\ref{lem:goe-absolute}}/2}.
\]
Under a maximal coupling of $\mathsf P$ and $\mathsf Q$, we therefore have
\[
 \Pp(X\ne Y\mid\mathcal H,\bar g)
 =\|\mathsf P-\mathsf Q\|_{\rm TV}
 \le CN^{-c_{\ref{lem:goe-absolute}}/4}.
\]
On the event $\{X=Y\}$, substituting \eqref{eq:comparison-Y} into the definition of $A_P$ in \Cref{lem:goe-exterior-reduction} gives, in the same eigenbasis,
\[
 A_P=\diag(\lambda_i)_{i\in I_{\mathsf J}}+\sqrt{tn/N}\,O_n
 +\bigl(\sqrt t\,\bar g-t\re m_{\sqrt{\lambda^2-t}}(E+\ii0)\bigr)\Id.
\]
Subtracting $E\Id$ and dividing by $h$ yields \eqref{eq:goe-deformed-window}.

\subsection{GOE statistics at the Brownian endpoint: Proof of \Cref{lem:goe-brownian-endpoint}}\label{sec:goe-endpoint}

Condition on $H(\tg-t)$ and $\bar g$ as in \Cref{lem:goe-deformed-window}. Let $\lambda_i$ denote the eigenvalues of the background $H(\tg-t)$ and recall that $h=N^{-1+\e_{\ref{lem:goe-absolute}}}$ by \Cref{lem:goe-exterior-reduction}. Set
\begin{equation}
 m_{\rm bg}(z):=\frac1N\sum_i\frac1{\lambda_i-z},\qquad
 I:=\{i:|\lambda_i-E|\le h\},\qquad d_i:=\frac{\lambda_i-E}{h}.
\label{eq:mbg0}
\end{equation}
For the site variables $bV_x+\sqrt{1-b^2}\,g_x$, the moment bounds used in the proof of \Cref{thm:general-local} hold uniformly in $b\in[0,1]$. A standard $\e$-net argument and a union bound therefore yield \eqref{eq:general-local-law} uniformly in $b$. Taking $b=\lambda_r/\sqrt{\lambda^2-t}$ and using \eqref{eq:scalarbounds}, we obtain, for some constant $c_{\rm bg}>0$ and with high probability,
\begin{equation}
 m_{\rm bg}(z)=m_{\sqrt{\lambda^2-t}}(z)+\OO(N^{-c_{\rm bg}}),
 \qquad \im m_{\rm bg}(z)\asymp1
\label{eq:mbg}     
\end{equation}
uniformly for $|\re z-E|\le h$ and $N^{-1+\delta/4}\le\im z\le h$.

We first estimate the contribution of the eigenvalues outside the window. For $|u|\le1/2$ and $i\notin I$, we have $|\lambda_i-E-hu|\ge|\lambda_i-E|/2$. Hence, for $0<y\le1$,
\begin{align}
 0&\le \im m_{\rm bg}(E+h(u+\ii y))-\frac1{Nh}\sum_{i\in I}\frac{y}{(d_i-u)^2+y^2} \notag\\
 &=\frac1N\sum_{i\notin I}\frac{hy}{(\lambda_i-E-hu)^2+h^2y^2}
 \le 8y \im m_{\rm bg}(E+\ii h).\label{eq:sum-not-in-I}
\end{align}
Choosing a sufficiently small constant $y_0>0$ and using the bounds on $\im m_{\rm bg}$ in \eqref{eq:mbg}, we obtain
\begin{equation}\label{eq:bound-Imm}
 c\le \frac1{Nh}\sum_{i\in I}\frac{y}{(d_i-u)^2+y^2}\le C
\end{equation}
uniformly for $|u|\le1/2$ and $N^{-1+\delta/4}/h\le y\le y_0$.
At $u=0$ and $y=y_0$, each summand is comparable to 1 since $|d_i|\le1$ for $i\in I$. Thus $|I|\asymp Nh$. Define $m_I(z):=|I|^{-1}\sum_{i\in I}(d_i-z)^{-1}$. It follows that
\begin{equation}
 \im m_I(u+\ii y)\asymp1,\qquad |u|\le1/2,\quad N^{-1+\delta/4}/h\le y\le10.
\label{eq:mI}     
\end{equation}
Indeed, for $y\le y_0$ this follows from \eqref{eq:bound-Imm} and $|I|\asymp Nh$. For $y_0\le y\le10$, each summand $y/((d_i-u)^2+y^2)$ is comparable to 1.
Set $\tau=\delta/\e_{\ref{lem:goe-absolute}}<1/16$. Since $\bar g$ is Gaussian with variance $N^{-1}$ and $Nt=N^\delta$, we have $\sqrt t\,|\bar g|\le t$ with high probability, and hence $|v|\le Ct/h$ by \eqref{eq:scalarbounds}. Taking $r=|I|^{-1+\tau/3}$, $R=|I|^{-1/8}$, and $\sigma=\tau/5$, we obtain from $|I|\asymp Nh$ that
\[
 hr\asymp N^{-1+\delta/3},\qquad
 r|I|^\sigma\ll T=\frac{t|I|}{Nh^2}\asymp |I|^{-1+\tau}\ll R^2|I|^{-\sigma},
 \qquad |v|\ll R .
\]
Since $hr\gg N^{-1+\delta/4}$ and $|u+v|\le1/2$ for $|u|\le R$, the bound \eqref{eq:mI} gives $\im m_I(u+v+\ii y)\asymp1$ uniformly for $|u|\le R$ and $r\le y\le10$. Thus $\diag(d_i-v)_{i\in I}$ is $(r,R)$-regular in the sense of \cite[Definition~2.1]{LANDON20191137} and has norm at most 2.

Let $m_{\rm fc}$ denote the Stieltjes transform at $0+\ii 0$  of the free convolution of the empirical spectral distribution of $\diag(d_i-v)_{i\in I}$ with the semicircle law of variance $T$. By \cite[Lemma~A.1]{LANDON20191137}, we have
\begin{equation}
 m_{\rm fc}=m_I(v+Tm_{\rm fc}),\qquad \im m_{\rm fc}\asymp1.
\label{bound-mfc}
\end{equation}
By Cauchy--Schwarz and the imaginary part of the self-consistent equation, we have 
\[
 |m_{\rm fc}|^2\le\frac1{|I|}\sum_{i\in I}|d_i-v-Tm_{\rm fc}|^{-2}=\frac1T.
\]
Set $z=E+h(v+Tm_{\rm fc})$. Since $|v|\le Ct/h\asymp T$, we have $|z-E|\le Ch\sqrt T$ and $\im z\asymp hT\asymp t$. In particular, $z$ lies in the domain of \eqref{eq:mbg}. By the definition of $m_I$ and the self-consistent equation,
\[
 \frac{|I|}{Nh}\,m_{\rm fc}
 =\frac1{Nh}\sum_{i\in I}\frac1{d_i-v-Tm_{\rm fc}}
 =\frac1N\sum_{i\in I}\frac1{\lambda_i-z}.
\]
Applying \eqref{eq:sum-not-in-I} with $u=v+T\re m_{\rm fc}$ and $y=T\im m_{\rm fc}$, we obtain
\[
 0\le\im m_{\rm bg}(z)-\frac{|I|}{Nh}\im m_{\rm fc}
 =\frac1N\sum_{i\notin I}\frac{\im z}{|\lambda_i-z|^2}
 \le 8T\im m_{\rm fc}\,\im m_{\rm bg}(E+\ii h)\le CT.
\]
Combining this estimate with the local law \eqref{eq:mbg} and the derivative bound in \eqref{eq:scalarbounds} yields
\begin{align}\label{eq:compare-density}
 \frac{|I|}{Nh}\frac{\im m_{\rm fc}}{\pi}
 &=\frac{\im m_{\rm bg}(z)}{\pi}+\OO(T) =\frac{\im m_{\sqrt{\lambda^2-t}}(E+\ii0)}{\pi}
   +\OO(T+N^{-c_{\rm bg}}+h/\lambda)=\rho+\oo(1).
\end{align}
To justify the last equality for both choices of $\rho$, let $r\in\{\sqrt{\lambda^2-t},\lambda\}$ and set $w=E+r^2m_r(E+\ii0)$. By \eqref{eq:scalarbounds}, $|w-E|\asymp\im w\asymp\lambda^2$, so $L\im w\gtrsim L^{2\varepsilon_\lambda}$. Using \eqref{eq:self} and \Cref{lem:analytic-grid}, then integrating the derivative bound \eqref{freecontinuumbounds} along the segment from $E$ to $w$, we obtain
\[
 m_r(E+\ii0)=m_{0,L}(w)=m_0(w)+\OO_D(N^{-D})=m_0(E+\ii0)+\OO(\lambda).
\]
Thus $\pi^{-1}\im m_{\sqrt{\lambda^2-t}}(E+\ii0)$ differs from both $\rho_d(E)$ and $\rho_N'(E)$ by $\OO(\lambda)$.

Fix $\rho\in\{\rho_d(E),\rho_N'(E)\}$ and $O\in C_c^\infty(\R^k)$. Let $\xi_i$ denote the eigenvalues of the matrix on the RHS of \eqref{eq:goe-deformed-window}. On the event that the background $H(\tg-t)$ and the shift $\bar g$ satisfy the preceding bounds and the coupling in \Cref{lem:goe-deformed-window} is available, define
\[
 Z:=\sum_{i_1,\ldots,i_k}^{\ne} O\!\left((Nh\rho\,\xi_{i_a})_{a=1}^k\right).
\]
Set $Z=0$ otherwise. 
For each realization of the background and shift in this event, \cite[Theorem~2.2]{LANDON20191137} compares the local statistics of the rescaled eigenvalues
\(
 w_i:=\pi^{-1}\p{|I|\im m_{\rm fc}} \xi_i
\)
with those of a $|I|\times |I|$ GOE at energy zero, rescaled by $|I|/\pi$. For each fixed $j$, converting the normalized $j$-point marginals in that theorem to sums over ordered $j$-tuples of distinct indices amounts to multiplying both rescaled integrals by
\(
 {|I|!}/\q{(|I|-j)!\,|I|^j}=1+\oo(1).
\)
Since $|I|\asymp Nh\to\infty$ uniformly on the good event, \cite[Section~2]{bourgade2016fixed} implies that, for each fixed test function in $C_c^\infty(\R^j)$, the rescaled GOE integrals are uniformly bounded and converge to the limit on the RHS of \eqref{eq:goe-limit}.
To pass to the scale $Nh\rho$, we use a smooth cutoff as in the argument leading to \eqref{eq:Lchi}. Fix a compact interval $\mathsf J$ centered at zero such that $\supp O\subset(\tfrac12\mathsf J)^k$, and choose $\chi\in C_c^\infty(\R)$ with $\chi\ge\mathbf1_{\mathsf J}$. By \eqref{eq:compare-density}, we have $|I|\im m_{\rm fc} =(1+\oo(1))\pi Nh\rho.$ 
Thus, both $O((w_{i_a})_{a=1}^k)$ and $O((Nh\rho\,\xi_{i_a})_{a=1}^k)$ vanish unless $w_{i_a}\in\mathsf J$ for every $a$.

Let $N_{\mathsf J}:=\#\{i:w_i\in\mathsf J\}$. For each $1\le j\le 2k$, applying \cite[Theorem~2.2]{LANDON20191137} to $\chi^{\otimes j}$ gives
\[
 \E\!\left[\sum_{i_1,\ldots,i_j}^{\ne}\prod_{a=1}^j\chi(w_{i_a})
 \,\middle|\,H(\tg-t),\bar g\right]\le C_{\chi,j}
\]
uniformly on the good event. The sum is at least $N_{\mathsf J}(N_{\mathsf J}-1)\cdots(N_{\mathsf J}-j+1)$.
This gives $\E[N_{\mathsf J}^{2k}\mid H(\tg-t),\bar g]\le C_{\chi,k}$.
Using $|Z|\le\|O\|_\infty N_{\mathsf J}^k$ on the good event, we get $\E|Z|^2\le C_O$. By \eqref{eq:compare-density} and the mean value theorem, the two summands differ by $\oo(1)$ uniformly over the at most $N_{\mathsf J}^k$ tuples for which either is nonzero. The moment bound therefore implies that changing the scale alters the conditional expectation by $\oo(1)$. Taking the expectation over the background and the shift, we conclude that $\E Z$ converges to the RHS of \eqref{eq:goe-limit}.

Let $\mathcal S_O(H(\tg))$ denote the sum in \eqref{eq:goe-limit} for $H(\tg)$ before taking the expectation. Choose $K>1$ so that $\supp O\subset[-\rho(K-1),\rho(K-1)]^k$. Fix a sufficiently small constant $\theta>0$, set $\eta=N^{-1+\theta}$, and write $G(z)=(H(\tg)-z\Id)^{-1}$. Since $K/N\le\eta$, the local law \eqref{eq:general-local-law} gives, with high probability,
\begin{equation}\label{eq:goe-endpoint-count}
 \#\{i:|\lambda_i(H(\tg))-E|\le K/N\}
 \le 2\sum_i\frac{\eta^2}{(\lambda_i(H(\tg))-E)^2+\eta^2}
 =2\eta\,\im\tr G(E+\ii\eta)
 \le CN^\theta.
\end{equation}
Thus at most $CN^{k\theta}$ tuples contribute to $\mathcal S_O(H(\tg))$ on this event. Using the deterministic bound $|\mathcal S_O(H(\tg))|\le N^k\|O\|_\infty$ on its complement, we obtain $\E|\mathcal S_O(H(\tg))|^2\le C_O N^{2k\theta}$.

We now restrict to the part of the good event used to define $Z$ on which \eqref{eq:goe-endpoint-count}, \eqref{eq:goe-schur-counts}, and \eqref{eq:goe-deformed-window} all hold. By \eqref{eq:goe-deformed-window}, the ordered eigenvalues of $A_P$ are $E+h\xi_i$. Inverting the counting inequalities in \eqref{eq:goe-schur-counts} therefore gives
\[
 \bigl|\lambda_{i+n_{\mathcal H_Q}(E)}(H(\tg))-(E+h\xi_i)\bigr|\le N^{-1-\nu}
\]
whenever either eigenvalue lies within $(K-1)/N$ of $E$. By our choice of $K$, every tuple contributing to either sum thus corresponds to a tuple of eigenvalues of $H(\tg)$ in $[E-K/N,E+K/N]$. There are at most $CN^{k\theta}$ such tuples. After rescaling by $N\rho$, the corresponding coordinates differ by at most $CN^{-\nu}$, so the mean value theorem bounds the difference between the two summands by $C_O N^{-\nu}$.
Moreover, by \Cref{lem:goe-exterior-reduction,lem:goe-deformed-window}, the exceptional event has probability at most $CN^{-c_{\ref{lem:goe-absolute}}/4}$. Applying Cauchy--Schwarz on this event and using the second-moment bounds for $\mathcal S_O(H(\tg))$ and $Z$, we obtain
\begin{equation}\label{eq:comparison-SO}
 \E\bigl|\mathcal S_O(H(\tg))-Z\bigr|
 \le C_O N^{k\theta}\bigl(N^{-\nu}+N^{-c_{\ref{lem:goe-absolute}}/8}\bigr)=\oo(1)
\end{equation}
provided that $k\theta<\min\{\nu,c_{\ref{lem:goe-absolute}}/8\}$. Since $\E Z$ converges to the right-hand side of \eqref{eq:goe-limit}, this proves \eqref{eq:goe-limit} for $H(\tg)$. Finally, for any compact interval $\mathsf J$, we apply this limit to smooth, compactly supported majorants of $\mathbf1_{\mathsf J^j}$ for $1\le j\le k$. As above, this bounds the factorial moments of the rescaled eigenvalue count in $\mathsf J$ through order $k$ and hence its $k$-th moment, proving \eqref{eq:moment-Nrho}.

\subsection{Green's function comparison: Proof of \Cref{lem:goe-product-transfer}}\label{sec:goe-return}

We first derive an OU comparison estimate that we will also use in \Cref{sec:que-general-proof}.
Let $F$ be a smooth observable such that $F$ and its first three derivatives in each diagonal entry are bounded by $N^C$ on all real configurations for some absolute constant $C>0$.
By the OU semigroup property, we may compute $\partial_s\E F(H_s)$ by applying \eqref{eq:OU-generator} to $\E[F(H_s)\mid V]$ as a function of $V$.
As in \eqref{bd:eq:source}, we then use \eqref{bd:eq:peano} in each variable $V_x$ to obtain
\begin{equation}\label{eq:ng-return-source}
 \partial_s\E F(H_s)
 =\lambda^3 e^{-3s/2}\sum_x
 \E\int_\R K_\mu^{(3)}(v)\,\partial_x^3F\bigl(H_s+\lambda e^{-s/2}(v-V_x)P_x\bigr)\dd v.
\end{equation}
Fix $\beta_{\rm cut}>0$ and a deterministic $A_N>0$. Suppose that the bound
\begin{equation}   
 \bigl|\partial_x^3F\bigl(H_s+\lambda e^{-s/2}(v-V_x)P_x\bigr)\bigr|\le A_N
 \qquad\text{for all }x,v\text{ with } |V_x|,|v|\le N^{\beta_{\rm cut}}
\label{eq:control-by-AN}   
\end{equation}
holds with high probability for each deterministic $s\in[0,T]$, with the failure probability bounded uniformly in $s$. 
We verify this bound below using the local law \eqref{eq:general-local-law} for $H_s$. The $\e$-net argument following \eqref{eq:mbg0} gives uniformity in $s\in[0,T]$.
On this event, the contribution from $|V_x|,|v|\le N^{\beta_{\rm cut}}$ to the integral in \eqref{eq:ng-return-source} is at most $C_\mu A_N$ in absolute value by \eqref{bd:eq:kernel-moments}. 
By the global polynomial bound on $\partial_x^3F$ and the moment bounds \eqref{eq:moment-bounds} and \eqref{bd:eq:kernel-moments}, the exceptional event and the two tails contribute $\OO_D(N^{-D})$ in expectation for every fixed $D>0$, as in the proof of \Cref{bd:prop:zag}. 
Integrating \eqref{eq:ng-return-source} over $[0,T]$ and using $T=-\log(1-\tg/\lambda^2)\le 2\tg/\lambda^2$, we obtain
\begin{equation}\label{eq:ou-observable-cost}
 |\E F(H_T)-\E F(H_0)|\le C N\lambda\tg A_N+N^{-D}.
\end{equation}

For $\im z>0$ and fixed $\tau\in\R$, set \( G:=(H_s-z\Id)^{-1}\) and \(R_x:=(H_s+\tau P_x-z\Id)^{-1}.\)
We use the site derivative $\partial_x$ from \eqref{eq:partial-xk-F} and write $|A|:=(A^*A)^{1/2}$ for the absolute value of a matrix $A$. For every integer $j\ge1$, we have
\begin{equation}\label{eq:physical-rank-one}
 (R_x)_{xx}=\frac{G_{xx}}{1+\tau G_{xx}},\qquad
 |\Tr(R_x-G)|\le\frac1{\im z},\qquad
 \Tr|\partial_x^j R_x|=\frac{j!}{\im z}|(R_x)_{xx}|^{j-1}\im(R_x)_{xx}.
\end{equation}
The first identity follows from the Sherman--Morrison formula \eqref{eq:def-Rx}. Taking the trace in the same formula and using Ward's identity, we obtain
\[
 |\Tr(R_x-G)|
 =\frac{|\tau|\,\bigl|\sum_y G_{yx}^2\bigr|}{|1+\tau G_{xx}|}
 \le\frac{|\tau|\,\|G\mathbf e_x\|_2^2}{|1+\tau G_{xx}|}
 =\frac{|\tau|\im G_{xx}}{|1+\tau G_{xx}|\im z}
 \le\frac1{\im z}.
\]
Finally, differentiating at fixed $\tau$ gives
\[
 \partial_x^jR_x=(-1)^j j!\,R_x(P_xR_x)^j
 =(-1)^j j!\,(R_x)_{xx}^{j-1}(R_x\mathbf e_x)(R_x\mathbf e_x)^\top.
\]
The only nonzero singular value of $(R_x\mathbf e_x)(R_x\mathbf e_x)^\top$ is $\|R_x\mathbf e_x\|_2^2$, which is $\im(R_x)_{xx}/\im z$ by Ward's identity. This proves the last identity in \eqref{eq:physical-rank-one}.

We next compare the smoothed statistics at the two endpoints of the OU flow. We use the Poisson kernel $p_h$ defined above \eqref{eq:kh-difference} and choose
\begin{equation}\label{eq:ng-return-powers}
 0<b<\frac{\varepsilon_\lambda-\gamma}{2(k+2)(k+3)},\qquad
 \alpha=(k+1)b,\qquad h=N^{-\alpha}.
\end{equation}
By the spectral theorem,
\begin{equation}\label{eq:ng-smear}
 L_{f,h}(H_s):=L_{p_h*f}(H_s)
 =\frac1{\pi N\rho}\int f(w)\im\Tr G(z_w)\,\dd w,\qquad
 z_w=E+\frac{w+\ii h}{N\rho}.
\end{equation}
Since $p_h$ has unit mass, $|L_{f,h}(H_s)|\le N\|f\|_\infty$. Moreover, $\|G(z_w)\|\le N\rho/h$, so differentiating \eqref{eq:ng-smear} gives global polynomial bounds on the first three site derivatives of $\Phi(H)=\prod_{j=1}^k L_{f_j,h}(H)$.

We need a local law at height $\eta'=N^{-1+b}$. For $z=E'+\ii\eta$ and $z'=E'+\ii\eta'$ with $0<\eta\le\eta'$, we have the inequality $\eta\im G_{xx}(z)\le\eta'\im G_{xx}(z')$. Thus, applying the resolvent identity and Ward's identity, we get
\[
 |G_{xx}(z)-G_{xx}(z')|
 \le (\eta'-\eta)\sqrt{\frac{\im G_{xx}(z)}{\eta}
                          \frac{\im G_{xx}(z')}{\eta'}}
 \le \frac{\eta'-\eta}{\eta}\im G_{xx}(z').
\]
By \eqref{eq:general-local-law} and \eqref{eq:scalarbounds}, we have $\max_x|G_{xx}(z')|\le C$ with high probability, uniformly for $|E'-E|\le\kappa/2$.
In particular, applying it at the spectral parameter $z_w$ gives $\max_x|G_{xx}(z_w)|\le C\eta'/\eta\le CN^{\alpha+b}$ uniformly for $w$ in the supports of the test functions. Now choose $\beta_{\rm cut}>0$ small enough so that $\beta_{\rm cut}+\alpha+b<\varepsilon_\lambda$. For $\tau=\lambda e^{-s/2}(v-V_x)$ with $|V_x|,|v|\le N^{\beta_{\rm cut}}$, we have
$|\tau G_{xx}(z_w)|\le CN^{\beta_{\rm cut}+\alpha+b-\varepsilon_\lambda}=\oo(1)$.
Hence, applying \eqref{eq:physical-rank-one} at $z=z_w$, we obtain 
\[
 |(R_x)_{xx}|+\frac1N|\Tr R_x|\le CN^{\alpha+b},\qquad
 \frac1N|\partial_x^j\Tr R_x|\le C_j N^{\alpha+j(\alpha+b)},\quad 1\le j\le3.
\]
Applying \eqref{eq:ng-smear} at $H_s+\tau P_x$, we obtain
\[
 \big|\partial_x^j L_{f,h}(H_s+\tau P_x)\big|
 \le C_f N^{(j+1)(\alpha+b)},\qquad 0\le j\le3.
\]
Leibniz's rule therefore gives $|\partial_x^3\Phi(H_s+\tau P_x)|\le CN^{(k+3)(\alpha+b)}$. Taking this bound as $A_N$ in \eqref{eq:ou-observable-cost} and using $N\lambda\tg\le N^{\gamma-\varepsilon_\lambda}$ and \eqref{eq:ng-return-powers}, we conclude that
\begin{equation}\label{eq:ng-return-cost}
 |\E\Phi(H_T)-\E\Phi(H_0)|
 \le C N^{\gamma-\varepsilon_\lambda+(k+3)(\alpha+b)}+\oo(1)=\oo(1).
\end{equation}

Finally, we remove the smoothing. For every $f\in C_c^\infty(\R)$ and $0<h\le1$, we have the elementary estimate
\begin{equation}\label{eq:goe-poisson-error}
 |(p_h*f)(w)-f(w)|\le C_f\frac{h}{1+w^2}.
\end{equation}
For $s\in\{0,T\}$, set $w_i=N\rho(\lambda_i(H_s)-E)$. At $z=E+\ii/(N\rho)$, the preceding resolvent estimate gives $\max_x|G_{xx}(z)|\le CN\rho\eta'\le CN^b$ with high probability. This gives
\[
 \sum_i\frac1{1+w_i^2}
 =\frac1{N\rho}\im\Tr G\pa{E+\frac{\ii}{N\rho}}\le CN^b.
\]
Since $f$ is compactly supported, this bound and \eqref{eq:goe-poisson-error} together give 
\[
 |L_f(H_s)|+|L_{f,h}(H_s)|\le C_fN^b,\qquad
 |L_f(H_s)-L_{f,h}(H_s)|\le C_f hN^b.
\]
Telescoping the product on this good event and using the deterministic bound $N\|f\|_\infty$ for each factor on the complementary event, we obtain, for any fixed $D>k$,
\[
 \E\absbb{\prod_{j=1}^k L_{f_j}(H_s)-\Phi(H_s)}
 \le C_D\bigl(hN^{kb}+N^{k-D}\bigr)
 =C_D\bigl(N^{-b}+N^{k-D}\bigr)=\oo(1),
\]
where we used $h=N^{-(k+1)b}$. Applying this estimate at both endpoints and invoking \eqref{eq:ng-return-cost} proves \Cref{lem:goe-product-transfer}.

\section{Estimating the covariance error}\label{sec:goe-covariance-errors}

\subsection{Relative covariance error: Proof of \Cref{lem:goe-relative}}\label{sec:goe-relative}

In the added-variance time $s=r^2(t-t_0)$, the spectral height is $\eta(s)=\eta_{t_0}-s=\eta_t$.
Consider the fourth moments
\[
 I_4:=\Tr\cL^2=\eta_t^2\sum_{x,y}|(\mathcal G_t)_{xy}|^4,\qquad
 J_4:=\eta_t^2\sum_{x,y}\bigl(\im(\mathcal G_t)_{xy}\bigr)^4.
\]
On each frozen interval, applying It\^o's formula as in \eqref{eq:fourth-sde} gives
\begin{align*}
 \dd I_4
 &=\Bigl[-2I_4+4\Tr\cL^3+2\re\Tr\bigl((\cL^+)^2(\cL^+)^*\bigr)
          +\mathcal E_{I_4}\Bigr]{\eta(s)}^{-1}{\dd s}+\dd M_{I_4},\\
 \dd J_4
 &=(-2J_4+\mathcal E_{J_4}){\eta(s)}^{-1}{\dd s}
   +6\eta_t^2\sum_{x,y,y'}\bigl(\im(\mathcal G_t)_{xy}\bigr)^2
       \bigl(\im[(\mathcal G_t)_{xy'}(\mathcal G_t)_{y'y}]\bigr)^2\,\dd s
   +\dd M_{J_4}.
\end{align*}
With $Z(t)=\eta_t\mathcal G_t\diag(\boldsymbol r_t)\mathcal G_t$ as in \eqref{eq:fourth-drift}, the drift errors and martingales are
\begin{align*}
 \mathcal E_{I_4}
 &=4\eta_t^2\sum_{x,y}|(\mathcal G_t)_{xy}|^2
       \re\bigl(\overline{(\mathcal G_t)_{xy}}Z_{xy}(t)\bigr),\qquad 
 \mathcal E_{J_4}
 =4\eta_t^2\sum_{x,y}\bigl(\im(\mathcal G_t)_{xy}\bigr)^3\im Z_{xy}(t),\\
 \dd M_{I_4}
 &=-4\eta_t^2\sum_{x,y,y'}|(\mathcal G_t)_{xy}|^2
       \re\bigl(\overline{(\mathcal G_t)_{xy}}(\mathcal G_t)_{xy'}(\mathcal G_t)_{y'y}\bigr)\,\dd B_{y'}(s),\\
 \dd M_{J_4}
 &=-4\eta_t^2\sum_{x,y,y'}\bigl(\im(\mathcal G_t)_{xy}\bigr)^3
       \im\bigl[(\mathcal G_t)_{xy'}(\mathcal G_t)_{y'y}\bigr]\,\dd B_{y'}(s).
\end{align*}

\begin{lemma}[Drift, martingale, and reset estimates]\label{lem:goe-fourth-estimates}
Suppose the good event of \Cref{lem:goe-frozen-input} holds. On each frozen interval, the drift errors and the quadratic variation rates satisfy
\begin{align}
 |\mathcal E_{I_4}|+|\mathcal E_{J_4}|
 &\le C(N\eta_t)^{1/4}\|\boldsymbol r_t\|_\infty I_4^{3/4},
 \label{eq:goe-fourth-lag}\\
 \frac{\dd}{\dd s}\p{[M_{I_4}]+[M_{J_4}]}
 &\le C\eta_t\sum_{x,y}|(\mathcal G_t)_{xy}|^6
 \le \frac{C}{\eta_t}\bigl(N^{-2\zeta}I_4+N\eta_t^2\eta_0^{-3/8}\bigr),
 \label{eq:goe-fourth-bracket}
\end{align}
where $\zeta>0$ is the exponent in \eqref{eq:Gt-local-GOE}, decreased if necessary. If, in addition, $\|\cL-N^{-1}\one\one^\top\|+\|\cL^+\|\le C N^{-c_{\cL}}$ for some constant $c_{\cL}>0$, then the drifts of $I_4$ and $J_4$ satisfy
\begin{equation}\label{eq:goe-fourth-drifts}
\begin{aligned}
 \eta_t\frac{\dd(I_4-M_{I_4})}{\dd s}
 &=-2I_4+4+\mathcal E_{I_4}+\OO(N^{-c_{\cL}})(1+I_4),\\
 \eta_t\frac{\dd(J_4-M_{J_4})}{\dd s}
 &=-2J_4+\tfrac32+\mathcal E_{J_4}+\OO(N^{-c_{\cL}})(1+I_4).
\end{aligned}
\end{equation}
At each reset, let $\xi$ be the correction vector in \eqref{eq:self-update} and let primes denote the values after the reset. Then
\begin{equation}\label{eq:goe-fourth-root-reset}
 \max\Bigl\{\bigl|(I_4')^{1/4}-I_4^{1/4}\bigr|,
             \bigl|(J_4')^{1/4}-J_4^{1/4}\bigr|\Bigr\}
 \le C(N\eta_t)^{1/4}\|\xi\|_\infty .
\end{equation}
\end{lemma}
\begin{proof}
By Ward's identity, we have $\|Z(t)\|_{\max}\le C\|\boldsymbol r_t\|_\infty$ and $\|Z(t)\|_{\rm HS}^2\le CN\eta_t^{-1}\|\boldsymbol r_t\|_\infty^2$. Applying H\"older's inequality gives \eqref{eq:goe-fourth-lag} since
\[
 |\mathcal E_{I_4}|+|\mathcal E_{J_4}|
 \le C\eta_t^2\Big(\sum_{x,y}|(\mathcal G_t)_{xy}|^4\Big)^{3/4}
    \big(\|Z(t)\|_{\max}^2\|Z(t)\|_{\rm HS}^2\big)^{1/4}.
\]
At a reset, using Minkowski's inequality, we obtain 
\begin{align*}
 \max\Bigl\{\bigl|(I_4')^{1/4}-I_4^{1/4}\bigr|,
             \bigl|(J_4')^{1/4}-J_4^{1/4}\bigr|\Bigr\}
 &\le \eta_t^{1/2}\Bigl(\sum_{x,y}|(\mathcal G_t'-\mathcal G_t)_{xy}|^4\Bigr)^{1/4} \le \eta_t^{1/2}N^{1/4}\max_x\|(\mathcal G_t'-\mathcal G_t)_{x\bullet}\|_4 .
\end{align*}
Inserting \eqref{eq:reset-row} into this bound proves \eqref{eq:goe-fourth-root-reset}. 
In each of $\dd M_{I_4}$ and $\dd M_{J_4}$, the coefficient of $\dd B_{y'}(s)$ is a sum of terms of the form $\eta_t^2(\mathcal G_t A\mathcal G_t)_{y'y'}$ or their complex conjugates, with $|A_{xy}|\le C|(\mathcal G_t)_{xy}|^3$. Using Ward's identity and $\|\mathcal G_t\|_{\max}\le C$, we get $\max_{y'}\|\mathcal G_t\mathbf e_{y'}\|_2^2\le C\eta_t^{-1}$. Then, by symmetry of $\mathcal G_t$, Cauchy--Schwarz, and $\|\mathcal G_t\|\le C/\eta_t$, we have 
\[
 \sum_{y'}|(\mathcal G_t A\mathcal G_t)_{y'y'}|^2
 \le \max_{y'}\|\mathcal G_t\mathbf e_{y'}\|_2^2\,\|A\mathcal G_t\|_{\rm HS}^2
 \le C\eta_t^{-3}\|A\|_{\rm HS}^2.
\]
Summing the squared Brownian coefficients therefore gives the first bound in \eqref{eq:goe-fourth-bracket},
\[
 \frac{\dd}{\dd s}\bigl([M_{I_4}]+[M_{J_4}]\bigr)
 \le C\eta_t^4\eta_t^{-3}\sum_{x,y}|(\mathcal G_t)_{xy}|^6
 =C\eta_t\sum_{x,y}|(\mathcal G_t)_{xy}|^6.
\]
For the second bound, we apply \eqref{eq:strong-free-start} at the initial spectral height $\eta_0=r^2+\eta_1\asymp\lambda^2$. Taking $\delta_0=3/4$ gives
\begin{align*}
 \max_x\sum_y |(M_r(z_*))_{xy}|^4
 &\le \tfrac1{10}\eta_0^{-1+\delta_0}=\tfrac1{10}\eta_0^{-1/4},\quad
 \sum_{x,y}|(M_r(z_*))_{xy}|^6
 \le \sum_x\Bigl(\sum_y |(M_r(z_*))_{xy}|^4\Bigr)^{3/2}
 \le CN\eta_0^{-3/8}.
\end{align*}
For $|(\mathcal G_t)_{xy}|>2C_DN^{-\zeta}$, \eqref{eq:Gt-local-GOE} gives
\(
 |(M_r(z_*))_{xy}|\ge |(\mathcal G_t)_{xy}|-C_DN^{-\zeta}
 \ge \tfrac12|(\mathcal G_t)_{xy}|.
\)
Splitting the sixth moment at this threshold and using the definition of $I_4$, we obtain
\begin{align*}
 \eta_t^2\sum_{x,y}|(\mathcal G_t)_{xy}|^6
 &\le 4C_D^2 N^{-2\zeta}\eta_t^2
       \sum_{|(\mathcal G_t)_{xy}|\le 2C_DN^{-\zeta}}|(\mathcal G_t)_{xy}|^4
       +2^6\eta_t^2\sum_{|(\mathcal G_t)_{xy}|>2C_DN^{-\zeta}}|(M_r(z_*))_{xy}|^6\\
 &\le C N^{-2\zeta}I_4+CN\eta_t^2\eta_0^{-3/8}.
\end{align*}
Dividing it by $\eta_t$ proves the second bound in \eqref{eq:goe-fourth-bracket}.

It remains to prove \eqref{eq:goe-fourth-drifts}. Since $N^{-1}\one\one^\top$ is a rank-one orthogonal projection, we have
\[
 \Tr\cL^3-1
 =\Tr\!\left[(\cL-N^{-1}\one\one^\top)
     \bigl(\cL^2+\cL(N^{-1}\one\one^\top)+N^{-1}\one\one^\top\bigr)\right].
\]
Applying $|\Tr(A_1A_2A_3)|\le\|A_1\|\,\|A_2\|_{\rm HS}\|A_3\|_{\rm HS}$ to each term and using $\|\cL\|_{\rm HS}^2=\|\cL^+\|_{\rm HS}^2=I_4$, we obtain
\begin{align}
 |\Tr\cL^3-1|
 &\le \|\cL-N^{-1}\one\one^\top\|\bigl(I_4+\sqrt{I_4}+1\bigr)
 \le C N^{-c_{\cL}}(1+I_4),\label{eq:cL3}\\
 \bigl|\Tr\bigl((\cL^+)^2(\cL^+)^*\bigr)\bigr|
 &\le \|\cL^+\|\,\|\cL^+\|_{\rm HS}^2
 \le C N^{-c_{\cL}}I_4.\label{eq:cL+3}
\end{align}
Substituting \eqref{eq:cL3} and \eqref{eq:cL+3} into the equation for $I_4$ gives the first estimate in \eqref{eq:goe-fourth-drifts}.
For $J_4$, by symmetry of $\mathcal G_t$ and the loop definitions in \eqref{eq:Lloops}, we can write 
\begin{align*}
 &6\eta_t^3\sum_{x,y,y'}\bigl(\im(\mathcal G_t)_{xy}\bigr)^2
       \bigl(\im[(\mathcal G_t)_{xy'}(\mathcal G_t)_{y'y}]\bigr)^2 =\tfrac32\Tr\bigl[(\cL+\re\cL^+)(\cL-\re\cL^+)^2\bigr]
       +\tfrac32\Tr\bigl[(\cL-\re\cL^+)(\im\cL^+)^2\bigr].
\end{align*}
Expanding the traces gives one leading term $\tfrac32\Tr\cL^3$. Every other term contains a factor $\re\cL^+$ or $\im\cL^+$. We may bound this factor in operator norm by $\|\cL^+\|\le C N^{-c_{\cL}}$ and each of the remaining two factors in Hilbert--Schmidt norm by $\sqrt{I_4}$. Thus we obtain
\[
6\eta_t^3\sum_{x,y,y'}\bigl(\im(\mathcal G_t)_{xy}\bigr)^2
       \bigl(\im[(\mathcal G_t)_{xy'}(\mathcal G_t)_{y'y}]\bigr)^2= \frac32\Tr\cL^3+\OO(N^{-c_{\cL}}I_4)
 =\frac32+\OO\bigl(N^{-c_{\cL}}(1+I_4)\bigr),
\]
where the last step uses \eqref{eq:cL3}. Inserting this into the equation for $J_4$ gives the second estimate in \eqref{eq:goe-fourth-drifts}.
\end{proof}

We also need an upper bound on the quadratic form of $\cL$ on $\one^\perp$.

\begin{lemma}
In the setting of \Cref{lem:goe-fourth-estimates}, for every real vector $a\perp\one$ and every scalar $p_*>0$, we have
\begin{equation}\label{eq:centered-sharp-form}
 a^\top\cL a
 \le C\Bigl(2\eta_t^{\nu_f}+\|\im\boldsymbol r_t\|_\infty+\eta_t L^2
      +\|\diag(\im\mathcal G_t)-p_*\one\|_\infty^2\Bigr)\|a\|_2^2.
\end{equation}
\end{lemma}
\begin{proof}      
On the good event of \Cref{lem:goe-frozen-input}, $\im(\mathcal G_t)_{xx}\asymp1$ and $\wt\eta_x\asymp1$ uniformly in $x$ and $t$. Recall the loops $\cL$ and $\cL^+$ from \eqref{eq:Lloops} and the decomposition $\cD=\mathscr L_1-\mathscr L_2$ of the weighted Laplacian from \eqref{eq:weight-Laplacian} and \eqref{eq:decompse-L12}.
By \eqref{eq:running-sharp} and \eqref{eq:ImGii}, respectively,
\begin{align}
 \cD^\dagger
 &\preceq (1+2\eta_t^{\nu_f})P_{\one^\perp}\diag(\wt\boldeta)^{-2}P_{\one^\perp}
          +C\eta_t\Delta^\dagger
          \qquad\text{on }\one^\perp, \label{eq:sharp-GOE-spatial}\\
 \diag(\wt\boldeta)^{-2}
 &\preceq (1+C\|\im\boldsymbol r_t\|_\infty)\mathscr L_1^{-1}.
 \label{eq:inv-beta-2}
\end{align}
Fix a real vector $a\perp\one$ and set $f=\diag(\wt\boldeta)^{-1}a$. As in the proof of \Cref{lem:cubic-overlap}, let
\[
 b= {\one^\top\mathscr L_1 f}/{\Tr\mathscr L_1},
 \qquad v=\mathscr L_1(f-b\one)\perp\one.
\]
For every scalar $p_*>0$, we have $\one^\top\mathscr L_1 f=(\diag(\im\mathcal G_t)-p_*\one)^\top a$. By $\Tr\mathscr L_1\asymp N$ and $\|a\|_1\le\sqrt N\|a\|$,  
\begin{align}
 b^2\Tr\mathscr L_1
 &=\frac{|(\diag(\im\mathcal G_t)-p_*\one)^\top a|^2}{\Tr\mathscr L_1}
 \le \frac C N\|\diag(\im\mathcal G_t)-p_*\one\|_\infty^2\|a\|_1^2
 \notag\\
 &\le C\|\diag(\im\mathcal G_t)-p_*\one\|_\infty^2\|a\|^2.
 \label{eq:sharp-GOE-tr-L1}
\end{align}
Moreover, $v^\top\mathscr L_1^{-1}v
=(f-b\one)^\top\mathscr L_1(f-b\one)
=f^\top\mathscr L_1 f-b^2\Tr\mathscr L_1$. Since $\|\mathscr L_1\|\le C$ and $\wt\eta_x\asymp1$,
\begin{equation}\label{eq:sharp-GOE-vsquare}
 \|v\|^2\le\|\mathscr L_1\|\,v^\top\mathscr L_1^{-1}v
 \le C f^\top\mathscr L_1 f\le C\|a\|^2.
\end{equation}
Now applying \eqref{eq:laplacian-inverse-lower} with $w=v$ and using $\mathscr L_1^{-1}v=f-b\one$, $\mathscr L_2\one=\mathscr L_1\one$, and $f^\top\mathscr L_2 f=a^\top\cL a$, we obtain
\begin{align}
 v^\top\cD^\dagger v
 &\ge (f-b\one)^\top(\mathscr L_1+\mathscr L_2)(f-b\one) =f^\top\mathscr L_1 f+a^\top\cL a-2b^2\Tr\mathscr L_1.
 \label{eq:v-Linv-v}
\end{align}
Substituting $f^\top\mathscr L_1 f=v^\top\mathscr L_1^{-1}v+b^2\Tr\mathscr L_1$ into \eqref{eq:v-Linv-v} gives $a^\top\cL a\le v^\top\cD^\dagger v-v^\top\mathscr L_1^{-1}v+b^2\Tr\mathscr L_1$. Then, applying \eqref{eq:sharp-GOE-spatial}--\eqref{eq:sharp-GOE-vsquare} together with $\|\Delta^\dagger\|\le C L^2$, we conclude \eqref{eq:centered-sharp-form}.
\end{proof}

Along the flow, the spectral height $\eta_t=\eta_1+r^2(1-t)$ decreases from $\eta_{t_0}$ to $\eta_1$. We parametrize the final part of the flow by
\[
 \mathfrak s(t):=1+\frac{\log(\eta_t/\eta_1)}{\varepsilon\log N},
 \qquad
 \eta_t=\eta_1N^{(\mathfrak s(t)-1)\varepsilon}
       \asymp N^{-1+\mathfrak s(t)\varepsilon},
\]
where the comparison uses $\eta_1\asymp\eta_*=N^{-1+\varepsilon}$. By \eqref{eq:ng-exponents}, $2\varepsilon\le 2\varepsilon_{\max}<\gamma$, and $\eta_{t_0}\asymp N^{-1+\gamma}$, so $\eta_{t_0}>\eta_1N^\varepsilon$ for all sufficiently large $N$. From the time when $\eta_t=\eta_1N^\varepsilon$ until $t=1$, the parameter $\mathfrak s(t)$ decreases from $2$ to $1$. For $1\le\mathfrak s(t)\le3/2$, \eqref{eq:goe-frozen-residual} and \eqref{eq:goe-reset-increment} yield
\begin{align*}
 (N\eta_t)^{1/4}\|\boldsymbol r_t\|_\infty
 &\le C_D (N\eta_t)^{1/4}\eta_t^{\delta_f/2}\sqrt{\log N},\quad 
 (N\eta_t)^{1/4}\|u_{j+1}-u_j\|_\infty
 \le C_D (N\eta_t)^{1/4}\eta_{t_{j+1}}^{\delta_f/2}(\log N)^{3/2}.
\end{align*}
Writing $\mathfrak s=\mathfrak s(t)$, the exponent of $N$ in the common factor $(N\eta_t)^{1/4}\eta_t^{\delta_f/2}$ satisfies
\[
 \frac{\mathfrak s\varepsilon}{4}-\frac{\delta_f}{2}(1-\mathfrak s\varepsilon)
 \le \varepsilon\Bigl[\frac38-\frac5{12}\Bigl(1-\frac32\varepsilon\Bigr)\Bigr]
 <-\frac{\varepsilon}{40},
\]
since $\delta_f=5\varepsilon/6$ and $\varepsilon<1/320$. Thus \eqref{eq:goe-fourth-lag} and Young's inequality $I_4^{3/4}\le(1+3I_4)/4$ give
\begin{equation}\label{eq:goe-fourth-lag2}
 |\mathcal E_{I_4}|+ |\mathcal E_{J_4}|\le C_D(N\eta_t)^{1/4}\eta_t^{\delta_f/2}\sqrt{\log N}\,I_4^{3/4}
 \le \oo(1)(1+I_4).
\end{equation}
On the same interval, $\eta_t\lesssim N^{-1+3\varepsilon/2}$ and $\eta_0\gtrsim\lambda^2\ge L^{-1+2\varepsilon_\lambda}$. Substituting these bounds into \eqref{eq:goe-fourth-bracket} yields
\begin{equation}\label{eq:goe-fourth-bracket2}
 \frac{\dd}{\dd s}\bigl([M_{I_4}]+[M_{J_4}]\bigr)
 \le \frac{C}{\eta_t}\bigl(N^{-2\zeta}I_4+N^{-1+3\varepsilon+3/(8d)}\bigr)
 \le \frac{C}{\eta_t}\bigl(N^{-2\zeta}I_4+N^{-4/5}\bigr).
\end{equation}

We next verify the hypothesis $\|\cL-N^{-1}\one\one^\top\|+\|\cL^+\|\le C_D N^{-c_{\cL}}$ of \Cref{lem:goe-fourth-estimates} for $1\le\mathfrak s(t)\le3/2$. At $\mathfrak s=2$ and $\mathfrak s=3/2$, the spectral heights are $\eta_1N^\varepsilon$ and $\eta_1N^{\varepsilon/2}$, respectively. Let $t_{j_0}$ and $t_{j_1}$ be the first and last reset times with heights in $[\eta_1N^{\varepsilon/2},\eta_1N^\varepsilon]$. Since each full frozen interval halves the spectral height, we have $j_1-j_0= \p{\varepsilon/2}\log_2 N+\OO(1)$.
For each reset time $t_j\ge t_{j_0}$, let $\cA_j=(\cL^+)'(t_j)$ denote the signed loop immediately after the reset. By \eqref{eq:reset-sharp-error0}, the residual vanishes and $\re\cA_j\preceq 3\Id/4$, so \eqref{wardmodulus} gives $\|\cA_j\|\le1$. On the frozen interval, the propagator in \eqref{eq:def-f} is $f_a(\cA_j)=a(t)\cA_j(\Id-(1-a(t))\cA_j)^{-1}$, where $a(t)=\eta_t/\eta_{t_j}$. Since $\re(\Id-(1-a)\cA_j)\succeq(1+3a)\Id/4$, we have
\[
 \|f_a(\cA_j)\|\le\frac{4a}{1+3a}\|\cA_j\|\le\|\cA_j\|,
 \qquad \|f_{1/2}(\cA_j)\|\le\frac45\|\cA_j\|.
\]
At an interior endpoint $t_{j+1}$, combining \eqref{eq:tracking} with the reset bounds \eqref{eq:reset-entry} and \eqref{eq:goe-reset-increment}, we obtain
\[
 \|\cA_{j+1}-f_{1/2}(\cA_j)\|
 \le C_D\sqrt{\log N}\,\eta_{t_j}^{2\nu_f}
     +C_D\eta_{t_{j+1}}^{\delta_f/2}(\log N)^{3/2}
 \le C_DN^{-\zeta'},
\]
where $\zeta'=(1-2\varepsilon)\nu_f>0$. Iterating from $\|\cA_{j_0}\|\le1$ yields
\[
 \|\cA_j\|\le(4/5)^{j-j_0}+5C_DN^{-\zeta'},\qquad j\ge j_0.
\]
For $j\ge j_1$, the first term is $\OO(N^{-(\varepsilon/2)\log_2(5/4)})$. Between resets, including on the final interval up to $t=1$, \eqref{eq:tracking} and $\|f_a(\cA_j)\|\le\|\cA_j\|$ therefore give
\begin{equation}\label{eq:goe-signed-loop-decay}
 \sup_{1\le\mathfrak s(t)\le3/2}\|\cL^+(t)\|\le C_DN^{-c_{\cL}},
 \qquad 0<c_{\cL}\le\min\{\zeta',(\varepsilon/2)\log_2(5/4)\}.
\end{equation}
To control $\cL$, take $p_*=\im m_*$ in \eqref{eq:centered-sharp-form}. Since $d\ge3$, we have $\eta_tL^2\lesssim N^{-1+2\varepsilon+2/d}\le N^{-1/3+2\varepsilon}$. Using \eqref{eq:Gt-local-GOE}, \eqref{eq:goe-frozen-residual}, and $\nu_f<\delta_f/2$, we obtain
\begin{equation}\label{eq:Lquad-one-perp}
 a^\top\cL a\le C_D\bigl(\eta_t^{\nu_f}+N^{-2\zeta}+N^{-1/3+2\varepsilon}\bigr)\|a\|_2^2,
 \qquad a\perp\one.
\end{equation}
For the lower bound, the Schur product theorem gives
$\cL-\re\cL^+=2\eta_t(\im\mathcal G_t)\odot(\im\mathcal G_t)\succeq0$. Set $P=N^{-1}\one\one^\top$ and $Q=\Id-P$. Combining \eqref{eq:goe-signed-loop-decay} and \eqref{eq:Lquad-one-perp} gives $\|Q\cL Q\|\le C_DN^{-c_{\cL}}$ for sufficiently small $c_{\cL}>0$.
Along the direction $\1$, \eqref{eq:schur-test} gives $\cL\wt\boldeta=\diag(\im\mathcal G_t)=\wt\boldeta+\im\boldsymbol r_t$. By \eqref{eq:Gt-local-GOE} and \eqref{eq:goe-frozen-residual}, both $\|\wt\boldeta-p_*\one\|_\infty$ and $\|\boldsymbol r_t\|_\infty$ are $\OO_D(N^{-c_{\cL}})$ after decreasing $c_{\cL}$ if necessary. Since $p_*\asymp1$ and $\|\cL\|\le C$ by \eqref{wardmodulus}, it follows that $\|\cL\one-\one\|_2\le C_DN^{1/2-c_{\cL}}$.
Finally, $\cL-P=Q\cL Q+P(\cL-P)+Q(\cL-P)P$. Thus
\begin{equation}\label{eq:L-Id}
 \|\cL-P\|\le\|Q\cL Q\|+2\|(\cL-P)P\|
 =\|Q\cL Q\|+ 2 N^{-1/2}\|\cL\one-\one\|_2
 \le C_DN^{-c_{\cL}}.
\end{equation}

Let $s_*$ be the added-variance time at which $\mathfrak s=3/2$.
For $0\le s\le u=r^2(1-t_0)$, let $\Omega(s)$ denote the event that the estimates of
\Cref{lem:goe-frozen-input} hold through time $t_0+s/r^2$, including all resets up to that time.
On $\Omega(s_*)$, \eqref{eq:fourth-rho-def} and \eqref{eq:running-row} give
\[
 I_4(s_*)=\eta(s_*)^{1+\delta_f}\sum_x\varrho_x(t_0+s_*/r^2)
 \le CN\eta(s_*)^{1+\delta_f}
 \le C N^{3\varepsilon/2-\delta_f(1-3\varepsilon/2)}
 \le C N^{7\varepsilon/10}.
\]
For $s\ge s_*$, define
\[
 \mathcal K(s)=41+C_0 N^{7\varepsilon/10}
       \left(\frac{\eta(s)}{\eta(s_*)}\right)^{7/4},
 \qquad
 \mathcal K'(s)=-\frac{7}{4\eta(s)}\bigl(\mathcal K(s)-41\bigr),
\]
with $C_0$ large enough that $I_4(s_*)\le\mathcal K(s_*)$ on $\Omega(s_*)$.
Between resets, \eqref{eq:goe-fourth-lag} and \eqref{eq:goe-fourth-drifts} give, on $\Omega(s)$,
\[
 \eta(s)\frac{\dd(I_4-M_{I_4})}{\dd s}
 \le 4+\oo(1)-(2-\oo(1))I_4
 \le 5-(2-\oo(1))I_4.
\]
Hence, whenever $1\le I_4/\mathcal K(s)\le2$, the product rule gives
\begin{align}
\frac{\dd}{\dd s}\!\left(\frac{I_4(s)}{\mathcal K(s)}
        -\int_{s_*}^{s}\frac{\dd M_{I_4}(w)}{\mathcal K(w)}\right) &=\frac{1}{\mathcal K(s)}\frac{\dd(I_4-M_{I_4})}{\dd s}
       -\frac{I_4\mathcal K'(s)}{\mathcal K(s)^2}\notag\\
 &\quad\le\frac{5-(2-\oo(1))I_4+\tfrac74 I_4(1-41/\mathcal K(s))}
                 {\eta(s)\mathcal K(s)}
 \le\frac{5-(\tfrac14-\oo(1))I_4}{\eta(s)\mathcal K(s)}
 <0,\label{eq:drift-I4}
\end{align}
where the last inequality uses $I_4\ge\mathcal K(s)\ge41$.
At a reset time $a$, let $I_4(a)$ be the value after the reset. Define
\begin{equation}\label{eq:goe-fourth-stopping-time}
 \tau:=u\wedge\inf\bigl\{a\in[s_*,u]:\ I_4(a)\ge2\mathcal K(a)
          \ \text{or}\ \Omega(a)^c\ \text{occurs}\bigr\},
 \qquad \inf\varnothing:=+\infty .
\end{equation}
For $s_*\le w<\tau$, we have $I_4(w)<2\mathcal K(w)$ and $\mathcal K(w)\ge41$.
Thus \eqref{eq:goe-fourth-bracket2} bounds the quadratic variation of the stopped martingale by
\begin{align}
 \left[\int_{s_*}^{\,\cdot\,\wedge\tau}\frac{\dd M_{I_4}(w)}{\mathcal K(w)}\right]_s
 &=\int_{s_*}^{s\wedge\tau}\frac{\dd[M_{I_4}](w)}{\mathcal K(w)^2}\le C(N^{-2\zeta}+N^{-\frac 4 5})\int_{s_*}^{s\wedge\tau}\frac{\dd w}{\eta(w)}
 \le C(N^{-2\zeta}+N^{-\frac 4 5})\log N .\label{eq:martingale-I4}
\end{align}
On $\Omega(u)$, summing \eqref{eq:goe-fourth-root-reset} over the $\OO(\log N)$ resets and using the pre-reset bound $I_4(s_j-)\le2\mathcal K(s_j)$ gives
\begin{align}
 \sum_{s_*<s_j\le\tau}\left[\Delta\!\left(\frac{I_4}{\mathcal K}\right)(s_j)\right]_+
 \le C N^{-\varepsilon/40}(\log N)^C\le\frac12.
\label{eq:incerment-I4}
\end{align}
Suppose that on $\Omega(u)$ the ratio $I_4/\mathcal K$ reaches or exceeds 2. We then integrate its differential over the last excursion above 1 up to the crossing at $\tau$. The continuous drift is nonpositive by \eqref{eq:drift-I4}, and the sum of positive reset increments includes any jump into or out of the interval $[1,2]$. Hence
\begin{align*}
 1\le \frac{I_4(\tau)}{\mathcal K(\tau)}-1
 &\le 2\sup_{s_*\le s\le u}
       \left|\int_{s_*}^{s\wedge\tau}\frac{\dd M_{I_4}(w)}{\mathcal K(w)}\right|
       +\sum_{s_*<s_j\le\tau}\left[\Delta\!\left(\frac{I_4}{\mathcal K}\right)(s_j)\right]_+ \le 2\sup_{s_*\le s\le u}
       \left|\int_{s_*}^{s\wedge\tau}\frac{\dd M_{I_4}(w)}{\mathcal K(w)}\right|+\tfrac12 .
\end{align*}
The factor $2$ arises because, for any $s_*\le a\le s\wedge\tau$,
\[
\left|\int_a^{s\wedge \tau}\frac{\mathrm dM_{I_4}(w)}{\mathcal K(w)}\right|
=\left|
\int_{s_*}^{s\wedge \tau}\frac{\mathrm dM_{I_4}(w)}{\mathcal K(w)}
-\int_{s_*}^a\frac{\mathrm dM_{I_4}(w)}{\mathcal K(w)}
\right|\\
\le 2\sup_{s_*\le s\le u}
\left|\int_{s_*}^{s\wedge\tau}\frac{\mathrm dM_{I_4}(w)}{\mathcal K(w)}\right|.
\]
Applying \eqref{eq:matrix-tail} in \Cref{lem:matrix-maximal} with $n_1=n_2=1$, $R=1/4$,
and $v_*=C(N^{-2\zeta}+N^{-4/5})\log N$, we obtain
\[
 \Pp\!\left(\Omega(u)\cap\{\exists\,s\in[s_*,u]:I_4(s)\ge2\mathcal K(s)\}\right)
 \le 2\exp\!\left(-\frac{c}{(N^{-2\zeta}+N^{-4/5})\log N}\right).
\]
Together with \Cref{lem:goe-frozen-input}, this gives $I_4(s)\le2\mathcal K(s)$ uniformly on $[s_*,u]$ with high probability. For $s=r^2(t-t_0)$ with $1\le\mathfrak s(t)\le11/10$, we have \({\eta(s)}/{\eta(s_*)}=N^{(\mathfrak s(t)-3/2)\varepsilon}\le N^{-2\varepsilon/5}.\)
Consequently, on the same event,
\begin{equation}\label{eq:bound-I4}
 I_4(s)\le2\mathcal K(s)
 \le82+2C_0 N^{[7/10-(7/4)(2/5)]\varepsilon}
 =82+2C_0,\qquad 1\le\mathfrak s(t)\le11/10 .
\end{equation}

Let $s_1$ and $s_2$ denote the added-variance times corresponding to $\mathfrak s=11/10$ and $\mathfrak s=1$, respectively. On $[s_1,s_2]$, \eqref{eq:bound-I4} gives $I_4\le82+2C_0$, so \eqref{eq:goe-fourth-lag} implies $|\mathcal E_{J_4}|\le C N^{-\varepsilon/40}$. Thus, between resets, \eqref{eq:goe-fourth-drifts} gives
\[
 \frac{\dd(J_4-M_{J_4})}{\dd s}
 =\frac{-2J_4+\tfrac32+\mathcal E_{J_4}+\OO(N^{-c_{\cL}})(1+I_4)}{\eta(s)}
 =\frac{-2(J_4-\tfrac34)+\OO(N^{-\wt c})}{\eta(s)},
 \qquad \wt c:=\min\{\varepsilon/40,c_{\cL}\}.
\]
Using \eqref{eq:goe-fourth-bracket2} and \eqref{eq:goe-fourth-root-reset}, as in \eqref{eq:martingale-I4} and \eqref{eq:incerment-I4}, we obtain
\begin{equation}\label{eq:martingale-J4}
\begin{aligned}
 [M_{J_4}]_{s_2}-[M_{J_4}]_{s_1}
 &\le C(N^{-2\zeta}+N^{-\frac 4 5})\log N,\ \ 
 \sum_{s_1<s_j\le s_2}\left(\frac{\eta(s_2)}{\eta(s_j)}\right)^2
       [\Delta J_4(s_j)]_+
 \le C N^{-\frac{\varepsilon}{40}}(\log N)^C .
\end{aligned}
\end{equation}
Since $\eta'(s)=-1$, the integrating factor for $J_4-3/4$ is $\eta(s)^{-2}$. Integrating between successive resets and adding the jumps gives
\begin{align*}
 J_4(s_2)-\frac34
 &=\left(\frac{\eta(s_2)}{\eta(s_1)}\right)^2
       \pa{J_4(s_1)-\frac34}
   +\int_{s_1}^{s_2}\left(\frac{\eta(s_2)}{\eta(w)}\right)^2
       \OO(N^{-\wt c})\frac{\dd w}{\eta(w)}\\
 &\quad+\int_{s_1}^{s_2}\left(\frac{\eta(s_2)}{\eta(w)}\right)^2\dd M_{J_4}(w)
   +\sum_{s_1<s_j\le s_2}\left(\frac{\eta(s_2)}{\eta(s_j)}\right)^2\Delta J_4(s_j).
\end{align*}
The initial term is $\OO(N^{-\varepsilon/5})$, since $0\le J_4(s_1)\le I_4(s_1)\le82+2C_0$ and $\eta(s_2)/\eta(s_1)=N^{-\varepsilon/10}$. The drift error is $\OO(N^{-\wt c})$. 
For the stochastic integral, integration by parts gives
\begin{align*}
 \left|\int_{s_1}^{s_2}\left(\frac{\eta(s_2)}{\eta(w)}\right)^2\dd M_{J_4}(w)\right|
 &=\left|M_{J_4}(s_2)-M_{J_4}(s_1)
   -\int_{s_1}^{s_2}\bigl(M_{J_4}(w)-M_{J_4}(s_1)\bigr)
        \frac{2\eta(s_2)^2}{\eta(w)^3}\,\dd w\right|\\
 &\le\left[2-\left(\frac{\eta(s_2)}{\eta(s_1)}\right)^2\right]
      \sup_{s_1\le a\le s_2}|M_{J_4}(a)-M_{J_4}(s_1)|.
\end{align*}
Applying the exponential martingale inequality \eqref{eq:matrix-tail} of \Cref{lem:matrix-maximal} with the bracket bound in \eqref{eq:martingale-J4}, and using the reset bound in the same equation, we obtain, for some constant $\wt c'>0$, with high probability,
\begin{equation}\label{eq:bound-J4}
 J_4(s_2)\le 3/4+N^{-\wt c'}.
\end{equation}

At the endpoint $t=1$, substituting $A=\eta_1\im\mathcal G_1$ into \eqref{eq:fourth-A} gives
\begin{align}
 \frac{\mathcal V(\eta_1\im\mathcal G_1)}{(N\eta_1)^2}
 &=J_4(s_2)-\frac{3}{2N}\|(\cL-\re\cL^+)\one\|^2
   +\frac{3}{4N^2}\bigl(\one^\top(\cL-\re\cL^+)\one\bigr)^2
   +\frac{6\eta_1^2}{N^2}\Tr\bigl((\im\mathcal G_1)^4\bigr)\notag\\
 &=J_4(s_2)-\frac34+\OO\bigl(N^{-c_{\cL}}+(N\eta_1)^{-1}\bigr) \le C\bigl(N^{-\wt c'}+N^{-c_{\cL}}+(N\eta_1)^{-1}\bigr).
 \label{eq:bound-V-J4}
\end{align}
Indeed, \eqref{eq:goe-signed-loop-decay} and \eqref{eq:L-Id} give
$\|(\cL-\re\cL^+)\one-\one\|_2\le CN^{1/2-c_{\cL}}$, so the middle two terms sum to $-3/4+\OO(N^{-c_{\cL}})$. The trace term is $\OO((N\eta_1)^{-1})$ because
\(
 \Tr\bigl((\im\mathcal G_1)^4\bigr)
 \le \|\im\mathcal G_1\|^3\Tr(\im\mathcal G_1)\le CN\eta_1^{-3}.
\)
The last inequality in \eqref{eq:bound-V-J4} follows from \eqref{eq:bound-J4}. By the spectral theorem, the resolvent identity \eqref{two-identities}, and Ward's identity, we can check that 
\[
 \mathsf P_I\preceq 2\eta_*\im G(z_*)\preceq C\eta_1\im\mathcal G_1.
\]
Since $\eta_1\asymp\eta_*=N^{-1+\varepsilon}$, \Cref{claim:comparison-Vs} and \eqref{eq:bound-V-J4} yield \eqref{eq:scale-Vweight}.
The uniformity in $\varepsilon$ and $u$ follows directly from the preceding estimates.

\subsection{Absolute covariance error: Proof of \Cref{lem:goe-absolute}}\label{sec:goe-transport}

We use the Brownian evolution to propagate \eqref{eq:scale-Vweight} to a smaller spectral window. Throughout this subsection, $t\in[\lambda_r^2,\lambda^2]$ denotes the total disorder variance. In this coordinate, the Hamiltonian in \eqref{eq:ng-slab} and its resolvent are
\[
 H_t:=H(t-\lambda_r^2)=\Delta_0+\lambda_r V+\diag\bigl(B_x(t-\lambda_r^2)\bigr),
 \qquad G_t(z):=(H_t-z\Id)^{-1}.
\]
Fix a reference energy $|E|\le 2d-\kappa/2$ throughout the induction. Let $(\lambda_i,\psi_i)$ be the eigenpairs of $H_t$. For $\ell>0$, let $P_\ell$ be its spectral projection onto $[E-\ell/N,E+\ell/N]$ and set 
\begin{equation}  
 \mathcal D_{ijkl}(t):=T_{ijkl}(t)-W_{ijkl},\qquad
 P_\ell=P_\ell(t):=\sum_{i:\,N|\lambda_i-E|\le\ell}\psi_i\psi_i^\top,\qquad
 U_t(\ell):=\ell^{-1}\sqrt{\mathcal V(P_\ell(t))}.
\label{eq:Ut-ell}   
\end{equation}
At height $h$, to bound $\E U_t(Nh)^2$, we study the evolution of
\[
 Y_t(h):=(Nh)^{-2}\E\mathcal V(R_t(h)),\qquad R_t(h):=h\im G_t(E+\ii h).
\]
The eigenvalue of $R_t(h)$ corresponding to $\psi_i$ is $r_i=h^2/((\lambda_i-E)^2+h^2)$.
The evolution of $Y_t(h)$ involves weighted contractions of two copies of $\mathcal D$. In the product $\mathcal D_{i_1i_2i_3i_4}\mathcal D_{i_5i_6i_7i_8}$, the $k$-th arguments of the first and second factors have labels $k$ and $4+k$, respectively. Let $\mathcal P$ be a partition of the eight labels into four unordered pairs. To each pair $e=\{a,b\}$ we assign a common index $i_a=i_b$ and the spectral weight
\[
 F_e(\zeta)=F_{z_e,w_e}(\zeta):=\frac{h^2}{(\zeta-z_e)(\zeta-w_e)},\quad
 |\re z_e-E|,|\re w_e-E|\le Ch,\quad ch\le|\im z_e|,|\im w_e|\le Ch.
\]
Let $j=j(\mathcal P)$ be the number of pairs contained in $\{1,2,3,4\}$. We then define the normalized contraction
\begin{equation}
 A_j:=(Nh)^{-2-j}\E\sum_{i_1,\ldots,i_8=1}^N
 \mathcal D_{i_1i_2i_3i_4}\mathcal D_{i_5i_6i_7i_8}
 \prod_{e=\{a,b\}\in\mathcal P}\delta_{i_a i_b}F_e(\lambda_{i_a}).
\label{eq:norm-contraction}     
\end{equation}
Fix $E$ and $b\ge2$. For $H_t$ at height $h$, define
\begin{equation}\label{eq:goe-contraction-supremum}
 \mathcal A_j(t,h;b):=\sup^{(b)}_{\mathcal P,\,(z_e,w_e)_{e\in\mathcal P}} |A_j|,
\end{equation}
where the supremum is over all pairings $\mathcal P$ with $j(\mathcal P)=j$ and all choices of poles for $F_e$ satisfying $|\re\zeta-E|\le bh$ and $h/b\le|\im\zeta|\le bh$ for every $e\in\mathcal P$ and $\zeta\in\{z_e,w_e\}$.

\begin{lemma}\label{lem:goe-contraction-representation}
In terms of the four-linear form $\mathcal Q$ defined in \eqref{eq:four-linear}, $A_j$ has the representation 
\begin{equation}\label{eq:Aj-in-Q}
 A_j=(Nh)^{-2-j}\E\sum_{x_1,\ldots,x_8}
 \mathcal Q(\mathbf e_{x_1},\ldots,\mathbf e_{x_4})
 \mathcal Q(\mathbf e_{x_5},\ldots,\mathbf e_{x_8})
 \prod_{e=\{a,b\}\in\mathcal P}[F_e(H_t)]_{x_a x_b}.
\end{equation}
If $j=0$ and $F_e(H_t)=R_t(h)$ for every $e\in\mathcal P$, then
\begin{equation}\label{eq:Aj-0}
 A_0=Y_t(h),\qquad \E U_t(Nh)^2\le16Y_t(h).
\end{equation}
\end{lemma}
\begin{proof}

Expanding the eigenvectors in the site basis and using the multilinearity of $\mathcal Q$, we obtain
\[
 \mathcal D_{i_1i_2i_3i_4}
 =\mathcal Q(\psi_{i_1},\ldots,\psi_{i_4})
 =\sum_{x_1,\ldots,x_4}
   \mathcal Q(\mathbf e_{x_1},\ldots,\mathbf e_{x_4})
   \prod_{a=1}^4\psi_{i_a}(x_a).
\]
We substitute this expansion for both tensor factors in \eqref{eq:norm-contraction}. For each pair $e=\{a,b\}$, the Kronecker delta sets $i_a=i_b$, and summing over the common index gives
\(
 \sum_i\psi_i(x_a)F_e(\lambda_i)\psi_i(x_b)
 =[F_e(H_t)]_{x_a x_b}
\)
by the spectral theorem. Taking the product over the four pairs and summing over $x_1,\ldots,x_8$, we obtain \eqref{eq:Aj-in-Q}.
For $j=0$, the indices of the second tensor factor are a permutation of those of the first. When all four matrix weights equal $R_t(h)$, we obtain from \eqref{eq:norm-contraction}, the symmetry of $\mathcal D$, and the eigenbasis formula \eqref{eq:VA-eigenbasis} that
\[
 A_0=(Nh)^{-2}\E\sum_{a,b,c,d}r_a r_b r_c r_d\,|\mathcal D_{abcd}|^2
    =(Nh)^{-2}\E\mathcal V(R_t(h))=Y_t(h).
\]
Finally, $r_i\ge1/2$ whenever $|\lambda_i-E|\le h$, so $P_{Nh}\preceq2R_t(h)$. Applying \Cref{claim:comparison-Vs} gives $\E U_t(Nh)^2\le 2^4 Y_t(h)$.
\end{proof}

Let $h_0$ be the largest spectral height in the current induction block, and fix a target height $h_*\le h_0$.
At a fixed time $t$, the inequality $P_{Nh_*}\preceq P_{Nh_0}$ and \Cref{claim:comparison-Vs} give
\begin{equation}      
 \E U_t(Nh_*)^2\le \left( {h_0}/{h_*}\right)^2\E U_t(Nh_0)^2.
\label{eq:fix-time-loss}
\end{equation}
The factor $(h_0/h_*)^2$ comes from the normalization in \eqref{eq:Ut-ell}. As the target window shrinks, this loss becomes too large to close the induction.

To avoid this loss, we transport the spectral parameters backward along their characteristics. Fix $t_*\in[\lambda_r^2+\tfrac34t_{\rm GOE},\,\lambda^2]$ and set $z=E+\ii h_*$. In the contraction $Y_{t_*}(h_*)=A_0$, all four spectral weights are $F_{z,\bar z}$.
We follow the characteristics of $z$ and $\bar z$ backward to $t_0=t_*-(h_0-h_*)$. At this time, $h(t_0)=h_*+t_*-t_0=h_0$, so the transported poles lie at the scale covered by the induction hypothesis. Integrating It\^o's formula forward from $t_0$ to $t_*$ and taking expectations, we decompose $Y_{t_*}(h_*)$ into the initial contraction, the integrated drift, and the integrated quadratic covariation.
As shown in \eqref{eq:goe-contraction-transport-coefficient2} for $j=0$, the four transported weights contribute a factor of order $(h_*/h_0)^4$. After normalization, the coefficient of the contraction at scale $h_0$ is therefore $\OO((h_*/h_0)^2)$, as reflected in \eqref{eq:goe-block-drift} below, compensating for the loss in \eqref{eq:fix-time-loss}.

Fix a pairing $\mathcal P$ in \eqref{eq:norm-contraction} with $j\in\{0,1,2\}$ pairs internal to the first tensor factor. We label its four pairs as $e_k=\{a_k,b_k\}$, $1\le k\le4$, and denote the terminal poles of $e_k$ by $z_k,w_k$. For each terminal pole $\zeta$, let $\zeta_t=\zeta+(t_*-t)m_{\sqrt{t_*}}(\zeta)$ for $t_0\le t\le t_*$. For fixed sites $x_1,\ldots,x_8$, define
\[
 X_k(t):=\frac{h_*^2}{z_k-w_k}
 \bigl[G_t(z_{k,t})-G_t(w_{k,t})\bigr]_{x_{a_k}x_{b_k}},
 \qquad z_{k,t}=(z_k)_t,\quad w_{k,t}=(w_k)_t.
\]
At $t=t_*$, the resolvent identity gives $X_k(t_*)=[F_{z_k,w_k}(H_{t_*})]_{x_{a_k}x_{b_k}}$. All divided differences at $z_k=w_k$ are understood by taking the limit $w_k\to z_k$. Along the characteristic $\zeta_t$, It\^o's formula gives
\[
 \dd G_t(\zeta_t)=\mathcal B_t(\zeta_t)\,\dd t
 +\sum_y\mathcal N_{t,y}(\zeta_t)\,\dd B_y(t-\lambda_r^2),
\]
where the drift and noise matrices are defined by
\[
 \mathcal B_t(\zeta):=G_t(\zeta)\diag\bigl(\diag G_t(\zeta)-m_{\sqrt t}(\zeta)\one\bigr)G_t(\zeta),
 \qquad \mathcal N_{t,y}(\zeta):=-G_t(\zeta)P_yG_t(\zeta).
\]
Taking the divided difference at $z_k,w_k$ yields $\dd X_k(t)=B_k(t)\,\dd t+\dd M_k(t)$, with $M_k(t_0)=0$ and
\begin{align*}
 B_k(t)&=\frac{h_*^2}{z_k-w_k}
   [\mathcal B_t(z_{k,t})-\mathcal B_t(w_{k,t})]_{x_{a_k}x_{b_k}},\\
 \dd M_k(t)&=\frac{h_*^2}{z_k-w_k}\sum_y
   [\mathcal N_{t,y}(z_{k,t})-\mathcal N_{t,y}(w_{k,t})]_{x_{a_k}x_{b_k}}\,\dd B_y(t-\lambda_r^2).
\end{align*}
Now, we apply the It\^o product rule to $\prod_{k=1}^4X_k(t)$ in \eqref{eq:Aj-in-Q} and integrate from $t_0$ to $t_*$. Since the stochastic integrals have zero expectation, we have
\begin{equation}\label{eq:goe-Aj-transport-evolution}
\begin{aligned}
 A_j&=\frac{1}{(Nh_*)^{2+j}}\sum_{x_1,\ldots,x_8}
 \mathcal Q(\mathbf e_{x_1},\ldots,\mathbf e_{x_4})
 \mathcal Q(\mathbf e_{x_5},\ldots,\mathbf e_{x_8})\\
 &\quad\times\E\Biggl[
 \prod_{k=1}^4X_k(t_0)
 +\sum_{k=1}^4\int_{t_0}^{t_*}\!\Bigl(\prod_{i\ne k}X_i(t)\Bigr)B_k(t)\,\dd t +\sum_{1\le k<l\le4}\int_{t_0}^{t_*}\!
 \Bigl(\prod_{i\ne k,l}X_i(t)\Bigr)\dd[M_k,M_l]_t\Biggr].
\end{aligned}
\end{equation}
We write \eqref{eq:goe-Aj-transport-evolution} as
\[
 A_j=I_{\rm init}+I_{\rm drift}+I_{\rm quad},
\]
where the three terms are the contributions of the \emph{initial value}, the \emph{integrated drift}, and the \emph{integrated quadratic covariation}, respectively.
For $Y_{t_*}(h_*)=A_0$, the symmetry of $\mathcal Q$ allows us to take $e_k=\{k,k+4\}$. Moreover, all four pole pairs are $(z,\bar z)$ with $z=E+\ii h_*$. Since $(\bar z)_t=\overline{z_t}$ and $z-\bar z=2\ii h_*$, the entries and coefficients in \eqref{eq:goe-Aj-transport-evolution} reduce to
\begin{equation}\label{eq:goe-A0-transport-evolution}
\begin{aligned}
 X_k(t)&=h_*\im[G_t(z_t)]_{x_k x_{k+4}},\qquad
 B_k(t)=h_*\im[\mathcal B_t(z_t)]_{x_k x_{k+4}},\\
 \dd M_k(t)&=h_*\sum_y\im[\mathcal N_{t,y}(z_t)]_{x_k x_{k+4}}\,\dd B_y(t-\lambda_r^2).
\end{aligned}
\end{equation}
Starting from the $j=0$ case of \eqref{eq:goe-Aj-transport-evolution}, a quadratic covariation can create an internal pair in each tensor factor.
Hence, the estimates below need to cover all cases $j=0,1,2$.

Fix $0<\varepsilon_0<\varepsilon_{\max}$ and choose the exponent $c_{\ref{lem:goe-relative}}$ in \eqref{eq:scale-Vweight} uniformly for $\varepsilon\in[\varepsilon_0/2,\varepsilon_0]$. Set
\[
 \kappa_0:=\min\{c_{\ref{lem:goe-relative}}/2,\,\varepsilon_0/4\}
 \qquad\text{and choose}\qquad
 0<\e_{\ref{lem:goe-absolute}}<\kappa_0/8.
\]
With $\kappa_0$ and $\e_{\ref{lem:goe-absolute}}$ fixed, decrease $c_{\ref{lem:goe-relative}}$ if necessary so that \eqref{eq:scale-Vweight} holds uniformly also for $\varepsilon\in[\e_{\ref{lem:goe-absolute}},\varepsilon_0/2]$. 
The normalized site potentials $(\lambda_r V_x+B_x(t-\lambda_r^2))/\sqrt t$ satisfy \eqref{eq:moment-bounds} uniformly for $t\in[\lambda_r^2,\lambda^2]$. Thus, as in the argument following \eqref{eq:mbg0}, we may apply \Cref{thm:general-local} to $H_t$ at coupling $\sqrt t$. By complex conjugation, the resulting estimate extends to the lower half-plane. Hence, for some $\al>0$,
\begin{equation}\label{eq:goe-transport-diagonal-law}
\sup_{\lambda_r^2\le t\le\lambda^2}\Pp\pB{\sup_{\zeta\in\mathcal Z}\max_x\bigl|(G_t(\zeta))_{xx}-m_{\sqrt t}(\zeta)\bigr|>N^{-\al}}\le N^{-D}
\end{equation}
for every fixed $D>0$, where $\mathcal Z=\{\zeta:|\re\zeta|\le2d-\kappa/4,\ N^{-1+\e_{\ref{lem:goe-absolute}}/2}\le|\im\zeta|\le1\}$. We carry out the induction from height $N^{-1+\varepsilon_0/2}$ down to $N^{-1+\e_{\ref{lem:goe-absolute}}}$. We divide the interval of exponents into $J$ equal blocks by setting
\begin{equation}
 J:=\left\lceil {8(\varepsilon_0/2-\e_{\ref{lem:goe-absolute}})}/{c_{\ref{lem:goe-relative}}}\right\rceil,
 \qquad \beta_i:=\varepsilon_0/2- {i}{J}^{-1}(\varepsilon_0/2-\e_{\ref{lem:goe-absolute}}),\quad 0\le i\le J.
\label{eq:interval-blocks}      
\end{equation}
On block $i+1$, the starting height is $h_0=N^{-1+\beta_i}$ and the target height satisfies $N^{-1+\beta_{i+1}}\le h_*\le h_0$. The block width $\beta_i-\beta_{i+1}\le c_{\ref{lem:goe-relative}}/8$ ensures that the factor $h_0/h_*$ in the covariance error from \Cref{lem:goe-relative} satisfies
\[
 \frac{h_0}{h_*}N^{-c_{\ref{lem:goe-relative}}/2}
 \le N^{\beta_i-\beta_{i+1}-c_{\ref{lem:goe-relative}}/2}
 \le N^{-3c_{\ref{lem:goe-relative}}/8}.
\]
The induction hypothesis bounds $\E U_t(\ell)^2$ for $N^{\beta_i}\le\ell\le N^{\varepsilon_0}$ with exponent $\kappa_i$. By estimating $\E U_{t_*}(Nh_*)^2$ for every $h_*$ in block $i+1$, we extend the bound with exponent $\kappa_{i+1}$ down to $\ell=N^{\beta_{i+1}}$, where 
\[\kappa_i:=\kappa_0-3i \fc_0,\quad \fc_0:=\tfrac1{32}\min\{c_{\ref{lem:goe-relative}},\al,\e_{\ref{lem:goe-absolute}},\kappa_0/J\}.\]
The following lemma estimates the initial term, the drift term, and the quadratic covariation term in \eqref{eq:goe-Aj-transport-evolution}. 

\begin{lemma}\label{lem:goe-contraction-transport}
Fix $0\le i<J$ and $b\ge2$. Take $h_0=N^{-1+\beta_i}$ and $N^{-1+\beta_{i+1}}\le h_*\le h_0$. For a deterministic terminal time $t_*$, let $t_0=t_*-(h_0-h_*)$ and $h(t)=h_*+t_*-t$. Suppose $[t_0,t_*]\subset[\lambda_r^2+t_{\rm GOE}/2,\lambda^2]$. Assume that for every $|E|\le2d-\kappa/2$,
\begin{equation}\label{eq:goe-block-input}
 \sup_{t\in[t_0,t_*]}\sup_{Nh_0\le\ell\le N^{\varepsilon_0}}\E U_t(\ell)^2\le N^{-\kappa_i}
\end{equation}
with $U_t(\ell)$ evaluated at the center $E$. For each such $E$, set
\(
 \mathcal Y:=\sup_{t_0\le t\le t_*}\sup_{h(t)\le h'\le h_0}Y_t(h').
\)
Fix $j\in\{0,1,2\}$. Take any pairing $\mathcal P$ with $j(\mathcal P)=j$ and, for every $e\in\mathcal P$, choose the two poles $z_e,w_e$ of $F_e$ so that
\[
 |\re\zeta-E|\le bh_*,\qquad h_*/b\le |\im\zeta|\le bh_*,
 \qquad \zeta\in\{z_e,w_e\}.
\]
For all such choices, the three terms in \eqref{eq:goe-Aj-transport-evolution} satisfy
\begin{align}
 |I_{\rm init}| &\le C(\log N)^C (h_*/h_0)^{2-j}N^{-\kappa_i},\qquad 
 |I_{\rm drift}| \le C(\log N)^C N^{-\al}(\mathcal Y+N^{-\kappa_i}),
 \label{eq:goe-block-drift}\\
 |I_{\rm quad}| &\le C(\log N)^C\!\left[
 N^{-\kappa_i+2\fc_0}+N^{-2\fc_0}\mathcal Y
 +\max_{j'\in\{0,\ldots,\min(j+1,2)\}}(Nh_*)^{j'-j-1}
 \sup_{t\in[t_0,t_*]}\mathcal A_{j'}(t,h(t);b')\right].
 \label{eq:goe-block-covariance-error}
\end{align}
Here $C>0$ and $b'\ge b$ depend only on $b$ and the fixed model parameters. At each time $t$, $\mathcal A_{j'}(t,h(t);b')$ is the supremum in \eqref{eq:goe-contraction-supremum} over all pairings with $j(\mathcal P)=j'$ and all poles satisfying $|\re\zeta-E|\le b'h(t)$ and $h(t)/b'\le|\im\zeta|\le b'h(t)$.
\end{lemma}

\begin{proof}[\bf Proof of \Cref{lem:goe-absolute}]
    
At $i=0$, \Cref{lem:goe-relative} with bulk margin $\kappa/2$ gives \eqref{eq:goe-block-input} for $N^{\varepsilon_0/2}\le\ell\le N^{\varepsilon_0}$. 
Indeed, \eqref{eq:fourth-P} gives the deterministic bound $\mathcal V(P)\le CN^3$ for every orthogonal projection $P$. Since the exceptional event in \eqref{eq:scale-Vweight} has probability at most $N^{-D}$, we obtain
\[
 \E U_t(\ell)^2\le N^{-2\kappa_0}+CN^{3-D}\le N^{-\kappa_0}
\]
for sufficiently large $D$, where the first term follows from the choice of $\kappa_0$. Now assume that \eqref{eq:goe-block-input} holds at step $i$ for all $t\in[\lambda_r^2+(\frac12+\frac{i}{4J})t_{\rm GOE},\lambda^2]$. Fix $h_*$ in block $i+1$ and choose
\[
 t_*\in\left[\lambda_r^2+\left(\frac12+\frac{i+1}{4J}\right)t_{\rm GOE},\lambda^2\right].
\]
Since $t_*-t_0=h_0-h_*\le h_0\le N^{-1+\varepsilon_0/2}=\oo(t_{\rm GOE}/J)$, the induction hypothesis applies throughout $[t_0,t_*]$.
For $b\ge2$, set
\[
 M_j(b):=\sup_{t_0\le t\le t_*}\ \sup_{h(t)\le h'\le h_0}
       \mathcal A_j(t,h';b),\qquad
 M(b):=\max_{0\le j\le2}M_j(b).
\]
We then apply \Cref{lem:goe-contraction-transport} with any $(t,h')$ in the above supremum as the terminal point. Indeed, the new starting time is $t-(h_0-h')\ge t_0$, and at each earlier time $s\in[t-(h_0-h'),t]$ the transported height satisfies $h'\!+t-s\ge h_*+t_*-s=h(s)$. Thus all the suprema on the RHS of the lemma are covered by $M_j(b')$, $0\le j\le2$, with the enlarged pole parameter $b'\ge b$.

In \eqref{eq:goe-block-covariance-error}, the coefficient $(Nh')^{j'-j-1}$ equals one for $j'=j+1$ and is at most $(Nh_*)^{-1}\le N^{-2\fc_0}$ for $j'\le j$. Since $\al\ge2\fc_0$, the terms involving $\mathcal Y$ in \eqref{eq:goe-block-drift} and \eqref{eq:goe-block-covariance-error} are bounded by $C(\log N)^C N^{-2\fc_0}M_0(b')$. Taking suprema in the three cases gives
\begin{align*}
 M_j(b)&\le C(\log N)^C\bigl(N^{-\kappa_i+2\fc_0}+N^{-2\fc_0}M(b')+M_{j+1}(b')\bigr),\quad j\in\{0,1\},\\
 M_2(b)&\le C(\log N)^C\bigl(N^{-\kappa_i+2\fc_0}+N^{-2\fc_0}M(b')\bigr).
\end{align*}
Substitute the $j=1$ bound at $b'>b$ into the $j=0$ bound, and then use the $j=2$ bound at $b''>b'$ to bound the resulting term $M_2(b'')$. This gives 
\[
 M(b)\le C(\log N)^C\bigl(N^{-\kappa_i+2\fc_0}+N^{-2\fc_0}M(b''')\bigr).
\]
Starting from the trivial bound $M(b)\le N^{C_0}$ for an absolute constant $C_0>0$, we iterate the last inequality $k$ times, starting at $b=2$, to get 
\[
 Y_{t_*}(h_*)\le\mathcal Y\le M_0(2)\le M(2)
 \le C_k(\log N)^{C_k}
 \bigl(N^{-\kappa_i+2\fc_0}+N^{C_0-2k\fc_0}\bigr)
 \ll N^{-\kappa_i+3\fc_0}=N^{-\kappa_{i+1}} ,
\]
provided $k$ is chosen sufficiently large. By \eqref{eq:Aj-0}, this extends the induction bound to every $Nh_*$ in the new block.
After induction over $J$ blocks, $\kappa_J>\kappa_0/2$. At $h_*=N^{-1+\e_{\ref{lem:goe-absolute}}}$ this gives, uniformly for $\lambda_r^2+3t_{\rm GOE}/4\le t_*\le\lambda^2$ and $|E|\le2d-\kappa/2$,
\[
 \E\mathcal V(P_{Nh_*})=(Nh_*)^2\E U_{t_*}(Nh_*)^2
 \le N^{2\e_{\ref{lem:goe-absolute}}-\kappa_J}
 \le N^{-\kappa_0/4},
\]
which proves \eqref{eq:goe-absolute}.  
\end{proof} 

\begin{proof}[\bf Proof of \Cref{lem:goe-contraction-transport}]
Fix the pairing $\mathcal P$ and assign a matrix $K_e$ to each of its four pairs. Write the site sum in \eqref{eq:Aj-in-Q} as
\[
 \mathscr C(K_1,\ldots,K_4):=
 \sum_{x_1,\ldots,x_8}
 \mathcal Q(\mathbf e_{x_1},\ldots,\mathbf e_{x_4})
 \mathcal Q(\mathbf e_{x_5},\ldots,\mathbf e_{x_8})
 \prod_{e=\{a,b\}\in\mathcal P}(K_e)_{x_a x_b},
 \qquad K_k=K_{e_k}.
\]
For $e=\{a,b\}$, let $X_e,B_e,M_e$ denote the matrices whose $(x_a,x_b)$ entries appear in \eqref{eq:goe-Aj-transport-evolution}.
In the estimates below, we implicitly restrict each expectation at a fixed time $t$ to the good event associated with \eqref{eq:goe-transport-diagonal-law}, \eqref{gn:eq:max-tail} and, when needed, \eqref{eq:scale-Vweight}. Since the integrands are bounded by $N^C$ for some absolute constant $C>0$, the contribution from the complementary event is $\OO(N^{C-D})$ uniformly in $t$ and hence negligible, as $D$ can be taken arbitrarily large.

\medskip
\noindent\textbf{Initial term.}
We estimate $I_{\rm init}=(Nh_*)^{-2-j}\E\mathscr C(X_1(t_0),\ldots,X_4(t_0))$.
The resolvent identity gives
\begin{equation}
 X_e(t)=\frac{h_*^2}{z_e-w_e}\bigl(G_t(z_{e,t})-G_t(w_{e,t})\bigr)
       =a_{e,t}F_{z_{e,t},w_{e,t}}(H_t),\qquad
 a_{e,t}:=\frac{h_*^2}{h^2}\frac{z_{e,t}-w_{e,t}}{z_e-w_e},\qquad h=h(t).
\label{eq:resolvent-X}      
\end{equation}
By \eqref{eq:self}, $m_{\sqrt t}(z_{e,t})=m_{\sqrt{t_*}}(z_e)$, and likewise for $w_e$. The characteristic formula gives \( |\im z_{e,t}|,|\im w_{e,t}|\asymp h\) and \(|z_{e,t}-w_{e,t}|\le Ch.\) Hence $|a_{e,t}|\le Ch_*/h$ whenever $|z_e-w_e|\ge h_*/b$. If $|z_e-w_e|<h_*/b$, the segment from $w_e$ to $z_e$ stays at distance at least $h_*/b$ from the real axis. Applying \eqref{eq:scalarbounds} and the mean value theorem, we get the same bound:
\[
 \left|\frac{z_{e,t}-w_{e,t}}{z_e-w_e}\right|
 =\left|1+(t_*-t)\int_0^1
 m'_{\sqrt{t_*}}\bigl(w_e+s(z_e-w_e)\bigr)\,\dd s\right|
 \le 1+C\frac{t_*-t}{h_*}\le C\frac{h}{h_*}.
\]
Thus $|a_{e,t}|\le Ch_*/h$ for every pair, and multiplying the four bounds gives
\begin{equation}\label{eq:goe-four-transport-factors}
 \left(\frac{h}{h_*}\right)^{2+j}\prod_{e\in\mathcal P}|a_{e,t}|
 \le C\left(\frac{h_*}{h}\right)^{2-j}.
\end{equation}
At $t=t_0$, we have $h(t_0)=h_0$. Substituting the four identities \eqref{eq:resolvent-X} into the product, we get
\begin{equation}\label{eq:goe-contraction-transport-coefficient}
 \frac{\prod_{e=\{a,b\}\in\mathcal P}[X_e(t_0)]_{x_a x_b}}{(Nh_*)^{2+j}}
 =\left(\frac{h_0}{h_*}\right)^{2+j}
 \left(\prod_{e\in\mathcal P}a_{e,t_0}\right)
 \frac{\prod_{e=\{a,b\}\in\mathcal P}
 [F_{z_{e,t_0},w_{e,t_0}}(H_{t_0})]_{x_a x_b}}{(Nh_0)^{2+j}} .
\end{equation}
Summing \eqref{eq:goe-contraction-transport-coefficient} over the sites with the weights in \eqref{eq:Aj-in-Q}, taking expectations, and applying \eqref{eq:goe-four-transport-factors} at $t=t_0$, we obtain
\begin{equation}\label{eq:goe-contraction-transport-coefficient2}
 |I_{\rm init}|\le C\left(\frac{h_*}{h_0}\right)^{2-j}
 \frac{\bigl|\E\mathscr C\bigl((F_{z_{e,t_0},w_{e,t_0}}(H_{t_0}))_{e\in\mathcal P}\bigr)\bigr|}
 {(Nh_0)^{2+j}} .
\end{equation}

Let $(\psi_i)_{i=1}^N$ be a real orthonormal eigenbasis of $H_{t_0}$, with corresponding eigenvalues $(\lambda_i)_{i=1}^N$. Expanding each $F_{z_{e,t_0},w_{e,t_0}}(H_{t_0})$ in this basis and using $\mathcal Q(\psi_a,\psi_b,\psi_c,\psi_d)=\mathcal D_{abcd}$ gives the following identity: 
\begin{equation}\label{eq:goe-initial-eigenbasis}
 \mathscr C\bigl((F_{z_{e,t_0},w_{e,t_0}}(H_{t_0}))_{e\in\mathcal P}\bigr)
 =\sum_{(i_e)_{e\in\mathcal P}}
 \mathcal D_{i_1i_2i_3i_4}\mathcal D_{i_5i_6i_7i_8}
 \prod_{e\in\mathcal P}
 \frac{h_0^2}{(\lambda_{i_e}-z_{e,t_0})(\lambda_{i_e}-w_{e,t_0})}.
\end{equation}
Each $i_e$ ranges from $1$ to $N$, with $i_a=i_b=i_e$ for $e=\{a,b\}$. We group each of the four sums by the shell containing $\lambda_{i_e}$, where the shells are chosen as $I_0=[E-h_0,E+h_0]$ and $I_k=\{y:2^{k-1}h_0<|y-E|\le2^kh_0\}$ for $k\ge1$. Let $s_k=2^kNh_0$. By \eqref{eq:PI-spectral}, the local law \eqref{eq:goe-transport-diagonal-law}, and the bounds on the poles, we have that
\begin{equation}\label{eq:shell-bound}
 \max_x(\mathsf P_{I_k})_{xx}\le Cs_k/N,\qquad
 \operatorname{rank}\mathsf P_{I_k}\le Cs_k,\qquad
 \max_{\zeta\in\{z_{e,t_0},w_{e,t_0}\}}\sup_{y\in I_k}
 \left|\frac{h_0}{y-\zeta}\right|\le CNh_0/s_k ,
\end{equation}
with high probability. 
Indeed, if $s_k/N\le1$, the spectral theorem and \eqref{eq:goe-transport-diagonal-law} give
\[
 (\mathsf P_{I_k})_{xx}\le 2\frac{s_k}{N}\im\bigl[G_{t_0}(E+\ii s_k/N)\bigr]_{xx}\le C\frac{s_k}{N}.
\]
If $s_k/N>1$, the same bound follows from $(\mathsf P_{I_k})_{xx}\le1$. Summing over $x$ yields $\operatorname{rank}\mathsf P_{I_k}=\Tr\mathsf P_{I_k}\le Cs_k$. The same argument applies with $h_0$ replaced by $h(t)$.

Fix a shell for each pair index. For each copy $\star\in\{1,2\}$ of $\mathcal D$, label the four positions locally by $1,\ldots,4$ and let $J_\star$ be the set of its $j$ internal pairs in this labeling. If position $\al$ has shell $I_{k_\al}$, set $s_\al=2^{k_\al}Nh_0$ and $\mathsf I_\al=\{i:\lambda_i\in I_{k_\al}\}$. Write $\ell_1\ge\cdots\ge\ell_4$ for the decreasing rearrangement of $s_1,\ldots,s_4$. For this copy, we then define
\[
 \mathcal D_{\rm shells}:=
 (\mathcal D_{i_1i_2i_3i_4})_{(i_1,i_2,i_3,i_4)\in\mathsf I_1\times\cdots\times\mathsf I_4},
 \qquad
 \|\mathcal D_{\rm shells}\|_{\rm HS}^2
 =\sum_{i_1\in\mathsf I_1,\ldots,i_4\in\mathsf I_4}|\mathcal D_{i_1i_2i_3i_4}|^2 .
\]

For $e=\{a,b\}$ with $a<b$ in the original labeling, we assign $h_0/(\lambda_i-z_{e,t_0})$ to $a$ and $h_0/(\lambda_i-w_{e,t_0})$ to $b$ for definiteness.
Denote the weight at position $\al$ by $\mathbf w_\al(i)$. In copy $\star$, hold the $4-2j$ indices shared with the other copy fixed and sum the weighted entries of $\mathcal D_{\rm shells}$ over the $j$ internal pair indices. Denote the resulting array by $D_\star$. For example, if $J_\star=\{\{1,2\}\}$, then $\mathsf I_1=\mathsf I_2$ and
\[
 D_\star(b,c)=\mathbf w_3(b)\mathbf w_4(c)
 \sum_{a\in\mathsf I_1}\mathbf w_1(a)\mathbf w_2(a)\mathcal D_{aabc},
 \qquad (b,c)\in\mathsf I_3\times\mathsf I_4 .
\]
Applying $|\sum_{i\in S}u_i|^2\le |S|\sum_{i\in S}|u_i|^2$ to each internal pair and using \eqref{eq:shell-bound}, we obtain
\begin{equation}\label{eq:goe-shell}
 \|D_\star\|_{\rm HS}\le B_\star:=
 C\|\mathcal D_{\rm shells}\|_{\rm HS}
 \prod_{\al=1}^4\frac{Nh_0}{s_\al}
 \prod_{\{a,b\}\in J_\star}\sqrt{\min(s_a,s_b)} .
\end{equation}
All four shells lie in $[E-\ell_1/N,E+\ell_1/N]$, so \eqref{eq:goe-projection-error} and \eqref{eq:Ut-ell} give $\|\mathcal D_{\rm shells}\|_{\rm HS}\le\ell_1U_{t_0}(\ell_1)$. Choose $r$ with $s_r=\ell_1$ and extend the sum over $i_r$ to the full eigenbasis. Then, by \eqref{eq:shell-bound}, we have another bound 
\[
 \sum_{\substack{i_\al\in\mathsf I_\al\\ \al\ne r}}
 \sum_{i_r=1}^N |T_{i_1i_2i_3i_4}|^2
 =N^2\sum_x\prod_{\al\ne r}(\mathsf P_{I_{k_\al}})_{xx}
 \le C\prod_{\al\ne r}s_\al=C\ell_2\ell_3\ell_4 .
\]
It is easy to check the same bound for $W$. Since $\mathcal D=T-W$, we obtain
\begin{equation}\label{eq:HS-D-shell}
 \|\mathcal D_{\rm shells}\|_{\rm HS}
 \le \min\bigl\{\ell_1U_{t_0}(\ell_1),\,C\sqrt{\ell_2\ell_3\ell_4}\bigr\}.
\end{equation}
Now set $q_\al=\ell_\al/(Nh_0)\ge1$. 
With \eqref{eq:goe-shell} and \eqref{eq:HS-D-shell}, we get  
\begin{equation}   
 \frac{B_\star}{(Nh_0)^{1+j/2}}
 \le \frac{C\|\mathcal D_{\rm shells}\|_{\rm HS}}{Nh_0q_1\sqrt{q_2q_3q_4}}
 \le C\min\{U_{t_0}(\ell_1),(Nh_0)^{3/2}/\ell_1\}=:S_\star .
\label{eq:Bstar-bound}   
\end{equation}
We have $\E S_\star^2\le CN^{-\kappa_i}$ by \eqref{eq:goe-block-input} when $Nh_0\le\ell_1\le N^{\varepsilon_0}$ and by $(Nh_0)^3/\ell_1^2\le N^{-\varepsilon_0/2}\le N^{-\kappa_i}$ when $\ell_1>N^{\varepsilon_0}$. For each shell assignment, Cauchy--Schwarz on the indices shared by the two copies of $\mathcal D$ bounds the contraction of $D_1,D_2$ by $B_1B_2$. Applying \eqref{eq:goe-contraction-transport-coefficient2} and Cauchy--Schwarz in expectation gives
\begin{equation}
 |I_{\rm init}|\le C(h_*/h_0)^{2-j}
 \sum_{\rm shells}(\E S_1^2\cdot \E S_2^2)^{1/2}
 \le C(\log N)^C(h_*/h_0)^{2-j}N^{-\kappa_i}.
\label{eq:I-init-bound}      
\end{equation}
For the second inequality, \eqref{gn:eq:max-tail} bounds $\max_i|\lambda_i|$ by $N^C$ with high probability, leaving $\OO(\log N)$ shells for each of the four pair indices. 

\medskip
\noindent\textbf{Drift term.} 
At time $t$, we apply \eqref{eq:goe-shell} with shells of height $h=h(t)$ instead of $h_0$. In each copy $\star$ of $\mathcal D$, define $B_\star$ and $S_\star$ at this height and order the four shell sizes as $\ell_1\ge\cdots\ge\ell_4$. If $Nh\le\ell_1\le Nh_0$, then \eqref{eq:Aj-0} gives $\E U_t(\ell_1)^2\le16Y_t(\ell_1/N)\le16\mathcal Y$. Otherwise, the same argument as above gives $\E S_\star^2\le CN^{-\kappa_i}$. Thus, we have 
\begin{equation}\label{eq:ES-star-two-cases}
 \E S_\star^2\le C
 \begin{cases}
 \mathcal Y,&Nh\le\ell_1\le Nh_0,\\
 N^{-\kappa_i},&\ell_1>Nh_0.
 \end{cases}
\end{equation}
Fix a pair $e\in\mathcal P$, write $z=z_{e,t}$ and $w=w_{e,t}$, and set $D_t(\xi)=\diag(\diag G_t(\xi)-m_{\sqrt t}(\xi)\one)$. The drift $B_e(t)$ in \eqref{eq:goe-Aj-transport-evolution} is given by the divided difference of $G_tD_tG_t$ at $z,w$, with the transport factor $a_{e,t}$. Since $|\im z|,|\im w|\ge ch$, take $\Gamma$ to be the positively oriented boundary of the union of the disks of radius $ch/4$ centered at $z$ and $w$. Cauchy's formula gives
\begin{equation}      
 hB_e(t)=\frac{a_{e,t}}{2\pi\ii}\oint_\Gamma
 (hG_t(\xi))D_t(\xi)(hG_t(\xi))\,
 \frac{h\,\dd\xi}{(\xi-z)(\xi-w)},\qquad
 \oint_\Gamma\frac{h\,|\dd\xi|}{|\xi-z|\,|\xi-w|}\le C.
\label{eq:contour-Gt-integral}
\end{equation}
Note that for some fixed $b'\ge b$, every $\xi\in\Gamma$ satisfies $|\re\xi-E|\le b'h$ and $h/b'\le|\im\xi|\le b'h$.

Write $\omega_\xi(y)=h/(y-\xi)$. For a shell $I_r$ at height $h$, let $\mathsf P_r=\mathbf 1_{I_r}(H_t)$ and $s_r=2^rNh$. By the spectral theorem and \eqref{eq:shell-bound}, with high probability,
\begin{equation}\label{eq:contour-Gt}
 hG_t(\xi)=\omega_\xi(H_t),\qquad
 \sup_{\xi\in\Gamma}\|\mathsf P_r\omega_\xi(H_t)\|
 \le \sup_{\xi\in\Gamma,\,y\in I_r}|\omega_\xi(y)|
 \le C\frac{Nh}{s_r},\qquad
 \operatorname{rank}\mathsf P_r\le Cs_r .
\end{equation}
Since the spectral projections commute with $\omega_\xi(H_t)$, the contour formula yields
\[
 \mathsf P_k(hB_e(t))\mathsf P_l
 =\frac{a_{e,t}}{2\pi\ii}\oint_\Gamma
 (\mathsf P_k\omega_\xi(H_t))\,
 (\mathsf P_k D_t(\xi)\mathsf P_l)\,
 (\omega_\xi(H_t)\mathsf P_l)
 \frac{h\,\dd\xi}{(\xi-z)(\xi-w)} .
\]
By \eqref{eq:goe-transport-diagonal-law}, $\sup_{\xi\in\Gamma}\|D_t(\xi)\|\le CN^{-\al}$ with high probability. The second bound in \eqref{eq:contour-Gt-integral} and \eqref{eq:contour-Gt} therefore give
\begin{align*}
 \|\mathsf P_k(hB_e(t))\mathsf P_l\|
 &\le C|a_{e,t}|\frac{Nh}{s_k}\frac{Nh}{s_l}\sup_{\xi\in\Gamma}\|D_t(\xi)\|
 \le C|a_{e,t}|N^{-\al}\frac{(Nh)^2}{s_k s_l},\\
 \|\mathsf P_k(hB_e(t))\mathsf P_l\|_{\rm HS}
 &\le \sqrt{\min\{\operatorname{rank}\mathsf P_k,\operatorname{rank}\mathsf P_l\}}\,
       \|\mathsf P_k(hB_e(t))\mathsf P_l\| \le C|a_{e,t}|N^{-\al}\frac{(Nh)^2}{s_k s_l}\sqrt{\min\{s_k,s_l\}} .
\end{align*}
When $e$ joins the two copies of $\mathcal D$, we contract its two indices using the first operator norm bound. When $e$ is internal to one copy, the second Hilbert--Schmidt bound supplies the factor $\sqrt{\min\{s_k,s_l\}}$ in \eqref{eq:goe-shell}. Dividing by $h$ to recover $B_e(t)$, we obtain the following bound on the absolute contribution of each shell assignment to the integrand, where the inequality uses \eqref{eq:goe-four-transport-factors} and Cauchy--Schwarz:
\[
 \frac{CN^{-\al}}{h}
 \frac{\prod_{e'\in\mathcal P}|a_{e',t}|}{(Nh_*)^{2+j}}\E[B_1B_2]
 \le \frac{CN^{-\al}}{h}\left(\frac{h_*}{h}\right)^{2-j}
       (\E S_1^2\,\E S_2^2)^{1/2}.
\]
Summing over the shells as in \eqref{eq:I-init-bound} and applying \eqref{eq:ES-star-two-cases}, we obtain
\begin{align*}
 |I_{\rm drift}|
 &\le C(\log N)^C N^{-\al}(\mathcal Y+N^{-\kappa_i})
       \int_{t_0}^{t_*}\left(\frac{h_*}{h}\right)^{2-j}\frac{\dd t}{h} \le C(\log N)^C N^{-\al}(\mathcal Y+N^{-\kappa_i})\log(h_0/h_*).
\end{align*}
Absorbing $\log(h_0/h_*)$ into the logarithmic factor proves \eqref{eq:goe-block-drift}.

\medskip
\noindent\textbf{Quadratic covariation.} 
For a differentiable function $F$, write $F^{[1]}(x,y)=(F(x)-F(y))/(x-y)$ for $x\ne y$ and $F^{[1]}(x,x)=F'(x)$. In the eigenbasis $\p{\psi_a}$ of $H_t$, the martingale part of $X_e(t)$ has matrix elements
\[
 \langle\psi_a,\dd M_e\psi_b\rangle
 =a_{e,t}F^{[1]}_{z_{e,t},w_{e,t}}(\lambda_a,\lambda_b)
 \sum_x\psi_a(x)\psi_b(x)\,\dd B_x(t-\lambda_r^2).
\]
For distinct $e,f\in\mathcal P$, using the quadratic variations of independent Brownian motions and the decomposition $T=W+\mathcal D$ of the overlap in \eqref{eq:Tijkl}, we get 
\begin{equation}\label{eq:goe-pair-covariation}
\begin{aligned}
 \langle\psi_a,\dd M_e\psi_b\rangle\langle\psi_c,\dd M_f\psi_d\rangle
 &=a_{e,t}a_{f,t}\frac{W_{abcd}+\mathcal D_{abcd}}{Nh}\frac{\dd t}{h} \bigl[hF^{[1]}_{z_{e,t},w_{e,t}}(\lambda_a,\lambda_b)\bigr]
 \bigl[hF^{[1]}_{z_{f,t},w_{f,t}}(\lambda_c,\lambda_d)\bigr].
\end{aligned}
\end{equation}
Again, Cauchy's formula gives the contour representation
\begin{equation}      
 hF^{[1]}_{z,w}(x,y)=-\frac{1}{2\pi\ii}\oint_\Gamma
 \omega_\xi(x)\omega_\xi(y)\frac{h\,\dd\xi}{(\xi-z)(\xi-w)} .
\label{eq:contour-hF1}
\end{equation}
Fix distinct pairs $e=\{r_1,r_2\}$ and $f=\{r_3,r_4\}$ in $\mathcal P$, and write $h=h(t)$. The contribution of the $W$ term in \eqref{eq:goe-pair-covariation} to $I_{\rm quad}$ is
\begin{equation}\label{eq:goe-quad-W-contribution}
\begin{aligned}
 I_{\rm quad}^{e,f}(W)
 &=\frac{1}{(Nh_*)^{2+j}}\int_{t_0}^{t_*}
   \frac{\prod_{e'\in\mathcal P}a_{e',t}}{Nh}\,\frac{\dd t}{h}\\
 &\quad\times\E\sum_{i_1,\ldots,i_8=1}^N
   \mathcal D_{i_1i_2i_3i_4}(t)\,\mathcal D_{i_5i_6i_7i_8}(t)\,
   \prod_{\substack{e'=\{r,s\} \in\mathcal P\setminus\{e,f\}}}
       \delta_{i_ri_s}F_{z_{e',t},w_{e',t}}(\lambda_{i_r})\\
 &\quad\times W_{i_{r_1}i_{r_2}i_{r_3}i_{r_4}}\,
   \bigl[hF^{[1]}_{z_{e,t},w_{e,t}}(\lambda_{i_{r_1}},\lambda_{i_{r_2}})\bigr]\,
   \bigl[hF^{[1]}_{z_{f,t},w_{f,t}}(\lambda_{i_{r_3}},\lambda_{i_{r_4}})\bigr].
\end{aligned}
\end{equation}
Replacing $W_{i_{r_1}i_{r_2}i_{r_3}i_{r_4}}$ in the last line by $\mathcal D_{i_{r_1}i_{r_2}i_{r_3}i_{r_4}}(t)$ gives $I_{\rm quad}^{e,f}(\mathcal D)$. Thus
\[
 I_{\rm quad}=\sum_{\{e,f\}\subset\mathcal P,\,e\ne f}
 \bigl(I_{\rm quad}^{e,f}(W)+I_{\rm quad}^{e,f}(\mathcal D)\bigr).
\]
To obtain \eqref{eq:goe-quad-W-contribution}, we substitute \eqref{eq:goe-pair-covariation} into the quadratic covariation term in \eqref{eq:goe-Aj-transport-evolution} and retain the contribution of $W$.
For each of the two remaining pairs $e'=\{r,s\}\in\mathcal P\setminus\{e,f\}$, \eqref{eq:resolvent-X} gives
\[
 \langle\psi_{i_r},X_{e'}(t)\psi_{i_s}\rangle
 =a_{e',t}\,\delta_{i_ri_s}F_{z_{e',t},w_{e',t}}(\lambda_{i_r}).
\]
The sums over the site indices yield the two factors of $\mathcal D$. Indeed, by multilinearity, \eqref{eq:four-linear}, and the orthonormality of the eigenvectors, we have 
 \begin{align*}
 \sum_{x_1,\ldots,x_4}\mathcal Q(\mathbf e_{x_1},\ldots,\mathbf e_{x_4})
       \prod_{r=1}^4\psi_{i_r}(x_r)
 &=\mathcal Q(\psi_{i_1},\ldots,\psi_{i_4}) =T_{i_1i_2i_3i_4}(t)-W_{i_1i_2i_3i_4}
 =\mathcal D_{i_1i_2i_3i_4}(t).
 \end{align*}
The same calculation for $x_5,\ldots,x_8$ gives $\mathcal D_{i_5i_6i_7i_8}(t)$.

We next apply \eqref{eq:contour-hF1} to the two divided differences in \eqref{eq:goe-quad-W-contribution}, with contour variables $\xi$ for $e$ and $\zeta$ for $f$.
For fixed $\xi$ and $\zeta$, each of the three pairings in \eqref{eq:covariance-Y} identifies two pairs of eigenvalue indices.
At each shared index, the two weights combine according to $\omega_\xi(y)\omega_\zeta(y)=F_{\xi,\zeta}(y)$.
Thus, we get 
\begin{align*}
 &W_{i_{r_1}i_{r_2}i_{r_3}i_{r_4}}\,
 \omega_\xi(\lambda_{i_{r_1}})\omega_\xi(\lambda_{i_{r_2}})
 \omega_\zeta(\lambda_{i_{r_3}})\omega_\zeta(\lambda_{i_{r_4}})\\
 &\quad=\delta_{i_{r_1}i_{r_2}}\delta_{i_{r_3}i_{r_4}}\,
   F_{\xi,\xi}(\lambda_{i_{r_1}})F_{\zeta,\zeta}(\lambda_{i_{r_3}}) +\delta_{i_{r_1}i_{r_3}}\delta_{i_{r_2}i_{r_4}}\,
   F_{\xi,\zeta}(\lambda_{i_{r_1}})F_{\xi,\zeta}(\lambda_{i_{r_2}}) +\delta_{i_{r_1}i_{r_4}}\delta_{i_{r_2}i_{r_3}}\,
   F_{\xi,\zeta}(\lambda_{i_{r_1}})F_{\xi,\zeta}(\lambda_{i_{r_2}}).
\end{align*}
For each term, let $\mathcal P'$ consist of the two pairs specified by its Kronecker deltas and the two pairs in $\mathcal P\setminus\{e,f\}$. Assign to each of the first two pairs its displayed weight $F'_{e'}$, and set \smash{$F'_{e'}=F_{z_{e',t},w_{e',t}}$} on $\mathcal P\setminus\{e,f\}$. By \eqref{eq:norm-contraction}, the second and third lines of \eqref{eq:goe-quad-W-contribution} can be written as
\begin{equation}\label{eq:reduction-to-A'}
 \E\sum_{i_1,\ldots,i_8=1}^N
 \mathcal D_{i_1i_2i_3i_4}(t)\mathcal D_{i_5i_6i_7i_8}(t)
 \prod_{e'=\{r,s\}\in\mathcal P'}\delta_{i_ri_s}F'_{e'}(\lambda_{i_r})
 =(Nh)^{2+j'}A_{j'},\qquad j'=j(\mathcal P').
\end{equation}
In $\mathcal P$, the first copy of $\mathcal D$ has four positions, of which $2j$ belong to internal pairs, and $4-2j$ pairs join the two copies. Replacing $e$ and $f$ removes at most two such pairs, so
\begin{equation}\label{eq:j'condition}
 4-2j'\ge (4-2j)-2,\qquad 0\le j'\le\min\{j+1,2\}.
\end{equation}
The case $j'=j+1$ occurs precisely when $e$ and $f$ both join the two copies and are replaced by one internal pair in each copy. The second bound in \eqref{eq:contour-Gt-integral} applies to each divided difference, and the contour points satisfy the pole conditions in \eqref{eq:goe-contraction-supremum} for a fixed $b'\ge b$. Thus, inserting \eqref{eq:reduction-to-A'} into \eqref{eq:goe-quad-W-contribution}, we obtain
\begin{align}
 \absb{I_{\rm quad}^{e,f}(W)}
 &\le C\max_{0\le j'\le\min\{j+1,2\}}\int_{t_0}^{t_*}
 \frac{(Nh)^{2+j'}}{(Nh_*)^{2+j}}\,
 \frac{\prod_{e'\in\mathcal P}|a_{e',t}|}{Nh}\,
 \mathcal A_{j'}(t,h;b')\,\frac{\dd t}{h}\notag\\
 &\le C\max_{0\le j'\le\min\{j+1,2\}}\int_{t_0}^{t_*}
 \left(\frac{h_*}{h}\right)^{2-j}(Nh)^{j'-j-1}
 \mathcal A_{j'}(t,h;b')\,\frac{\dd t}{h}\notag\\
 &\le C\log\!\left(\frac{h_0}{h_*}\right)
 \max_{0\le j'\le\min\{j+1,2\}}(Nh_*)^{j'-j-1}
 \sup_{t_0\le t\le t_*}\mathcal A_{j'}(t,h(t);b'),
 \label{eq:goe-wick-transport}
\end{align}
where the second inequality follows from \eqref{eq:goe-four-transport-factors}. For the last inequality, we used $h=h(t)\ge h_*$ and $j'-j-1\le0$, while $\int_{t_0}^{t_*}\dd t/h(t)=\log(h_0/h_*)$. This gives the maximum term in \eqref{eq:goe-block-covariance-error}.

To estimate $I_{\rm quad}^{e,f}(\mathcal D)$, replace $W$ in the last line of \eqref{eq:goe-quad-W-contribution} by $\mathcal D(t)$ and apply \eqref{eq:contour-hF1} to both divided differences, using $\xi$ for $e$ and $\zeta$ for $f$.
As in the drift estimate, assign to each position $\alpha$ a shell $I_{k_\alpha}$ at height $h=h(t)$, and write $\mathsf I_\alpha=\{i:\lambda_i\in I_{k_\alpha}\}$ and $s_\alpha=2^{k_\alpha}Nh$. For each remaining pair $e'=\{r,s\}\in\mathcal P\setminus\{e,f\}$, we order its positions so that $r<s$.
The weight at position $\alpha$ is now given by
\[
 \mathbf w_\alpha(i)=
 \begin{cases}
 \omega_\xi(\lambda_i),&\alpha\in e,\\
 \omega_\zeta(\lambda_i),&\alpha\in f,\\
 \omega_{z_{e',t}}(\lambda_i),&\alpha=r\text{ in a remaining pair }e'=\{r,s\},\\
 \omega_{w_{e',t}}(\lambda_i),&\alpha=s\text{ in a remaining pair }e'=\{r,s\}.
 \end{cases}
\]
Let $\Lambda_1=\{1,2,3,4\}$ and $\Lambda_2=\{5,6,7,8\}$. In copy $\star$, the selected positions are $K_\star=\Lambda_\star\cap(e\cup f)$, and the remaining internal pairs are $J_\star=\{e'\in\mathcal P\setminus\{e,f\}:e'\subset\Lambda_\star\}$. Write $\mathbf a_\star=(i_\alpha)_{\alpha\in K_\star}$ for the selected indices. The tuple $\mathbf b$ contains one common index for each remaining pair that joins the two copies. With $\mathbf b$ and $\mathbf a_\star$ fixed, we sum over the index $n_{e'}$ for each $e'\in J_\star$ to obtain
\[
 D_\star(\mathbf b,\mathbf a_\star)
 =\sum_{(n_{e'})_{e'\in J_\star}}
   \mathcal D_{(i_\alpha)_{\alpha\in\Lambda_\star}}(t)
   \prod_{\alpha\in\Lambda_\star}\mathbf w_\alpha(i_\alpha),
 \qquad i_r=i_s=n_{e'}\in\mathsf I_r
 \quad\text{for }e'=\{r,s\}\in J_\star .
\]
By \eqref{eq:contour-Gt}, each weight satisfies $|\mathbf w_\alpha(i)|\le CNh/s_\alpha$ on its shell. Applying Cauchy--Schwarz to each internal sum as in \eqref{eq:goe-shell}, and using the rank bound in \eqref{eq:shell-bound}, we get
\[
 \pB{\sum_{\mathbf b,\mathbf a_\star}|D_\star(\mathbf b,\mathbf a_\star)|^2}^{1/2}
 \le B_\star:=
 C\big\|(\mathcal D_{(i_\alpha)_{\alpha\in\Lambda_\star}}(t))_{i_\alpha\in\mathsf I_\alpha}\big\|_{\rm HS}
 \prod_{\alpha\in\Lambda_\star}\frac{Nh}{s_\alpha}
 \prod_{\{r,s\}\in J_\star}\sqrt{\min(s_r,s_s)} .
\]
Write the selected factor as a matrix with entries $(\mathcal D_{\rm sel})_{\mathbf a_1,\mathbf a_2}=\mathcal D_{i_{r_1}i_{r_2}i_{r_3}i_{r_4}}(t)$. We also define $(T_{\rm sel})_{\mathbf a_1,\mathbf a_2}$ and \smash{$(W_{\rm sel})_{\mathbf a_1,\mathbf a_2}$} in the same way.
Suppose one of the sets $K_\star$ is empty, say $K_1=\varnothing$. Then all four selected positions lie in $K_2=\{5,6,7,8\}$, so $\mathcal D_{\rm sel}$ has a single row indexed by the empty tuple and one column for each $\mathbf a_2=(i_5,i_6,i_7,i_8)\in\mathsf I_5\times\cdots\times\mathsf I_8$. 
For general $K_1,K_2$, Cauchy--Schwarz gives
\begin{align*}
 \absB{\sum_{\mathbf b,\mathbf a_1,\mathbf a_2}
 D_1(\mathbf b,\mathbf a_1)(\mathcal D_{\rm sel})_{\mathbf a_1,\mathbf a_2}
 D_2(\mathbf b,\mathbf a_2)}
 &\le \|\mathcal D_{\rm sel}\|\sum_{\mathbf b}
 \|D_1(\mathbf b,\cdot)\|_2\,\|D_2(\mathbf b,\cdot)\|_2 \le \|\mathcal D_{\rm sel}\|B_1B_2 .
\end{align*}
This bound is uniform in $\xi,\zeta$, and each contour kernel has bounded absolute integral by \eqref{eq:contour-Gt-integral}. Thus the absolute contribution of this shell assignment to $I_{\rm quad}^{e,f}(\mathcal D)$ over $[t_0,t_*]$ is bounded by
\begin{equation}\label{eq:DDD-contributions}
 C\int_{t_0}^{t_*}\frac{\prod_{e'\in\mathcal P}|a_{e',t}|}{(Nh_*)^{2+j}\,Nh}
 \E[B_1B_2\|\mathcal D_{\rm sel}\|]\,\frac{\dd t}{h}
 \le C\int_{t_0}^{t_*}\left(\frac{h_*}{h}\right)^{2-j}
 \frac{\E[B_1B_2\|\mathcal D_{\rm sel}\|]}{(Nh)^{3+j}}\,\frac{\dd t}{h},
\end{equation}
where the inequality follows from \eqref{eq:goe-four-transport-factors}.

We estimate the RHS of \eqref{eq:DDD-contributions} according to the largest of the four selected shell sizes. Suppose first that $\max_{\alpha\in e\cup f}s_\alpha\le Nh_0$. Then all four selected shells lie in $[E-h_0,E+h_0]$, so \eqref{eq:Ut-ell} and \eqref{eq:scale-Vweight} give
$\|\mathcal D_{\rm sel}\|\le\|\mathcal D_{\rm sel}\|_{\rm HS}\le\sqrt{\mathcal V(P_{Nh_0})}\le Nh_0N^{-c_{\ref{lem:goe-relative}}/2}$
with high probability. Since $|J_\star|\le j$, \eqref{eq:Bstar-bound} at height $h$ gives $B_\star\le C(Nh)^{1+j/2}S_\star$. Applying Cauchy--Schwarz and \eqref{eq:ES-star-two-cases}, we obtain
\begin{equation}\label{eq:B1B2Dsel}
 \frac{\E[B_1B_2\|\mathcal D_{\rm sel}\|]}{(Nh)^{3+j}}
 \le C\frac{h_0}{h}N^{-c_{\ref{lem:goe-relative}}/2}
       (\mathcal Y+N^{-\kappa_i})
 \le C N^{-2\fc_0}(\mathcal Y+N^{-\kappa_i}).
\end{equation}
Suppose now that $\max_{\alpha\in e\cup f}s_\alpha>Nh_0$. For each nonempty $K_\star$, choose $\al_\star\in K_\star$ such that $s_{\al_\star}=\max_{\alpha\in K_\star}s_\alpha$. We claim that
\begin{equation}\label{eq:Dsel-bound}
 \|\mathcal D_{\rm sel}\|\le C
 \prod_{\star:K_\star\ne\varnothing}
 \prod_{\alpha\in K_\star\setminus\{\al_\star\}}\sqrt{s_\alpha}.
\end{equation}
If either $K_1$ or $K_2$ is empty, $\mathcal D_{\rm sel}$ is a row or column vector, and \eqref{eq:Dsel-bound} follows directly from \eqref{eq:HS-D-shell}.
Assume now that both $K_1$ and $K_2$ are nonempty. For each copy $\star$, list the positions in $K_\star$ as $\beta_1,\ldots,\beta_k$, with $\beta_k=\al_\star$. Here $k=|K_\star|\in\{1,2,3\}$. For any array
$u=(u_{j_1,\ldots,j_k})\in\ell^2(\mathsf I_{\beta_1}\times\cdots\times\mathsf I_{\beta_k})$,
define
\[
 \Phi_u(x)=\sum_{j_1\in\mathsf I_{\beta_1}}\cdots
  \sum_{j_k\in\mathsf I_{\beta_k}}
  u_{j_1,\ldots,j_k}\,\psi_{j_1}(x)\cdots\psi_{j_k}(x).
\]
Write $\mathbf j=(j_1,\ldots,j_{k-1})$. Applying Cauchy--Schwarz in $\mathbf j$ at each site $x$ and then using \eqref{eq:shell-bound}, we obtain
\begin{align*}
 \|\Phi_u\|_2^2
 &\le \sum_x\left(\prod_{p=1}^{k-1}(\mathsf P_{I_{k_{\beta_p}}})_{xx}\right)
       \sum_{\mathbf j}\absB{\sum_{j_k\in\mathsf I_{\beta_k}}
             u_{\mathbf j,j_k}\psi_{j_k}(x)}^2\\
 &\le C\left(\prod_{p=1}^{k-1}\frac{s_{\beta_p}}{N}\right)
       \sum_{\mathbf j}\sum_x\absB{\sum_{j_k\in\mathsf I_{\beta_k}}
             u_{\mathbf j,j_k}\psi_{j_k}(x)}^2
 = C\|u\|_2^2\prod_{\alpha\in K_\star\setminus\{\al_\star\}}\frac{s_\alpha}{N}.
\end{align*}
The equality follows from orthonormality of the eigenvectors in the sum over $j_k$.
For unit vectors $u$ and $v$ in the row and column index spaces of $T_{\rm sel}$, respectively, \eqref{eq:Tijkl} gives
\[
 |\langle u,T_{\rm sel}v\rangle|
 =N\absB{\sum_x\overline{\Phi_u(x)}\Phi_v(x)}
 \le N\|\Phi_u\|_2\|\Phi_v\|_2
 \le C\prod_{\star=1}^2\prod_{\alpha\in K_\star\setminus\{\al_\star\}}\sqrt{s_\alpha}.
\]
Indeed, since $|K_1|+|K_2|=4$, the two factors of $N^{-1/2}$ cancel the prefactor $N$. It is straightforward to check the same bound for $W_{\rm sel}$. This proves \eqref{eq:Dsel-bound} since $\mathcal D_{\rm sel}=T_{\rm sel}-W_{\rm sel}$.

Fix a copy $\star$ and let $\ell_1\ge\cdots\ge\ell_4$ be its four shell sizes in decreasing order. Each pair in $J_\star$ contributes the square root of the smaller of its two shell sizes, while \eqref{eq:Dsel-bound} omits a largest shell in $K_\star$ whenever $K_\star$ is nonempty. Since the pairs in $J_\star$ are disjoint from one another and from $K_\star$, the square-root factors come from distinct positions and omit at least one position of size $\ell_1$.
Each of $e$ and $f$ contributes at most one position to $K_\star$, plus one more if the pair is internal to this copy. Exactly $j-|J_\star|$ of the two pairs are internal, so $|K_\star|\le 2+j-|J_\star|$. Together with $|J_\star|\le j$, this gives $|J_\star|+(|K_\star|-1)_+\le j+1$. Since $\ell_d/(Nh)\ge1$, we obtain
\begin{align*}
 \prod_{\{r,s\}\in J_\star}\sqrt{\min(s_r,s_s)}
 \prod_{\alpha\in K_\star\setminus\{\al_\star\}}\sqrt{s_\alpha}
 &\le (Nh)^{\frac{|J_\star|+(|K_\star|-1)_+}{2}}
       \prod_{d=2}^4\sqrt{\frac{\ell_d}{Nh}} \le (Nh)^{(j+1)/2}\prod_{d=2}^4\sqrt{\frac{\ell_d}{Nh}},
\end{align*}
where the product over $\al$ is understood to be $1$ if $K_\star=\varnothing$. Substituting this estimate into the definition of $B_\star$ in \eqref{eq:goe-shell} and applying \eqref{eq:Bstar-bound} at height $h$, we get
\begin{align*}
 B_\star\prod_{\alpha\in K_\star\setminus\{\al_\star\}}\sqrt{s_\alpha}
 &\le C(Nh)^{(j+1)/2}\|\mathcal D_{\rm shells}\|_{\rm HS}
      \prod_{d=1}^4\frac{Nh}{\ell_d}
      \prod_{d=2}^4\sqrt{\frac{\ell_d}{Nh}}
 \le C(Nh)^{(3+j)/2}S_\star .
\end{align*}
Multiplying the bounds for the two copies, using \eqref{eq:Dsel-bound}, and applying Cauchy--Schwarz, we obtain
\begin{equation}\label{eq:B1B2Dsel2}
 \frac{\E[B_1B_2\|\mathcal D_{\rm sel}\|]}{(Nh)^{3+j}}
 \le C(\E S_1^2\,\E S_2^2)^{1/2}
 \le C N^{-\kappa_i/2}(\mathcal Y+N^{-\kappa_i})^{1/2}.
\end{equation}
For the last inequality, recall that $\max_{\alpha\in e\cup f}s_\alpha>Nh_0$. By symmetry, we may assume that the first copy contains a shell of size greater than $Nh_0$. Then \eqref{eq:ES-star-two-cases} gives $\E S_1^2\le CN^{-\kappa_i}$ and $\E S_2^2\le C(\mathcal Y+N^{-\kappa_i})$.

We insert \eqref{eq:B1B2Dsel} and \eqref{eq:B1B2Dsel2} into \eqref{eq:DDD-contributions} and sum over the shell assignments as in \eqref{eq:I-init-bound}.
The time integral is again bounded by $\int_{t_0}^{t_*}\dd t/h(t)=\log(h_0/h_*)$. Applying Young's inequality to the term $N^{-\kappa_i/2}\sqrt{\mathcal Y}$ in \eqref{eq:B1B2Dsel2} and summing over the six unordered pairs $\{e,f\}$, we obtain
\[
 \sum_{\{e,f\}\subset\mathcal P,\,e\ne f}|I_{\rm quad}^{e,f}(\mathcal D)|
 \le C(\log N)^C\bigl(N^{-\kappa_i+2\fc_0}+N^{-2\fc_0}\mathcal Y\bigr).
\]
Combining this estimate with \eqref{eq:goe-wick-transport} proves \eqref{eq:goe-block-covariance-error}.
\end{proof}

\section{Quantum unique ergodicity}\label{sec:que-general-proof}

We prove \Cref{thm:que-general-fixed}. Write \(A^\circ=\diag(\mathring a)\) with \(\mathring a\perp\one\). Since \(\|A\|\le1\), we have \(\|\mathring a\|_2^2\le N\) and \(\|A^\circ\|\le2\).
We first consider the Brownian endpoint \(H(\tg)\) in \eqref{eq:ng-slab}, where \(\tg=N^{-1+\gamma}\) and \(\gamma\) is given by \eqref{eq:ng-exponents}.
Fix \(0<e<\min\{\varepsilon_{\max},\gamma/2\}\) and set \(h=N^{-1+e}\).
We prove that for some constant \(c>0\),
\begin{equation}\label{eq:que-general-endpoint-form}
 \sup_{|v|\le2d-\kappa/2}
 \E\,h\Tr(R_h(v) A^\circ R_h(v) A^\circ)\le C N^{-c}\|\mathring a\|_2^2,
 \qquad R_h(v):=\im(H(\tg)-v-\ii h)^{-1}.
\end{equation}
Indeed, we fix \(|v|\le2d-\kappa/2\) and apply \Cref{lem:goe-frozen-input} with \(u=\tg\) and \(z_*=v+\ii h\). At the terminal time, \(r:=\eta_1\asymp h\) and \(\mathfrak s=1\).
By \eqref{eq:Lloops} and the symmetry of \(\mathcal G_1\), 
\(\cL-\re\cL^+=2r(\im\mathcal G_1)\odot(\im\mathcal G_1)\).
Since \(\mathring a\perp\one\), it follows from \eqref{eq:goe-signed-loop-decay} and \eqref{eq:Lquad-one-perp} that, for every fixed \(D>0\), with probability at least \(1-N^{-D}\),
\begin{equation}\label{eq:tr-RARA}
 2r\Tr\bigl((\im\mathcal G_1)A^\circ(\im\mathcal G_1)A^\circ\bigr)
 =\mathring a^\top(\cL-\re\cL^+)\mathring a
 \le N^{-c}\|\mathring a\|_2^2.
\end{equation}
To transfer this bound to \(R_h(v)\), let \(G(z_*)=(H(\tg)-z_*\Id)^{-1}\).
Since \(\|\eta_1\mathcal G_1\|\le C\) and \(\|\bepsilon\|_\infty=\oo(1)\), the second identity in \eqref{two-identities} gives
\[
 \|G(z_*)f\|_2\le\|\mathcal G_1 f\|_2+\oo(1)\|G(z_*)f\|_2
\]
for every vector \(f\). Solving this inequality for $\|G(z_*)f\|_2$ and applying Ward's identity, we obtain
\[
 \langle f,R_h(v)f\rangle=h\|G(z_*)f\|_2^2
 \le Ch\|\mathcal G_1 f\|_2^2\le C\langle f,(\im\mathcal G_1)f\rangle \implies 0\preceq R_h(v)\preceq C\im\mathcal G_1.
\]
Since \(A^\circ X A^\circ\succeq0\) whenever \(X\succeq0\), we may apply the above inequality successively to the two factors \(R_h(v)\) in the trace and get 
\[
 h\Tr\bigl(R_h(v)A^\circ R_h(v)A^\circ\bigr)
 \le Cr\Tr\bigl((\im\mathcal G_1)A^\circ(\im\mathcal G_1)A^\circ\bigr)
 \le C N^{-c}\|\mathring a\|_2^2,
\]
where we used \eqref{eq:tr-RARA} in the second step. Taking the expectation of this inequality on the good event and using the deterministic bound \(h\Tr(R_h(v)A^\circ R_h(v)A^\circ)\le h^{-1}\|\mathring a\|_2^2\) on the exceptional event, we get \eqref{eq:que-general-endpoint-form}. 

As in \eqref{eq:comparison-X}, we separate the common Gaussian shift \(\xi=N^{-1}\sum_x B_x(\tg)\) from the centered increments. The shift has variance \(\sigma^2=\tg/N\) and is independent of \(H^\circ=H(\tg)-\xi\Id\). Let \(\{\psi_i\}\) be an orthonormal eigenbasis of \(H^\circ\) with corresponding eigenvalues \(e_i\). Then \(H(\tg)\psi_i=(e_i+\xi)\psi_i\).
Writing \(p_h(x)=h/[\pi(x^2+h^2)]\) for the Poisson kernel, we have
\(R_h(v)\psi_i=\pi p_h(e_i+\xi-v)\psi_i\). Hence
\begin{equation}\label{eq:trace-expansion}
 h\Tr\bigl(R_h(v)A^\circ R_h(v)A^\circ\bigr)
 =\pi^2 h\sum_{i,j}p_h(e_i+\xi-v)p_h(e_j+\xi-v)\,\bigl|\avg{\psi_i,A^\circ\psi_j}\bigr|^2.
\end{equation}
Condition on \(H^\circ\) and let \(\phi_\sigma\) denote the Gaussian density of \(\xi\). Fix \(i,j\) with \(|e_i-e_j|\le h\). To bound the Gaussian density from below relative to \(\phi_\sigma(v-e_i)\), choose \(\theta\in\{-1,1\}\) so that \(\theta(v-e_i)\le0\).
Restricting the integral to \(\xi=v-e_i+\theta s\) with \(0\le s\le h\), we obtain
\begin{align}
 \E_\xi\!\left[h p_h(e_i+\xi-v)p_h(e_j+\xi-v)\right]
 &\ge h\int_0^h p_h(s)p_h(e_j-e_i+\theta s)\,\phi_\sigma(v-e_i+\theta s)\,\dd s \notag\\
 &\ge h\int_0^h \frac{1}{2\pi h}\,\frac{1}{5\pi h}\,
 \exp\!\left(-\frac{2\theta s(v-e_i)+s^2}{2\sigma^2}\right)\phi_\sigma(v-e_i)\,\dd s \notag\\
 &\ge \frac{e^{-h^2/(2\sigma^2)}}{10\pi^2}\,\phi_\sigma(v-e_i)
 \ge \frac{e^{-1/2}}{10\pi^2}\,\phi_\sigma(v-e_i).
 \label{eq:trace-expansion2}
\end{align}
Here we used \(|e_j-e_i+\theta s|\le2h\), \(2\theta s(v-e_i)+s^2\le h^2\), and \(h\le\sigma\) since \(e<\gamma/2\). For \(0<q\le h/2\), set \(I_q=[E-q,E+q]\). If both shifted eigenvalues lie in \(I_q\), then \(|e_i-e_j|\le2q\le h\). Thus
\[
 \Pp\bigl(e_i+\xi,e_j+\xi\in I_q\mid H^\circ\bigr)
 \le \mathbf1_{\{|e_i-e_j|\le h\}}\int_{I_q}\phi_\sigma(v-e_i)\,\dd v.
\]
In \eqref{eq:trace-expansion}, we retain only the terms with \(|e_i-e_j|\le h\) and apply \eqref{eq:trace-expansion2} to their conditional expectations.
Integrating over \(I_q\), using the preceding probability bound, and averaging over \(H^\circ\), we obtain
\begin{equation}\label{eq:que-general-shift}
 \E\sum_{e_i+\xi,e_j+\xi\in I_q}\bigl|\avg{\psi_i,A^\circ\psi_j}\bigr|^2
 \le C\int_{I_q}\E\,h\Tr\bigl(R_h(v)A^\circ R_h(v)A^\circ\bigr)\,\dd v
 \le CqN^{-c}\|\mathring a\|_2^2,
\end{equation}
where the last inequality follows from \eqref{eq:que-general-endpoint-form}. 

Choose the constant $\fc$ and two scales $w$ and $q$ as 
\[
 0<\fc<\min\{e/3,c/6,(\varepsilon_\lambda-\gamma)/3\},\qquad
 w=N^{-1+\fc},\qquad q=N^{-1+3\fc}.
\]
We take $c_{\rm QUE}=\fc$ in \eqref{eq:que-general-compression}. Since $q\le h/2$ for all sufficiently large $N$ and $\|\mathring a\|_2^2\le N$, \eqref{eq:que-general-shift} bounds the expected sum over pairs of eigenvalues of $H(\tg)$ in $I_q$ by $CN^{3\fc-c}$. To transfer this estimate to $H$ by Green's function comparison, we first replace the spectral projection onto $I_w$ by a smooth function of the matrix. For a real symmetric matrix $M'$, define
\[
 \mathcal K(M'):=w\im\bigl(M'-(E+\ii w)\Id\bigr)^{-1},\qquad
 F(M'):=\Tr\bigl(\mathcal K(M')A^\circ\mathcal K(M')A^\circ\bigr).
\]
At the Brownian endpoint, $\mathcal K=\mathcal K(H(\tg))$ satisfies
\[
 \mathcal K\psi_i=k_i\psi_i,\qquad
 k_i=\frac{w^2}{(e_i+\xi-E)^2+w^2},\qquad
 F(H(\tg))=\sum_{i,j}k_i k_j\bigl|\avg{\psi_i,A^\circ\psi_j}\bigr|^2.
\]
Since $0\le k_i\le1$, \eqref{eq:que-general-shift} gives
\[
 \E\sum_{e_i+\xi,e_j+\xi\in I_q} k_i k_j
 \bigl|\avg{\psi_i,A^\circ\psi_j}\bigr|^2
 \le CqN^{-c}\|\mathring a\|_2^2\le CN^{3\fc-c}.
\]
For the remaining terms, we use $k_i\le(w/q)^2$ whenever $e_i+\xi\notin I_q$. By symmetry in $i,j$,
\begin{align*}
 \sum_{\substack{i,j:\,(e_i+\xi,e_j+\xi)\notin I_q^2}}
 k_i k_j\bigl|\avg{\psi_i,A^\circ\psi_j}\bigr|^2
 &\le 2\sum_j k_j\sum_{i:\,e_i+\xi\notin I_q}
 k_i\bigl|\avg{\psi_i,A^\circ\psi_j}\bigr|^2\\
 &\le 2\left(\frac wq\right)^2\sum_j k_j\|A^\circ\psi_j\|_2^2
 \le 2\left(\frac wq\right)^2\|A^\circ\|^2\Tr\mathcal K.
\end{align*}
By the local law at height $w$ (\Cref{lem:goe-frozen-input,lem:physical-conversion} with $\varepsilon=\fc$), we have, with high probability,
\[
 \Tr\mathcal K=w\sum_x\im\bigl[(H(\tg)-(E+\ii w)\Id)^{-1}\bigr]_{xx}\le CNw.
\]
Since $\Tr\mathcal K\le N$ deterministically, $\E\Tr\mathcal K\le CNw+N^{1-D}\le CNw$ for $D>1$. Combining the two contributions and using $\|A^\circ\|\le2$ and $6\fc<c$, we obtain
\begin{equation}
 \E F(H(\tg))\le C\bigl(N^{3\fc-c}+(w/q)^2Nw\bigr)
 =C\bigl(N^{3\fc-c}+N^{-3\fc}\bigr)\le C N^{-3\fc}.
\label{eq:EG-GOE}      
\end{equation}

Finally, we transfer the bound \eqref{eq:EG-GOE} to the original matrix $H$ using the OU comparison \eqref{eq:ou-observable-cost}. As in \Cref{sec:goe-return}, we take $T=-\log(1-\tg/\lambda^2)$ so that $H_0=H$ and $H_T$ has the same law as $H(\tg)$. Set $z=E+\ii w$ and write $G(s)=(H_s-z\Id)^{-1}$. 
The argument following \eqref{eq:mbg0} shows that the local law \eqref{eq:general-local-law} holds for $H_s$ uniformly in $s\in[0,T]$. Combining this estimate for $\fd=\fc/2$ with \eqref{eq:scalarbounds} yields, for every fixed $D>0$,
\[
\inf_{0\le s\le T}\Pp\!\left(\max_x|G_{xx}(s)|\le C\right)\ge 1-N^{-D}.
\]
To verify \eqref{eq:control-by-AN}, we fix $0<\beta_{\rm cut}<\varepsilon_\lambda$. Set $\tau=\lambda e^{-s/2}(v-V_x)$ and $R_x=(H_s+\tau P_x-z\Id)^{-1}$. On the event $\max_x|G_{xx}(s)|\le C$, we have, uniformly for $|v|,|V_x|\le N^{\beta_{\rm cut}}$,
\[
 |\tau G_{xx}(s)|\le 2C\lambda N^{\beta_{\rm cut}}=\oo(1),\qquad
 |(R_x)_{xx}|={|G_{xx}(s)|}/{|1+\tau G_{xx}(s)|}\le 2C.
\]
We evaluate $\mathcal K$, $F$, and their site derivatives at $H_s+\tau P_x$, keeping $\tau$ fixed when differentiating. Since $\mathcal K=w\im R_x$, \eqref{eq:physical-rank-one} gives
\[
 \Tr|\partial_x^j\mathcal K|
 \le w\Tr|\partial_x^j R_x|
 =j!|(R_x)_{xx}|^{j-1}\im(R_x)_{xx}\le C_j,\qquad 1\le j\le3.
\]
By the product rule and cyclicity of the trace, we have 
\begin{align*}
 \partial_x^3 F
 &=2\Tr\bigl((\partial_x^3\mathcal K)A^\circ\mathcal K A^\circ\bigr)
   +6\Tr\bigl((\partial_x^2\mathcal K)A^\circ(\partial_x\mathcal K)A^\circ\bigr).
\end{align*}
Using $\|\mathcal K\|\le1$ and $\|\partial_x\mathcal K\|\le\Tr|\partial_x\mathcal K|$, we obtain
\[
 |\partial_x^3 F|
 \le \|A^\circ\|^2\bigl(2\Tr|\partial_x^3\mathcal K|\,\|\mathcal K\|
       +6\Tr|\partial_x^2\mathcal K|\,\|\partial_x\mathcal K\|\bigr)\le C.
\]
The deterministic bound $\|\partial_x^j\mathcal K\|\le j!w^{-j}$ gives $|\partial_x^jF|\le C_jNw^{-j}$ for $0\le j\le3$. Thus \eqref{eq:ou-observable-cost} applies with $A_N=C$. Combining it with \eqref{eq:EG-GOE} and using $3\fc<\varepsilon_\lambda-\gamma$, we obtain 
\begin{equation}\label{eq:EG-GOE2}
 \E F(H)\le \E F(H(\tg))+CN\lambda\tg+N^{-D}
 \le C\bigl(N^{-3\fc}+N^{\gamma-\varepsilon_\lambda}\bigr)+N^{-D}
 \le CN^{-3\fc}.
\end{equation}

Let $(\psi_i)$ be an orthonormal eigenbasis of $H$ with eigenvalues $(\lambda_i)$. Since
$\mathbf1_{I_w}(\lambda_i)\le 2w^2/((\lambda_i-E)^2+w^2)$, the spectral expansion of $F(H)$ and \eqref{eq:EG-GOE2} give, for $P=\mathbf1_{I_w}(H)$,
\[
 \E\|PA^\circ P\|_{\rm HS}^2
 =\E\sum_{\lambda_i,\lambda_j\in I_w}|\avg{\psi_i,A^\circ\psi_j}|^2
 \le 4\E F(H)\le CN^{-3\fc}.
\]
This proves the first bound in \eqref{eq:que-general-compression}. The second follows from Markov's inequality. 

\bibliographystyle{abbrv}
\bibliography{ref}

\begin{thebibliography}{100}

\bibitem{AbouChacraThouless1974}
R.~Abou-Chacra and D.~J. Thouless.
\newblock Self-consistent theory of localization. {II}. localization near the
  band edges.
\newblock {\em J. Phys. C}, 7:65--75, 1974.

\bibitem{AbouChacra1973}
R.~Abou-Chacra, D.~J. Thouless, and P.~W. Anderson.
\newblock A selfconsistent theory of localization.
\newblock {\em J. Phys. C}, 6:1734--1752, 1973.

\bibitem{PRL_Anderson}
E.~Abrahams, P.~W. Anderson, D.~C. Licciardello, and T.~V. Ramakrishnan.
\newblock Scaling theory of localization: Absence of quantum diffusion in two
  dimensions.
\newblock {\em Phys. Rev. Lett.}, 42:673--676, 1979.

\bibitem{Bethe-Anderson}
A.~Aggarwal and P.~Lopatto.
\newblock Mobility edge for the {A}nderson model on the {B}ethe lattice.
\newblock {\em arXiv:2503.08949}, 2025.

\bibitem{Aizenman1994}
M.~Aizenman.
\newblock Localization at weak disorder: Some elementary bounds.
\newblock {\em Rev. Math. Phys.}, 06(05a):1163--1182, 1994.

\bibitem{AENSS2006}
M.~Aizenman, A.~Elgart, S.~Naboko, J.~H. Schenker, and G.~Stolz.
\newblock Moment analysis for localization in random {Schr{\"o}dinger}
  operators.
\newblock {\em Invent. Math.}, 163:343--413, 2006.

\bibitem{AizenmanEtAl2009Bernoulli}
M.~Aizenman, F.~Germinet, A.~Klein, and S.~Warzel.
\newblock On {Bernoulli} decompositions for random variables, concentration
  bounds, and spectral localization.
\newblock {\em Probab. Theory Related Fields}, 143:219--238, 2009.

\bibitem{Aizenman1993}
M.~Aizenman and S.~Molchanov.
\newblock {Localization at large disorder and at extreme energies: an
  elementary derivation}.
\newblock {\em Comm. Math. Phys.}, 157(2):245--278, 1993.

\bibitem{ASFH2001}
M.~Aizenman, J.~H. Schenker, R.~M. Friedrich, and D.~Hundertmark.
\newblock Finite-volume fractional-moment criteria for {Anderson} localization.
\newblock {\em Comm. Math. Phys.}, 224(1):219--253, 2001.

\bibitem{ASW2006}
M.~Aizenman, R.~Sims, and S.~Warzel.
\newblock Stability of the absolutely continuous spectrum of random
  {Schr\"odinger} operators on tree graphs.
\newblock {\em Probab. Theory Related Fields}, 136(3):363--394, 2006.

\bibitem{AizenmanWarzel2009Levels}
M.~Aizenman and S.~Warzel.
\newblock On the joint distribution of energy levels of random
  {Schr{\"o}dinger} operators.
\newblock {\em J. Phys. A}, 42:045201, 2009.

\bibitem{AizenmanWarzel2011Bounded}
M.~Aizenman and S.~Warzel.
\newblock Absence of mobility edge for the {Anderson} random potential on tree
  graphs at weak disorder.
\newblock {\em EPL}, 96:37004, 2011.

\bibitem{Bethe_PRL}
M.~Aizenman and S.~Warzel.
\newblock Extended states in a {L}ifshitz tail regime for random
  {S}chr\"odinger operators on trees.
\newblock {\em Phys. Rev. Lett.}, 106:136804, 2011.

\bibitem{AizenmanWarzel2012Ballistic}
M.~Aizenman and S.~Warzel.
\newblock Absolutely continuous spectrum implies ballistic transport for
  quantum particles in a random potential on tree graphs.
\newblock {\em J. Math. Phys.}, 53:095205, 2012.

\bibitem{aizenman2013resonant}
M.~Aizenman and S.~Warzel.
\newblock Resonant delocalization for random {S}chr{\"o}dinger operators on
  tree graphs.
\newblock {\em J. Eur. Math. Soc. (JEMS)}, 15(4):1167--1222, 2013.

\bibitem{Aizenman_book}
M.~Aizenman and S.~Warzel.
\newblock {\em Random operators: disorder effects on quantum spectra and
  dynamics}, volume 168 of {\em Graduate Studies in Mathematics}.
\newblock American Mathematical Society, Providence, 2015.

\bibitem{Quadratic_vector}
O.~H. Ajanki, L.~Erd{\H{o}}s, and T.~Kr{\"u}ger.
\newblock Quadratic vector equations on complex upper half-plane.
\newblock {\em Mem. Amer. Math. Soc.}, 261(1261), 2019.

\bibitem{AnantharamanSabri2017}
N.~Anantharaman and M.~Sabri.
\newblock Quantum ergodicity for the {Anderson} model on regular graphs.
\newblock {\em J. Math. Phys.}, 58:091901, 2017.

\bibitem{AnantharamanSabri2019}
N.~Anantharaman and M.~Sabri.
\newblock Quantum ergodicity on graphs: from spectral to spatial
  delocalization.
\newblock {\em Ann. of Math. (2)}, 189:753--835, 2019.

\bibitem{Anderson}
P.~W. Anderson.
\newblock Absence of diffusion in certain random lattices.
\newblock {\em Phys. Rev.}, 109:1492--1505, 1958.

\bibitem{ArrasBordenave2023}
A.~Arras and C.~Bordenave.
\newblock Existence of absolutely continuous spectrum for {Galton--Watson}
  random trees.
\newblock {\em Comm. Math. Phys.}, 403:495--527, 2023.

\bibitem{BaoErdosSchnelli}
Z.~Bao, L.~Erd{\H{o}}s, and K.~Schnelli.
\newblock Local stability of the free additive convolution.
\newblock {\em J. Funct. Anal.}, 271(3):672--719, 2016.

\bibitem{Bapst2014}
V.~Bapst.
\newblock The large connectivity limit of the {Anderson} model on tree graphs.
\newblock {\em J. Math. Phys.}, 55:092101, 2014.

\bibitem{BarbarouxCombesHislop1997}
J.-M. Barbaroux, J.-M. Combes, and P.~D. Hislop.
\newblock Localization near band edges for random {Schr\"odinger} operators.
\newblock {\em Helv. Phys. Acta}, 70:16--43, 1997.

\bibitem{BarezLong2026Gaussian}
S.~Barez and C.~D. Long.
\newblock Extended states and localized tails in the three-dimensional
  {Gaussian} {Anderson} model.
\newblock \href{https://hexagonmath.org/2612.00538v1}{Hexagon:2612.00538v1},
  2026.

\bibitem{Biane}
P.~Biane.
\newblock On the free convolution with a semi-circular distribution.
\newblock {\em Indiana Univ. Math. J.}, 46(3):705--718, 1997.

\bibitem{BinderGoldsteinVoda2015}
I.~Binder, M.~Goldstein, and M.~Voda.
\newblock On fluctuations and localization length for the {Anderson} model on a
  strip.
\newblock {\em J. Spectr. Theory}, 5:193--225, 2015.

\bibitem{BDH2025}
A.~Black, R.~Drogin, and F.~Hern{\'a}ndez.
\newblock Self-consistent equations and quantum diffusion for the {Anderson}
  model.
\newblock {\em arXiv:2506.06468}, 2025.

\bibitem{Black:2025CMP}
A.~Black, R.~Drogin, and F.~Hern{\'a}ndez.
\newblock Tail bounds for the dyson series of random schr{\"o}dinger equations.
\newblock {\em Comm. Math. Phys.}, 406(12):320, 2025.

\bibitem{Borland1963TheNature}
R.~E. Borland.
\newblock The nature of the electronic states in disordered one-dimensional
  systems.
\newblock {\em Proc. Roy. Soc. London Ser. A}, 274(1359):529--545, 1963.

\bibitem{bourgade2016fixed}
P.~Bourgade, L.~Erd{\H{o}}s, H.-T. Yau, and J.~Yin.
\newblock Fixed energy universality for generalized wigner matrices.
\newblock {\em Comm. Pure Appl. Math.}, 69(10):1815--1881, 2016.

\bibitem{BourgadeHuang2026Loops}
P.~Bourgade and J.~Huang.
\newblock Loop equations characterize random matrix statistics.
\newblock {\em arXiv:2607.07617}, 2026.

\bibitem{Bourgain2002Random}
J.~Bourgain.
\newblock On random {Schr{\"o}dinger} operators on {$\mathbb{Z}^2$}.
\newblock {\em Discrete Contin. Dyn. Syst.}, 8:1--15, 2002.

\bibitem{Bourgain2004Bernoulli}
J.~Bourgain.
\newblock On localization for lattice {Schr{\"o}dinger} operators involving
  {Bernoulli} variables.
\newblock In {\em Geometric Aspects of Functional Analysis}, volume 1850 of
  {\em Lecture Notes in Math.}, pages 77--99. Springer, Berlin, 2004.

\bibitem{Bourgain2005Bernoulli}
J.~Bourgain.
\newblock {Anderson}--{Bernoulli} models.
\newblock {\em Mosc. Math. J.}, 5:523--536, 2005.

\bibitem{Bourgain2013Strip}
J.~Bourgain.
\newblock A lower bound for the {Lyapounov} exponents of the random
  {Schr{\"o}dinger} operator on a strip.
\newblock {\em J. Stat. Phys.}, 153:1--9, 2013.

\bibitem{Bourgain2005}
J.~Bourgain and C.~Kenig.
\newblock On localization in the continuous {A}nderson-{B}ernoulli model in
  higher dimension.
\newblock {\em Invent. Math.}, 161(2):389--426, 2005.

\bibitem{BucajEtAl2019}
V.~Bucaj, D.~Damanik, J.~Fillman, V.~Gerbuz, T.~VandenBoom, F.~Wang, and
  Z.~Zhang.
\newblock Localization for the one-dimensional {Anderson} model via positivity
  and large deviations for the {Lyapunov} exponent.
\newblock {\em Trans. Amer. Math. Soc.}, 372:3619--3667, 2019.

\bibitem{Carmona1982_Duke}
R.~Carmona.
\newblock {Exponential localization in one dimensional disordered systems}.
\newblock {\em Duke Math. J.}, 49(1):191--213, 1982.

\bibitem{Carmona1987}
R.~Carmona, A.~Klein, and F.~Martinelli.
\newblock Anderson localization for {B}ernoulli and other singular potentials.
\newblock {\em Comm. Math. Phys.}, 108(1):41--66, 1987.

\bibitem{CarLa1990}
R.~Carmona and J.~Lacroix.
\newblock {\em Spectral Theory of Random {S}chr{\"o}dinger Operators}.
\newblock Birkh{\"a}user, Boston, 1990.

\bibitem{PhysRevLett.64.5}
G.~Casati, I.~Guarneri, F.~Izrailev, and R.~Scharf.
\newblock Scaling behavior of localization in quantum chaos.
\newblock {\em Phys. Rev. Lett.}, 64:5--8, 1990.

\bibitem{PhysRevLett.64.1851}
G.~Casati, L.~Molinari, and F.~Izrailev.
\newblock Scaling properties of band random matrices.
\newblock {\em Phys. Rev. Lett.}, 64:1851--1854, 1990.

\bibitem{Chen2005}
T.~Chen.
\newblock Localization lengths and {Boltzmann} limit for the {Anderson} model
  at small disorders in dimension 3.
\newblock {\em J. Stat. Phys.}, 120(1--2):279--337, 2005.

\bibitem{CombesThomas1973}
J.-M. Combes and L.~Thomas.
\newblock Asymptotic behaviour of eigenfunctions for multiparticle
  {Schr{\"o}dinger} operators.
\newblock {\em Comm. Math. Phys.}, 34:251--270, 1973.

\bibitem{Damanik2002}
D.~Damanik, R.~Sims, and G.~Stolz.
\newblock {Localization for one-dimensional, continuum, {B}ernoulli-{A}nderson
  models}.
\newblock {\em Duke Math. J.}, 114(1):59--100, 2002.

\bibitem{DelyonLevySouillard1985}
F.~Delyon, Y.~L{\'e}vy, and B.~Souillard.
\newblock {Anderson} localization for multi-dimensional systems at large
  disorder or large energy.
\newblock {\em Comm. Math. Phys.}, 100:463--470, 1985.

\bibitem{DingSmart2020}
J.~Ding and C.~Smart.
\newblock Localization near the edge for the {A}nderson {B}ernoulli model on
  the two dimensional lattice.
\newblock {\em Invent. Math.}, 219(2):467--506, 2020.

\bibitem{DS2025}
R.~Drogin and C.~K. Smart.
\newblock The regular tree {Anderson} model at low disorder.
\newblock {\em arXiv:2511.10564}, 2025.

\bibitem{DYYY25_d3}
S.~Dubova, F.~Yang, H.-T. Yau, and J.~Yin.
\newblock Delocalization of non-mean-field random matrices in dimensions $d\ge
  3$.
\newblock {\em arXiv:2507.20274}, 2025.

\bibitem{DY}
S.~Dubova and K.~Yang.
\newblock {Quantum diffusion and delocalization in one-dimensional band
  matrices via the flow method}.
\newblock {\em arXiv:2412.15207}, 2024.

\bibitem{DYYY25}
S.~Dubova, K.~Yang, H.-T. Yau, and J.~Yin.
\newblock Delocalization of two-dimensional random band matrices.
\newblock {\em arXiv:2503.07606}, 2025.

\bibitem{Dyson1962BM}
F.~J. Dyson.
\newblock A {Brownian}-motion model for the eigenvalues of a random matrix.
\newblock {\em J. Math. Phys.}, 3:1191--1198, 1962.

\bibitem{Efetov1982Metallic}
K.~B. Efetov.
\newblock Statistics of the levels in small metallic particles.
\newblock {\em Sov. Phys. JETP}, 56:467--475, 1982.

\bibitem{ElgartKlein2019}
A.~Elgart and A.~Klein.
\newblock Eigensystem multiscale analysis for {Anderson} localization in energy
  intervals.
\newblock {\em J. Spectr. Theory}, 9:711--765, 2019.

\bibitem{erdos2013delocalization}
L.~Erdos, A.~Knowles, H.-T. Yau, and J.~Yin.
\newblock Delocalization and diffusion profile for random band matrices.
\newblock {\em Comm. Math. Phys.}, 323(1):367--416, 2013.

\bibitem{ErdPecRamSchYau2010}
L.~Erd{\H{o}}s, S.~P{\'e}ch{\'e}, J.~A. Ram{\'{\i}}rez, B.~Schlein, and H.-T.
  Yau.
\newblock Bulk universality for {Wigner} matrices.
\newblock {\em Comm. Pure Appl. Math.}, 63(7):895--925, 2010.

\bibitem{erdHos2025zigzag}
L.~Erd{\H{o}}s and V.~Riabov.
\newblock The zigzag strategy for random band matrices.
\newblock {\em arXiv:2506.06441}, 2025.

\bibitem{ESY2007}
L.~Erd{\H{o}}s, M.~Salmhofer, and H.-T. Yau.
\newblock Quantum diffusion for the {Anderson} model in the scaling limit.
\newblock {\em Ann. Henri Poincar{\'e}}, 8(4):621--685, 2007.

\bibitem{ESY2007Recollisions}
L.~Erd{\H o}s, M.~Salmhofer, and H.-T. Yau.
\newblock Quantum diffusion of the random {Schr{\"o}dinger} evolution in the
  scaling limit {II}. the recollision diagrams.
\newblock {\em Comm. Math. Phys.}, 271:1--53, 2007.

\bibitem{ESY2008}
L.~Erd{\H o}s, M.~Salmhofer, and H.-T. Yau.
\newblock {Quantum diffusion of the random Schr{\"o}dinger evolution in the
  scaling limit}.
\newblock {\em Acta Math.}, 200(2):211 -- 277, 2008.

\bibitem{ErdSchYau2011}
L.~Erd{\H{o}}s, B.~Schlein, and H.-T. Yau.
\newblock Universality of random matrices and local relaxation flow.
\newblock {\em Invent. Math.}, 185(1):75--119, 2011.

\bibitem{erdHos2012local}
L.~Erd{\H{o}}s, B.~Schlein, H.-T. Yau, and J.~Yin.
\newblock The local relaxation flow approach to universality of the local
  statistics for random matrices.
\newblock {\em Ann. Inst. Henri Poincar{\'e} Probab. Stat.}, 48(1):1--46, 2012.

\bibitem{ErdosYau2000Boltzmann}
L.~Erd{\H o}s and H.-T. Yau.
\newblock Linear {Boltzmann} equation as the weak coupling limit of a random
  {Schr{\"o}dinger} equation.
\newblock {\em Comm. Pure Appl. Math.}, 53:667--735, 2000.

\bibitem{erdHos2017dynamical}
L.~Erd{\H{o}}s and H.-T. Yau.
\newblock {\em A dynamical approach to random matrix theory}, volume~28.
\newblock American Mathematical Soc., 2017.

\bibitem{erdHos2012bulk}
L.~Erd{\H{o}}s, H.-T. Yau, and J.~Yin.
\newblock Bulk universality for generalized {Wigner} matrices.
\newblock {\em Probab. Theory Related Fields}, 154(1):341--407, 2012.

\bibitem{evers2008anderson}
F.~Evers and A.~D. Mirlin.
\newblock Anderson transitions.
\newblock {\em Rev. Modern Phys.}, 80(4):1355--1417, 2008.

\bibitem{PhysRevLett.66.986}
M.~Feingold, D.~M. Leitner, and M.~Wilkinson.
\newblock Spectral statistics in semiclassical random-matrix ensembles.
\newblock {\em Phys. Rev. Lett.}, 66:986--989, 1991.

\bibitem{FroeseHaslerSpitzer2007}
R.~Froese, D.~Hasler, and W.~Spitzer.
\newblock Absolutely continuous spectrum for the {Anderson} model on a tree: a
  geometric proof of {Klein}'s theorem.
\newblock {\em Comm. Math. Phys.}, 269:239--257, 2007.

\bibitem{FroeseHaslerSpitzer2009}
R.~Froese, D.~Hasler, and W.~Spitzer.
\newblock Absolutely continuous spectrum for a random potential on a tree with
  strong transverse correlations and large weighted loops.
\newblock {\em Rev. Math. Phys.}, 21:709--733, 2009.

\bibitem{FroSpen_1985}
J.~Fr{\"o}hlich, F.~Martinelli, E.~Scoppola, and T.~Spencer.
\newblock {Constructive proof of localization in the Anderson tight binding
  model}.
\newblock {\em Comm. Math. Phys.}, 101(1):21--46, 1985.

\bibitem{FroSpen_1983}
J.~Fr{\"o}hlich and T.~Spencer.
\newblock {Absence of diffusion in the Anderson tight binding model for large
  disorder or low energy}.
\newblock {\em Comm. Math. Phys.}, 88(2):151--184, 1983.

\bibitem{FuWang2026Diffusion}
H.~Fu and S.~Wang.
\newblock Fixed-time quantum diffusion for the weakly disordered {Anderson}
  model.
\newblock
  \href{https://hexagonmath.org/pdf/2612.03607v1}{Hexagon:2612.03607v1}, 2026.

\bibitem{GerminetDeBievre1998}
F.~Germinet and S.~{De Bi{\`e}vre}.
\newblock Dynamical localization for discrete and continuous random
  {Schr\"odinger} operators.
\newblock {\em Comm. Math. Phys.}, 194:323--341, 1998.

\bibitem{GerminetKlein2001}
F.~Germinet and A.~Klein.
\newblock Bootstrap multiscale analysis and localization in random media.
\newblock {\em Comm. Math. Phys.}, 222:415--448, 2001.

\bibitem{Germinet2013}
F.~Germinet and A.~Klein.
\newblock {A comprehensive proof of localization for continuous Anderson models
  with singular random potentials}.
\newblock {\em J. Eur. Math. Soc. (JEMS)}, 15(1):53--143, 2013.

\bibitem{GMP}
I.~Y. Gol'dshtein, S.~A. Molchanov, and L.~A. Pastur.
\newblock A pure point spectrum of the stochastic one-dimensional
  {S}chr{\"o}dinger operator.
\newblock {\em Funct. Anal. Appl.}, 11(1):1--8, 1977.

\bibitem{HeHuangWang2026}
Y.~He, J.~Huang, and X.~Wang.
\newblock Bulk universality of random regular graphs.
\newblock {\em arXiv:2610.08127}, 2026.

\bibitem{HenheikKnowles2026Bernoulli}
J.~Henheik and A.~Knowles.
\newblock {Bernoulli} flow for {Erd{\H{o}}s--R{\'e}nyi} graphs.
\newblock \href{https://arxiv.org/abs/2609.15566v1}{arXiv:2609.15566v1}, 2026.

\bibitem{Hernandez2024Semigroup}
F.~Hern{\'a}ndez.
\newblock Quantum diffusion via an approximate semigroup property.
\newblock {\em Probab. Math. Phys.}, 5:1039--1184, 2024.

\bibitem{Hurtado2026}
O.~Hurtado.
\newblock Localization and unique continuation for non-stationary
  {Schr{\"o}dinger} operators on the {2D} lattice.
\newblock {\em Comm. Math. Phys.}, 407:64, 2026.

\bibitem{Hurtado2026ThreeDimensions}
O.~Hurtado.
\newblock Localization for non-stationary {Anderson} models in three
  dimensions.
\newblock \href{https://arxiv.org/abs/2603.17810}{arXiv:2603.17810}, 2026.

\bibitem{ishii1973localization}
K.~Ishii.
\newblock Localization of eigenstates and transport phenomena in the
  one-dimensional disordered system.
\newblock {\em Progr. Theoret. Phys. Suppl.}, 53:77--138, 1973.

\bibitem{JaksicLast2000}
V.~Jak{\v{s}}i{\'c} and Y.~Last.
\newblock Spectral structure of {Anderson} type {Hamiltonians}.
\newblock {\em Invent. Math.}, 141:561--577, 2000.

\bibitem{JaksicLast2026Bethe}
V.~Jak{\v s}i{\'c} and Y.~Last.
\newblock Extended states on the {Bethe} lattice revisited.
\newblock {\em arXiv:2610.11611}, 2026.

\bibitem{JLW2026}
V.~Jak{\v s}i{\'c}, Y.~Last, and S.~Warzel.
\newblock A note on extended states on the {Bethe} lattice.
\newblock {\em arXiv:2609.06987}, 2026.

\bibitem{JitomirskayaZhu2019}
S.~Jitomirskaya and X.~Zhu.
\newblock Large deviations of the {Lyapunov} exponent and localization for the
  {1D} {Anderson} model.
\newblock {\em Comm. Math. Phys.}, 370:311--324, 2019.

\bibitem{Kirsch2007}
W.~Kirsch.
\newblock An invitation to random {S}chroedinger operators.
\newblock {\em arXiv:0709.3707}, 2007.

\bibitem{Klein1994}
A.~Klein.
\newblock Absolutely continuous spectrum in the {Anderson} model on the {Bethe}
  lattice.
\newblock {\em Math. Res. Lett.}, 1(4):399--407, 1994.

\bibitem{Klein1996Spreading}
A.~Klein.
\newblock Spreading of wave packets in the {Anderson} model on the {Bethe}
  lattice.
\newblock {\em Comm. Math. Phys.}, 177:755--773, 1996.

\bibitem{Klein1998}
A.~Klein.
\newblock Extended states in the {Anderson} model on the {Bethe} lattice.
\newblock {\em Adv. Math.}, 133(1):163--184, 1998.

\bibitem{KorotyaevMoller2019}
E.~Korotyaev and J.~S. M{\o}ller.
\newblock Weighted estimates for the {Laplacian} on the cubic lattice.
\newblock {\em Ark. Mat.}, 57(2):397--428, 2019.

\bibitem{KotaniNakano2014}
S.~Kotani and F.~Nakano.
\newblock Level statistics of one-dimensional {Schr{\"o}dinger} operators with
  random decaying potential.
\newblock In Z.-Q. Chen, N.~Jacob, M.~Takeda, and T.~Uemura, editors, {\em
  Festschrift {Masatoshi Fukushima}: In Honor of {Masatoshi Fukushima}'s
  Sanju}, volume~17 of {\em Interdisciplinary Mathematical Sciences}, pages
  343--373. World Scientific, 2014.

\bibitem{KritchevskiValkoVirag2012}
E.~Kritchevski, B.~Valk{\'o}, and B.~Vir{\'a}g.
\newblock The scaling limit of the critical one-dimensional random
  {Schr{\"o}dinger} operator.
\newblock {\em Comm. Math. Phys.}, 314(3):775--806, 2012.

\bibitem{KunzSou}
H.~Kunz and B.~Souillard.
\newblock Sur le spectre des op{\'e}rateurs aux diff{\'e}rences finies
  al{\'e}atoires.
\newblock {\em Comm. Math. Phys.}, 78(2):201--246, 1980.

\bibitem{2D_Band}
X.~Lai and F.~Yang.
\newblock Localization lengths for two-dimensional random band matrices:
  Exponential lower bounds.
\newblock {\em arXiv:2609.24426}, 2026.

\bibitem{LANDON20191137}
B.~Landon, P.~Sosoe, and H.-T. Yau.
\newblock Fixed energy universality of dyson brownian motion.
\newblock {\em Adv. Math.}, 346:1137--1332, 2019.

\bibitem{LanYau2015}
B.~Landon and H.-T. Yau.
\newblock Convergence of local statistics of {D}yson {B}rownian motion.
\newblock {\em Comm. Math. Phys.}, 355(3):949--1000, 2017.

\bibitem{LeeRamakrishnan1985}
P.~A. Lee and T.~V. Ramakrishnan.
\newblock Disordered electronic systems.
\newblock {\em Rev. Modern Phys.}, 57:287--337, 1985.

\bibitem{Li2022LargeDisorder}
L.~Li.
\newblock {Anderson}--{Bernoulli} localization at large disorder on the {2D}
  lattice.
\newblock {\em Comm. Math. Phys.}, 393:151--214, 2022.

\bibitem{LiLiuZhang2026}
L.~Li, S.~Liu, and L.~Zhang.
\newblock Localization near the edge for the lattice {Anderson-Bernoulli} model
  on general dimension.
\newblock {\em arXiv:2609.30209}, 2026.

\bibitem{LiZhang2019}
L.~Li and L.~Zhang.
\newblock {Anderson–Bernoulli localization on the three-dimensional lattice
  and discrete unique continuation principle}.
\newblock {\em Duke Math. J.}, 171(2):327--415, 2022.

\bibitem{LifshitsGredeskulPastur1988}
I.~M. Lifshits, S.~A. Gredeskul, and L.~A. Pastur.
\newblock {\em Introduction to the Theory of Disordered Systems}.
\newblock Wiley, New York, 1988.

\bibitem{LiuLopatto2026Mobility}
S.~Liu and P.~Lopatto.
\newblock Mobility edge for the {Anderson} model on random regular graphs.
\newblock \href{https://arxiv.org/abs/2603.14230}{arXiv:2603.14230}, 2026.

\bibitem{LiuShiZhang2025Alloy}
S.~Liu, Y.~Shi, and Z.~Zhang.
\newblock On localization for the alloy-type {Anderson}--{Bernoulli} model with
  long-range hopping.
\newblock \href{https://arxiv.org/abs/2508.12714}{arXiv:2508.12714}, 2025.

\bibitem{LiuShiZhang2026Percolation}
S.~Liu, Y.~Shi, and Z.~Zhang.
\newblock Absolutely continuous spectrum for the {Anderson}--{Bernoulli} model
  at large disorder and quantum percolation in high dimensions.
\newblock \href{https://hexagonmath.org/2612.03331v2}{Hexagon:2612.03331v2},
  2026.

\bibitem{LiuShiZhang2026Hierarchical}
S.~Liu, Y.~Shi, and Z.~Zhang.
\newblock {Anderson} localization for the hierarchical {Anderson}--{Bernoulli}
  model on {$\mathbb{Z}^d$}.
\newblock \href{https://arxiv.org/abs/2604.18989}{arXiv:2604.18989}, 2026.

\bibitem{LiuShiZhang2026LongRange}
S.~Liu, Y.~Shi, and Z.~Zhang.
\newblock Localization and unique continuation for the {Anderson}--{Bernoulli}
  model with long-range hopping on {$\mathbb{Z}$}.
\newblock \href{https://arxiv.org/abs/2607.03472}{arXiv:2607.03472}, 2026.

\bibitem{Marx2011}
C.~A. Marx.
\newblock Continuity of spectral averaging.
\newblock {\em Proc. Amer. Math. Soc.}, 139:283--291, 2011.

\bibitem{MillerDerrida1994}
J.~Miller and B.~Derrida.
\newblock Weak-disorder expansion for the {Anderson} model on a tree.
\newblock {\em J. Stat. Phys.}, 75:357--388, 1994.

\bibitem{Minami1996}
N.~Minami.
\newblock Local fluctuation of the spectrum of a multidimensional {Anderson}
  tight binding model.
\newblock {\em Comm. Math. Phys.}, 177(3):709--725, 1996.

\bibitem{MirlinFyodorov1991Bethe}
A.~D. Mirlin and Y.~V. Fyodorov.
\newblock Localization transition in the {Anderson} model on the {Bethe}
  lattice: spontaneous symmetry breaking and correlation functions.
\newblock {\em Nuclear Phys. B}, 366:507--532, 1991.

\bibitem{Molchanov1981}
S.~A. Molchanov.
\newblock The local structure of the spectrum of the one-dimensional
  {Schr{\"o}dinger} operator.
\newblock {\em Comm. Math. Phys.}, 78(3):429--446, 1981.

\bibitem{mott1961theory}
N.~F. Mott and W.~D. Twose.
\newblock The theory of impurity conduction.
\newblock {\em Adv. Phys.}, 10(38):107--163, 1961.

\bibitem{Nakano2014GaussianBeta}
F.~Nakano.
\newblock Level statistics for one-dimensional {Schr{\"o}dinger} operators and
  {Gaussian} beta ensemble.
\newblock {\em J. Stat. Phys.}, 156:66--93, 2014.

\bibitem{OpenAI2026AbsolutelyContinuous}
{OpenAI}.
\newblock Absolutely continuous spectrum for weak-disorder {Anderson} models in
  dimensions at least three.
\newblock
  \href{https://github.com/openai/math/blob/main/preprints/Absolutely-Continuous-Spectrum-for-Weak-Disorder-Anderson-Models-in-Dimensions-at-Least-Three-September-23-2026/paper.pdf}{OpenAI
  Math Release preprint}, Oct. 2026.

\bibitem{OpenAI2026RegularGraphDisorder}
{OpenAI}.
\newblock Fixed-energy universality for weak {Anderson} disorder on random
  regular graphs.
\newblock
  \href{https://github.com/openai/math/blob/main/preprints/Fixed-energy-universality-for-weak-Anderson-disorder-on-random-regular-graphs-October-5-2026/fixed-energy-universality-weak-anderson-disorder-random-regular-graphs.pdf}{OpenAI
  Math Release preprint}, Oct. 2026.

\bibitem{OpenAI2026RegularGraphs}
{OpenAI}.
\newblock {GOE} bulk universality for fixed-degree random regular graphs.
\newblock
  \href{https://github.com/openai/math/blob/main/preprints/GOE-bulk-universality-for-fixed-degree-random-regular-graphs-September-23-2026/paper.pdf}{OpenAI
  Math Release preprint}, Sept. 2026.

\bibitem{OpenAI2026PurePoint}
{OpenAI}.
\newblock Pure-point spectrum for the two-dimensional anderson model at every
  positive disorder.
\newblock
  \href{https://github.com/openai/math/blob/main/preprints/Pure-Point-Spectrum-for-the-Two-Dimensional-Anderson-Model-at-Every-Positive-Disorder-September-23-2026/paper.pdf}{OpenAI
  Math Release preprint}, Oct. 2026.

\bibitem{PascazioScardicchioTarzia2023}
S.~Pascazio, A.~Scardicchio, and M.~Tarzia.
\newblock Anderson localization on the {Bethe} lattice.
\newblock In {\em Spin Glass Theory and Far Beyond: Replica Symmetry Breaking
  After 40 Years}, pages 335--352. World Scientific, 2023.

\bibitem{PasturFigotin1992}
L.~Pastur and A.~Figotin.
\newblock {\em Spectra of Random and Almost-Periodic Operators}, volume 297 of
  {\em Grundlehren der mathematischen Wissenschaften}.
\newblock Springer-Verlag, Berlin, 1992.

\bibitem{RangamaniZhu2025}
N.~Rangamani and X.~Zhu.
\newblock Dynamical localization for the singular {Anderson} model in
  {$\mathbb{Z}^d$}.
\newblock {\em J. Math. Phys.}, 66:023505, 2025.

\bibitem{Sadel2018Antitrees}
C.~Sadel.
\newblock {GOE} statistics for {Anderson} models on antitrees and thin boxes in
  {$\mathbb Z^3$} with deformed {Laplacian}.
\newblock {\em Electron. J. Probab.}, 23(76):1--24, 2018.

\bibitem{SadelVirag2016}
C.~Sadel and B.~Vir{\'a}g.
\newblock A central limit theorem for products of random matrices and {GOE}
  statistics for the {Anderson} model on long boxes.
\newblock {\em Comm. Math. Phys.}, 343(3):881--919, 2016.

\bibitem{SchlagShubinWolff2002}
W.~Schlag, C.~Shubin, and T.~Wolff.
\newblock Frequency concentration and localization lengths for the {Anderson}
  model at small disorders.
\newblock {\em J. Anal. Math.}, 88:173--220, 2002.

\bibitem{ShklovskiiEtAl1993}
B.~I. Shklovskii, B.~Shapiro, B.~R. Sears, P.~Lambrianides, and H.~B. Shore.
\newblock Statistics of spectra of disordered systems near the metal-insulator
  transition.
\newblock {\em Phys. Rev. B}, 47:11487--11490, 1993.

\bibitem{SimonWolff}
B.~Simon and T.~Wolff.
\newblock Singular continuous spectrum under rank one perturbations and
  localization for random {Hamiltonians}.
\newblock {\em Comm. Pure Appl. Math.}, 39(1):75--90, 1986.

\bibitem{Spohn1977Transport}
H.~Spohn.
\newblock Derivation of the transport equation for electrons moving through
  random impurities.
\newblock {\em J. Stat. Phys.}, 17:385--412, 1977.

\bibitem{Stollmann2001}
P.~Stollmann.
\newblock {\em Caught by Disorder: Bound States in Random Media}, volume~20 of
  {\em Progress in Mathematical Physics}.
\newblock Birkh{\"a}user, Boston, 2001.

\bibitem{Stolz2011}
G.~Stolz.
\newblock An introduction to the mathematics of {Anderson} localization.
\newblock In {\em Entropy and the Quantum {II}}, volume 552 of {\em
  Contemporary Mathematics}, pages 71--108. American Mathematical Society,
  Providence, 2011.

\bibitem{Tropp2011Freedman}
J.~A. Tropp.
\newblock {Freedman}'s inequality for matrix martingales.
\newblock {\em Electron. Commun. Probab.}, 16:262--270, 2011.

\bibitem{ValkoVirag2009Carousel}
B.~Valk{\'o} and B.~Vir{\'a}g.
\newblock Continuum limits of random matrices and the {Brownian} carousel.
\newblock {\em Invent. Math.}, 177:463--508, 2009.

\bibitem{ValkoVirag2014}
B.~Valk{\'o} and B.~Vir{\'a}g.
\newblock Random {Schr{\"o}dinger} operators on long boxes, noise explosion and
  the {GOE}.
\newblock {\em Trans. Amer. Math. Soc.}, 366(7):3709--3728, 2014.

\bibitem{vonDreifusKlein1989}
H.~von Dreifus and A.~Klein.
\newblock A new proof of localization in the {Anderson} tight binding model.
\newblock {\em Comm. Math. Phys.}, 124:285--299, 1989.

\bibitem{Sooster2019}
P.~von Soosten and S.~Warzel.
\newblock Non-ergodic delocalization in the {R}osenzweig--{P}orter model.
\newblock {\em Lett. Math. Phys.}, 109(4):905--922, 2019.

\bibitem{10.1214/19-ECP278}
P.~von Soosten and S.~Warzel.
\newblock {Random characteristics for Wigner matrices}.
\newblock {\em Electron. Commun. Probab.}, 24:1--12, 2019.

\bibitem{Warzel2013Bethe}
S.~Warzel.
\newblock Surprises in the phase diagram of the {Anderson} model on the {Bethe}
  lattice.
\newblock In {\em XVIIth International Congress on Mathematical Physics}, pages
  239--253. World Scientific, 2013.

\bibitem{Wegner1981DOS}
F.~Wegner.
\newblock Bounds on the density of states in disordered systems.
\newblock {\em Z. Phys. B}, 44:9--15, 1981.

\bibitem{Xu:2024aa}
C.~Xu, F.~Yang, H.-T. Yau, and J.~Yin.
\newblock Bulk universality and quantum unique ergodicity for random band
  matrices in high dimensions.
\newblock {\em Ann. Probab.}, 52(3):765--837, 2024.

\bibitem{yang2022delocalization}
F.~Yang, H.-T. Yau, and J.~Yin.
\newblock Delocalization and quantum diffusion of random band matrices in high
  dimensions {II}: T-expansion.
\newblock {\em Comm. Math. Phys.}, 396(2):527--622, 2022.

\bibitem{yang2021delocalization}
F.~Yang, H.-T. Yau, and J.~Yin.
\newblock Delocalization and quantum diffusion of random band matrices in high
  dimensions {I}: Self-energy renormalization.
\newblock {\em Comm. Math. Phys.}, 407(7):151, 2026.

\bibitem{YY_25}
H.-T. Yau and J.~Yin.
\newblock Delocalization of one-dimensional random band matrices.
\newblock {\em arXiv:2501.01718}, 2025.

\end{thebibliography}
\end{document}